\documentclass[12pt]{article}
\usepackage{iftex}
\ifPDFTeX\usepackage[utf8]{inputenc}\fi
\usepackage{amsmath,amsthm,amssymb}
\usepackage[paperheight=11in,paperwidth=8.5in,outer=1in,inner=1in,bottom=1in,top=1in]{geometry}
\usepackage{booktabs,longtable,array}
\usepackage{tikz}
\usepackage{needspace}
\newtheorem{defi}{Definition}[section]
\newtheorem{rmk}[defi]{Remark}
\newtheorem{prop}[defi]{Proposition}
\newtheorem{thm}[defi]{Theorem}
\newtheorem{eg}[defi]{Example}
\newtheorem{coro}[defi]{Corollary}
\newtheorem{lem}[defi]{Lemma}

\newcommand{\C}{\mathbb C}
\newcommand{\im}{\operatorname{Im}}
\newcommand{\id}{\operatorname{id}}
\newcommand{\Hom}{\operatorname{Hom}}
\newcommand{\End}{\operatorname{End}}
\newcommand{\Tr}{\operatorname{Tr}}
\newcommand{\gr}{\operatorname{gr}}

\newcommand{\lk}{\operatorname{lk}}
\newcommand{\Int}{\operatorname{Int}}
\newcommand{\act}{\mathbin{\triangleright}}
\usepackage[colorlinks,linkcolor=blue]{hyperref}
\hypersetup{
  pdftitle={2-group equivariant Alterfold TQFT},
  pdfauthor={Zixuan Feng; Zhengwei Liu},
  pdfcreator={},
  pdfproducer={}
}
\begin{document}
\title{2-group equivariant Alterfold TQFT}
\author{%
  Zixuan Feng\textsuperscript{1}\qquad Zhengwei Liu\textsuperscript{1,2}\\[0.6em]
  {\small\textsuperscript{1}Tsinghua University, Beijing, China}\\
  {\small\textsuperscript{2}Beijing Institute of Mathematical Sciences and Applications, Beijing, China}\\[0.4em]
  {\small Email (Zixuan Feng): \texttt{fzx22@mails.tsinghua.edu.cn}}\\[0.4em]
  {\small Email (Zhengwei Liu): \texttt{zhengweiliu@mail.tsinghua.edu.cn}}
}
\date{}
\maketitle
\begin{abstract}
We construct $2$-group equivariant Alterfold topological quantum field theories in arbitrary bulk dimension $n+1\ge3$. For a $2$-group presented by a crossed module $\chi$, the input is a $\chi$-equivariant $S^n$-algebra satisfying strong semisimplicity, complete finiteness, and two Morita invariance conditions. Its higher representation theory produces an emergent $\chi$-graded spherical $n$-category. We prove that the state sum yields a well-defined partition function satisfying the global $S^{k-1}$-relations. From this partition function we reconstruct a TQFT with both space and time boundaries. The construction specializes to the ordinary and $G$-equivariant Alterfold theories. In dimension three, we construct sphere algebras from spherical crossed-module graded fusion categories and identify the associated TQFTs with the S\"ozer--Virelizier state-sum HQFTs under the stated finiteness assumptions. This extends the Alterfold higher-algebra construction from group backgrounds to homotopy $2$-types.
\end{abstract}
\tableofcontents

\section{Introduction}

Topological quantum field theory grew out of the interaction between
geometry, topology, and quantum field theory. Atiyah's axioms express
the compatibility of a field theory with cutting and gluing
\cite{atiyah1988topological}, while Witten's work relates quantum
field theory to Donaldson theory and to the Jones polynomial
\cite{Witten88,Witten89}. The Reshetikhin--Turaev and
Turaev--Viro constructions provide fundamental algebraic models in
dimension three \cite{RT91,turaev1992state,barrett1996invariants}.
These developments lead to a general problem: how can local algebraic
data construct field theories in higher dimensions and on manifolds
with additional geometric structures \cite{BD95,Lurie09}? Such structures allow a field
theory to retain symmetry backgrounds, defects, and boundary conditions,
which are essential in both quantum topology and the study of phases
of matter \cite{LW05,KK12}.

The role of symmetry is particularly visible in symmetry-protected
topological (SPT) phases and symmetry-enriched topological (SET) phases \cite{HBFL16}.
Group cohomology and cobordism provide constructions and classification
tools for SPT phases \cite{CGW13,Kapustin14,FH21}. Symmetry fractionalization,
defects, and gauging in SET phases are organized by graded and crossed
categorical structures \cite{barkeshli2019symmetry}; symmetry extensions
also provide constructions of symmetric gapped interfaces
\cite{WWW18}. In tensor category theory, Etingof, Nikshych, and Ostrik
relate extensions of fusion categories to maps into classifying spaces
of higher groupoids \cite{etingof2010fusion}. A theory retaining a
specified symmetry background can distinguish these sectors and study
their behavior under gluing and boundary operations.

The mathematical formulation of fixed backgrounds is Turaev's homotopy
quantum field theory (HQFT), whose manifolds carry maps to a target
space \cite{turaev1999homotopy,Rod02}. For a discrete group $G$, the target is
$K(G,1)$ \cite{Tur00}. Dijkgraaf--Witten theory supplies a fundamental relation
between finite gauge theory and group cohomology
\cite{dijkgraaf1990topological,FQ93}; Turaev and Virelizier construct
three-dimensional state-sum HQFTs from spherical $G$-fusion categories
\cite{turaev20123}. In arbitrary dimension, Feng and Liu construct
$G$-equivariant Alterfold TQFTs from $G$-equivariant $S^n$-algebras,
with both space and time boundaries \cite{FL26}. The present paper
extends that construction from groups to $2$-groups.

The mathematical study of $2$-groups connects crossed modules,
homotopy $2$-types, higher gauge theory, and extension theory \cite{BH91,PT08}.
Baez and Lauda develop their categorical descriptions and cohomological
classification \cite{BL04}. Higher connections and surface transport
are studied by Pfeiffer, Baez and Schreiber, and Baez and Huerta
\cite{Pfeiffer03,BS04,BH11,SW13}; Schommer-Pries studies central extensions
of smooth $2$-groups and constructs a finite-dimensional String
$2$-group \cite{SP11}. Their topological applications include Yetter's
TQFTs from homotopy $2$-types, Porter's extension to homotopy $n$-types,
and the mapping-space and categorical-group constructions of Faria
Martins and Porter \cite{Yetter93,Porter98,FMP07}. S\"ozer and Virelizier
develop monoidal categories graded by crossed modules and construct
three-dimensional HQFTs with target $B\chi$ from spherical
$\chi$-fusion categories \cite{SV23}.

Higher symmetry also plays a substantial role beyond the TQFT community.
Gaiotto, Kapustin, Seiberg, and Willett formulate generalized global
symmetries in terms of extended operators \cite{GKSW15}, and Sharpe
discusses their description by higher groups \cite{Sharpe15}.
C\'ordova, Dumitrescu, and Intriligator study continuous $2$-group
symmetries, while Benini, C\'ordova, and Hsin analyze $2$-group symmetry
defects, backgrounds, and anomalies \cite{CDI18,BCH19}. Tachikawa
explains how gauging finite subgroups can produce extensions involving
higher-form symmetry \cite{Tachikawa20}. In the study of topological
phases, Kapustin and Thorngren relate finite $2$-group gauge theories
to gapped phases \cite{KT13}; Thorngren and von Keyserlingk develop
higher SPT phases and anomaly inflow \cite{TvK15}; Bullivant and
collaborators construct higher lattice gauge models
\cite{BCFMM20}; and Barkeshli, Chen, Hsin, and Kobayashi connect
higher-group symmetry in finite gauge theories with topological phases
and stabilizer codes \cite{BCHK24}. These directions motivate a
construction in which higher symmetry backgrounds and local algebraic
operations are treated together.

Alterfold theory provides a geometric approach to TQFT based on higher
algebra and its representation theory. Liu, Ming, Wang, and Wu introduced
$3$-alterfolds and their quantum invariants \cite[Theorem~3.9]{liu20233}, constructed
the associated TQFT \cite[Theorem~4.11]{LMWW23b}, and developed applications to
topological modular invariance, $\alpha$-induction, and Morita contexts
\cite[Sections~3 and~8]{LMWW24}. Their three-dimensional framework contains the
Turaev--Viro theory of a spherical fusion category $\mathcal C$ and the
Reshetikhin--Turaev theory of its Drinfeld center \cite[Theorem~5.1]{LMWW23b}. The comparison
$\mathrm{TV}_{\mathcal C}\cong\mathrm{RT}_{Z(\mathcal C)}$ belongs
to the comparison results of Turaev--Virelizier and Balsam,
the latter following his joint work with Kirillov
\cite{RT91,TV10,BK10,Balsam11}; for a unitary modular input its
closed-manifold specialization is the familiar modulus-square relation \cite[p.~538, Eq.~(1)]{SV25}.
Liu subsequently developed a hypersphere-functional construction of
state-sum TQFTs in arbitrary dimension \cite[Theorem~6.42]{Liu24}. Feng and Liu
introduced the corresponding $G$-equivariant higher-algebra input and
construction \cite[Theorem~6.38]{FL26}. We develop the crossed-module version of
this higher-algebraic approach.

Fix a crossed module of discrete groups
\[
 \chi=(\partial:H\longrightarrow G,\act).
\]
We use stratified PL manifolds to give a combinatorial description of
$\chi$-structures. On an $m$-manifold $\mathcal M$, an element
$e\in\mathcal M^{(m-1)}$ carries $g_e\in G$, and an element
$f\in\mathcal M^{(m-2)}$ carries $h_f\in H$. The local conditions
encode the composition of path and surface transport \cite{PT08,BCFMM20}. This description
allows $\chi$-backgrounds to be cut and glued in the Alterfold
construction.

The local input is a $\chi$-equivariant $S^n$-algebra
$\mathcal V=(V,Z)$, with crossed-module graded disk operations and a
sphere functional. When $H=1$, it specializes to the $G$-equivariant
$S^n$-algebra of \cite{FL26}; when $H=G=1$, it specializes to the
$S^n$-algebra of \cite{Liu24}. Its two-dimensional disk operations
include the planar algebra language of Jones, with the spherical
evaluation supplied by $Z$ \cite{Jones99,HPT16}. Under the semisimplicity
and finiteness hypotheses used in the construction, the higher
representation theory of $\mathcal V$ gives an emergent
$\chi$-graded spherical $n$-category. Its morphisms provide the local
state labels, and its traces and global dimensions provide their weights.

The effect of the $2$-group background can be seen at the first two
levels of a triangulation. Write
\begin{equation}\label{eq:homotopy-groups}
 \Pi_1=\operatorname{coker}\partial=G/\operatorname{Im}\partial,
 \qquad \Pi_2=\ker\partial.
\end{equation}
These are the first and second homotopy groups of $B\chi$
\cite{BHS11,BL04,BHR21}. Along a $1$-simplex, the background determines a
path class in $\Pi_1$, and its $G$-labels range over
$g\operatorname{Im}\partial$. Along a $2$-simplex, its boundary
transport determines $\partial h$; if a filling exists, the possible
$H$-labels form $h_0\Pi_2$. Thus the first homotopy group controls
the path sectors, while the second supplies the surface-filling
degrees of freedom. These are the two levels at which the state sum
differs from the ordinary and group-equivariant constructions.

We impose strong semisimplicity \textup{(SS)}, complete finiteness
\textup{(CF)}, and two Morita invariance conditions. In dimensions
$n\ge3$, their weighted sums can be written as follows. For an
irreducible $0$-morphism $\alpha_0$, \textup{(MI-1)} requires
\[
 \sum_{\substack{
     \alpha_1\text{ an irreducible }\alpha_0\text{--}\alpha_0\text{ bimodule}\\
     \gr(\alpha_1)\in g\operatorname{Im}\partial}}
       \frac{\Tr(\alpha_1)^2}{\mu(\alpha_1)}=\mu(\alpha_0).
\]
The value is independent of the admissible coset
$g\operatorname{Im}\partial$.
\par\needspace{7\baselineskip}
For an irreducible $1$-morphism
$\alpha_1$, \textup{(MI-2)} requires
\[
 \sum_{\substack{
     \alpha_2\text{ an irreducible }\alpha_1\text{--}\alpha_1
          \text{ bimodule in the relative filling }s\\
     \gr(\alpha_2)\in h_s\Pi_2}}
       \frac{\Tr(\alpha_2)^2}{\mu(\alpha_2)}=\mu(\alpha_1).
\]
Here $g\in G$ and $h_s\in H$ are read in the fixed local markings.
If $w_s\in G$ is the boundary word, the second degree condition is
equivalently $\partial\gr(\alpha_2)=w_s$, with
$\partial h_s=w_s$. The value is independent of the admissible
relative filling $s$. The summands are the irreducible relative
representatives specified in Definition~\ref{def:four-conditions}.
The two identities give the normalizations of the $0$--$1$ and
$1$--$2$ adjacent relations, respectively.

Our cobordisms have both time boundaries and space boundaries, the
latter carrying labels from $\mathcal V$. We construct the partition
function on bulk vectors and use universal reconstruction
\cite{blanchet1995topological,LMWW23b} to obtain state spaces and cobordism maps.

\begin{thm}[The $\chi$-equivariant Alterfold construction]
\label{thm:four-global}
Let $n\ge3$, let $\chi=(\partial:H\to G,\act)$ be a crossed module
of discrete groups, and let $\mathcal V$ be a $\chi$-equivariant
$S^n$-algebra. Use the relative filling data, representatives, and
global dimensions of Definition~\ref{def:four-conditions}. If
$\mathcal V$ satisfies \textup{(SS)}, \textup{(CF)},
\textup{(MI-1)}, and \textup{(MI-2)}, its surgery sum defines a
well-defined partition function characterized by the global
$S^{k-1}$-relations and sphere evaluation. Universal reconstruction
gives a symmetric monoidal functor
\[
 \mathcal Z_V:\operatorname{Bord}_{n+1}^{\chi,V}
       \longrightarrow\operatorname{Vect}^{\mathrm{fd}}_{\C}.
\]
The partition function is independent of the full transverse
triangulation and the auxiliary choices allowed by the representative
convention, is invariant under background homotopies relative to the
entire labeled boundary, annihilates local space-boundary null
relations, and has value $1$ on the empty bordism.
\end{thm}

The proof uses the local surgery relations to define the state sum and
the adjacent relations to compare different decompositions. The new
comparisons occur at the path and surface levels and use
\textup{(MI-1)} and \textup{(MI-2)}. The reconstruction then retains
the algebraic space-boundary operations as part of the TQFT.

In dimension three, the crossed-module graphical calculus of a
spherical $\chi$-fusion category $\mathcal C$ \cite[Section~5]{SV23} defines an
$S^2$-algebra $\mathcal V_{\mathcal C}$ whose emergent category is
equivalent to $\mathcal C$. On a dual cellular decomposition, the
successive sphere relations reproduce the categorical state sum.
Theorem~\ref{thm:sv-hqft-comparison} proves that, when $\Pi_2$ and
$\operatorname{Im}\partial$ are finite, the resulting Alterfold TQFT
restricted to cobordisms without space boundary is symmetrically
monoidally naturally isomorphic to the S\"ozer--Virelizier HQFT
\cite{SV23}. The comparison identifies the local graph evaluations,
boundary pairings and cylinder images. It places the categorical
three-dimensional theory within the higher-algebra construction.

Section~\ref{sec:backgrounds} introduces $\chi$-labeled PL manifolds.
Sections~\ref{sec:input} and~\ref{sec:category} develop the sphere
algebras, emergent categories, and algebraic conditions.
Section~\ref{sec:cobordism} defines spacetime cobordisms, and
Section~\ref{sec:moves} constructs the partition function and TQFT.
Section~\ref{sec:examples} treats categorical inputs, the
three-dimensional construction, and the HQFT comparison.
The appendices contain the local and geometric proofs.
Throughout, manifolds are compact oriented PL manifolds, vector spaces
are over $\C$, the space-boundary dimension is $n\ge2$, and the bulk
dimension is $n+1$. We fix a crossed-module presentation and use
$D^0=\{\mathrm{pt}\}$ and $S^{-1}=\varnothing$.

\section{\texorpdfstring{Stratified PL manifolds with $\chi$-labelings}{Stratified PL manifolds with chi-labelings}}\label{sec:backgrounds}

A path transverse to the walls of a $G$-labeled manifold reads a
word in $G$. In the group case the word around a small normal disk
is trivial \cite[Definition~3.9]{FL26}. For a crossed module, the disk
itself carries a label in $H$ whose image under $\partial$ is this
word. In simplicial language, Porter and Turaev assign labels to
edges and triangles and impose a cocycle condition on tetrahedra
\cite[pp.~120--121]{PT08}. We give the corresponding conditions
on the strata and determine which data must be kept when a disk
is replaced relative to its boundary.

Throughout the article, manifolds are compact oriented PL manifolds,
with specified collars on their boundaries and common product coordinates
at corners. We use finite stratifications and combinatorial triangulations.
All identifications preserve the prescribed boundary data. The relative
geometric constructions used in the state sum are stated in
Proposition~\ref{prop:controlled-geometric-package} and proved in
Appendix~\ref{app:global-geometry}.

\subsection{PL manifolds and stratifications}
\label{subsec:pl-conventions}

We use the PL conventions of \cite[Section~2]{FL26}. We record
the stratification and boundary data that will be retained throughout.

\begin{defi}[Stratified PL manifolds {\cite[Section~2]{FL26}}]
\label{def:recursive-pl-stratification}
A \textbf{stratified PL manifold} $\mathcal M=(M;M^i)$ is a PL
$m$-manifold with a finite filtration
\[
 \varnothing=M^{-1}\subset M^0\subset\cdots\subset M^m=M
\]
by closed subsets, satisfying the recursive local product and
boundary collar conditions of \cite[Section~2]{FL26}.
In particular, a point in a $k$-dimensional stratum has a stratified
PL neighborhood of the form $\mathbb R^k\times c\mathcal S$ in the
interior, or $\mathbb H^k\times c\mathcal S$ at the boundary, where
$\mathcal S$ is a stratified PL sphere of dimension $m-k-1$ and
$\mathbb H^k=\mathbb R^{k-1}\times[0,\infty)$; at a boundary point
$k\ge1$. Here $c\mathcal S$ is the open cone and $c\varnothing$ is
a point. We write
\[
 \mathcal M=(M;M^i),\qquad
 \mathcal M^{(i)}=\pi_0(M^i\setminus M^{i-1}).
\]
An element $e\in\mathcal M^{(i)}$ is an \textbf{$i$-dimensional defect}.
For $i<0$, put $\mathcal M^{(i)}=\varnothing$.
The elements $c\in\mathcal M^{(m)}$ are \textbf{chambers}
and the elements $e\in\mathcal M^{(m-1)}$ are \textbf{walls}.
Boundary faces have
the induced stratification, with
$(\partial M)^j=\partial M\cap M^{j+1}$, and specified stratified
product collars. At corners these collars agree on their intersections.
Orientations and coorientations required for labeling are specified
as additional data.
\end{defi}

\begin{defi}[Stratified maps and identifications]
\label{def:stratified-maps}
A \textbf{stratified PL map} preserves the filtration and the boundary.
A \textbf{stratified PL homeomorphism} is a PL homeomorphism for which
both it and its inverse are stratified. The identifications used here
also preserve orientations, prescribed faces, and their product collars.
For labeled manifolds they transport the labels, starting chambers,
and comparison paths.
\end{defi}

A subdivision of an auxiliary triangulation does not change
$\mathcal M$ or introduce new elements of $\mathcal M^{(0)}$.
The restriction on interior zero-dimensional defects in disk
operations is stated separately in Definition~\ref{def:operad}.

\subsection{Transverse triangulations}
\label{subsec:pl-transverse-conventions}

\begin{defi}[Transversality and fullness]
\label{def:transverse-full}
Let $P$ be a $j$-dimensional PL submanifold, with its
prescribed boundary faces, of a stratified $m$-manifold
$M$. It is transverse to the stratification if, at each
point $x$ of its intersection with a $k$-stratum, a local product chart
$U\cong V\times cL$ from the stratified PL definition can be chosen so that
\[
 P\cap U=R\times cL,
 \qquad \dim R=j+k-m,
\]
where $R$ is a PL submanifold of $V$. Its prescribed
boundary faces have the corresponding product form in
these charts; in particular
$\partial P\cap U=(\partial R)\times cL$.
An intersection with $j+k-m<0$ is empty.

A combinatorial triangulation of $M$ is transverse if
every closed simplex, with its faces, is transverse in
this sense. It is full relative to the true boundary
if every simplex whose vertices lie in $\partial M$
is itself contained in $\partial M$. Equivalently,
$\partial M$ is a full subcomplex.
\end{defi}

Links, stars and open stars are taken in the combinatorial
triangulation. A simplex of dimension $j$ has a PL sphere
or PL ball as link according to whether it is an interior
or boundary simplex. We use $S^{-1}=D^{-1}=\varnothing$.

\begin{defi}[Relative ambient isotopy]
\label{def:relative-isotopy}
An \textbf{ambient PL isotopy} of $M$ is a PL map
$F:M\times I\to M$ whose slices are PL homeomorphisms and
$F_0=\id_M$. It is \textbf{relative} to specified boundary data
if it is stationary on their designated product collars.
Stratifications and labels are transported by $F_t$.
\end{defi}

\begin{defi}[Refinement of a stratification]
\label{def:refinement}
A \textbf{refinement} of a stratification is a new stratification on
the same PL manifold such that each new defect is contained in an
old defect. A refinement relative to prescribed boundary data agrees
with the old filtration on the designated boundary collar.
\end{defi}

Refining a stratification changes its defects, whereas subdividing
an auxiliary triangulation leaves the given stratification and labels
unchanged. The relative constructions below retain the prescribed
collars in both cases.

\begin{defi}[Stellar subdivision]
\label{def:stellar-subdivision}
Let $K$ be a finite simplicial complex, let $\vartheta$ be a nonempty
simplex of $K$, and choose $p\in\operatorname{Int}\vartheta$.
The \textbf{stellar subdivision at $\vartheta$} replaces
$\vartheta*\operatorname{lk}_K(\vartheta)$ by
$p*\partial\vartheta*\operatorname{lk}_K(\vartheta)$ and retains
all simplices not containing $\vartheta$. Here $*$ denotes the
simplicial join. The replacement agrees with the old complex on
$\partial\vartheta*\operatorname{lk}_K(\vartheta)$.
\end{defi}

\begin{defi}[Shellable ball]
\label{def:shellable-ball}
A finite triangulation of a PL $d$-ball, $d\ge1$, is
\textbf{shellable} if its top-dimensional simplices admit an ordering
$\sigma_1,\ldots,\sigma_N$ such that, for $i\ge2$,
\[
 \sigma_i\cap\bigcup_{j<i}\sigma_j
\]
is a union of facets of $\sigma_i$ and is a PL $(d-1)$-ball.
Such an ordering is a \textbf{shelling}. For a PL sphere the same
condition is imposed except that the final intersection is the whole
boundary of the last simplex. A point and the empty link have their
usual trivial shellings, and the two vertices of $S^0$ give its shelling.
\end{defi}

\subsection{Crossed modules and the strict 2-group}

\begin{defi}[Crossed module]\label{def:crossed}
A \textbf{crossed module} consists of the following data:
\begin{itemize}
\item discrete groups $H$ and $G$ and a group homomorphism $\partial:H\to G$;
\item a left action $\act:G\to\operatorname{Aut}(H)$.
\end{itemize}
These data satisfy the following properties:
\begin{itemize}
\item $\partial(g\act h)=g\partial(h)g^{-1}$ for $g\in G$ and $h\in H$;
\item $\partial(h)\act k=hkh^{-1}$ for $h,k\in H$.
\end{itemize}
The second property is the Peiffer identity. The groups in \eqref{eq:homotopy-groups} will be used throughout.
\end{defi}

\begin{prop}\label{prop:kernel}
The subgroup ${\operatorname{Im}\partial}$ is normal in $G$, the subgroup $\Pi_2$ is central in $H$, and the $G$-action on $\Pi_2$ factors through $\Pi_1$.
\end{prop}
\begin{proof}
The first crossed-module identity gives $g\partial(h)g^{-1}=\partial(g\act h)\in {\operatorname{Im}\partial}$. If $a\in \Pi_2$, the second identity gives $aka^{-1}=\partial(a)\act k=k$ for every $k\in H$. Finally $\partial(h)\act a=hah^{-1}=a$, so ${\operatorname{Im}\partial}$ acts trivially on $\Pi_2$.
\end{proof}

\begin{defi}[The strict $2$-group associated with a crossed module]
\label{def:strict-two-group}
The \textbf{strict $2$-group associated with $\chi$} has a single object, $1$-arrows $g\in G$, and a $2$-arrow with label $h$ from $g$ to $\partial(h)g$. Vertical composition has label $kh$ when the arrow with label $h$ is followed by the one with label $k$. Horizontal composition of labels $h$ at $g$ and $k$ at $u$ has label
\begin{equation}\label{eq:horizontal}
 h(g\act k)
\end{equation}
at $gu$.
\end{defi}

The Peiffer identity verifies interchange; the calculation is given
in Proposition~\ref{prop:degreecheck}.

We use its classifying space $B\chi$. The classifying-space result used here is the two-term case of \cite[Propositions 2.4.4 and 2.4.7]{BHS11}: $BG$ may be taken as a subcomplex of $B\chi$, with
\begin{equation}\label{eq:classify}
 \pi_2(B\chi,BG)\cong H,\quad
 \pi_1(B\chi)=\Pi_1,\quad \pi_2(B\chi)=\Pi_2,\quad
 \pi_j(B\chi)=0\quad(j>2),
\end{equation}
and the relative boundary map is $\partial$. The relative disk arguments
below use this description of $(B\chi,BG)$. The action and the full
crossed-module structure are retained throughout.

\subsection{\texorpdfstring{$\chi$-labelings}{chi-labelings}}

\begin{defi}[$\chi$-labeled manifold]\label{def:chi-labeled-manifold}
A $\chi$-labeled manifold is
\begin{itemize}
\item a stratified PL manifold $\mathcal M=(M;M^i)$, with $m=\dim M$;
\item an element $g_e\in G$ at each codimension-one defect
$e\in\mathcal M^{(m-1)}$, with a chosen coorientation;
\item an element $h_f\in H$ at each codimension-two defect
$f\in\mathcal M^{(m-2)}$, with a chosen orientation of its normal disk,
a starting chamber on its normal circle, and the paths used to
compare starting chambers.
\end{itemize}
The local choices agree under the product identifications along each
defect and on boundary collars. The labeling $L_{\mathcal M}=(g_e,h_f)$
satisfies the following conditions:
\begin{itemize}
\item At each $f\in\mathcal M^{(m-2)}$, take a small oriented normal
disk. Let $e_1,\ldots,e_r\in\mathcal M^{(m-1)}$ be its successive
incident codimension-one defects, counted with multiplicity from the
chosen starting chamber. Then
\begin{equation}\label{eq:stratified-fakeflat}
 g_{e_1}^{\epsilon_1}\cdots g_{e_r}^{\epsilon_r}=\partial h_f,
 \qquad g_{e_i}\in G,\quad h_f\in H,
\end{equation}
where $\epsilon_i=1$ when the traversal agrees with the chosen
coorientation of $e_i$, and $\epsilon_i=-1$ otherwise.
\item At each codimension-three defect $v\in\mathcal M^{(m-3)}$,
the labels on the boundary of a small normal three-ball have trivial
two-dimensional holonomy. More explicitly, cut its boundary sphere
into disks, compare their starting chambers by the specified paths,
and compose the $H$-labels using \eqref{eq:horizontal}, with inverses
for reversed orientations. The resulting $2$-arrow is the identity.
Here every path label is a product of the elements $g_e\in G$
on the crossed defects $e\in\mathcal M^{(m-1)}$, and every face label
comes from an incident $h_f\in H$, $f\in\mathcal M^{(m-2)}$.
Equivalently, on a triangulated normal three-ball these are the
tetrahedron equations \eqref{eq:tetra} below.
\end{itemize}
A condition in codimension greater than $m$ is omitted.
Reversing a path replaces its label by its inverse. Changing a
starting chamber transports the relevant $H$-label by the $G$-action
$\triangleright$; the chosen paths specify that transport.
\end{defi}

These choices make each $g_e\in G$ and $h_f\in H$ an actual element
in a fixed coordinate convention. The codimension-three condition
is independent of the subdivision used to compute the composition,
by associativity and the Peiffer identity. It is not a consequence
of the codimension-two condition.

We next give the same equations in ordered simplicial coordinates,
which will be used for the gauge formulas. In the dual decomposition
of a triangulated $m$-manifold, an edge $[ij]$ corresponds to a
codimension-one defect $e_{ij}\in\mathcal M^{(m-1)}$, and a triangle
$[ijk]$ to a codimension-two defect $f_{ijk}\in\mathcal M^{(m-2)}$.
We write $g_{ij}=g_{e_{ij}}\in G$ and $h_{ijk}=h_{f_{ijk}}\in H$.

\begin{defi}[Simplicial $\chi$-labeling]\label{def:labels}
Let $K$ be a finite ordered simplicial complex. A $\chi$-labeling has the following data:
\begin{itemize}
\item $g_{ij}\in G$ for every edge $[ij]$ with $i<j$;
\item $h_{ijk}\in H$ for every triangle $[ijk]$ with $i<j<k$.
\end{itemize}
These data satisfy the following properties:
\begin{itemize}
\item On every triangle,
\begin{equation}\label{eq:fakeflat}
 \partial h_{ijk}=g_{ij}g_{jk}g_{ik}^{-1}.
\end{equation}
\item On every tetrahedron $[ijkl]$ with $i<j<k<l$,
\begin{equation}\label{eq:tetra}
 h_{ijk}h_{ikl}=(g_{ij}\act h_{jkl})h_{ijl}.
\end{equation}
\end{itemize}
Repeated-vertex simplices have identity labels. Reversed paths are interpreted by inverses; arbitrary surface orientations are interpreted by the corresponding pasting in the strict $2$-group.
\end{defi}

\begin{prop}[Tetrahedral coherence]\label{prop:tetra}
The data in Definition~\ref{def:labels} specify a map into the nerve of the strict $2$-group. For dimensions above three there are no additional independent labels or equations.
\end{prop}
\begin{proof}
The triangle label is a $2$-arrow $g_{ik}\Rightarrow g_{ij}g_{jk}$. On a tetrahedron, the two pastings from $g_{il}$ to $g_{ij}g_{jk}g_{kl}$ have labels $h_{ijk}h_{ikl}$ and $(g_{ij}\act h_{jkl})h_{ijl}$. Their equality is exactly \eqref{eq:tetra}. In this nerve an $m$-simplex is a normal lax functor from the ordered category $[m]$ to the one-object $2$-category, using $h_{ijk}^{-1}$ as the compositor if lax compositors point from the composite to the long edge. It is specified by its arrows and compositors; its coherence is the equality for each triple composition. That equality is already the tetrahedron condition. Hence all higher simplices are determined by the compatible edges and triangles. Realizing the nerve gives a map $|K|\to B\chi$.
\end{proof}

Thus the simplicial equations give the two conditions of
Definition~\ref{def:chi-labeled-manifold} on a dual decomposition.
On a general stratified PL manifold $\mathcal M$, one retains the
specified starting chambers and paths when computing the labels
$h_f\in H$ for $f\in\mathcal M^{(m-2)}$. Their choice is part of
the labeling convention.

\begin{eg}[Fake flatness alone is insufficient]\label{eg:fake}
Let $\Pi_2$ be a nontrivial abelian group, $G=1$, $H=\Pi_2$, and $\partial$ the trivial map. In additive notation \eqref{eq:fakeflat} imposes no condition, while \eqref{eq:tetra} says
\[
 h_{ijk}+h_{ikl}=h_{jkl}+h_{ijl}.
\]
On one tetrahedron, set $h_{012}=a\ne0$ and set its other three face labels to zero. This labeling satisfies every codimension-two condition but violates coherence. It therefore does not define a $B\chi$-background on that tetrahedron.
\end{eg}

The cellular description will be used for the gauge formulas. The PL
constructions retain the stratifications, labels, and collars themselves.
Lemma~\ref{lem:actual-core-comparisons} constructs comparisons by coning
labeled links, and Proposition~\ref{prop:controlled-geometric-package}
supplies the relative positioning statements.

\subsection{The classifying space}

The groups $\Pi_1$ and $\Pi_2$, even together with their action, need not determine
the background two-type. The following finite example also distinguishes
strictness of a crossed module from vanishing of its skeletal associator.
The crossed module and its nonzero class occur in
\cite[Eq.~(2.43), p.~22, and footnote~10, p.~26]{BHR21}.

\begin{prop}\label{prop:postnikov}
Let $H=G=\mathbb Z/4$, let $\partial h=2h$, and set
$g\act h=(-1)^g h$. This is a crossed module with
$\Pi_1=\Pi_2=\mathbb Z/2$ and trivial induced action. Its Postnikov class is
nonzero. Consequently its classifying space is not homotopy equivalent
to that of $\mathbb Z/2\xrightarrow{0}\mathbb Z/2$ with trivial action,
although both have the same homotopy groups and action.
\end{prop}
\begin{proof}
All calculations in $G$ and $H$ are modulo four. Equivariance follows
from $2(-1)^g h=2h=g+2h-g$. The Peiffer identity holds because $2h$
acts trivially and $H$ is abelian. Directly,
${\operatorname{Im}\partial}=\Pi_2=\{0,2\}$ and $\Pi_1=G/{\operatorname{Im}\partial}=\mathbb Z/2$; sign change fixes $\Pi_2$.
The pair identities in \eqref{eq:classify} identify the sequence
\[
 0\longrightarrow\pi_2(B\chi)\longrightarrow
 \pi_2(B\chi,BG)\longrightarrow\pi_1(BG)
 \longrightarrow\pi_1(B\chi)\longrightarrow1
\]
with $0\to \Pi_2\to H\xrightarrow{\partial}G\to \Pi_1\to1$.
In particular, relative disk labels with the same boundary differ
by an element of $\Pi_2$.

Write $p,q,r\in \Pi_1$ as zero or one, and add their arguments modulo two.
Choose $s(0)=0$, $s(1)=1$, and $t(1,1)=1$, with every other $t(p,q)=0$.
Then $\partial t(p,q)=s(p)+s(q)-s(p+q)$. The tetrahedral defect is
\[
 \kappa(p,q,r)=s(p)\act t(q,r)+t(p,q+r)
                  -t(p,q)-t(p+q,r).
\]
It vanishes when any argument is zero, whereas
$\kappa(1,1,1)=-1+0-1-0=2$. Identifying $\Pi_2$ with $\mathbb F_2$
by $2\mapsto1$, we obtain $\kappa(p,q,r)=pqr$. This is a cocycle,
since its coboundary is
\[
 qrs+(p+q)rs+p(q+r)s+pq(r+s)+pqr=0
 \quad\text{in }\mathbb F_2.
\]
It cannot be a coboundary, even of an unnormalized cochain.
Indeed, if $\delta b=\kappa$, then evaluation at $(1,0,1)$ gives
$b(0,1)=b(1,0)$, but evaluation at $(1,1,1)$ gives
$(\delta b)(1,1,1)=b(1,0)-b(0,1)=0$, a contradiction.

For completeness, the obstruction interpretation can be seen directly
on the bar model of $B\Pi_1$. Its edges, triangles, and tetrahedra are
indexed by $p$, $(p,q)$, and $(p,q,r)$, respectively. Lifting an edge
by $s(p)$ and a triangle by $t(p,q)$ gives the displayed defect on the
tetrahedron boundary. This is the obstruction in
$\pi_2(B\chi)=\Pi_2$ to extending the lift over that tetrahedron.
Changing a triangle lift by $b(p,q)\in \Pi_2$ changes the defect by
$\delta b$; hence its cohomology class is the first Postnikov class.
This is the universal obstruction described in
\cite[Appendix~C.3, Eq.~(C.3), p.~45]{BHR21}.

The same argument proves directly that the canonical projection
$p_\chi:B\chi\to B\Pi_1$ has no homotopy section. Suppose that a map
$j:B\Pi_1\to B\chi$ induces the identity on $\Pi_1$. After choosing a
basepoint path, homotope its edge loops to the prescribed $s(p)$:
they represent the same elements of $\pi_1(B\chi)=\Pi_1$.
The homotopy extension property for the bar one-skeleton extends
this homotopy to $j$. Its triangle classes must now be $t(p,q)+b(p,q)$
for some $\Pi_2$-valued two-cochain $b$, by the exact sequence above.
Extension over every tetrahedron would force
$\kappa+\delta b=0$, contrary to the non-coboundary calculation.
In particular, no such $j$ can be a homotopy section.

For the zero-boundary crossed module, choose $s=\id$ and $t=0$.
Its class is zero, and the inclusion of the group part supplies a
section $j_0:B\Pi_1\to B\chi_0$. If an equivalence
$F:B\chi_0\to B\chi$ existed, then $p_\chi F j_0$ would induce
the identity on $\Pi_1$, whose only automorphism is the identity.
Since $B\Pi_1$ is a $K(\Pi_1,1)$, this composite would be homotopic to
$\id_{B\Pi_1}$, contradicting the preceding paragraph.
\end{proof}

The original crossed module is strict. Its nonzero class appears when
one chooses representatives for $\Pi_1$; the lift data retain the coherence
that the two abstract homotopy groups alone do not record.

\subsection{Extensions of boundary labelings}\label{sec:sectors}

\begin{defi}[Relative filling class]\label{def:filling}
Fix a specified continuous map $b:S^{k-1}\to B\chi$.
A \textbf{relative filling} has the following data:
\begin{itemize}
\item a map $f:D^k\to B\chi$;
\item a fixed boundary collar, and markings and base paths whenever a group element is used as a coordinate for a class.
\end{itemize}
The required property is:
\begin{itemize}
\item the restriction of $f$ is exactly $b$, with the boundary collar fixed throughout.
\end{itemize}
Two fillings are equivalent if they are homotopic through such maps, fixed on $S^{k-1}$. Denote their set of classes by $\mathcal F_k(b)$.
\end{defi}

\begin{defi}[Comparison cylinder]
\label{def:comparison-cylinder}
Let $f_0,f_1:D^k\to B\chi$ have the same specified boundary $b$.
A \textbf{comparison cylinder with fixed side} is a map
$F:D^k\times I\to B\chi$ restricting to $f_i$ on $D^k\times\{i\}$
and to $b\circ\operatorname{pr}_{S^{k-1}}$ on $S^{k-1}\times I$,
with the prescribed product collars. More generally, a comparison
may have a specified homotopy on its side; that homotopy is then part
of its data.

For $\chi$-labeled PL disks, an \textbf{actual comparison} is a
$\chi$-labeled PL $(k+1)$-disk, identified with $D^k\times I$,
with these endpoint and side faces
and their full product collars. Its stratification and labels, as well
as the induced background map, are retained.
\end{defi}

\begin{lem}[Cylinder criterion]\label{lem:cylinder}
For fillings $f_0,f_1$ of $b$, a map $F:D^k\times I\to B\chi$ with end restrictions $f_0,f_1$ and side restriction $F(x,t)=b(x)$ exists if and only if $[f_0]=[f_1]$ in $\mathcal F_k(b)$.
\end{lem}
\begin{proof}
Such an $F$ is exactly a homotopy relative to the boundary. Equivalently, the prescribed map on $\partial(D^k\times I)$ extends to the product ball. This characterization also shows that allowing an arbitrary interior filling of the cylinder cannot remove an obstruction in its fixed boundary map.
\end{proof}

\begin{prop}[Relative filling classification]\label{prop:fillclassification}
The following statements hold, with fixed base paths.
\begin{itemize}
\item Path classes between prescribed endpoints form a torsor for $\Pi_1$.
\item A loop $b:S^1\to B\chi$ bounds a disk if and only if its class in $\Pi_1$ is trivial. If it bounds, $\mathcal F_2(b)$ is a torsor for $\Pi_2$.
\item A based two-sphere bounds a three-ball if and only if its class in $\Pi_2$ is trivial. A sphere of dimension at least three always bounds.
\item If $k\ge3$ and $\mathcal F_k(b)$ is nonempty, it has one element.
\end{itemize}
\end{prop}
\begin{proof}
Choose a reference path. Concatenating with its inverse identifies any other path class with an element of $\pi_1(B\chi)$, and gives a free transitive action. For a loop, extension across a disk is the definition of nullhomotopy. If one disk filling $f_*$ is fixed, gluing a second filling to the reflected $f_*$, keeping the common boundary fixed, gives a based two-sphere. Inserting a based sphere into a small interior disk gives the inverse operation. These operations define a free transitive action of $\pi_2(B\chi)$ on $\mathcal F_2(b)$.

The same gluing and insertion argument in dimension $k\ge2$ identifies the difference between two fillings with an element of $\pi_k(B\chi)$, after a reference filling and marking have been fixed. Nullhomotopy of the glued sphere is equivalent to the relative cylinder extension in Lemma~\ref{lem:cylinder}. Formula~\eqref{eq:classify} therefore proves uniqueness for $k\ge3$. Finally, extension of $S^j$ over $D^{j+1}$ is precisely the vanishing of its homotopy class; use $\pi_2=\Pi_2$ and $\pi_j=0$ for $j>2$.
\end{proof}

The group coordinates are worth making explicit.

\begin{prop}[Coset coordinates]\label{prop:cosets}
The $G$-labels representing a fixed path class $q\in \Pi_1$ form $g{\operatorname{Im}\partial}={\operatorname{Im}\partial}g$, for any lift $g$ of $q$. For a marked loop in $BG$ with class $w\in G$, the relative disk classes in $(B\chi,BG)$ with boundary $w$ are
\begin{equation}\label{eq:fiber}
 \partial^{-1}(w)=h_0\Pi_2=\Pi_2 h_0
\end{equation}
if $w\in {\operatorname{Im}\partial}$, and there are none otherwise. Fixing the actual boundary loop, rather than only its class, gives the same description after a boundary homotopy is chosen.
\end{prop}
\begin{proof}
The first assertion is the definition of the quotient $G\to \Pi_1$. For the second use $\pi_2(B\chi,BG)\cong H$ with boundary $\partial$. If $\partial h=\partial h_0$, then $h_0^{-1}h\in \Pi_2$, proving \eqref{eq:fiber}; centrality follows from Proposition~\ref{prop:kernel}. The group $BG$ is aspherical, so changing a representative loop by a chosen based homotopy introduces no extra two-sphere class inside $BG$. The choice of that boundary identification is part of the marking, rather than an implicit canonical choice.
\end{proof}

\begin{thm}[Local sector theorem]\label{thm:mainlocal}
Let $\chi=(\partial:H\to G,\act)$ be a crossed module of discrete groups, and fix all boundary markings and side homotopies.
\begin{itemize}
\item The $G$-representatives of a prescribed path class form a coset of ${\operatorname{Im}\partial}$.
\item If a disk boundary has based holonomy $w\in G$, its relative filling labels form $\partial^{-1}(w)$, when nonempty. This is a torsor for $\Pi_2$.
\item Two such disks are joined by a cylinder with the prescribed constant side background if and only if their relative filling classes agree. Thus the complete filling class of a fixed-background replacement is prescribed. All raw labels in the torsor can occur only with their compensating interface data included.
\item For disks of dimension at least three, an extendible boundary has a unique filling class relative to the boundary. A two-sphere boundary still has an extension obstruction in $\Pi_2$.
\end{itemize}
\end{thm}
\begin{proof}
The assertions follow from Propositions~\ref{prop:fillclassification}
and \ref{prop:cosets}, together with the cylinder criterion of
Lemma~\ref{lem:cylinder}. The fixed-background replacement is stated
explicitly in Theorem~\ref{thm:sector} below.
\end{proof}

\subsection{Relative extensions and comparison cylinders}

Consider a product surgery neighborhood $D^k\times D^{n+1-k}$ with its given background. A candidate new core disk and the original core have the same marked attaching boundary. The usual shell construction requires a background on $D^k\times I$ with the prescribed side. The cylinder criterion determines its admissibility.

\begin{thm}[Fixed-background sector rule]\label{thm:sector}
In the preceding product-shell construction, an admissible replacement core must have the same relative filling class as the original core. For $k=1$, its raw $G$-transport can vary precisely in the original ${\operatorname{Im}\partial}$-coset. For $k=2$, its disk class is one specified point of $\mathcal F_2(b)$; in coordinates with fixed markings this is one specified $h_0\in\partial^{-1}(w)$. For $k\ge3$, equality of filling classes is automatic whenever both cores fill the same boundary.
\end{thm}
\begin{proof}
Apply Lemma~\ref{lem:cylinder}. Propositions~\ref{prop:fillclassification} and \ref{prop:cosets} identify the relative classes in dimensions one and two, and give uniqueness in higher dimensions. Different cellular representatives of the same two-dimensional class are allowed; the assertion concerns their class, not a particular triangulation or a single face label in an arbitrary presentation.
\end{proof}

\begin{eg}[A nonextendible replacement sphere]\label{eg:disk}
Take $\chi=(\Pi_2\to1)$ and use additive notation. Let the boundary circle have constant background. Choose disks $f_a$ and $f_b$ representing $a,b\in \Pi_2$. The map on the sphere obtained by gluing $f_a$ and the oppositely oriented $f_b$ represents $a-b$. Hence these disks can be the two ends of the required shell exactly when $a=b$.

For $\Pi_2=\mathbb Z/2$, the two fillings have exactly the same circle boundary, but one cannot replace the zero filling by the nonzero filling inside the fixed shell. A scalar coefficient in a state sum cannot create the missing background on this shell.
\end{eg}

A comparison with a specified nonconstant side homotopy can compensate
a difference in $\Pi_2$. Its side data are retained when comparisons
are glued. Thus the class of the complete disk can remain fixed while
the label on a smaller subdisk varies. The following proposition
describes this compensation.

\begin{prop}[Compensated cylinders and subdisks]\label{prop:compensation}
Let $b:S^1\to B\chi$ be a fixed based loop with disk fillings $f_0,f_1$. Allow the side of $D^2\times I$ to be a based self-homotopy $s$ of $b$, with its basepoint seam fixed. There exists such an $s$ for which the prescribed boundary map extends over $D^2\times I$. For a specified $s$, extension holds exactly when the difference sphere of $f_0,f_1$, plus the oriented charge of $s$, is zero in $\Pi_2$.

In particular, for $B\chi=K(\Pi_2,2)$ and constant boundary, a total disk of class $a_0$ can contain a subdisk of any class $a$, provided its complementary annulus has charge $a_0-a$ and is constant on both boundary circles. The total relative class remains $a_0$.
\end{prop}
\begin{proof}
Begin with the constant side homotopy. Its prescribed boundary sphere represents the difference of the two fillings, with the boundary orientation. A based self-homotopy of $b$ is a loop in the based loop space at $b$, so its relative charge lies in $\pi_1(\Omega B\chi,b)\cong \Pi_2$. Equivalently, insert a sphere representative into a small disk in the side cylinder, away from the basepoint seam. This changes the boundary-sphere class by its charge and realizes every element of $\Pi_2$. Choose the negative of the original difference. The resulting sphere is nullhomotopic and fills the product ball. Conversely, any extending boundary sphere has zero class, giving the stated criterion.

For the subdisk assertion, insert representatives for $a$ and $a_0-a$ into disjoint disks, the latter lying in the complementary annulus, and take the map constant outside their supports. Gluing adds their classes and gives $a+(a_0-a)=a_0$. Proposition~\ref{prop:fillclassification} supplies the homotopy relative to the outer boundary. These are statements about background maps. A diagrammatic realization must also furnish any algebraic coupon required at the compensating defect; it cannot insert a forbidden bare zero-dimensional stratum.
\end{proof}

\begin{prop}[The shell ambiguity for Move~$1$]\label{prop:shell}
Let $d\ge3$, and give the entire boundary of
\[
 W=D^1\times S^{d-2}\times I
\]
the constant background. Relative homotopy classes of backgrounds on $W$ form $\Pi_2$. Thus fixing both endpoint path types does not in general make the connecting shell unique up to relative gauge.
\end{prop}
\begin{proof}
Regard $D^1\times I$ as $D^2$. Collapsing the full boundary gives
\[
 W/\partial W\cong (D^2/\partial D^2)\wedge(S^{d-2})_+
 \simeq S^2\vee S^d,
\]
where $(S^{d-2})_+$ denotes a disjoint basepoint and the homotopy splitting is the suspension splitting. Based maps from this wedge to $B\chi$ are pairs of classes in $\pi_2(B\chi)$ and $\pi_d(B\chi)$. The latter vanishes and the former is $\Pi_2$. Proposition~\ref{prop:relativepresentation} identifies relative homotopy with the cellular gauge relation; alternatively the nontrivial class already distinguishes the background maps. Therefore different classes cannot be identified by gauge invariance relative to the full shell boundary.
\end{proof}

The shell in this proposition is exactly the product of a core-comparison cylinder with the normal sphere in a Move~$1$ neighborhood. Compatibility of endpoint disks is controlled by $\pi_k$; ambiguity of the comparison between them can appear in $\pi_{k+1}$. This is why the choice of shell must be kept separate from the choice of core.

\begin{prop}[Restoring the inner region removes the relative shell distinction]\label{prop:restored-shell}
In Proposition~\ref{prop:shell}, fill the inner boundary by the constant background on $D^1\times D^{d-1}$. All resulting backgrounds on the original local $d$-ball are homotopic relative to its external boundary. Their restrictions to the cut shell need not be homotopic relative to its entire boundary. Any comparison that removes the shell distinction must therefore allow transport across the new inner interface.
\end{prop}
\begin{proof}
The boundary maps match and are constant, so each filling is defined. The resulting maps on the original ball have the same external boundary. Their relative classes differ by $\pi_d(B\chi)=0$ for $d\ge3$, hence coincide. If the restricted comparison fixed every part of the shell boundary, it would identify the corresponding elements of $\Pi_2$ in Proposition~\ref{prop:shell}; this is impossible for distinct elements. Thus the inner interface must move during such a comparison. The homotopy on the filled ball extends by the constant homotopy on the unchanged exterior.
\end{proof}

The comparison on the restored ball transports the data on the new
inner boundary. To use this comparison in a state sum, the algebraic
data on that boundary must also be transported compatibly with their
pairing. Such transport is part of the equivariant input when these
comparisons are used.

\begin{center}
\begin{tabular}{p{.13\textwidth}p{.35\textwidth}p{.39\textwidth}}
\toprule
Core & Boundary extension & Classes of fillings, when nonempty\\
\midrule
$D^1$ & endpoints in the connected target & a $\Pi_1$-torsor; raw lifts of one class form an ${\operatorname{Im}\partial}$-coset\\
$D^2$ & loop trivial in $\Pi_1$ & an $\Pi_2$-torsor; fixed shell selects one class\\
$D^3$ & two-sphere trivial in $\Pi_2$ & one class\\
$D^k$, $k\ge4$ & every sphere extends & one class\\
\bottomrule
\end{tabular}
\end{center}

\begin{lem}[Actual collared core comparisons]
\label{lem:actual-core-comparisons}
Let $D_0,D_1$ be $\chi$-labeled PL $k$-disks
with identified boundary and a specified compatible
side cylinder. Retain the full endpoint and side
product collars. There is an actual $\chi$-labeled
comparison disk $C\cong D^k\times I$ with this boundary
whenever the relative filling obstruction vanishes.
More explicitly:
\begin{enumerate}
\item For $k=0$, a chosen element of $\Pi_1$ is represented
by a labeled interval; a chosen lift in $G$ can be used.
\item For $k=1$, let $w$ be the ordered $G$-word on
the glued boundary circle. A comparison exists exactly
when $w\in\im\partial$. Any prescribed
$h\in\partial^{-1}(w)$ is realized, retaining its
relative $\Pi_2$-bridge class.
\item For $k=2$, a comparison exists exactly when
the glued marked sphere has zero class in $\Pi_2$.
Equivalently, the complete relative disk colors agree
with the specified side transport.
\item For $k\ge3$, every such coherent boundary
admits a comparison.
\end{enumerate}
These comparisons use actual specified defects and their
labels, rather than only abstract maps to $B\chi$.
\end{lem}
\begin{proof}
Glue the endpoint disks to the side cylinder, with
the outgoing orientation reversed where appropriate,
to obtain the specified labeled $S^k$. Retain a
product collar of this entire sphere, including its
corners, and cone its inner boundary stratification.
Only physical background strata and their $G,H$
labels are coned; algebraic coupons, if present,
stay on the original boundary with their specified
background caps.

For $k=0$, give the interval a stratification $\mathcal I$ with one oriented defect $e\in\mathcal I^{(0)}$
and label it by the chosen $g\in G$. Its class in
$\Pi_1$ is the required path class. For $k=1$, the
defects $e\in\mathcal S^{(0)}$ on the boundary circle $\mathcal S$ cone to radial defects $\widetilde e\in(\Lambda\mathcal S)^{(1)}$, carrying the same labels $g_{\widetilde e}=g_e\in G$.
Color the cone point by $h$. Its fake-flatness
equation is $\partial h=w$, with exactly the given
ordered boundary convention. This proves both
existence and retention of the chosen bridge.

For $k=2$, codimension-one and codimension-two
labels cone from the boundary. Their equations
away from the apex are inherited. The apex is
the only new codimension-three stratum. Its link
is the specified marked sphere, so its coherence
equation is trivial spherical two-holonomy. That
holonomy lies in $\ker\partial$ and is precisely
the difference class of the two resolved fillings,
with their given side marking. Thus its equation
holds exactly under the stated condition. In a
simplicial presentation this is the same condition
for extending the prescribed boundary labels over
the cone's three-cells; it is the relative cellular
filling criterion proved earlier.

For $k\ge3$, the cone apex has codimension
$k+1\ge4$. Every codimension at most three stratum
is the cone of a boundary stratum of the same
codimension, so all its equations are inherited.
There is no additional low-dimensional equation
at the apex. Its recursive filtered link is the
given $S^k$, and $\pi_k(B\chi)=0$ ensures that
this is also the required coherent background
extension in the classifying-space description.

The cone with the retained boundary collar is a
PL $(k+1)$-ball. The prescribed boundary
identification with $\partial(D^k\times I)$
extends over the ball; retaining the collar first
makes the extension agree on the whole endpoint
and side product collars. The cone of a recursive
PL filtration is again such a filtration: away
from the apex it is the old filtration times an
interval, and at the apex its link is the old
filtered sphere. No local-flatness claim about
this singular apex is made.

Finally, this is a comparison in the bulk. For
$k<n$, its product with $S^{n-k}$ makes the cone
point a stratum of positive dimension. At $k=n$
the cone point lies in the bulk interior. Neither
case creates a forbidden bare point in a sphere
operation. This completes the actual realization.
\end{proof}

\begin{coro}[Total choices on admissible local inputs]
\label{cor:actual-comparison-totality}
Once the typed surgery set is restricted by the
relative filling criterion, actual collared
comparisons can be chosen on every admissible
parameterized local input and summand, retaining
any prescribed allowed bridge class. Such choices
extend to the total local comparison rules used by the
controlled evaluation.
\end{coro}
\begin{proof}
Apply Lemma~\ref{lem:actual-core-comparisons} to
each parameterized input and retain its collars.
Choose one resulting comparison for each input
and transport it only along the specified collar
identifications. This asserts no canonical choice
fixed by every automorphism of an unparameterized
input. At $k=2$, a compensated raw label qualifies
only after its compensator is included in the
complete endpoint type and side data.
\end{proof}

\subsection{Existence of transverse triangulations}

\begin{prop}[Transverse triangulations]\label{prop:initial-transverse}
A compact stratified PL manifold admits a finite full transverse
triangulation. Let $F\subset\partial B$ be a compact codimension-zero
boundary face, put $M=\overline{\partial B\setminus F}$, and assume
$F\cap M=\partial F=\partial M$. If $F$ has a stratified product
collar in $B$ compatible with its boundary collar, a prescribed full
transverse triangulation of $F$ extends to a full transverse
triangulation of $B$, without changing the given triangulation of $F$.
\end{prop}
\begin{proof}
The positioning theorem of \cite[Theorem 2.21 and Theorem A.8]{FL26}
applies to the finite recursive filtration of
Definition~\ref{def:recursive-pl-stratification}. It gives a transverse
triangulation. Relative derived subdivision makes an ordinary
triangulation full without changing its boundary; positioning then
preserves fullness. This is the construction of
\cite[Proposition A.22]{FL26}.
For the extension, the face and collar hypotheses are exactly those
of \cite[Theorem 2.22 and Theorem A.10]{FL26}. Its exact boundary
extension leaves the triangulation of $F$ unchanged. Apply the
relative fullification followed by boundary-fixed positioning, as in
\cite[Proposition A.22]{FL26}. No isotopy fixed on a larger
prescribed positive-width collar is asserted here.
\end{proof}

\subsection{Relative PL constructions}

\begin{prop}[Relative PL constructions]
\label{prop:controlled-geometric-package}
Work with finite recursive PL filtrations and full triangulations relative to the true boundary. Require all supplied boundary collars and corner identifications to be compatible. Then the following constructions are available.
\begin{enumerate}
\item A prescribed relative subdivision can be prepared transversely by cell-preserving isotopies retaining the designated boundary data. A finite family of marked filtrations can be carried simultaneously when its retained boundary products use common collar coordinates. Individual transversality of several boundary filtrations alone is not substituted for this compatibility.
\item In a face-first cutting order, the truncated next core is a proper locally flat disk with compatible marked normal product neighborhoods. After inserting an actual admissible core comparison and a buffered coupon, the later truncated cells retain these properties. A finite state family can use common underlying cuts.
\item In the retained controlled product presentations, consecutive incomparable cores have disjoint short neighborhoods, or the specified shared unchanged end cap and disjoint changed central neighborhoods. Their coordinate comparison consists of the retained product-collar truncations.
\item For a stellar change with center $\vartheta$, when both endpoint complexes are transverse to the same physical bulk, the common interface $\partial \vartheta*\operatorname{lk}(\vartheta)$ can be processed first using the same physical cuts and full marked data. Positive-width removal of its internal seams separates the inside and outside; the inside is a ball with the inherited relative interior face list.
\item A stellar subdivision has a finite factorization through centers with shellable links, retaining its interface and exterior. The factorization preserves fullness. Sufficient further derived subdivisions of a PL ball or sphere are shellable.
\end{enumerate}
For the second assertion, the relative filling criterion is required. Lemma~\ref{lem:actual-core-comparisons} then supplies the actual $\chi$ comparisons, including a prescribed allowed bridge class. The statement does not enlarge their filling sectors.
\end{prop}
\begin{proof}
The constructions and their relative boundary conditions are proved in
Appendix~\ref{app:global-geometry}.
\end{proof}

\section{\texorpdfstring{$\chi$-equivariant hyper disk algebras and hyper sphere algebras}{chi-equivariant hyper disk algebras and hyper sphere algebras}}\label{sec:input}

In a planar algebra, a tangle acts by inserting diagrams into its
inner disks \cite{Jones99}. Liu extends this operation to $n$-disks
and uses a functional on $S^n$ to pair disk vectors
\cite[Section~4]{Liu24}. In the $G$-equivariant construction the
boundary labels of an empty disk must extend over the disk
\cite[Definition~3.1]{FL26}. For $\chi$, we also retain the relative
class of the extension. Gluing two reflected copies with matching
extension classes gives an extendible labeled sphere and defines
the sphere pairing. Example~\ref{eg:disk} describes the dependence
on the extension class in dimension two.

\subsection{\texorpdfstring{$\chi$-equivariant empty disks}{chi-equivariant empty disks}}

\begin{defi}[$\chi$-equivariant empty disk]\label{def:color}
Let $n\ge2$. A \textbf{$\chi$-equivariant empty disk} is a stratified PL
manifold $\mathcal S$ with a specified identification
$|\mathcal S|\cong S^{n-1}$, together with the following data:
\begin{itemize}
\item each codimension-one defect $e\in\mathcal S^{(n-2)}$ is
labeled by an element $g_e\in G$;
\item each codimension-two defect $f\in\mathcal S^{(n-3)}$ is
labeled by an element $h_f\in H$;
\item the orientations, starting chambers and paths are specified
as in Definition~\ref{def:chi-labeled-manifold}, and the labels satisfy
its codimension-two and codimension-three conditions;
\item the labeling $L_{\mathcal S}$ extends to a $\chi$-labeled
stratified PL manifold $\mathcal D$ with $|\mathcal D|\cong D^n$
and $\partial\mathcal D=\mathcal S$, with a specified product collar.
Thus the labels $g_{\widetilde e}\in G$ for
$\widetilde e\in\mathcal D^{(n-1)}$ and $h_{\widetilde f}\in H$
for $\widetilde f\in\mathcal D^{(n-2)}$ restrict to the given labels
on $\mathcal S$ and satisfy the same two conditions in $\mathcal D$.
The relative homotopy class of this extension is included in the data.
\end{itemize}
In the last item, two extensions have the same class when their
maps $D^n\to B\chi$ are homotopic while the map on the prescribed
boundary collar is fixed. The extension is auxiliary data attached
to the empty disk; it is not a disk operation.
We denote the empty disk by $c$ and its reflection by $\overline c$.
It is also called an $n$-disk color when regarded as an object of
the disk operad.
\end{defi}

\begin{coro}[Extension of an empty disk]\label{cor:empty-disk-extensions}
For $n=2$, the boundary circle has only labels $g_e\in G$ at
$e\in\mathcal S^{(0)}$. Extension to $\mathcal D$ requires that
their oriented product lie in $\operatorname{Im}\partial$;
the possible relative extension classes form a $\Pi_2$-torsor.
For $n=3$, extension requires the class of the labeled boundary
$S^2$ in $\Pi_2$ to be zero, and the extension class is then unique.
For $n\ge4$, both the obstruction and the ambiguity vanish.
\end{coro}
\begin{proof}
For $n=2$, the boundary loop is nullhomotopic precisely
when its oriented product maps to the identity of
$\Pi_1=G/\operatorname{Im}\partial$. Once an extension
exists, its relative classes form the $\Pi_2$-torsor of
Proposition~\ref{prop:fillclassification}. For $n=3$,
the obstruction is the boundary class in $\Pi_2$, and
the ambiguity is $\pi_3(B\chi)=0$. For $n\ge4$,
both $\pi_{n-1}(B\chi)$ and $\pi_n(B\chi)$ vanish.
\end{proof}

Changing an auxiliary extension within its relative homotopy class
does not change the stratification or labels on $\mathcal S$, and
does not identify distinct disk operations.

\begin{prop}[Gluing matching extensions]\label{prop:pairingdomain}
Two $n$-disks representing the same empty disk, with the second reflected, glue to a nullhomotopic $n$-sphere. For $n=2$, equality of their relative extension classes is necessary as well as sufficient. Thus a functional on extendible labeled spheres defines a pairing between the corresponding reflected disk spaces.
\end{prop}
\begin{proof}
Equality of the relative classes supplies a cylinder homotopy. Its boundary is the glued sphere with a product equatorial collar, so it extends over an $(n+1)$-ball. For $n=2$, the converse is the difference-sphere criterion in Proposition~\ref{prop:fillclassification}.
\end{proof}

\subsection{\texorpdfstring{$\chi$-equivariant $D^n$-algebras}{chi-equivariant D(n)-algebras}}

The objects of the disk operad are the empty disks of
Definition~\ref{def:color}. Their relative extension classes can
equivalently be recorded by a grading of the disk spaces, as in
Subsection~\ref{sec:gradedpackaging}.

\begin{defi}[$\chi$-equivariant $n$-tangles]\label{def:operad}
Let $T^n(r)$ be a closed $n$-disk with the interiors of $r$ disjoint
little $n$-disks removed. A \textbf{$\chi$-equivariant $n$-tangle} has the following data:
\begin{itemize}
\item a stratified PL manifold $\mathcal T$ with
$|\mathcal T|\cong T^n(r)$ and $T^0\cap\mathring T=\varnothing$;
\item a labeling $L_{\mathcal T}$ consisting of $g_e\in G$ for
$e\in\mathcal T^{(n-1)}$ and $h_f\in H$ for
$f\in\mathcal T^{(n-2)}$, satisfying
Definition~\ref{def:chi-labeled-manifold};
\item empty disks $c_0,c_1,\ldots,c_r$, with underlying stratified
spheres $\mathcal S_0,\mathcal S_1,\ldots,\mathcal S_r$, and
stratified boundary identifications
\[
 \iota:\mathcal S_0\sqcup\bigsqcup_{j=1}^r\overline{\mathcal S_j}
       \longrightarrow\partial\mathcal T,
\]
with product collars.
\end{itemize}
These data satisfy
\begin{itemize}
\item $L_{\mathcal T}|_{\mathcal S_j}=L_{\mathcal S_j}$ for every
boundary component; explicitly, on incident defects the labels
$g_e\in G$ and $h_f\in H$ restrict to the corresponding boundary
labels, with the stated orientations;
\item gluing extensions $\mathcal D_j$ representing the chosen
classes of $c_j$, $1\le j\le r$, into the input boundaries produces
an extension in the chosen class of the output $c_0$.
\end{itemize}
The operad has empty disks as objects and these tangles as operations.
Operations are taken up to parameterized stratified PL isomorphisms
and relative isotopies preserving the labels, orientations, chosen
starting chambers, paths and boundary identifications. Input disks
are transported during an isotopy; the parameterized output boundary
is fixed. Auxiliary realizations of one fixed labeling may be
changed by homotopy relative to the full boundary. Distinct
stratified labeled tangles are not identified merely because their
maps to $B\chi$ are homotopic. Composition is gluing.
\end{defi}

\begin{prop}\label{prop:operad}
Composition in Definition~\ref{def:operad} is well-defined and associative, with product collars as identity operations.
\end{prop}
\begin{proof}
The collar identifications make gluing of backgrounds and strata literal on each seam. Product collars concatenate the boundary strata, and the seam is suppressed; no bare zero-dimensional interior stratum is created. Replacing an auxiliary realization of fixed labels by a boundary-fixed homotopy extends by the constant homotopy on the other pieces; it does not change the stratified labeled diagram. If input caps first produce an intermediate relative extension class and then the output class, gluing all caps at once produces the same class. This proves closure under composition. The two orders of multiple gluing have the canonical boundary-preserving PL identification, and the same background on every piece. They therefore represent the same operation. A product collar has the required unit property.
\end{proof}

\begin{eg}[A closed defect circle]\label{eg:wallcircle}
A two-dimensional disk with no codimension-one defects and a stratified disk $\mathcal D$ containing a closed defect $e\in\mathcal D^{(1)}$ with $g_e=1_G\in G$ have homotopic background maps. They give different disk operations. In a graphical realization assigning $\Omega_{1_G}$ to $e$, the circle contributes $d(\Omega_{1_G})$, which need not equal $1$. The equivalence relation on tangles therefore retains the stratified labeled diagram as well as its background.
\end{eg}

\begin{defi}[$\chi$-equivariant $D^n$-algebra]\label{def:Dn}
A \textbf{$\chi$-equivariant $D^n$-algebra}, or a $\chi$-$D^n$-algebra,
is a representation $V$ of the operad of $\chi$-equivariant $n$-tangles
in complex vector spaces. Thus it assigns a space $V_c$ to each empty
disk and a multilinear map to each tangle, respecting composition,
permutations and units.
\end{defi}

\subsection{\texorpdfstring{$V$-labeled manifolds}{V-labeled manifolds}}

Fix a $\chi$-equivariant $D^n$-algebra $V$. We use the
\emph{labeled at} convention of the $G$-equivariant construction:
a vector is inserted in a parameterized disk with the corresponding
labeled boundary and relative extension class.

\begin{defi}[$V$-labeled manifolds]\label{def:V-labeled-manifold}
A \textbf{$V$-labeled manifold} with support a compact oriented
PL $n$-manifold $M$ consists of the following data:
\begin{itemize}
\item a $\chi$-labeled stratified PL manifold obtained from $M$
by removing finitely many disjoint parameterized open $n$-disks,
with product collars on all boundary components;
\item an empty disk $c$ and a vector $v\in V_c$ at each removed disk.
\end{itemize}
The boundary identifications preserve the labels and orientations.
Away from the removed disks there are no interior
zero-dimensional strata. The specified vectors are called the
\textbf{labels at} those disks. Thus each algebraic insertion
includes its relative extension class. When $n=2$, its $H$-label
is recorded by this extension class and the degree of the
chosen vector.
\end{defi}

\begin{defi}[Null vectors and condensation spaces]\label{def:relative-diagrams}
Fix a compact PL $n$-manifold $X$ with a specified labeled
boundary collar. A \textbf{permitted disk} is a parameterized
closed PL $n$-ball $U\subset X$ with product collars; it may
meet $\partial X$ in a portion of $\partial U$.
A linear combination of $V$-labeled manifolds is a
\textbf{null vector in $U$} if all its terms agree outside $U$
and on the entire labeled boundary collar of $U$, and the
corresponding linear combination of their values in the same
empty-disk space is zero.

The \textbf{condensation space}, also called the relative diagram
space, is the free complex span of $V$-labeled manifolds with
the prescribed boundary, modulo multilinearity and these null
vectors. Equivalently, a local disk may be replaced by its value
in the corresponding disk space. All data outside that disk,
including the data on $\partial X$, remain fixed. Corners are
interpreted using the prescribed product collars.
\end{defi}

\begin{prop}[Gluing condensation spaces]\label{prop:relative-diagram-gluing}
Gluing a fixed exterior $V$-labeled manifold preserves the
relations of Definition~\ref{def:relative-diagrams}.
\end{prop}
\begin{proof}
After exterior gluing, a null vector in $U$ is still a linear
combination with the same exterior and the same zero value in
the disk space of $U$. It is therefore a null vector in the
glued manifold. Multilinearity is also preserved.
\end{proof}

\subsection{\texorpdfstring{$\chi$-equivariant $S^n$-algebras}{chi-equivariant S(n)-algebras}}

We now define the sphere functional on extendible $V$-labeled spheres.

\begin{defi}[$V$-labeled spheres]\label{def:decoratedsphere}
A \textbf{$V$-labeled sphere}, also called a decorated sphere, has the following data:
\begin{itemize}
\item a $\chi$-labeled, oriented stratified PL $n$-sphere $\mathcal S$ with finitely many disjoint parameterized open $n$-disks removed, and product collars on their boundaries. Its labels are $g_e\in G$
for $e\in\mathcal S^{(n-1)}$ and $h_f\in H$ for
$f\in\mathcal S^{(n-2)}$, satisfying
Definition~\ref{def:chi-labeled-manifold};
\item an empty-disk color and a vector in its space $V_c$ at each removed disk, matched to the boundary orientation.
\end{itemize}
These data satisfy the following properties:
\begin{itemize}
\item the stratified labeled presentation has no other bare zero-dimensional strata;
\item all boundary identifications preserve the specified labels.
\end{itemize}
Gluing the extensions specified by its empty disks defines the
total background class of the sphere. The sphere is
\textbf{extendible} if this class is nullhomotopic. Its vectors
are algebraic labels with the specified extension classes.
Write $\widetilde S^n(V)$ for the condensation space of these
spheres, and $\widehat S^n(V)$ for its subspace represented by
extendible spheres.
\end{defi}

\begin{defi}[$\chi$-equivariant $S^n$-algebra]\label{def:Sn}
A \textbf{$\chi$-equivariant $S^n$-algebra}, denoted $\mathcal V=(V,Z)$ or simply a $\chi$-$S^n$-algebra, has the following data:
\begin{itemize}
\item a $\chi$-equivariant $D^n$-algebra $V$, with spaces $V_c$
and the multilinear operation maps of Definition~\ref{def:Dn};
\item a linear functional $Z:\widehat S^n(V)\to\C$.
\end{itemize}
These data satisfy the following properties:
\begin{itemize}
\item operation maps respect gluing, units, and permutations of inputs;
\item $Z$ respects oriented decorated PL isomorphisms and the declared background identifications;
\item for every $c$, the pairing
\begin{equation}\label{eq:pairing}
 V_c\times V_{\overline c}\longrightarrow\C,
 \qquad (x,y)\longmapsto Z(x\cup y)
\end{equation}
is nondegenerate.
\end{itemize}
Finiteness, semisimplicity, and positivity are additional conditions, not part of this definition.
We retain the subscript $V$ in the notation for the emergent category
and the TQFT; the sphere functional $Z$ is understood as part of
the fixed pair $\mathcal V=(V,Z)$.
\end{defi}

Proposition~\ref{prop:pairingdomain} shows that
\eqref{eq:pairing} is evaluated on $\widehat S^n(V)$.
The functional is defined on this subspace. Its extension by
zero to other background classes is treated in
Proposition~\ref{prop:packpairing}.

An auxiliary disk attached along a
specified boundary is sometimes called a filling disk. Its relative
extension class is exactly the datum in Definition~\ref{def:color}.
Its role is to specify the empty-disk class of an insertion.

\subsection{Grading by extensions}\label{sec:gradedpackaging}

For $n=2$, the relative extension class may be recorded by a
grading on the vector space assigned to the labeled boundary.
The disk operations and the sphere pairing respect this grading.

\begin{defi}[Extension degrees]\label{def:extension-degrees}
Fix a parameterized boundary $b$ with its labels, markings,
background and collar, and let $\mathcal F_2(b)$ be its set
of relative extension classes. A fixed punctured-disk operation
$T$, with boundaries $b_1,\ldots,b_r$ and $b_0$, has the
\textbf{extension-degree map}
\begin{equation}\label{eq:capdegree}
 \tau_T:\prod_{i=1}^r\mathcal F_2(b_i)\longrightarrow\mathcal F_2(b_0)
\end{equation}
obtained by gluing representatives of its input extension classes.
The operation includes the full stratification and labeling of $T$.
\end{defi}

\begin{prop}[Composition of extension degrees]\label{prop:extension-degrees}
The map $\tau_T$ is independent of the chosen representatives,
the product annulus has identity degree map, and
\[
 \tau_{T\circ(T_1,\ldots,T_r)}
 =\tau_T\circ(\tau_{T_1},\ldots,\tau_{T_r}),
\]
for every defined operadic composition.
\end{prop}
\begin{proof}
A boundary-fixed homotopy of an input extension extends by
the constant homotopy on the other pieces. It leaves the
output relative class unchanged. Gluing all input extensions
at once gives the same labeled disk as either iterated
gluing. The product annulus preserves the original extension.
\end{proof}

\begin{prop}[Extension-graded disk spaces]\label{prop:gradedpackaging}
Disk-algebra data indexed by empty disks are equivalent to
boundary-indexed spaces with specified decompositions
\begin{equation}\label{eq:packspace}
 W_b=\bigoplus_{\xi\in\mathcal F_2(b)}W_{b,\xi}
\end{equation}
whose operations take a homogeneous input tuple of degrees $(\xi_i)$ to degree $\tau_T((\xi_i))$. Morphisms in the second description are required to preserve this grading.
\end{prop}
\begin{proof}
From empty-disk data set $W_{b,\xi}=V_{(b,\xi)}$. The operation on each homogeneous input tuple extends uniquely by multilinearity to the direct sums, since every vector has finite support. Its identities follow term by term from the disk-operation identities and the composition rule for $\tau$. Conversely, take the specified homogeneous summands of \eqref{eq:packspace} and restrict the operations. These constructions are inverse on spaces, operations and degree-preserving morphisms.
\end{proof}

In a rectangle $X\to Y$, a fixed cut identifies these extension
degrees with $\partial^{-1}(|Y||X|^{-1})$. Thus
\eqref{eq:packspace} is the $H$-grading of $\Hom(X,Y)$;
components outside this fiber vanish. Composition and tensor
product have degrees $kh$ and $h(|X|\act k)$, respectively.
The specified grading is part of the data in both descriptions.

\begin{prop}[Pairing and zero extension]\label{prop:packpairing}
The reflected sector pairings induce the block diagonal pairing
\begin{equation}\label{eq:packpairing}
 B_b(x,y)=\sum_{\xi\in\mathcal F_2(b)}
 B_{b,\xi}(x_\xi,y_{\overline\xi})
 \quad\text{on }W_b\times W_{\overline b}.
\end{equation}
It is nondegenerate if and only if every sector pairing is nondegenerate. A sphere functional on null backgrounds extends consistently by zero on nonnull homogeneous backgrounds, followed by multilinearity on the graded spaces.
\end{prop}
\begin{proof}
The sum in \eqref{eq:packpairing} is finite for each pair of vectors. The cylinder criterion says that two caps joined along the specified product seam give a null sphere exactly in matching reflected sectors. This proves the asserted form of the pairing. A nonzero homogeneous component can be tested independently, so its left and right radicals vanish exactly when all sector radicals vanish.

For the functional, expand each coupon into its finitely many homogeneous components. A local substitution replaces its input caps by the output class \eqref{eq:capdegree}. The total sphere class is unchanged relative to the exterior. On null terms the original functional respects this relation; on nonnull terms both sides have value zero. Thus the extension respects all local substitutions and multilinearity. It adds no equivalence between distinct stratified labeled diagrams.
\end{proof}

The equivalence of Proposition~\ref{prop:gradedpackaging}
uses the functional on the null sector, or its zero extension
in Proposition~\ref{prop:packpairing}. Values prescribed
independently on other sphere classes are additional data.
For an infinite direct sum, the pairing gives an injective
map $W_{\overline b}\to W_b^*$; this map need not be surjective.

\begin{prop}[Inverse pairing tensors]\label{prop:packtensor}
The space $W_b$ is finite-dimensional exactly when only finitely many of its summands are nonzero and every summand is finite-dimensional. Under this condition, with nondegenerate pairings, let $C_\xi$ be the inverse tensor of the sector pairing. Then
\begin{equation}\label{eq:packtensor}
 C_b=\sum_\xi C_\xi\in W_b\otimes W_{\overline b}
\end{equation}
is the inverse tensor of \eqref{eq:packpairing}. Its summand $C_\xi$ corresponds to the sector projection $P_\xi$, so $\sum_\xi P_\xi=\id_{W_b}$.
\end{prop}
\begin{proof}
The dimension assertion follows from the algebraic direct sum. Choose dual bases in each nonzero sector. Contracting $C_\xi$ against a vector kills its other homogeneous components and reproduces its $\xi$-component. Summing gives the identity. This proves \eqref{eq:packtensor} and its basis independence.
\end{proof}

Thus the inverse tensor of the total graded space is the sum
of its sector tensors. Its restriction to a fixed sector
$\eta$ is $C_\eta$. Formula~\eqref{eq:packtensor} is an
algebraic tensor when the contributing sectors satisfy the
stated finiteness condition.

\begin{eg}[Coevaluation and multiplication]\label{eg:sector-coevaluation}
Put $W=\C[\Pi_2]$ for finite abelian $\Pi_2$ and pair
$e_a,e_b$ by $\delta_{ab,1}$. The tensor
\[
 C_W=\sum_{a\in \Pi_2}e_a\otimes e_{a^{-1}}
\]
contracts to $\id_W$: pairing its second factor with $e_b$
returns $e_b$. Multiplication sends it to $|\Pi_2|e_1$.
Similarly, each fixed-degree tensor of
Theorem~\ref{thm:complete} composes to $\id_X$; summing
these compositions gives the factor in
Corollary~\ref{cor:overcount}.
\end{eg}

For a fixed bulk, the prescribed relative class selects
the extension sector. Applying its sector projection to
the total tensor gives the tensor for that class.
In the surgery relations we retain this projection and
the corresponding geometric extension.

\begin{prop}[A compensated kernel sum]\label{prop:compensated-average}
Let $\Pi_2$ be a finite abelian group, written additively, and put $m=|\Pi_2|$. Set $W=\bigoplus_{a\in \Pi_2}\C e_a$, and let $V_s=\C\varepsilon_s$ describe one fixed total sector. Define
\[
 R_s:W\to V_s,\quad R_s(e_a)=\varepsilon_s,
 \qquad
 S_s:V_s\to W,\quad S_s(\varepsilon_s)=m^{-1}\sum_a e_a.
\]
Then $R_sS_s=\id_{V_s}$ and
\begin{equation}\label{eq:compensated-average}
 (R_s\otimes S_s^*)C_W=C_{V_s},
\end{equation}
where $C_W\in W\otimes W^*$ and $C_{V_s}\in V_s\otimes V_s^*$ are the ordinary coevaluation tensors. The section $S_s$ is the unique translation-invariant section of $R_s$.
\end{prop}
\begin{proof}
There are $m$ terms, so $R_sS_s(\varepsilon_s)=\varepsilon_s$. For the dual bases, $S_s^*(e^a)=m^{-1}\varepsilon^s$, hence
\[
 (R_s\otimes S_s^*)\sum_a e_a\otimes e^a
 =m^{-1}\sum_a\varepsilon_s\otimes\varepsilon^s
 =\varepsilon_s\otimes\varepsilon^s.
\]
More generally, this is the natural coevaluation identity for any finite-dimensional retraction $RS=\id$. A section has coefficients $\rho_a$ with $\sum_a\rho_a=1$. Translation invariance forces them all equal, hence equal to $m^{-1}$. In fact $S_sR_s=m^{-1}\sum_{b\in \Pi_2}L_b$, where $L_b(e_a)=e_{a+b}$.
\end{proof}

In the linearized $\chi=(\Pi_2\to1)$ example, the map from
sector $a$ to total sector $s$ is realized by the compensating
label $e_{s-a}$, and its inverse uses $e_{a-s}$.
Proposition~\ref{prop:compensation} gives the corresponding
background annulus. Formula~\eqref{eq:compensated-average}
therefore sums all kernel labels with their compensators and
the factor $m^{-1}$ while fixing the total sector. The factor
acts through $R_s\otimes S_s^*$; by itself, $m^{-1}C_W$
contracts to $m^{-1}\id_W$. The equivariant transport below
and the graphical realization in Section~\ref{sec:examples}
give the corresponding operations on surgery diagrams.

\subsection{Equivariant transport}
\label{subsec:seam-equivariant-input}

Equivariant transport compares auxiliary cuts of a fixed
$V$-labeled diagram. It preserves the external diagram,
its boundary collars and its total relative extension class.
We define the transport on disk and annular operations
before using it in the surgery relations.

\begin{defi}[The groupoid of seam presentations]
\label{def:seam-groupoid}
A \textbf{marked seam groupoid} has the following data and properties.

The data are:
\begin{itemize}
\item Fix a parameterized external stratified labeled diagram, its collars,
and the full relative total filling class.
First form the groupoid of seam presentations before inserting
boundary projectors. Its objects are admissible internal cuts
with their complete $\chi$ labels, relative extension classes,
chosen incident chambers, their local neighborhoods and the
types of their common boundaries. After an action is specified, decorate
these objects by boundary projectors and retain the arrows
carrying each projector to its declared image under that
action.
\item An arrow is a specified invertible change of
that auxiliary seam, represented by a relative coherent
gauge prism and its retained boundary identifications.
\item Composition is
gluing of these specified prisms, with the declared
gauge-of-gauge and subdivision identifications.
\end{itemize}
The required properties are:
\begin{itemize}
\item The arrow transports all seam types and projectors and is the
identity on the fixed external diagram.
\item The arrow preserves the specified defects of the
external diagram.
\item Composition uses the full crossed-module data and
their coherence. Arrows include their specified gauge prisms
and are identified only by the declared gauge-of-gauge and
subdivision relations. In particular, automorphisms are retained.
\end{itemize}

One may take the homotopy $1$-groupoid of the specified
gauge-prism $2$-category and use ordinary linear
representations of this groupoid. Each arrow preserves
the full relative extension class; for a Move $1$ shell
it therefore preserves the specified $\Pi_2$-class.
\end{defi}

\begin{defi}[Equivariant structure]
\label{def:seam-equivariance}
The data are:
\begin{itemize}
\item A \textbf{seam-equivariant structure} on a $\chi$-equivariant $S^n$-algebra
includes a coherent action on its disk and
annular operations, as well as an invertible linear
transport $T_\lambda$ for each
arrow $\lambda$ of the marked seam groupoids. Its domain
and codomain are the corresponding fully marked sector
spaces, with their prescribed boundary labels.
\item For every seam change used below, specify its
realization by admissible invertible insertions at the seam,
or by a finite linear combination of disk or
annular operations with legal retained backgrounds.
\item The realizations have specified operation
pushforwards. In particular, for every product, unit,
annulus, cap, primitive tube and higher composition used
in the dimension recursion or surgery element, each
required family of seam changes agreeing on the glued
boundary collars has a specified pushed-forward
operation $O'$ and its retained boundary identifications.
All specified stratification and labeling data, incident-face compensators and
projector types are included.
\end{itemize}
The required properties are:
\begin{itemize}
\item For a realization by a finite linear combination, the two inverse-composition
identities hold in the given sphere algebra.
\item Transport is functorial for the specified prism
composition, and is natural under the retained collar
maps and declared comparison identifications. Its action
on an automorphism is not required to be the identity.
\item Pushforward is coherent
under substitution, disjoint union and reflection: the
two resulting realizations agree by the existing
disk-operation relations and the declared seam
coherences. Products, units and caps are pushed to the corresponding
operations for the transported color and its actual reference caps;
annuli are pushed to annuli. The pushed-forward operation
is required to exist for every specified compatible family
of seam changes. Transport commutes with these operations:
\[
 T_{\lambda_0}V(O)
   =V(O')\bigl(T_{\lambda_1}\otimes\cdots
                         \otimes T_{\lambda_r}\bigr).
\]
All internal seam types and source--target projectors
are carried by this equation. It includes compatibility
with gluing, products, units and the recursively typed
higher compositions.
\item Reflection gives the dual seam arrow, and the
sphere pairings are preserved:
\[
 Z(T_\lambda x\cup T_{\bar\lambda}y)=Z(x\cup y).
\]
The functional is natural under compatible seam changes
on a closed decorated sphere. Thus induced product
algebra maps are unital algebra isomorphisms preserving
the cap traces.
\item The prism action and the operation realizations
must agree.
\end{itemize}

Thus an equivariant structure includes both the linear
prism action and its realizations by operations of $V$.
These realizations are part of the specified data.
\end{defi}

\begin{defi}[Local diagram spaces]\label{def:local-diagram-module}
For a fixed external diagram and its full relative
extension class, the \textbf{local diagram space} is the
complex span of its $V$-labeled interface diagrams modulo
multilinearity and the given disk-operation relations.
This quotient uses the disk relations of $V$.
\end{defi}

\begin{prop}[Transport of local diagrams]\label{prop:local-diagram-transport}
A seam-equivariant structure induces invertible transport
on the local diagram spaces. The transported diagram is
represented by a finite linear combination of $V$-labeled
diagrams with the prescribed external boundary.
\end{prop}
\begin{proof}
Insert the specified operation realizations for the seam
change. Their compatibility with substitution preserves
every disk-operation relation, so the resulting map is
well-defined on the quotient. The inverse seam realization
gives its inverse by the two inverse-composition identities
in Definition~\ref{def:seam-equivariance}. Each realization
is a finite linear combination, so transport has the
stated diagrammatic form.
\end{proof}

\begin{rmk}[Defects and auxiliary cuts]
Seam transport preserves the closed defect of
Example~\ref{eg:wallcircle}, and hence its contribution
$d(\Omega_{1_G})$. It changes the auxiliary cut while
retaining the external $V$-labeled diagram. An automorphism
of a seam presentation may act with nontrivial linear
holonomy, subject to the stated functorial and pairing
compatibilities.
\end{rmk}

\section{\texorpdfstring{Emergent $\chi$-graded spherical $n$-category}{Emergent chi-graded spherical n-category}}\label{sec:category}

In the planar case, a pivotal category with a symmetrically
self-dual generator can be recovered from its planar algebra
\cite[Theorem~2.4]{HPT16}. In higher dimensions, one may start
with a spherical fusion $2$-category to construct a four-dimensional
state sum \cite{DR18}, or incorporate a grading by a $3$-group
to treat maps to a homotopy $3$-type \cite{Cellot26}.

Here we start with a $\chi$-equivariant $S^n$-algebra
$\mathcal V=(V,Z)$. We obtain morphisms by splitting
idempotents and compute their traces by gluing. The grading matters
already for a single projector. In the categorical case, splitting
an idempotent of $H$-degree $1$ preserves the grading, as we explain
in Proposition~\ref{prop:karoubi}. We then use annular equivalence
to specify the sums defining global dimensions and the two Morita
invariance conditions.

\subsection{Idempotent completion}\label{subsec:geometric-higher}

The construction follows Feng--Liu \cite[Section~4]{FL26} and
Liu \cite[Definition~5.43]{Liu24}. We first define the product
algebras and their traces, and then use their idempotents to
construct morphisms and bimodule fusion.

\Needspace{7\baselineskip}
\begin{defi}[Product algebras]\label{def:product-algebra}
For $0\leq k<n$, a \textbf{product type} is a $\chi$-labeled
collared $k$-ball $D$, with its boundary marks and a specified thickening
\[
 B_D=D\times D^{n-k}.
\]
The labels and background on $B_D$ are pulled back from $D$. Fix product charts near the boundary faces and their intersections, and round the corners within these charts. Write
\[
 c_D=\bigl(\partial B_D,[\operatorname{pr}_D^*f_D]\bigr),
 \qquad \mathfrak{B}_D=V_{c_D}.
\]
The space $\mathfrak B_D$ uses the product extension class.
Its \textbf{multiplication} places two vectors in successive
smaller copies of $B_D$ in one normal coordinate and evaluates
the resulting disk operation. Its \textbf{unit} is the vector
represented by the bare product ball $B_D$. We call
$\mathfrak B_D$ the \textbf{product algebra} of $D$.
\end{defi}

\begin{defi}[Trace]\label{def:product-trace}
The \textbf{trace} on $\mathfrak B_D$ is
\[
 \operatorname{Tr}_D(x)
   =Z\bigl(x\cup_{\partial B_D}\overline{B_D}\bigr).
\]
The second factor is the reflected product extension, so the
glued sphere is extendible. We write $\Tr(x)$ when the product
type is fixed.
\end{defi}

\begin{defi}[Morphisms and bimodules]\label{def:geometric-labels}
For $0\le k<n$, a \textbf{$k$-morphism} has the following data:
\begin{itemize}
\item a product type $D$ and lower morphisms on its collared
boundary faces, whose product data agree at face intersections;
\item an idempotent $p\in\mathfrak B_D$.
\end{itemize}
The boundary morphisms act by inserting their idempotents in
the prescribed collars, and $p$ is required to be absorbed by
each such action. For a source--target presentation, this condition is
\begin{equation}\label{eq:geom-absorption}
 PpJ=p.
\end{equation}
Here $P,J$ are the source and target collar projectors; the
equivalent separate conditions are $Pp=p$ and $pJ=p$.
The boundary morphisms and collars are part of the type of $p$.
When the source and target are $\alpha_-$ and $\alpha_+$,
we also call $p$ an \textbf{$\alpha_-$--$\alpha_+$ bimodule}.

An \textbf{$n$-morphism} is a vector in the disk space for
the prescribed relative extension class, absorbed by its
boundary collar projectors. The resulting subspace is called
a \textbf{corner space}. We retain the corner space in each
admissible extension class. Their direct sum is described in
Subsection~\ref{sec:gradedpackaging}. Finite direct sums of
homogeneous morphisms are allowed, and compositions distribute
over these sums.
In a labeled manifold, these morphisms are also called
labels of their specified types.
\end{defi}

\begin{defi}[Bimodule fusion]\label{def:bimodule-fusion}
Let $\alpha_0,\alpha_1,\alpha_2$ be $k$-morphisms with the
required common lower boundary, and let $\beta_i$ be an
$\alpha_i$--$\alpha_{i+1}$ bimodule for $i=0,1$.
Their \textbf{fusion}
\[
 \beta_0\otimes_{\alpha_1}\beta_1
\]
is obtained by concatenating their collared $(k+1)$-balls
along the common $\alpha_1$ face and evaluating the
corresponding disk operation. All labels and relative
extension classes agree on the gluing collar.
For $k=n-1$, the same operation composes vectors in the
top corner spaces.
\end{defi}

\begin{defi}[Irreducible morphisms]\label{def:irreducible-morphisms}
For $0\le k<n$, a primitive idempotent of the neutral product
algebra $\mathfrak{B}_D$, with the prescribed boundary projectors, is called
an \textbf{irreducible $k$-morphism}. Its type is $D$, its link
boundary is $\partial D$ with the given lower labels, and its
quantum dimension is $\Tr(p)$. In formulas we also call it a
primitive $k$-label. The top $n$-morphisms are the vectors in the
corresponding corner spaces. The global dimension $\mu(p)$ will
be defined separately by the descending trace sum.
\end{defi}

The boundary morphisms are specified together with an idempotent.
Taking unit boundary projectors gives the full product algebra;
other boundary projectors select its corresponding corners.
For $n=2$, $\mathfrak B_D$ with $\dim D=1$ is the neutral
rectangle endomorphism algebra. The other $H$-graded rectangle
spaces occur among the top corner spaces.

\begin{thm}[Higher representation theory]\label{thm:geometric-output}
Let $\mathcal V=(V,Z)$ be a $\chi$-equivariant $S^n$-algebra.
Its product algebras, morphisms and bimodule fusion have the following properties.
\begin{enumerate}
\item Each $\mathfrak{B}_D$ is a unital associative algebra with nondegenerate cyclic trace pairing. It is commutative when $n-k\geq2$.
\item The morphisms and top corner spaces are closed under admissible collared gluing. Their compositions have product identities and satisfy associativity and interchange. More generally, two expressions representing the same $V$-labeled parameterized PL operation have the same value.
\item Coordinate rotations and bending give geometric duals, compatible with the boundary projectors. The functional $Z$ gives cut-independent evaluations of closed decorated sphere diagrams with null background, and hence spherical scalar neutral traces.
\item The retained background data give a $\chi$-grading. In dimensions one and two its compositions obey the source--target, vertical-composition, and tensor rules of Definition~\ref{def:gradedcat}. Mixed finite sums are sums of homogeneous labels.
\end{enumerate}
With the finiteness and semisimplicity hypotheses of
\cite[Definition~5.43]{Liu24}, this higher representation theory
is the emergent $\chi$-graded spherical $n$-category.
\end{thm}

\begin{proof}
\emph{The neutral product algebra.}
Stack two smaller product balls in one normal coordinate, retaining the product-labeled complement. This is an operation
\[
 m_D:\mathfrak{B}_D\otimes \mathfrak{B}_D\longrightarrow \mathfrak{B}_D.
\]
The input product fillings glue to the output product filling. Moreover, every core zero-stratum acquires a normal factor of positive dimension, so the operation creates no forbidden bare interior zero-stratum. The bare product ball supplies $1_D$. Evaluating the same three-block operation in two orders gives associativity; inserting the bare product ball gives the unit equations.

If there are two normal coordinates, the two corresponding products have the same unit and satisfy interchange: their two iterated evaluations are the same four-block operation. The Eckmann--Hilton calculation shows that the products agree and are commutative. This also shows independence of the selected normal coordinate in this case.

Close a vector by the reflected bare product ball and put
\[
 \operatorname{Tr}_D(x)=Z\bigl(x\cup_{\partial B_D}\overline{B_D}\bigr).
\]
The two relative extension classes cancel, so this is in the domain of $Z$. Moving the cut of the normal circle gives $\operatorname{Tr}_D(xy)=\operatorname{Tr}_D(yx)$. Normal reflection identifies the oppositely oriented product copy with the required input parameterization, and thereby identifies $(x,y)\mapsto\operatorname{Tr}_D(xy)$ with the nondegenerate sphere pairing. This is a linear identification with the oppositely oriented copy, not an orientation-reversal invariance axiom; no conjugation or positivity is used.

\emph{Boundary actions and gluing.}
Inserting a boundary projector twice is the same disk operation as inserting its square; hence the resulting collar operator is idempotent. Choose the actual source and target projector carriers disjoint, while retaining the prescribed product neighborhoods at their common boundary corners. Their actions then commute. The compatibility required at higher corner intersections identifies the two orders of inserting the same boundary data. Hence their simultaneous absorption subspace is the image of commuting idempotent operators. Reflection moves a collar insertion to the other side of the sphere pairing, so reflected boundary projectors are adjoint. The reflected corner pairing is consequently nondegenerate, and is perfect whenever the corner spaces are finite-dimensional.

Suppose $D=D_0\cup_FD_1$ is a collared gluing with matching labels on $F$, and the result is a ball. The corresponding product-thickened operation defines $p\star_Fq\in \mathfrak{B}_D$. Core gluing and normal multiplication form the same rectangular four-input operation. Therefore
\begin{equation}\label{eq:geom-grid}
 (p\star_Fq)(p'\star_Fq')=(pp')\star_F(qq').
\end{equation}
Taking $p'=p$ and $q'=q$ proves that the glued label is idempotent. Exterior collar operators can be inserted in the corresponding input before gluing, so the exterior absorption conditions persist. The matching projector on $F$ is absorbed by both input labels. This proves closure on the supplied boundary types. The same argument for top vectors uses multilinear gluing and commuting boundary actions, proving closure of the top corner spaces.

\emph{Identities and coherence.}
The identity on a label $p$ reclassifies one normal interval as an additional core direction. After thickening, its vector is the same $p$ in the same $n$-ball. If at least two normal coordinates were available, the equality of their products proved above shows that $p$ remains idempotent for a remaining normal coordinate. If there was only one normal coordinate, the resulting identity is a top vector, and no further idempotence condition is required. Its new endpoint collar projectors act by $p^2=p$, so it has the required boundary absorption. Composing with an absorbed label removes the extra $p$ by \eqref{eq:geom-absorption}; shortening the remaining product collar is an admitted relative isotopy. These are the two unit equations. Associativity follows by evaluating the common three-block core decomposition. Interchange follows by evaluating a common rectangular grid of core blocks. Whiskering first takes the requisite product identities of lower labels and then applies the same admissible gluing operation; its compatibility equations are the corresponding grid identities. Each statement retains the full labeled background and all boundary marks. For any further equality represented by an identification of decorated PL operations, the operation-representation axiom gives the asserted equality. In particular, this argument does not identify different stratified labeled diagrams solely from a homotopy of their background maps.

\emph{Duals and sphere traces.}
Rotate a source--target core coordinate and a normal coordinate through $180^\circ$. This orientation-preserving ambient operation reverses the corresponding boundary directions and carries the absorption equations to the rotated ones. Bending the product strips defines the corresponding evaluations and coevaluations. Each snake composite straightens to a product strip with the projector inserted twice, and equals the identity by $p^2=p$ and absorption. Relations between further geometric rotations hold whenever the corresponding decorated PL operations agree. The top-level reflection is the one already used in the sphere pairing.

Closing any permitted decorated sphere diagram with null total background gives its value under $Z$. Moving the cut that presents this closed diagram is a decorated oriented PL identification. Its value is unchanged, proving the claimed spherical scalar trace property. A nonneutral homogeneous closure need not be a scalar and may lie outside the domain of $Z$; no such scalar is inserted by this construction.

\emph{Degrees.}
Forgetting the vectors and projectors retains the labeled core background. A marked one-dimensional core has degree $g\in G$. A marked globular two-cell has degree $h\in H$ satisfying $\partial h=|Y||X|^{-1}$. The gluing operations paste exactly these cellular labels, giving
\[
 \deg(vu)=\deg(v)\deg(u),\qquad
 \deg(u\otimes v)=\deg(u)\bigl(|X|\act\deg(v)\bigr).
\]
These are the degree computations of Proposition~\ref{prop:degreecheck}. Product identities have identity degrees. The inverse of a degree-$h$ isomorphism has degree $h^{-1}$, whereas the pivotal dual of $f:X\to Y$ has degree $|X|^{-1}\act h$, by the tensor-degree formula and the degree-one evaluation maps. Higher-dimensional labels retain the compatible coherent cellular background. Neutral product projectors do not change the background. The operations therefore respect every homogeneous sector and extend to finite sums by linearity and distributivity.
\end{proof}

\begin{prop}[Boundary decomposition of an idempotent]\label{rmk:geometric-scope}
Suppose a specified finite family of commuting orthogonal boundary projectors $P_\beta$ sums to one and commutes with an idempotent $p$. Then
\[
 p=\sum_\beta pP_\beta
\]
is an orthogonal idempotent decomposition. If $p$ is primitive,
exactly one term is nonzero.
\end{prop}
\begin{proof}
Since $p$ commutes with $P_\beta$, the product $pP_\beta$
is idempotent. Orthogonality of the $P_\beta$ gives
orthogonality of these products, and their sum is
$p\sum_\beta P_\beta=p$. A nonzero primitive idempotent
has no decomposition into two nonzero orthogonal idempotents.
Hence exactly one product is nonzero.
\end{proof}

This is the boundary decomposition for the specified family of
face projectors, as in \cite[Definitions~5.38--5.39, p.~28]{Liu24}.
Comparison with different decompositions and annular representatives
uses the results of Section~\ref{sec:moves}, retaining the same
boundary types and extension classes.

\subsection{\texorpdfstring{$\chi$-grading}{chi-grading}}

We use the crossed-module grading of \cite[Sections~3--4]{SV23},
with $H$ for the small group and $G$ for the large group.
The following formulas describe the grading and its behavior
under idempotent completion.

\begin{defi}[Crossed-module grading]\label{def:gradedcat}
A $\C$-linear monoidal category with a \textbf{$\chi$-grading} has the following data:
\begin{itemize}
\item homogeneous objects $X$ with degree $|X|\in G$, from which all objects are obtained by finite direct sums;
\item decompositions $\Hom(X,Y)=\bigoplus_{h\in H}\Hom^h(X,Y)$;
\item monoidal structure maps and degree-one inclusion and projection maps for the specified direct sums.
\end{itemize}
The properties are:
\begin{itemize}
\item $\Hom^h(X,Y)=0$ unless $|Y|=\partial(h)|X|$;
\item $|X\otimes U|=|X||U|$ and $|\mathbf1|=1$;
\item if $f$ has degree $h$ and $f'$ degree $k$, then $f'\circ f$ has degree $kh$;
\item if $f:X\to Y$ has degree $h$ and $u:U\to V$ degree $k$, then $f\otimes u$ has degree $h(|X|\act k)$;
\item identities, associators, unitors, and direct-sum structure maps have degree $1_H$.
\end{itemize}
All degree formulas involving $|X|$ or $|Y|$ apply to homogeneous objects; they extend by the specified finite direct sums. The \textbf{neutral subcategory} $\mathcal C^1$ has the same objects and only degree-$1_H$ morphisms.
\end{defi}

\begin{prop}[Degree compatibility]\label{prop:degreecheck}
The tensor degree in Definition~\ref{def:gradedcat} has the required source and target, and the two sides of the interchange law have the same degree.
\end{prop}
\begin{proof}
For $f:X\to Y$ and $u:U\to V$ of degrees $h,k$,
\[
 \partial\bigl(h(|X|\act k)\bigr)|X||U|
 =\partial(h)|X|\partial(k)|U|=|Y||V|.
\]
Let the next two morphisms have degrees $h',k'$. The degree of $(f'\otimes u')\circ(f\otimes u)$ is
\[
 h'(|Y|\act k')h(|X|\act k).
\]
Since $|Y|=\partial(h)|X|$, the Peiffer identity gives $(|Y|\act k')h=h(|X|\act k')$. The displayed degree becomes $h'h(|X|\act(k'k))$, which is the degree of $(f'\circ f)\otimes(u'\circ u)$.
\end{proof}

\begin{prop}[Neutral Karoubi completion]\label{prop:karoubi}
Splitting idempotents in $\End^1(X)$ preserves the $\chi$-grading. Splitting all idempotents in $\End(X)$ does not in general preserve this grading.
\end{prop}
\begin{proof}
For homogeneous $X,Y$ and neutral idempotents $p,q$, assign $(X,p)$ the degree $|X|$, and put
\[
 \Hom^h((X,p),(Y,q))=q\Hom^h(X,Y)p.
\]
The identity is $p$, of degree one. Composition has the prescribed degree because $p,q$ are neutral. The tensor idempotent $p\otimes q$ is also neutral, and the source-target and tensor rules restrict to these corners. For a general finite direct sum, neutral morphisms between distinct $G$-degree blocks vanish. A neutral idempotent is therefore block diagonal by degree; split its homogeneous blocks and take their direct sum. This proves the first assertion.

For the second, let $\chi=(\mathbb Z/2\to1)$ and linearize its one-object strict $2$-group. Its endomorphism algebra is $\C[\mathbb Z/2]=\C1\oplus\C a$, while its neutral endomorphism algebra is $\C1$. The primitive idempotents
\[
 p_+=\frac{1+a}{2},\qquad p_-=\frac{1-a}{2}
\]
are not homogeneous. Since an identity in the given grading
has degree one, these idempotents cannot be the identities
of homogeneous objects with the inherited grading.
\end{proof}

\begin{defi}[Pivotal and spherical structures]\label{def:pivotal-chi-category}
A \textbf{pivotal $\chi$-graded category} is a pivotal category
with the grading of Definition~\ref{def:gradedcat}, in which
evaluation and coevaluation have degree $1_H$ and
$|X^*|=|X|^{-1}$ for homogeneous $X$. It is
\textbf{spherical} when its neutral subcategory is spherical.
We use these conventions from \cite[Sections~4.8--4.10]{SV23}.
\end{defi}

\begin{prop}[Trace degrees]\label{prop:trace}
Suppose a $\chi$-graded category is pivotal, its evaluation and coevaluation maps have degree one, and $|X^*|=|X|^{-1}$. For a homogeneous endomorphism $f:X\to X$ of degree $a$, one has $a\in \Pi_2$. With right closure through $X\otimes X^*$ and left closure through $X^*\otimes X$, the two trace degrees are respectively
\[
 a\quad\hbox{and}\quad |X|^{-1}\act a.
\]
For $a=1$ both traces lie in $\End^1(\mathbf1)$.
\end{prop}
\begin{proof}
The source-target rule gives $\partial(a)=1$. Apply the tensor-degree formula to $f\otimes\id_{X^*}$ and to $\id_{X^*}\otimes f$. All evaluation and coevaluation maps have degree one, so composition does not change the displayed degrees.
\end{proof}

For the scalar dimensions in
Subsection~\ref{subsec:homogeneous-completeness}, we also require
$\End^1(\mathbf1)=\C$ and write
$d(X)=\operatorname{tr}(\id_X)$. A neutral trace is then a
scalar; other trace degrees retain the values of
Proposition~\ref{prop:trace}. This restriction agrees with
the domain of the sphere functional. The product-algebra
construction and the several-vacuum case allow a nonsimple unit.

\subsection{Annular equivalence}
\label{subsec:relative-annular-definition}

In dimension three, annular diagrams occur in the tube category
of \cite[Section~4.1]{liu20233}. Alterfolds also encode Morita
contexts and the two choices of $\alpha$-induction
\cite[Sections~2.1 and~3.2]{LMWW24}. Here annuli compare two
labels with the same link boundary before we choose representatives
for a surgery sum.

Fix $0\leq k<n$, put $q=n-k$, and retain a parameterized
collared $(k-1)$-sphere $S$, its coherent background, and
its compatible lower boundary projectors $\lambda$.
For $k=0$ these boundary data are empty. Let $D,E$ be
parameterized $k$-disk types with this same complete
boundary data, including chosen incident chambers and their local neighborhoods and whiskers.
Write $\mathfrak{B}_D=V_{c_D}$ and $\mathfrak{B}_E=V_{c_E}$ for their neutral
product algebras from Definition~\ref{def:geometric-labels}.
Their product reference caps are retained. Write
$\mathfrak{B}_D^\lambda,\mathfrak{B}_E^\lambda$ for the subspaces absorbed by
the specified boundary collar projectors.

\begin{defi}[Annular operations]
\label{def:relative-annular-operations}
The data are:
\begin{itemize}
\item A \textbf{relative annulus} from $D$ to $E$ is a finite
decorated stratified labeled presentation on
\[
 R_{k,q}=D^k\times
       \bigl(D^q\setminus\operatorname{Int}(\tfrac12D^q)\bigr).
\]
\item The full labels, boundary projectors,
relative extension data and any comparison markings are
part of the presentation.
\end{itemize}
The required properties are:
\begin{itemize}
\item Its inner normal face has the $D$-product type, its
outer normal face has the $E$-product type, and its
entire side has the prescribed $S$-product type.
\item All intersections have compatible positive-width
product collars and common orthant corner charts.
\item Its algebraic coupons are
finite and supported away from these collars; away
from coupons it has no bare interior zero-strata.
\item The annulus is required to be admissible: after the
collar push-in described below,
capping its distinguished input by $c_D$ and its coupon
inputs by their specified relative extension classes gives the output
cap $c_E$, with the prescribed side labels and relative
extension classes.
\end{itemize}

Let $\operatorname{Ann}_\lambda(D,E)$ be the complex
span of these presentations modulo multilinearity,
parameterized relative PL identifications and the local
disk-operation relations. Finite linear combinations
are allowed. When an operation is inserted in a specified
background, retain its individual annular presentations.
\end{defi}

The nominal inner block $D^k\times\tfrac12D^q$ meets
the outer side when $k>0$. It is therefore not itself
an interior input of Definition~\ref{def:operad}.
Shortening the side collar places it in the interior and
defines the following action.

\begin{lem}[Collar push-in and annular composition]
\label{lem:relative-annular-action}
Every $T\in\operatorname{Ann}_\lambda(D,E)$ acts linearly
by $\chi$-equivariant disk operations, with the prescribed
boundary projector operators inserted,
\[
 T_*:\mathfrak{B}_D\longrightarrow \mathfrak{B}_E.
\]
Its restriction carries $\mathfrak{B}_D^\lambda$ into $\mathfrak{B}_E^\lambda$.
Relative annular gluing gives composition of these
restricted maps, and the bare product annulus acts
as the identity on $\mathfrak{B}_D^\lambda$.
\end{lem}
\begin{proof}
Choose a smaller core $D^k_\epsilon$ by shortening the
retained $S$-collar. Keep the annular presentation on
$D^k_\epsilon\times
(D^q\setminus\operatorname{Int}(\tfrac12D^q))$ and
extend over the discarded side band using its prescribed
product background. The distinguished input is now
\[
 B_{\mathrm{in}}=D^k_\epsilon\times\tfrac12D^q
       \subset\operatorname{Int}(D^k\times D^q).
\]
The same retained collar coordinates identify its
entire boundary and cap with $c_D$. The missing side
band is filled by the prescribed $S$-product, including
the compatible boundary projector collars. Round corners
within these common product charts, suppressing only
the artificial gluing seams. The side extension is
the existing product continuation; it chooses no new
filling and inserts no additional surface charge.
Every input is now
an interior $n$-disk, and every coupon remains away
from its boundary. Product extension supplies a positive
interval or normal-disk factor to each side stratum;
it creates no forbidden bare interior zero-stratum.
The cap condition in the definition makes this an
operation of the existing operad of $\chi$-equivariant $n$-tangles.
For $k=0$ no core shortening or side extension is needed.

Let $\Pi_D,\Pi_E$ be the simultaneous boundary collar
projector operators of
Theorem~\ref{thm:geometric-output}. Evaluate the resulting
operation $\widetilde T$ with the specified coupon vectors
and set
\[
 T_*=\Pi_E\,V(\widetilde T)\,\Pi_D.
\]
These projectors are themselves actual disk operations;
the formula is the action on the full product algebras,
factoring through their specified absorbed subspaces.
Two sufficiently
short push-ins admit a common shorter choice. Changing
between them changes only product-collar coordinates
and the location of the interior input; extending or
shortening these collars is a parameterized relative
isotopy with its input parameterization transported.
Repeated boundary-projector insertions agree because
the projectors are idempotent and the specified input
is absorbed by them. Thus the restricted map is
independent of these choices, and the displayed
projector formula gives the same full-algebra map.
A boundary projector
slides through the retained side product collar, so
absorption at the input gives absorption at the output.

For two annuli choose nested normal radii and one common
shorter side collar. Their pushed-in disk operations
then compose by literal operadic substitution. The
result is the push-in of their glued annulus; matching
relative extension classes and boundary projectors are retained.
This also shows that the stated local relations are
respected by gluing. The bare annulus is the product
collar operation, with only the absorbed boundary
projectors, and hence acts as the identity on the
specified corner. This proves the action and composition
statements using the disk-operation relations.
\end{proof}

\begin{defi}[Annular equivalence]
\label{def:relative-annular-equivalence}
Nonzero irreducible morphisms $p\in \mathfrak{B}_D^\lambda$
and $p'\in \mathfrak{B}_E^\lambda$ are \textbf{annular equivalent
relative to their common boundary}
if the following data exist:
\begin{itemize}
\item $T\in\operatorname{Ann}_\lambda(D,E)$;
\item $S'\in\operatorname{Ann}_\lambda(E,D)$.
\end{itemize}
They satisfy the following property:
\begin{itemize}
\item
\[
 T_*(p)=p',\qquad S'_*(p')=p.
\]
\end{itemize}
The witnesses need not be inverse on the full algebras.
All fixed boundary markings and resolved cap types
are retained in this relation. A relative representative
system means one primitive from each such class in the
specified admissible typed family.
\end{defi}

\begin{prop}[Annular equivalence]\label{prop:annular-equivalence}
The relation of Definition~\ref{def:relative-annular-equivalence}
is an equivalence relation for each prescribed boundary type
and relative extension data.
\end{prop}
\begin{proof}
The product annulus proves reflexivity. Interchanging the
two witnesses proves symmetry. For transitivity, glue
the two forward witnesses and the two reverse witnesses.
Lemma~\ref{lem:relative-annular-action} identifies their
actions with the corresponding composites.
\end{proof}

The relation retains the full boundary projector type and
the specified filling coordinate. Its relation to neutral
isomorphisms and to homogeneous orbits is described in
dimension two below. When $q=1$, the annular support has
two strip components.

\subsection{Complete finiteness}

\begin{defi}[Complete finiteness in the surgery sectors]\label{def:finite}
For the surgery relations of Section~\ref{sec:moves},
\textbf{complete finiteness in the prescribed sectors} has the following data:
\begin{itemize}
\item the prescribed annular equivalence and marked extension sectors;
\item the representative sets and top-sector spaces in the specified relations, and the zero-morphism representatives.
\end{itemize}
The required properties are:
\begin{itemize}
\item every representative set $\mathcal I_k(B,U)$ used in \eqref{eq:move} is finite;
\item every top-sector space in \eqref{eq:topmove} is finite-dimensional;
\item there are finitely many zero-morphism representatives.
\end{itemize}
\end{defi}

The condition concerns the summation sets in their entirety.
In particular, a sum over an $\operatorname{Im}\partial$-coset
or a $\Pi_2$-torsor requires finiteness of the full set of
contributing representatives, in addition to finiteness in
each individual degree.

\begin{prop}[Finiteness of the state sum]\label{prop:finitebranch}
Fix a finite ordered list of admissible surgery steps. If
Definition~\ref{def:finite} holds for every resulting summation
set, the state sum is finite.
\end{prop}
\begin{proof}
The root has finitely many successors. Inductively a finite set of nodes, each with finitely many successors, has a finite set of successors. The list of steps is finite, so the set of terminal branches is finite. Every branch has a finite product of coefficients.
\end{proof}

Strong semisimplicity concerns the neutral disk algebras and
the nonzero global dimensions, while (CF) supplies the required
finiteness. Proposition~\ref{prop:karoubi} explains the use of
neutral idempotents. The spanning, annular decomposition and
meridional-cut results below give representatives for the
interfaces occurring in the surgery relations.

\begin{eg}[Path lifts for the identity crossed module]\label{eg:rawlifts}
For $\chi=(\id:G\to G)$, all path labels lie in the same
$\Pi_1$-sector. In the linearized strict $2$-group there is
a neutral simple for every $g\in G$, and a unique homogeneous
bridge between any two such objects. Thus the neutral-simple
representatives form a $G$-indexed family, whereas the
quotient by all homogeneous equivalences has one class.
Changing between these sums requires the corresponding
bridge or quotient map. If $G$ is infinite, the sum over
all lifts is infinite even though the homogeneous Hom
spaces are finite-dimensional.
\end{eg}

\subsection{Global dimensions, (SS), (CF), (MI-1) and (MI-2)}
\label{subsec:four-local}

Throughout this subsection $n\ge3$. Use the morphisms of
Theorem~\ref{thm:geometric-output}, and choose
primitive annular representatives separately for every
complete marked link, boundary projector list, and actual
admissible sector, using the relative convention of
Subsection~\ref{subsec:typed-incidence}. A comparison rule chooses
one comparison for each representative; this comparison is
part of the choice of representative.

\begin{defi}[Global dimensions]\label{def:global-dimensions}
For an irreducible $k$-morphism $\beta$, let
$\mathcal E_k(\beta;s)$ be the chosen irreducible
$(k+1)$-morphism representatives with the complete
$\beta$--$\beta$ boundary and admissible relative sector $s$.
Set $\mu=1$ for irreducible $(n-1)$-morphisms. Descending in $k$,
define the \textbf{global dimension} by
\[
 \mu(\beta)=
 \sum_{\gamma\in\mathcal E_k(\beta;s_0)}
       \frac{\Tr(\gamma)^2}{\mu(\gamma)}.
\]
Here $s_0$ is the product reference sector for $k=0,1$,
and the unique extendible relative $(k+1)$-disk sector
for $k\ge2$. The marked product reference fixes the
identity in the relevant path or surface torsor.
For the calculations below, abbreviate
\[
 M_k(\beta;s)=
 \sum_{\gamma\in\mathcal E_k(\beta;s)}
       \frac{\Tr(\gamma)^2}{\mu(\gamma)}.
\]
Admissibility is the background extension condition, independently
of whether the corresponding algebraic space is zero.
The sum over an empty family is zero.
\end{defi}

Proposition~\ref{prop:exact-typed-incidence} identifies these
representatives with the terms in the adjacent relation.

\begin{defi}[Strong semisimplicity, complete finiteness and Morita invariance]
\label{def:four-conditions}
Fix the relative representative convention and the global
dimensions of Definition~\ref{def:global-dimensions}. The
four conditions are:
\begin{description}
\item[(SS)] \textbf{Strong semisimplicity.} Every neutral product algebra with core
dimension $n-1$ is semisimple, and every recursively
defined primitive dimension $\mu$ is nonzero.
\item[(CF)] \textbf{Complete finiteness.} All disk spaces used for the top tensors
are finite-dimensional; every actual typed move and
incidence representative set is finite; and the
zero-label representative set is finite.
\item[(MI-1)] \textbf{Morita invariance in path sectors.}
For each chosen irreducible $0$-morphism $\alpha_0$
in every actual complete typed family
and every admissible marked path sector $q\in\Pi_1$,
represented by $g\in G$,
\[
 \sum_{\substack{\alpha_1\in\mathcal E_0(\alpha_0;q)\\
                  \gr(\alpha_1)\in g\operatorname{Im}\partial}}
       \frac{\Tr(\alpha_1)^2}{\mu(\alpha_1)}
       =\mu(\alpha_0).
\]
\item[(MI-2)] \textbf{Morita invariance in surface sectors.}
For each chosen irreducible $1$-morphism $\alpha_1$
in every actual complete typed family
and every admissible marked relative surface sector $s$,
\[
 \sum_{\substack{\alpha_2\in\mathcal E_1(\alpha_1;s)\\
                  \gr(\alpha_2)\in h_s\Pi_2}}
       \frac{\Tr(\alpha_2)^2}{\mu(\alpha_2)}
       =\mu(\alpha_1).
\]
Here the fixed boundary markings determine its boundary
word $w_s$, and $h_s$ is a reference with
$\partial h_s=w_s$. The entire relative filling $s$,
the boundary markings, the whiskers and the transported
$\Pi_2$-torsor are retained.
\end{description}
\end{defi}

The quantifier over complete typed families includes those reached
under all permitted local comparison rules and their hybrids. It is not
restricted to the families appearing in one evaluation. The protected
representative reduction below explains why the two mass identities
need only be tested on these chosen representatives.

\subsection{A basis}
\label{subsec:protected-reduction}

We prove the spanning and representative reductions used in the
adjacent identity, following \cite[Proposition~4.20]{FL26}.
For $n\ge3$, a complementary $n$-disk has a unique relative
background class once its boundary is fixed. We first split its
vector into primitive idempotents, then replace them by the chosen
annular representatives while retaining the disks needed for the
two possible adjacent cuts.

\begin{lem}[Primitive idempotents and traces]
\label{lem:primitive-span-trace}
Let $\mathfrak A$ be a finite-dimensional semisimple unital complex algebra.
Its primitive idempotents linearly span $\mathfrak A$, and $p\mathfrak A p=\C p$ for every
primitive idempotent $p$. If $t:\mathfrak A\to\C$ is cyclic and the pairing
$(x,y)\mapsto t(xy)$ is nondegenerate, then $t(p)\ne0$ for every
primitive idempotent $p$.
\end{lem}
\begin{proof}
Write $\mathfrak A\cong\bigoplus_r M_{d_r}(\C)$. In a matrix block, each
$E_{ii}$ is primitive, and, for $i\ne j$, so is $E_{ii}+E_{ij}$:
it is an idempotent of rank one. Hence
$E_{ij}=(E_{ii}+E_{ij})-E_{ii}$ is a linear combination of primitive
idempotents. This proves spanning. A primitive idempotent lies in
one block and has rank one there, which also proves $p\mathfrak A p=\C p$.

Cyclicity makes $t$ vanish on commutators. The matrix-unit
identities show that its restriction to the $r$th block is
$\lambda_r\operatorname{tr}_{\mathrm{mat}}$. Nondegeneracy is
equivalent to $\lambda_r\ne0$ for every block. A primitive
idempotent in that block has trace $\lambda_r$, as required.
\end{proof}

For a $\chi$-labeled $k$-disk $D$ and $q=n-k\ge1$, let $c_D$
be the color of $\partial(D\times D^q)$ with its product cap.
Assume the product disk operations give $V_{c_D}$ its usual unital
stacking algebra; denote it by $\mathfrak{B}_D$. This notation specifies a
particular parameterized boundary and cap, rather than an
unrestricted sum over background sectors. For $n\ge3$, every
extension of that same boundary lies in the relative extension class of $c_D$.

\begin{prop}[Spanning away from a specified product disk]
\label{prop:protected-span}
Let $n\ge3$, $0\le k<n$, $q=n-k$, and let $L$ be a decorated
diagram on $X=D^k\times S^q$ with a prescribed product background
on $\partial D^k\times S^q$. Suppose the following data have
actually been chosen:
\begin{itemize}
\item a closed parameterized angular disk $C\subset S^q$ whose
closed complement is a PL $q$-disk, together with a smaller closed
disk $C_0\subset\operatorname{int}C$;
\item a coherent labeled $k$-disk $D$, and a collar-preserving
identification of the restriction of $L$ to $D^k\times C$ with
the bare product $D\times C$, including all markings;
\item a finite-dimensional semisimple algebra $\mathfrak{B}_D$ as above.
\end{itemize}
Then $L$ is a finite linear combination of diagrams obtained by
inserting primitive idempotents of $\mathfrak{B}_D$ in the complementary disk,
modulo a local disk-operation relation supported in
$D^k\times\overline{S^q\setminus C}$. In particular, that relation
is disjoint from $D^k\times C_0$ and preserves the specified
boundary background and its markings.
\end{prop}
\begin{proof}
The complementary region has support $D^k\times D^q$, an
$n$-disk. Its parameterized boundary background is precisely the
one defining $c_D$: the part adjacent to $C$ is the boundary of
the specified product, and its other part is the prescribed side
product. It extends by the product cap.

The actual background on the complementary disk is another
extension of this same boundary. Since $\pi_n(B\chi)=0$ for
$n\ge3$, Proposition~\ref{prop:fillclassification} identifies
its relative filling class with that of the product cap. Thus
collapsing its decorated diagram by the disk operations gives an
element $a\in \mathfrak{B}_D$, in the specified color. This is the step that
would require a sector restriction in dimension two.

By Lemma~\ref{lem:primitive-span-trace}, write
$a=\sum_{j=1}^m c_jp_j$ with primitive idempotents $p_j\in \mathfrak{B}_D$.
Replace the complementary disk diagram by this linear combination
of coupons. The difference is a disk-operation relation on that
disk. Its support misses $D^k\times C_0$; outside the disk every
stratum, marking and coupon is unchanged. All inserted coupons
have color $c_D$, so every replacement has the same relative
filling class and is an admissible local relation. This proves
the assertion.
\end{proof}

\begin{rmk}
The proposition uses all primitive idempotents of one specified
algebra; it does not say that an arbitrarily chosen orthogonal
family is a vector-space basis. It also does not yet replace those
idempotents by a preselected annular representative system. Such
a replacement must retain the annular bridge and control the two
possible cutting regions. These are separate requirements.
\end{rmk}

\subsection{Annular representatives}
\label{subsec:annular-recut}

Here annular equivalence is Definition~\ref{def:relative-annular-equivalence}, supplied
by actual relative annular operations. It is not identified with neutral
isomorphism, and its representatives need not be the neutral
simple objects used in homogeneous categorical completeness.

\begin{prop}[Two protected sides for a standard annular insertion]
\label{prop:annular-recut}
Let $n\ge3$, $q=n-k\ge2$, and let $D,E$ be $\chi$-labeled
$k$-disks with the same collared boundary $S$. Suppose their
specified disk algebras $\mathfrak{B}_D,\mathfrak{B}_E$ are finite-dimensional and
semisimple. Let $p\in \mathfrak{B}_D$, $p'\in \mathfrak{B}_E$ be primitive idempotents
and let $T:\mathfrak{B}_D\to \mathfrak{B}_E$ be an actual admissible annular operation
with $T(p)=p'$. Its inner type is $D$, its outer type is $E$,
and its side is the prescribed $S$-product.

In $D^k\times S^q$, choose disjoint standard north and south
angular carriers. Allow the annular insertion and coupon
carriers to be chosen in the north carrier, with a specified
smaller standard north product disk and a disjoint south
product disk. Suppose any separately protected first-surgery
region is outside the tube except for a specified side collar
contained in a larger common product collar. Then the standard recut
construction gives
\begin{equation}\label{eq:annular-protected}
 \Theta_E(p')=c\,\Theta_D(p)+R_R+R_S,
\end{equation}
where $\Theta_D(p)$ denotes the $D$-product tube with a $p$
coupon. The null terms $R_R$ avoid the north product disk,
the null terms $R_S$ avoid the south product disk, and all
avoid the protected first-surgery collar. The annular bridge
and its markings are retained in every intermediate diagram.
If the standard $Z$-induced geometric disk traces are nondegenerate, then
$c=\Tr(p')/\Tr(p)\ne0$.
\end{prop}
\begin{proof}
For $k>0$, truncate beyond the protected side collar, while
remaining inside the larger common product collar.
A PL change of its interval coordinate identifies the smaller
disks with $D,E$ and identifies their product disk operations.
We work on these smaller disks and restore the outer collar
unchanged. Every relation carrier is therefore disjoint from
the protected first-surgery collar. For $k=0$ this step is
empty, and the first surgery is outside the tube by hypothesis.

Insert the annulus in the north carrier. Parametrize its
inner normal disk as $D^{q-1}\times[-2,2]$ and represent
its input $p^2$ by two consecutive $p$ carriers. Leave a
bare product slab $D^{q-1}\times[-\epsilon,\epsilon]$
between them, with the protected north disk strictly inside
this slab. These carriers may be chosen in the specified
north region. The identities $T(p)=p'$ and $p^2=p$
are local disk-operation relations in the north carrier.
They replace $\Theta_E(p')$ by a diagram $L$, with
\[
 \Theta_E(p')-L=R_S,
\]
where $R_S$ avoids the south carrier.

Recut the normal sphere at the bare slab. The complementary
normal $q$-disk is the union of the two end $p$ carriers and
the closed exterior of the entire annular input disk. That
exterior contains the whole annulus $T$ and the original
$E$-exterior; its support is a $q$-ball with the $D$-product
boundary. After multiplying by the smaller $k$-disk it is an
$n$-ball. Let $a$ be its disk-operation value. Its actual
boundary is the one defining $\mathfrak{B}_D$, and its filling has the
same relative class as the product cap since $\pi_n(B\chi)=0$.
Thus $a\in \mathfrak{B}_D$ is well typed. In particular, $a$ includes
the entire annular comparison map, not a trivial replacement
for part of that map.

Collapse this middle disk to its $a$ coupon. The recut
complement is now a bare $D$-product disk with the three
coupons $p,a,p$. Shrinking their carriers inside their product
collars and moving the small normal disks through the bare
product region gives the ordinary three-input stacking
operation. The normal dimension $q\ge2$ allows the carriers
to be placed in the indicated order. The attached
parametrizations move with them. Consequently the value of
the complementary disk is $pap$.

By Lemma~\ref{lem:primitive-span-trace}, $p\mathfrak{B}_Dp=\C p$, so
$pap=c p$. Replace the complementary disk by this vector,
placing the remaining coupon in the north carrier outside
the protected gap. This local disk-operation relation is
supported in the complement of the gap. It gives
\[
 L-c\Theta_D(p)=R_R.
\]
Adding the two identities proves
\eqref{eq:annular-protected}. For a finite linear combination
of annuli, apply the construction to its summands using the
same boundary product carriers and add the resulting null
terms; no simultaneous positioning of their interiors is
required.

Finally close both tubes by the same $S$-product cap and
apply $Z$. The null relations vanish and the two evaluations
are $\Tr(p')$ and $\Tr(p)$ respectively. Lemma
\ref{lem:primitive-span-trace} makes both traces nonzero,
and gives the stated formula for $c$.
\end{proof}

\begin{rmk}[Scope of the recut]
This is a construction with freely chosen standard carriers
inside the specified north region and a fixed side collar.
It does not assert that arbitrary pre-existing north, south
and first-surgery regions can simultaneously be positioned
this way. Such an application still needs its relative PL
preparation. No assertion is made for $q=1$, or that full
annular equivalence preserves every neutral or homogeneous
degree. The annular information is retained in $a$ and may
affect the coefficient $c$.
\end{rmk}

\subsection{Homogeneous completeness}
\label{subsec:homogeneous-completeness}

The top relation uses the inverse pairing in each homogeneous
morphism space. The following semisimplicity condition gives
the corresponding completeness identity.

\begin{defi}[Homogeneous semisimplicity]\label{def:hss}
The data for \textbf{homogeneous semisimplicity} are:
\begin{itemize}
\item a $\chi$-graded pivotal category $\mathcal C$;
\item a representative set $I$ of homogeneous simple objects of $\mathcal C^1$.
\end{itemize}
The required properties are:
\begin{itemize}
\item every object is a finite direct sum in $\mathcal C^1$ of objects in $I$, each representative $Y$ has $\End^1(Y)=\C\id_Y$, and $\Hom^1(Y,Z)=0$ for distinct representatives $Y,Z\in I$;
\item for every neutral simple $X$ and every $h\in H$, some neutral simple $Y$ admits a degree-$h$ isomorphism $Y\to X$ whose inverse has degree $h^{-1}$;
\item neutral traces are spherical, $\End^1(\mathbf1)=\C$, and $d(Y)\ne0$ for $Y\in I$.
\end{itemize}
The trace is the pivotal trace of the full category, so its cyclicity applies to composable homogeneous maps whose composites are neutral.
\end{defi}

\begin{thm}[Homogeneous completeness]\label{thm:complete}
Under Definition~\ref{def:hss}, fix $h\in H$ and a homogeneous object $X$. For $Y\in I$, the pairing
\begin{equation}\label{eq:hom-pair}
 \Hom^h(Y,X)\times\Hom^{h^{-1}}(X,Y)\longrightarrow\C,
 \qquad (u,v)\longmapsto\operatorname{tr}_X(uv)
\end{equation}
is perfect. Only finitely many $Y$ contribute. For any trace-dual bases $u_{Y,j}$ and $v_{Y,j}$,
\begin{equation}\label{eq:complete}
 \sum_{Y\in I} d(Y)\sum_j u_{Y,j}v_{Y,j}=\id_X.
\end{equation}
\end{thm}
\begin{proof}
First suppose $X$ is neutral simple. Choose a degree-$h$ isomorphism $t:Y\to X$ with $Y$ neutral simple. If $Z$ is another neutral simple and $u:Z\to X$ has degree $h$, then $t^{-1}u:Z\to Y$ is neutral. It is zero unless $Z$ and $Y$ represent the same neutral simple, and in that case the space of such maps is one-dimensional. Thus exactly one representative contributes. Cyclicity gives
\[
 d(Y)=\operatorname{tr}_Y(t^{-1}t)
 =\operatorname{tr}_X(tt^{-1})=d(X).
\]
The dual of $t$ in \eqref{eq:hom-pair} is $t^{-1}/d(X)$; its contribution to \eqref{eq:complete} is the identity.

For general $X$, choose a neutral decomposition with maps $q_{i,r}:X_i\to X$ and $p_{i,r}:X\to X_i$ such that
\[
 \sum_{i,r}q_{i,r}p_{i,r}=\id_X,\qquad
 p_{i,r}q_{j,s}=\delta_{ij}\delta_{rs}\id_{X_i}.
\]
For each distinct simple $X_i$ choose a degree-$h$ isomorphism $t_i:Y_i\to X_i$. Distinct $X_i$ have distinct neutral classes $Y_i$, since a neutral isomorphism between the $Y_i$ would give one between the $X_i$. The maps $q_{i,r}t_i$ form bases of the nonzero homogeneous Hom spaces. Their trace-dual maps are
\[
 \frac{t_i^{-1}p_{i,r}}{d(X_i)}.
\]
This follows by multiplying and taking the trace; the resulting matrix is the identity by the displayed decomposition. It proves perfectness and finiteness. Since $d(Y_i)=d(X_i)$, the weighted sum is $\sum q_{i,r}p_{i,r}=\id_X$. The inverse tensor of a perfect pairing is independent of bases, so the result holds for any dual bases.
\end{proof}

\begin{eg}[Degree shifts of simple objects]\label{eg:shift}
Let $\Pi_2=\mathbb Z/2$, and let objects be finite-dimensional
$\Pi_2$-graded vector spaces. Allow all linear maps, graded
by their degree shift, and take the usual tensor product.
This gives a $\chi=(\Pi_2\to1)$-graded category. The neutral
simples are the graded lines $L_0,L_1$. The nonzero shift
exchanges them: its homogeneous endomorphism space on
$L_0$ is zero, whereas the corresponding Hom space from
$L_1$ to $L_0$ is one-dimensional. Thus the term for $L_1$
is the nonzero contribution to \eqref{eq:complete} in
that degree.
\end{eg}

\begin{coro}[Summing homogeneous contractions]\label{cor:overcount}
If $\Pi_2$ is finite and one adds the left side of \eqref{eq:complete} for all $h\in h_0\Pi_2$, the result is $|\Pi_2|\id_X$. It is not $\id_X$ when $\Pi_2\ne1$ and $X\ne0$. Dividing that finite sum by $|\Pi_2|$ does give $\id_X$. If $\Pi_2$ is infinite, no finite sum is supplied by this prescription.
\end{coro}
\begin{proof}
Each fixed-$h$ identity has right side $\id_X$. There are
$|\Pi_2|$ elements in the coset, and $|\Pi_2|$ is invertible
in $\C$ when $\Pi_2$ is finite. An infinite coset gives
no finite linear sum by this prescription. To use the
normalized average in a surgery relation, one retains
the corresponding compensated operations, as in
Proposition~\ref{prop:compensated-average}.
\end{proof}

\begin{eg}[The linearized two-group]\label{eg:finite}
Let $\Pi_2$ be a finite abelian group and linearize the one-object strict $2$-group for $\chi=(\Pi_2\to1)$, adding finite direct sums. Its neutral category has one simple object $X$, and
\[
 \Hom^a(X,X)=\C e_a,\quad e_ae_b=e_{ab},\quad d(X)=1.
\]
The trace-dual basis vector to $e_a$ is $e_{a^{-1}}$.
A fixed-degree contraction is $e_ae_{a^{-1}}=\id_X$,
and their sum in $\End(X)$ is $|\Pi_2|\id_X$.
For $\Pi_2=\mathbb Z/2$ this is $2\id_X$.
These are compositions into a fixed endomorphism space.
The total-space coevaluation is the tensor of
Proposition~\ref{prop:packtensor}.
\end{eg}

Appendix~\ref{app:orbit-comparisons} gives the alternative full-Hom
resolution using homogeneous orbits and finite stabilizers. The
dimension-two graphical realization uses neutral-simple representatives.

\section{\texorpdfstring{$\chi$-Alterfold cobordism category}{chi-Alterfold cobordism category}}\label{sec:cobordism}

In an HQFT a map to the target space is part of the data on a
cobordism \cite{turaev1999homotopy,Tur00}. Its homotopy class is
taken relative to the boundary \cite[Definition~1.2]{Rod02}.
In the Alterfold setting a time slice may itself have boundary
\cite[Section~5]{FL26}. For example, the cylinder on $F$ has a
space boundary $\partial F\times I$ joining the boundaries of the
two time slices. When we compose two cylinders, the common time
slice disappears and the two space boundaries join along
$\partial F$. We specify the $\chi$-labels on all these faces and
the $\mathcal V$-labels on the space boundary before passing to
gauge equivalence.

\subsection{Bulk vectors}

Let $\mathcal V=(V,Z)$ be a $\chi$-equivariant $S^n$-algebra.
\begin{defi}[Bulk vector]\label{def:bulk-vector}
A \textbf{bulk vector} is a triple $\mathcal B=(B,\mathcal M,P)$
consisting of the following data:
\begin{itemize}
\item a compact oriented $\chi$-labeled PL $(n+1)$-manifold $(B,P)$;
\item a $\mathcal V$-labeling $\mathcal M$ on $M=\partial B$, whose
underlying $\chi$-labeling is $P|_M$;
\item a specified stratified product collar of $M$, preserving its labels.
\end{itemize}
The labeled manifold $\mathcal M$ is the \textbf{space boundary}.
Its vector labels, local empty disks, and chosen extensions are those
of Definition~\ref{def:V-labeled-manifold}, applied locally on $M$.
We also use bulk vectors for their formal complex linear combinations.
\end{defi}

The partition function will first be defined on bulk vectors.
To construct a TQFT we also allow incoming and outgoing time
boundaries. They carry the prescribed background but no algebraic
vector labels. The following definition specifies the gluing data.

\subsection{Spacetime cobordism category}

\begin{defi}[$\chi$-equivariant time boundary]
\label{def:time-boundary}
A \textbf{$\chi$-equivariant time boundary} is a compact oriented
$\chi$-labeled PL $n$-manifold $F$, possibly with boundary, with a
specified stratified boundary collar. Its labeling includes the
starting chambers and paths of
Definition~\ref{def:chi-labeled-manifold}. Time boundaries have no
algebraic vector labels.
\end{defi}

\begin{defi}[$\chi$-equivariant spacetime cobordism]
\label{def:spacetime-cobordism}
A \textbf{$\chi$-equivariant spacetime cobordism} from $F_-$ to $F_+$
consists of the following data:
\begin{itemize}
\item a compact oriented $\chi$-labeled PL $(n+1)$-manifold $(B,P)$
with corners;
\item a compact $n$-dimensional space face $M\subset\partial B$
with a $\mathcal V$-labeling $\mathcal M$;
\item incoming and outgoing identifications of $\overline{F_-}$ and
$F_+$ with faces of $\partial B$, with stratified product collars
and common product coordinates at the corners.
\end{itemize}
These data satisfy the following conditions:
\begin{itemize}
\item The time faces are disjoint, and
\[
 \partial B=M\cup\overline{F_-}\cup F_+,
 \qquad \partial M=\partial F_-\sqcup\overline{\partial F_+},
\]
with the induced orientations. Space and time faces meet along these
prescribed corners.
\item The time identifications preserve all $\chi$-labeling data.
The underlying labeling of $\mathcal M$ is $P|_M$, so it extends
over the given bulk $B$.
\item The collars agree on their intersections and preserve the
stratifications, labels, starting chambers, and comparison paths.
\item The space boundary has finitely many algebraic vector labels,
represented by coupons with compact support in its interior, disjoint
from the time and corner collars. Their local empty disks and chosen
extensions are those of Definition~\ref{def:V-labeled-manifold}.
\end{itemize}
\end{defi}

\begin{defi}[Isomorphisms]
\label{def:cobordism-isomorphism}
An \textbf{isomorphism} is an orientation-preserving PL homeomorphism
that intertwines the time identifications and transports the
space-boundary vector labels, all $\chi$-labels, prescribed extensions,
and product collars.
\end{defi}

\begin{defi}[$\chi$-equivariant spacetime cobordism category]
\label{def:chi-bordism-category}
The \textbf{$\chi$-equivariant spacetime cobordism category}
$\operatorname{Bord}_{n+1}^{\chi,V}$ has time boundaries as objects
and isomorphism classes of spacetime cobordisms as morphisms.
Composition is gluing along identified time faces and their product
collars. The identity of $F$ is $F\times I$, with undecorated space
boundary $\partial F\times I$. The tensor product is disjoint union,
with the empty manifold as unit. The boundary-relative background
quotient is defined below. Compatibility of the partition function
with this quotient and with space-boundary linear relations is proved
in Section~\ref{sec:moves}.
\end{defi}

\begin{prop}\label{prop:cobordism-category}
The category $\operatorname{Bord}_{n+1}^{\chi,V}$ is symmetric monoidal.
\end{prop}
\begin{proof}
The collar identifications make gluing associative up to the
isomorphisms of Definition~\ref{def:cobordism-isomorphism} and
identify gluing a product cylinder with the original cobordism.
Coupon supports are disjoint from the gluing collars, so gluing
preserves the restriction on zero-dimensional defects of the space
boundary. Disjoint union is compatible with gluing; its symmetry,
associativity, and unit identifications are the usual collared PL
identifications and preserve all labels.
\end{proof}

\subsection{Gauge transformations}\label{sec:gauge}

\begin{defi}[Vertex and edge gauge transformations]
\label{def:gauge-transformations}
Let $(g,h)$ be a $\chi$-labeling of a finite ordered triangulation $K$.
A \textbf{vertex gauge} is a family $a_i\in G$, acting by
\begin{equation}\label{eq:vertexgauge}
 G_{ij}=a_i g_{ij}a_j^{-1},\qquad H_{ijk}=a_i\act h_{ijk}.
\end{equation}
An \textbf{edge gauge} is a family $u_{ij}\in H$, acting after \eqref{eq:vertexgauge} by
\begin{equation}\label{eq:edgegauge}
 \begin{split}
 g'_{ij}&=\partial(u_{ij})G_{ij},\\
 h'_{ijk}&=u_{ij}(G_{ij}\act u_{jk})H_{ijk}u_{ik}^{-1}.
 \end{split}
\end{equation}
A gauge is \textbf{relative to the boundary} if both parameter
families are the identity on the fixed boundary collar. Two labelings
on $K$ are \textbf{gauge equivalent relative to the boundary} if
they are related by such a vertex gauge followed by an edge gauge.
\end{defi}

\begin{prop}[Preservation of coherence]\label{prop:gaugeflat}
Equations~\eqref{eq:vertexgauge}--\eqref{eq:edgegauge} preserve both \eqref{eq:fakeflat} and \eqref{eq:tetra}. They define invertible transformations. Every transformation is a composition of finitely many single-vertex and single-edge transformations.
\end{prop}
\begin{proof}
Equivariance of $\partial$ gives
\[
 \partial H_{ijk}=a_i\partial h_{ijk}a_i^{-1}
 =G_{ij}G_{jk}G_{ik}^{-1}.
\]
Applying $a_i\act(-)$ to \eqref{eq:tetra} gives the vertex-transformed equation because $G_{ij}\act(a_j\act x)=a_i\act(g_{ij}\act x)$.

For the edge transformation rename $G,H$ as $g,h$. Applying $\partial$ to $h'_{ijk}$ gives
\[
 \partial h'_{ijk}
 =(\partial u_{ij}g_{ij})(\partial u_{jk}g_{jk})
   (\partial u_{ik}g_{ik})^{-1},
\]
which is fake flatness for $g'$. For the tetrahedron, cancel the middle $u_{ik}^{-1}u_{ik}$ and use Peiffer to obtain
\begin{align*}
 h'_{ijk}h'_{ikl}
 &=u_{ij}(g_{ij}\act u_{jk})h_{ijk}(g_{ik}\act u_{kl})h_{ikl}u_{il}^{-1}\\
 &=u_{ij}(g_{ij}\act u_{jk})((g_{ij}g_{jk})\act u_{kl})h_{ijk}h_{ikl}u_{il}^{-1}\\
 &=u_{ij}\bigl(g_{ij}\act[u_{jk}(g_{jk}\act u_{kl})h_{jkl}]\bigr)h_{ijl}u_{il}^{-1}.
\end{align*}
The second equality uses $\partial h_{ijk}g_{ik}=g_{ij}g_{jk}$. In the other side of the desired equation, use
\[
 (\partial u_{ij}g_{ij})\act z
 =u_{ij}(g_{ij}\act z)u_{ij}^{-1}.
\]
After the $u_{jl}$ factors cancel, $(g'_{ij}\act h'_{jkl})h'_{ijl}$ is exactly the last displayed expression.

Vertex transformations compose by pointwise multiplication. Applying edge parameters $u$ and then $v$ is the edge transformation with parameters $v_{ij}u_{ij}$: substitute \eqref{eq:edgegauge} twice and use the last Peiffer identity to move $u_{ij}$ through the action. Inverses therefore use inverse parameters. Each pointwise family factors into families supported on individual vertices or edges, and $K$ is finite.
\end{proof}

\begin{defi}[Gauge of gauge]\label{def:gauge-of-gauge}
For parameters $(a,u)$, a \textbf{gauge-of-gauge transformation} is
a family $s_i\in H$ with transformed parameters
\begin{equation}\label{eq:gauge2}
 a_i^{\mathrm{new}}=\partial(s_i)a_i,\qquad
 u_{ij}^{\mathrm{new}}=u_{ij}(G_{ij}\act s_j)s_i^{-1},
\end{equation}
where $G$ is the intermediate labeling in \eqref{eq:vertexgauge}.
It is relative to the boundary collar when $s_i=1$ there.
\end{defi}

\begin{prop}[Gauge of gauge]\label{prop:gauge2}
The pairs $(a,u)$ and $(a^{\mathrm{new}},u^{\mathrm{new}})$ in
\eqref{eq:gauge2} give exactly the same final labeling. Relative
transformations retain the boundary collar.
\end{prop}
\begin{proof}
The new intermediate edge is $\partial(s_i)G_{ij}\partial(s_j)^{-1}$. Substituting this and $u^{\mathrm{new}}$ into the first equation of \eqref{eq:edgegauge} cancels the extra $\partial(s_i)$ and $\partial(s_j)$, leaving $\partial(u_{ij})G_{ij}$.

For faces, the new intermediate face is $s_iH_{ijk}s_i^{-1}$. Substitute all three new edge parameters into the second equation of \eqref{eq:edgegauge}. After using Peiffer and cancelling the $s_j$ factors, the only additional middle expression is
\[
 ((G_{ij}G_{jk})\act s_k)\,H_{ijk}\,(G_{ik}\act s_k)^{-1}.
\]
Since $G_{ij}G_{jk}=\partial(H_{ijk})G_{ik}$, Peiffer makes this expression $H_{ijk}$. The final face label is consequently unchanged.
\end{proof}

These transformations change the presentation of a fixed background.
Their relation with homotopy of background maps is given by the
following proposition.

\subsection{Gauge equivalence and background homotopy}

\begin{prop}[Relative presentation theorem]\label{prop:relativepresentation}
Let $(K,L)$ be a finite simplicial pair, and fix a realization on $|L|$ of labels satisfying Definition~\ref{def:chi-labeled-manifold}, with vertices at the basepoint of $B\chi$ and edges in $BG$. Extensions of these labels to $K$, modulo the relative gauges \eqref{eq:vertexgauge}--\eqref{eq:edgegauge}, correspond to homotopy classes relative to $|L|$ of maps $|K|\to B\chi$ extending that fixed realization. Choices of higher-cell realizations do not affect the correspondence.
\end{prop}
\begin{proof}
We use the homotopy extension property for a CW pair and \eqref{eq:classify}. Given a map extending the fixed one on $|L|$, choose paths moving the images of the other vertices to the basepoint; extend these homotopies over $|K|$, fixing $|L|$. Each edge is now a based path. The surjection $G=\pi_1(BG)\to \Pi_1=\pi_1(B\chi)$ lets us replace it, relative to its endpoints, by a loop in $BG$. Extend these homotopies as well. Every face then defines an element of $\pi_2(B\chi,BG)=H$ with boundary \eqref{eq:fakeflat}. The sphere on a tetrahedron is the difference of its two pastings. The injection $\pi_2(B\chi)\to\pi_2(B\chi,BG)$, which follows from $\pi_2(BG)=0$, identifies its vanishing with \eqref{eq:tetra}.

Conversely, realize each $g_{ij}$ by a loop in $BG$. Realize $h_{ijk}$ by a relative disk and attach a boundary homotopy in $BG$ to obtain the prescribed literal boundary loop. The ambiguity of this adjustment has zero class in $\pi_2(BG)$. The tetrahedron equation allows extension over every three-simplex. For an $r$-simplex with $r\ge4$, the obstruction lies in $\pi_{r-1}(B\chi)=0$, so the extension continues. The realizations prescribed on $L$ are left untouched.

To compare realizations, use the product CW decomposition of $K\times I$. Adjust each vertical vertex path into $BG$, by the same surjectivity and relative homotopy extension argument. The resulting loops give $a_i$. The edge squares give elements $u_{ij}\in H$, interpreted after the vertex gauge as $u_{ij}:G_{ij}\Rightarrow g'_{ij}$. Their source-target condition is the first equation of \eqref{eq:edgegauge}. The two pastings from $G_{ik}$ to $g'_{ij}g'_{jk}$ along a triangle prism have labels
\[
 h'_{ijk}u_{ik}\quad\hbox{and}\quad
 u_{ij}(G_{ij}\act u_{jk})H_{ijk}.
\]
Their equality is exactly the face equation of \eqref{eq:edgegauge}. All parameters on $L$ are identities.

Conversely, given these relative parameters, choose the vertical paths and edge squares. The face formula makes each triangle-prism sphere nullhomotopic and hence fillable. For prisms over simplices of dimension $r\ge3$, the obstruction lies in $\pi_r(B\chi)=0$. Fill them successively, fixing $L\times I$. This constructs a relative homotopy. Applying the same argument to identical labels, with identity parameters, shows independence of all realization choices. This completes both directions.
\end{proof}

This is the relative form of the classifying-space correspondence;
compare the mapping theorem of \cite[Theorem A]{BH91}. The proof
retains the prescribed realization on the subcomplex at every step.

\begin{lem}[Making a boundary-relative homotopy stationary on a collar]\label{lem:collarhomotopy}
Suppose two endpoint maps are the same product map on $\partial B\times[0,3\epsilon]$. A homotopy between them fixed on $\partial B$ can be replaced, without changing its endpoints, by one stationary on $\partial B\times[0,\epsilon]$.
\end{lem}
\begin{proof}
Choose a continuous function $\varphi:[0,3\epsilon]\to[0,3\epsilon]$ with $\varphi(s)=0$ for $s\le\epsilon$ and $\varphi(s)=s$ for $s\ge2\epsilon$. Define $r:B\to B$ by $r(x,s)=(x,\varphi(s))$ on the collar and the identity elsewhere. Precompose the spatial variable of the homotopy by $r$. It becomes stationary on the smaller collar because the original homotopy fixes $\partial B$. Its endpoints do not change, since both endpoint maps are constant in the collar coordinate where $r$ differs from the identity.
\end{proof}

\begin{lem}
The equivalence relation generated by background gauge transformations
and background homotopies fixed on the entire boundary and its
prescribed collars is compatible with composition and disjoint union
in $\operatorname{Bord}_{n+1}^{\chi,V}$.
\end{lem}
\begin{proof}
Every such transformation or homotopy is constant on the time faces
and their collars, so it extends over a glued cobordism by the identity
or constant homotopy on the other piece. It also fixes the space
boundary and its vector labels. These extensions commute with
disjoint union, which proves the assertion.
\end{proof}

\begin{defi}[$\chi$-equivariant spacetime TQFT]
\label{def:spacetime-tqft}
We use the quotient category $\operatorname{Bord}_{\chi,\mathcal V}$ of
$\operatorname{Bord}_{n+1}^{\chi,V}$ by background gauge equivalence
and homotopy of the maps to $B\chi$, relative to the entire boundary
and its prescribed product collars. All space-boundary vector labels
and their boundary data are retained. A \textbf{$\chi$-equivariant
spacetime TQFT}, or a \textbf{$\chi$-equivariant TQFT with spacetime
boundary}, is a symmetric monoidal functor
\[
 \mathcal Z:\operatorname{Bord}_{\chi,\mathcal V}
 \longrightarrow \operatorname{Vect}_{\mathbb C}^{\mathrm{fd}}.
\]
\end{defi}

\section{\texorpdfstring{$\chi$-equivariant Alterfold TQFT}{chi-equivariant Alterfold TQFT}}\label{sec:moves}

The four moves of Liu, Ming, Wang and Wu evaluate a $3$-alterfold
by changing the separating surface locally
\cite[Theorem~3.9]{liu20233}. In arbitrary dimension the local
surgery is indexed by the dimension $k$ of the core disk
\cite[Definition~6.7]{Liu24}. For a group background, Move~$1$
retains the transport along a path \cite[Lemma~6.5]{FL26}.
For a crossed module, Move~$2$ also retains the relative class of
a surface. These two restrictions enter the proof at the adjacent
pairs $(0,1)$ and $(1,2)$.

Fix a representative set of irreducible $k$-morphisms in each
complete boundary type, for $0\le k\le n-1$, as in Section~\ref{sec:category}.
All sums below use these representatives. We first define the
$S^{k-1}$-relations, then use them to construct the partition function
on a full transverse triangulation. The adjacent relations give
independence of the choices. Finally we prove gauge invariance and
apply the universal construction to the spacetime cobordism category.

\subsection{\texorpdfstring{$S^{k-1}$-relations}{S(k-1)-relations}}

\begin{defi}[$S^{k-1}$-relations]\label{def:sphere-relations}
Let $\mathcal B=(B,\mathcal M,P)$ be a bulk vector, with space
boundary $M=\partial B$. Choose a collared product neighborhood
\[
 U\cong D^k\times D^{n+1-k},\qquad
 U\cap M\cong S^{k-1}\times D^{n+1-k},
\]
with its given $\chi$-labels and boundary identifications. An
\textbf{$S^{k-1}$-relation}, also called \textbf{Move $k$}, removes
a smaller normal neighborhood of the core and labels the new
boundary $D^k\times S^{n-k}$ as follows.

For $0\le k<n$, let $\mathcal I_k(\mathcal B,U)$ be the finite
set of chosen irreducible $k$-morphisms admitted by the complete
boundary and extension conditions. For each $\alpha$ in this set,
choose one actual comparison background from its new boundary to
the unchanged outer boundary of $U$. The lower morphisms, relative
filling, labels and attaching collars are retained. Denote the
resulting bulk vector by $\mathcal B_\alpha$. The relation is
\begin{equation}\label{eq:move}
 [\mathcal B]=\sum_{\alpha\in\mathcal I_k(\mathcal B,U)}
       \frac{\Tr(\alpha)}{\mu(\alpha)}[\mathcal B_\alpha],
 \qquad 0\le k<n.
\end{equation}
All dimensions in the denominators are nonzero. Theorem~\ref{thm:sector}
gives the extension condition on the summands. In particular, Move~$1$
retains its path sector in $\Pi_1$, and Move~$2$ retains its complete
relative surface filling. When raw labels are used, their compensating
comparisons form part of $\mathcal B_\alpha$.

For $k=n$, the prescribed reflected disk spaces are finite-dimensional
and their pairing is perfect. Choose dual bases $e_j\in V_c$ and
$e^j\in V_{\overline c}$, put the two vectors on the two new disks,
and set
\begin{equation}\label{eq:topmove}
 [\mathcal B]=\sum_j[\mathcal B_{e_j,e^j}],
 \qquad \sum_j e_j\otimes e^j\in V_c\otimes V_{\overline c}.
\end{equation}
No global dimension is assigned to a vector $e_j$.
For $k=n+1$, an isolated labeled ball is replaced by
$Z(\partial\mathcal B)[\varnothing]$. Its boundary sphere is in the
domain of $Z$ because its labels extend over the given ball.
\end{defi}

The partition function will satisfy these relations in every legal
collared product neighborhood, by Theorem~\ref{thm:derived-global-relations}.

\begin{prop}[Basis independence of the top tensor]\label{prop:dual}
For finite-dimensional sector spaces with nondegenerate pairing, the tensor in \eqref{eq:topmove} is independent of the choice of dual bases. It gives the identity contraction on $V_c$. Moreover, if $U:V_c\to V_{c'}$ and $W:V_{\overline c}\to V_{\overline {c'}}$ are isomorphisms preserving the pairing, then $U\otimes W$ carries this tensor to the corresponding tensor for $c'$.
\end{prop}
\begin{proof}
The perfect pairing identifies $V_{\overline c}$ with $V_c^*$. Under $V_c\otimes V_c^*\cong\End(V_c)$, the tensor $\sum e_j\otimes e^j$ corresponds to $\id_{V_c}$. This proves the first two assertions. For the last, pairing preservation makes $Ue_j$ and $We^j$ dual bases, so the image tensor is the target inverse pairing tensor. In particular, a proved isometric interface transport would suffice to compare top-move contractions across that interface; no bijection between separately chosen basis vectors is needed.
\end{proof}

\subsection{The two Morita invariance conditions in the adjacent relations}

The group-case adjacent calculation \cite[Theorem~6.9]{FL26} has the form
\begin{equation}\label{eq:scalarcollapse}
 \frac{\Tr(\beta)}{\mu(\beta)}
 \sum_{\gamma\in\mathcal E(\beta;s)}
 \frac{\Tr(\gamma)^2}{\mu(\gamma)}.
\end{equation}
The set $\mathcal E(\beta;s)$ is the set remaining after a valid annular-basis reduction; $s$ is the background sector actually fixed by the bulk. It is necessary to derive this set before specifying the normalization.

\begin{lem}[Scalar cancellation criterion]\label{lem:scalar}
Assume an adjacent calculation has been reduced to \eqref{eq:scalarcollapse}, with a finite set $\mathcal E(\beta;s)$ and $\mu(\beta)\ne0$. If
\begin{equation}\label{eq:MIsector}
 \sum_{\gamma\in\mathcal E(\beta;s)}
 \frac{\Tr(\gamma)^2}{\mu(\gamma)}=\mu(\beta),
\end{equation}
the contribution is $\Tr(\beta)$. If also $\Tr(\beta)\ne0$, this equality of contributions implies \eqref{eq:MIsector}.
\end{lem}
\begin{proof}
Substitute \eqref{eq:MIsector} in \eqref{eq:scalarcollapse}. Conversely divide the equality of contributions by $\Tr(\beta)/\mu(\beta)$ when it is nonzero.
\end{proof}

For the $0$--$1$ comparison, $s$ is a path sector in $\Pi_1$.
Condition (MI-1) equates the masses for these sectors. For the
$1$--$2$ comparison with $n\ge3$, $s$ is a complete relative
surface class, with its boundary markings and transports retained.
Condition (MI-2) equates these resolved masses with the product
reference mass. Theorem~\ref{cor:four-local} states the precise
conditions after the relative incidence sets have been identified.
Subsection~\ref{subsec:raw-mass-scope} proves their translation into
compensated raw-label sums and distinguishes this from an aggregate
sum over different total filling classes.

\begin{rmk}[The endpoint $n=2$]
When $n=2$, Move~$2$ is the top move \eqref{eq:topmove}. Its labels are homogeneous Hom vectors, not irreducible $2$-idempotents. Theorem~\ref{thm:complete} gives fixed-degree completeness, while Proposition~\ref{prop:packtensor} gives the full graded-space coevaluation. Composing all fixed-degree contractions into the same output without normalization instead gives Corollary~\ref{cor:overcount}. Proposition~\ref{prop:compensated-average} supplies a finite compensated alternative. These operations must not be conflated. Also, replacing matrix completeness by the scalar assertion that every homogeneous endomorphism sector of each simple has the same dimension would exclude Example~\ref{eg:shift}. The intrinsic endpoint mass in \eqref{eq:mf-top-mass} sums over the source neutral simples in the prescribed vacuum block. The resulting saturated condition \eqref{eq:mf-mi-two} is proved to imply the required homogeneous completeness.
\end{rmk}

\subsection{Adjacent relations}
\label{subsec:completed-four-theorem}

\begin{defi}[Adjacent moves]\label{def:adjacent-moves}
An \textbf{adjacent pair $(k,k+1)$} consists of a standard collared
cancelling pair of cores of dimensions $k$ and $k+1$, with a fixed
external boundary, and two successive moves. Perform Move~$k$ at
the first core and, in each resulting summand, perform Move~$k+1$
at the prescribed adjacent meridian. Specify all comparison
backgrounds and coupon carriers. They must be legal for the actual
labels and must be chosen from the current local input, independently
of a reflected test and of labels not yet selected. The second move
uses the sector induced by its particular first comparison. All
gluings preserve the external collar.

In the standard angular model there are two alternative second
meridians, placed in disjoint positive and negative windows. Write
$F^k_+$ and $F^k_-$ for the resulting two-cut expansions. They act
first on labeled presentations. Evaluate any isolated ball components
by $Z$; the remaining outgoing disk, with its fixed outer collar,
is the \textbf{completed output}. The \textbf{adjacent identity}
states that this output equals the original disk vector. Equivalently,
their pairings with every reflected test agree, using the same first
and second comparisons for all tests.
\end{defi}

The two second meridians allow a local disk relation to be evaluated
using a cut disjoint from its support. The construction of the
completed map on presentations and its descent to disk spaces are
given in Subsection~\ref{subsec:completed-pairs}.

\begin{thm}[Adjacent identity]
\label{cor:four-local}
Let $n\ge3$ and let $\mathcal V=(V,Z)$ be a $\chi$-equivariant $S^n$-algebra
in the recursive collared PL category described above. Use the
relative representative convention and global dimensions
of Definition~\ref{def:four-conditions}, and assume its four
conditions \textup{(SS)}, \textup{(CF)}, \textup{(MI-1)},
and \textup{(MI-2)}.

Then every standard collared adjacent pair, realized
in the protected angular-window/free-facet model,
has the following properties.
\begin{enumerate}
\item Its completed output equals the original local
input vector. This holds with every reflected test
for the same first and second local comparison rule. In a
uniform input-slot presentation it is the identity
operator on the whole resolved local space.
\item Different actual Move~$1$ shell classes give
the same completed $(1,2)$ output, using in each
branch its own induced second sector. No bijection
of their intermediate state sets is required.
\item A separated shellable ball evaluated from the
outset in a prescribed paired collapse order has
complete value $Z$ of its original decorated
boundary. The local comparison rules may depend on the
full past history, but not on future labels or
on a subsequently attached reflected test.
\end{enumerate}
\end{thm}
\begin{proof}
We follow the adjacent calculation in \cite[Theorem~6.9]{FL26},
retaining the comparison backgrounds at both cuts. Fix the exterior
collar and the local comparison rules. The lower product algebras are
the same product-thickened $n$-disks, with some normal directions
viewed as core directions and with the prescribed boundary projectors.
Thus (SS), (CF), and Theorem~\ref{thm:geometric-output} give the finite
semisimple algebras and nondegenerate cyclic traces used below.
Primitive traces are nonzero by
Lemma~\ref{lem:primitive-span-trace}.

\emph{(1) The pair $(n,n+1)$.}
Let $e_i,e^i$ be dual bases of the local reflected disk spaces. The
two moves insert their inverse tensor and evaluate its ball cap.
For every input $x$ and reflected test $y$, the resulting value is
\[
 \sum_i\langle x,e^i\rangle\langle e_i,y\rangle
       =\langle x,y\rangle.
\]
This is the inverse-pairing identity, and hence is an identity of
disk vectors. All pairings have the same prescribed filling class.

\emph{(2) The pair $(n-1,n)$.}
Keep the complete lower boundary fixed. Its top corner spaces form
a linear category whose objects are the $(n-1)$-disk projectors.
For $n\ge3$ the relative $n$-disk filling, when it exists, is unique,
so the endomorphism algebra of $(D,p)$ is $p\mathfrak{B}_Dp$.
The two components of a relative top annulus are strips. Their
actions are compositions of top morphisms. For primitive objects,
a nonzero morphism has an inverse: pair it with a reverse morphism
of nonzero trace, use the one-dimensional primitive endomorphism
corners, and rescale. Consequently the annular representatives at
this level are precisely the simple isomorphism representatives.
This is the strip calculation of Lemma~\ref{lem:top-adjacent-base};
in particular it keeps any relative $\Pi_2$-class of a
two-dimensional core when $n=3$.

Choose a primitive decomposition of an object $X$, with inclusions
and projections
\[
 f_{S,i}:S\longrightarrow X,\qquad
 g_{S,i}:X\longrightarrow S,\qquad
 g_{S,i}f_{T,j}=\delta_{S,T}\delta_{i,j}\id_S,
 \quad \sum_{S,i}f_{S,i}g_{S,i}=\id_X.
\]
Put $d_S=\Tr(\id_S)$. Cyclicity shows that the trace-dual of
$f_{S,i}$ is $g_{S,i}/d_S$. Since $\mu(S)=1$, the first move has
weight $d_S$, and the top move contracts the two strips. Its output is
\[
 \sum_S\frac{\Tr(S)}{\mu(S)}
          \sum_i f_{S,i}\frac{g_{S,i}}{d_S}
       =\sum_{S,i}f_{S,i}g_{S,i}=\id_X.
\]
This proves the second identity before attaching an external test.

\emph{(3) Reduction for $0\le k\le n-2$.}
Proceed downwards in $k$, assuming the $(k+1,k+2)$ identity.
We first compare the two second meridians. After the common first
cut, write the shell as $(D^k\times I)\times S^{n-k}$ and choose
the two disjoint angular windows. Their middle modifications have
disjoint supports. For each pair of middle states the resulting
labeled diagram is therefore the same in either order. The common
remaining support is
\[
 (D^k\times I)\times
 \bigl(S^{n-k}\setminus(\Int B_+\cup\Int B_-)\bigr)
 \cong (D^k\times I\times I)\times S^{n-k-1}.
\]
Lemma~\ref{lem:generic-meridian} supplies a product chart for a
meridian of this actual labeled region.
Proposition~\ref{prop:generic-meridian-interchange} identifies it
as the next adjacent core in both orders. Its central fiber retains
the two actual middle comparisons, their endpoint types, and all
$\Pi_2$-labels. Using that same final core on both sides gives
\[
 F^{k+1}_-F^k_+=F^{k+1}_+F^k_-
\]
as finite diagram expansions. Here the rightmost factor first
performs Move~$k$ and the positive middle cut; the leftmost factor
performs the remaining negative middle cut and the common final cut.
The other composite reverses the two middle cuts. Its final state
set may depend on both middle labels, and is chosen once for their
common resulting diagram. At a top cut the equality uses the
inverse-pairing tensor, independently of its basis. Applying $Z$
and the induction hypothesis gives
\[
 ZF^k_+=ZF^{k+1}_-F^k_+
       =ZF^{k+1}_+F^k_-=ZF^k_-.
\]
The first and middle rules stay fixed. The auxiliary final chart may
be selected separately in a resulting diagram, since the higher
adjacent identity holds for each such legal chart.

By Proposition~\ref{prop:protected-span} and the annular recut
of Proposition~\ref{prop:annular-recut}, each input is a finite
linear combination of representative tubes and local null terms.
Each null term is supported away from the first cut and from at
least one of the two second windows. For a term avoiding the positive
window, retain $F^k_+$; for one avoiding the negative window, retain
$F^k_-$. Lemma~\ref{lem:actual-wall-prism} realizes the disk
replacement in a collar of its support, keeping the two avoided
cutting regions and their labels fixed. The same local comparison
rule therefore applies to every term of the relation. After these
cuts the original disk-operation relation is still present, so $Z$
annihilates it. Equality $ZF^k_+=ZF^k_-$ disposes of both types of
null terms. The prescribed-window construction and its support
control are those of Proposition~\ref{prop:protected-generic-adjacent}.
Here only its geometric realization is used; the scalar calculation
that finishes the induction follows next.

Let $\alpha_k$ be a surviving representative. A nonzero term with
first inserted representative $\widehat\alpha_k$ gives an annular
comparison from $\widehat\alpha_k$ to $\alpha_k$, by the actual
partial caps of Proposition~\ref{prop:constructed-caps}.
Thus $\widehat\alpha_k=\alpha_k$ in the chosen representative
system. Proposition~\ref{prop:exact-typed-incidence} identifies the
second sum with precisely
$\mathcal E_k(\alpha_k;s)$: the irreducible
$\alpha_k$--$\alpha_k$ bimodules with the complete boundary and
the sector induced by the retained comparison. Here $s$ is fixed
only after the past history, first label and actual first bridge
have been fixed; it may differ from one branch to another. A comparison
is chosen once and contributes no further multiplicity.

Open the resulting pair at its outgoing bare product disk. For a
second label $\alpha_{k+1}$, its output is the partial cap
$T_{\alpha_{k+1}}(\alpha_k)$. Endpoint absorption and the trace
identity give
\[
 T_{\alpha_{k+1}}(\alpha_k)
   \in\alpha_k\mathfrak{B}_D\alpha_k=\C\alpha_k,
 \qquad
 \Tr\bigl(T_{\alpha_{k+1}}(\alpha_k)\bigr)
   =\Tr(\alpha_{k+1}).
\]
Therefore, as in Proposition~\ref{prop:open-pair-cap},
\[
 T_{\alpha_{k+1}}(\alpha_k)
   =\frac{\Tr(\alpha_{k+1})}{\Tr(\alpha_k)}\alpha_k.
\]
Both original endpoint projectors are retained and absorbed in this
formula. The weighted completed output is consequently
\[
 \frac{\Tr(\alpha_k)}{\mu(\alpha_k)}
 \sum_{\alpha_{k+1}\in\mathcal E_k(\alpha_k;s)}
 \frac{\Tr(\alpha_{k+1})}{\mu(\alpha_{k+1})}
 T_{\alpha_{k+1}}(\alpha_k)
 =\frac1{\mu(\alpha_k)}
 \sum_{\alpha_{k+1}\in\mathcal E_k(\alpha_k;s)}
 \frac{\Tr(\alpha_{k+1})^2}{\mu(\alpha_{k+1})}\alpha_k.
\]
For $2\le k\le n-2$, the relative $(k+1)$-disk filling is unique
whenever it exists. The displayed sum is the defining global
dimension $\mu(\alpha_k)$, so the output is $\alpha_k$.

\emph{(4) The pair $(1,2)$.}
Let $s$ be the complete relative surface sector induced by the
actual first comparison. The same calculation gives
\[
 \frac1{\mu(\alpha_1)}
 \sum_{\alpha_2\in\mathcal E_1(\alpha_1;s)}
       \frac{\Tr(\alpha_2)^2}{\mu(\alpha_2)}\alpha_1
       \overset{\mathrm{(MI\text{-}2)}}=\alpha_1.
\]
In raw coordinates the labels in this incidence family satisfy
$\partial\gr(\alpha_2)=w_s$, or
$\gr(\alpha_2)\in h_s\Pi_2$. The same actual relative filling
$s$, its boundary identifications and any compensating labels are
part of each summand. Thus (MI-2) is applied to the sector of this
branch of the calculation.

\emph{(5) The pair $(0,1)$.}
The second core is a path. If its transport represents
$g\operatorname{Im}\partial$, the surviving incidence family is
$\mathcal E_0(\alpha_0;[g])$. Its completed output is
\[
 \frac1{\mu(\alpha_0)}
 \sum_{\alpha_1\in\mathcal E_0(\alpha_0;[g])}
       \frac{\Tr(\alpha_1)^2}{\mu(\alpha_1)}\alpha_0
       \overset{\mathrm{(MI\text{-}1)}}=\alpha_0,
 \qquad \gr(\alpha_1)\in g\operatorname{Im}\partial.
\]
This completes the descending induction. All the sums are finite
by (CF). The representative computations are identities in the
open disk spaces, and the protected null-relation argument works
after every reflected test is attached outside the fixed local
neighborhood. Nondegeneracy now gives the completed disk identity.
Equivalently, if $q_c(P)$ denotes the disk evaluation of a local
presentation and $\widetilde C(P)$ its completed output, then
\[
 \langle\widetilde C(P)-q_c(P),y\rangle=0
       \quad\text{for every }y\in V_{\overline c},
 \qquad \widetilde C(P)=q_c(P).
\]
It follows that the completed map descends through the disk relations,
as in Lemma~\ref{lem:completed-pair-descent}.

Apply this identity separately to two choices of a Move~$1$ shell.
Each uses its own induced second sector and has the same completed
output, namely the original disk vector. This proves the second
assertion without identifying their intermediate sectors.

Finally, take a paired collapse order for a separated shellable ball.
Fix any complete past state. At the last free-face pair, the identity
just proved replaces its finite two-step sum by the preceding local
vector, while every separated top ball contributes its defining
$Z$-value. Repeat backwards through the paired list. At each step
the comparison rule has already been chosen from that past state,
and the remaining exterior is only a reflected test. Thus the
identity applies pointwise to every past state. Finite branching
permits summation over them and gives $Z$ of the original boundary.
Lemma~\ref{lem:paired-relative-list} supplies the paired face list,
and Lemma~\ref{lem:single-paired-block} identifies each free-facet
block, with its inherited collars, as a standard adjacent pair.
This proves the third assertion.
\end{proof}

Appendix~\ref{app:adjacent} gives the collared constructions used
in this proof: partial caps, the typed incidence calculation, and
the common meridian for the comparison of three cuts. The dimension-two
versions are proved in Section~\ref{sec:examples}.

\subsection{Partition function}\label{sec:controlled-evaluation}

\begin{defi}[Algorithm for the partition function]\label{def:partition-algorithm}
Assume that all representative sets used in the relations are finite,
the top pairing spaces are finite-dimensional, and all normalizing
global dimensions are nonzero. These are the finiteness and
nonvanishing requirements in \textup{(CF)} and \textup{(SS)} for the
chosen convention. Let $\mathcal B=(B,\mathcal M,P)$ be a bulk vector.
Choose a full
transverse triangulation $K$ and order its nonboundary faces of dimensions $0,\ldots,n$ so that
each proper face precedes its cofaces. Fix the local comparison data
according to Definition~\ref{def:local-policy}.
\begin{itemize}
\item Start with $\mathcal B_0=\mathcal B$. At a $k$-face, take its
remaining truncated core in each summand of the current bulk vector.
\item Apply Move~$k$ in its collared product neighborhood, including
the chosen comparison background and the prescribed irreducible
morphism or dual-basis labels. Keep the complete boundary and
filling data in each resulting summand.
\item Continue over the ordered face list, extending every step
linearly. Evaluate each terminal ball by $Z$ of its labeled boundary.
\end{itemize}
The resulting scalar is denoted $E(B,K;\mathfrak p)$, where
$\mathfrak p$ records the local comparison choices.
\end{defi}

Lemma~\ref{lem:actual-core-comparisons} provides the comparisons
allowed by the relative extension criterion, and
Proposition~\ref{prop:controlled-geometric-package} proves continuation.
Complete finiteness and Proposition~\ref{prop:finitebranch} make the
sum finite. We next prove independence of $K$, the face-first order
and the permitted choices $\mathfrak p$.

\subsection{Independence of local choices}
\label{subsec:local-policy-reduction}

We now prove that the algorithm is independent of its local choices.
Throughout this subsection we use the completed adjacent identities
as equalities of local disk operators, with the same cores, comparison
backgrounds and state choices for every reflected test.
For $n\ge3$ these identities follow from
Theorem~\ref{cor:four-local}; their dimension-two versions are proved
in Section~\ref{sec:examples}. The geometric constructions retain the
complete $\chi$-labeling on each common interface.

\begin{defi}[Local comparison rule]\label{def:local-policy}
Fix the representative sets and weights in the $S^{k-1}$-relations.
A \textbf{local comparison rule} assigns an admissible comparison
background to every parameterized marked input neighborhood and
current summand of a cut. The designated cell belongs to these
input data. We require the following.
\begin{enumerate}
\item The assignment depends only on that neighborhood and summand.
It is defined for every admissible local input of the specified
type, including inputs obtained after other local choices.
\item The assignment is transported by the specified product-collar
shortenings, extensions and coordinate changes. An unchanged
product end collar retains its chosen relative surface comparison.
\end{enumerate}
A rule with these properties is called \textbf{collar-natural}.
The parameters and collar identifications are retained as part of
the input. Thus a choice on one parameterized input is transported
along those identifications. In the top move, the inverse pairing
tensor is used independently of its expression in dual bases.
\end{defi}

\begin{defi}[Permitted local comparison rules]
\label{def:permitted-policy-class}
A class of total collar-natural local comparison rules is
\textbf{permitted} if it has the following properties.
\begin{enumerate}
\item Every completed adjacent pair satisfies the local disk-operator
identity for the rules in this class.
\item The class is closed under the prescribed collar and coordinate
transports, exchanges of disjoint cuts, and replacement of the
whole local rule on a designated cell. This includes replacement
inside a vertex star and the matching assignments on a common
interface.
\item Rules in the class extend to new cells in the stellar and
cellular preparations.
\item The class contains the meridional and radial product choices
used below, with the prescribed uniformity in each summation family.
\end{enumerate}
For $n\ge3$ we use all total collar-natural rules for the fixed
complete typed representative convention. Theorem~\ref{cor:four-local}
gives their adjacent identities, and
Corollary~\ref{cor:actual-comparison-totality} gives the required
actual comparisons. For the graphical construction with $n=2$ we
use the uniform rules of Lemma~\ref{lem:n2-policy-closure}, or those
of Lemma~\ref{lem:word-carrier-policy} for the original word carriers.
\end{defi}

\begin{lem}[Order exchanges for a local comparison rule]
\label{lem:local-policy-order}
In a finite controlled computation with a collar-natural local
comparison rule, two linear extensions of the nonboundary face order give
the same value. Comparisons and all sector markings are transported
in each exchange.
\end{lem}
\begin{proof}
It suffices to interchange consecutive incomparable faces.
After their common proper nonboundary faces have been cut, their
remaining cores are disjoint, except possibly along the remaining
part of a true-boundary face. In the disjoint case choose disjoint
short neighborhoods. Each operation leaves the other's marked
input neighborhood unchanged. Locality therefore preserves both
index sets and both chosen comparisons; the two finite sums commute.

In the second case the controlled-core geometry gives two inward
rays over the common true-boundary face. Choose one short full
cap and disjoint ray tubes outside it. The first core uses the cap
and its own tube; the second begins at the cap frontier. Both orders
remove the same union. The fillings and coupons are unchanged in
the common cap and the endpoint collars, and their changed central
regions are disjoint. Thus the input to each local comparison rule changes
only by the prescribed product-collar shortening. Collar naturality
identifies its summands, comparisons and coefficients. In particular,
no new $\Pi_2$-charge is inserted by the shortening. The completed marked
diagrams agree term by term. Finite distributivity proves the exchange.

Any two linear extensions are connected by these exchanges.
The proof never replaces a transported comparison by an independently
chosen shell. Nor can an earlier choice acquire a dependence on a
remote label placed later in the new order: locality excludes that
dependence from the outset.
\end{proof}

\begin{coro}[Shellable tails with local comparison rules]
\label{cor:local-policy-tail}
Suppose a common prefix has separated a ball whose remaining
inherited face list is the relative interior face list of a
shellable ball. Its complete sum is the sphere evaluation of its
marked boundary, for every collar-natural local comparison rule in the permitted class in that tail.
\end{coro}
\begin{proof}
Use Lemma~\ref{lem:local-policy-order} to take the paired collapse
order. The local free-facet model identifies each pair with an
actual completed-pair operator. Backward induction removes these
operators, starting with the final top ball. Any isolated top ball
is evaluated immediately and contributes its defining scalar factor.
The induction holds for every past state and every legal comparison
chosen from that state. In particular, the second sector in a
$1$--$2$ pair may depend on the first shell. The completed-pair
identity is applied in that actual sector.
\end{proof}

\begin{prop}[Choice replacement inside a shellable vertex star]
\label{prop:policy-star}
Let $K$ be full relative to the true boundary and transverse to the
same fixed physical marked bulk. Let $v$ be an interior vertex
whose link is shellable. Two collar-natural local comparison rules which
agree on cuts at all simplices not containing $v$ give the same
complete sum. Their choices inside the star need not agree.
\end{prop}
\begin{proof}
Put $L=\lk_Kv$ and $U=v*L$. The interface $L$ is a subcomplex,
and its nonboundary faces form an initial segment of a suitable
face-first order. Use Lemma~\ref{lem:local-policy-order} to take
this prefix first. It has the same local comparison rules in both computations.
Use the same physical collars, cuts, comparisons and prefix states.

The common-interface construction removes the whole internal
interface, with positive width at its true-boundary seams.
It separates the inside and outside, and the inside is a ball.
For every prefix state $s$, its complete marked inside boundary
and the prefix weight $w_s$ coincide on both sides. The remaining
inside cells are exactly the inherited relative interior cells of
$v*L$, namely the cells containing $v$. Since $L$ is shellable,
$v*L$ is shellable. Corollary~\ref{cor:local-policy-tail} therefore
replaces the complete inside sum by the same $Z$ of that boundary.
The outside comparison rules and input diagrams agree by locality.
Consequently both complete sums equal
\[
 \sum_s w_s\,Z(\partial U_s)\,E_{\mathrm{out}}(s).
\]
No matching of the interior states or their relative shell classes
is required.
\end{proof}

\begin{thm}[Choice independence on a locally shellable full triangulation]
\label{thm:policy-locally-shellable}
If every interior vertex link of a full transverse triangulation
$K$ is shellable, its complete sum is independent of the
collar-natural local comparison rule in the permitted class, with representative sets and weights fixed.
\end{thm}
\begin{proof}
List the finitely many interior vertices. Starting from one comparison rule,
replace its rules on all cuts whose designated simplex contains
the first vertex by those of the second comparison rule, then do the same
for the next vertex. Proposition~\ref{prop:policy-star} preserves
the value at each stage. Rules already replaced remain those of
the second comparison rule. Fullness ensures that every nonboundary simplex
contains an interior vertex: otherwise all its vertices would lie
in the true boundary and fullness would place the simplex there.
Thus every cut has been covered when the list is exhausted.
\end{proof}

\begin{prop}[Relative stellar comparison for local comparison rules]
\label{prop:policy-stellar}
Suppose $K'$ is a stellar subdivision of a full triangulation $K$
at a simplex $\vartheta$, put $L=\operatorname{lk}_K(\vartheta)$, and suppose
both are transverse to the same physical marked bulk. The
controlled sums agree for comparison rules matched on the common interface
$\partial \vartheta*L$ and on the exterior of the affected
star, with collar-natural local comparison rules in the permitted class in its interior.
\end{prop}
\begin{proof}
First suppose the center $\vartheta$ has shellable link $L$. The common
interface is $\partial \vartheta*L$, and the two inside balls are
$\vartheta*L$ and $p*\partial \vartheta*L$. Use the common fine collars for the
interface prefix. The positive-width seam construction gives
identical complete boundary diagrams and weights for each prefix
state. Both inside balls are shellable. Their complete sums are
therefore the same boundary evaluation by
Corollary~\ref{cor:local-policy-tail}; their outside factors agree.

For a general stellar center use the finite shellable-link
factorization of the stellar move. It fixes the old interface and
exterior and preserves fullness. Take a common subdivision $H$
of its finitely many members. Subdivision preparation starting
from the already transverse finer endpoint gives a cell-preserving
isotopy making the transported bulk transverse to $H$, hence to
every member by amalgamation. That isotopy preserves both endpoint
cell structures. Transport the entire endpoint comparison rules and labels;
their sums are unchanged by literal PL naturality. Apply the
shellable-link case to the factorization with the following
two-sided comparison rule assignment. The left preparation uses centers
$\vartheta*C$ and the right preparation uses centers $p*C$; both fix the
old interface $\partial \vartheta*L$. Retain the prescribed endpoint
rules on cells surviving their respective preparation, and put
the same rules on auxiliary cells of the prepared central
interface. These prescriptions are consistent: a surviving cell
in that interface belongs to the old common interface or exterior,
where the endpoint rules already agree. Choose rules on all other
new cells freely, retaining them through subsequent steps whenever
the cell survives. Since a designated cell is part of a comparison rule's
input, rules assigned to distinct cells impose no further equality
condition. Each preparation step thus has matched interface and
exterior rules, and the central shellable-link comparison allows
the two interior rules to differ. Apply these comparisons and
transport back. No later fixed-triangulation choice-independence
statement is used to identify the terminal comparison rules.
This uses neither arbitrary shell-filling comparison nor isotopy
invariance for a fixed triangulation.
\end{proof}

\begin{thm}[Fixed-triangulation local-choice independence]
\label{thm:fixed-triangulation-policy}
Under the stated local completed-pair identity and controlled
geometric input, the complete sum on every full transverse
triangulation is independent of its collar-natural local comparison rule within the permitted class,
with representative sets and weights fixed.
\end{thm}
\begin{proof}
There is a finite subdivision in which every interior vertex link
is shellable. For completeness, prepare each original interior
vertex link by stellar moves with shellable links, inducting on
link dimension, and then use sufficiently many derived subdivisions
to make that link shellable. Lift a link center $C$ to $v*C$.
Its link is $\lk_{\lk_Kv}C$, while the new vertex has link
$\partial(v*C)*\lk_K(v*C)$, which is shellable. Previously
prepared vertex links undergo stellar subdivisions and remain
shellable. New centers lie in the interior, so fullness is retained.
There are finitely many original vertices; all newly introduced
ones already have shellable links.

Subdivision preparation, followed by pulling back the subdivision,
makes the resulting refinement transverse to the original physical
bulk. The preparing isotopy preserves every original cell; its
effect on the original computation is literal transport of all
data. Every center in this refinement has a shellable ambient
link, so only the already proved shellable-link case of
Proposition~\ref{prop:policy-stellar} is needed to carry either starting
comparison rule to some local comparison rule on this same refinement. The two refined
values agree by Theorem~\ref{thm:policy-locally-shellable}.
Transport back to obtain the original equality.
\end{proof}

\subsection{Triangulation independence}
\label{subsec:transverse-connectors}

We record the geometric point needed to pass from subdivision
comparisons to arbitrary transverse triangulations. The numerical
input remains the completed-pair disk-operator identity used in
Subsection~\ref{subsec:local-policy-reduction}.

Appendix~\ref{app:pl-connectors} proves the two PL lemmas needed here.
They position the marked families with transverse intermediate endpoints
while retaining the prescribed final PL map. Together with the comparison rule
comparison, they give the following theorem.

\begin{thm}[Well-definedness of the partition function]
\label{thm:general-transverse-comparison}
Under the controlled continuation and interface geometry and the
local completed-pair disk-operator identity, the controlled sum
is invariant under ambient PL isotopy and independent of the
full transverse triangulation and collar-natural local comparison rule in the permitted class.
\end{thm}
\begin{proof}
The comparison rule statement is Theorem~\ref{thm:fixed-triangulation-policy}.
Refine a triangulation until every vertex link is shellable,
including boundary links. One constructive method prepares each
original vertex link by shellable-link stellar subdivisions and
lifts a center $C$ to $v*C$. New vertex links are joins of
shellable complexes; previously prepared links stay shellable.
All these subdivisions preserve fullness. Prepare two given
isotopy endpoints separately to this refinement by isotopies
preserving the original cells. Literal naturality and subdivision
comparison reduce to endpoints transverse to the same refinement.

Apply Lemma~\ref{lem:exact-transverse-connector}. For one of its
steps put $U=v*\operatorname{lk}(v)$. The endpoints agree near
the common interface $\operatorname{lk}(v)$. Choose equal
interface and exterior comparison rules, and run the common interface
prefix. For each actual prefix state, the complete inside tail
has the shellable inherited cell list and evaluates to $Z$ of
its complete boundary diagram. The outside factors agree.
At a boundary vertex the true-boundary cap is carried by an
isotopy fixed near its seam, so its sphere-functional value
also agrees. This proves isotopy invariance. No transversality
during an individual star-supported path is required.

For full triangulations $K_0,K_1$ transverse to the same bulk,
choose an ordinary common subdivision $H$ and position the bulk
transverse to $H$. Its transported position is also transverse
to both $K_i$. Isotopy invariance compares each original value
with its transported value, and subdivision comparison equates
both transported values with the $H$-value. We have not assumed
that the ordinary common subdivision was initially transverse.
\end{proof}

We may therefore write
\[
 Z(\mathcal B)=E(B,K;\mathfrak p)
\]
for the partition function of the bulk vector. As in the group
construction, the same letter $Z$ denotes the sphere functional and
its extension to bulk vectors. In local factorization arguments
below we also write $\Phi$ for this scalar function.

\subsection{Local relations in the bulk}
\label{subsec:derived-ball-factorization}

\begin{defi}[Local ball factorization]\label{def:LBF}
Let $\Phi$ be a scalar evaluation of decorated $\chi$-labeled
finite PL presentations, and let $E$ evaluate their decorated
boundaries. We say that $\Phi$ has \textbf{local ball factorization}
if, for every admissible PL $d$-ball
$U\subset\operatorname{int}B$ with a specified collared interface,
\begin{equation}\label{eq:LBF}
 \Phi(B,P)=\sum_{j\in J}c_j\,
 \Phi_{\mathrm{out}}(B\setminus\mathring U,P;j)\,
 E(\partial U,P|_{\partial U};j).
\end{equation}
Here $J$ is finite. The complete interface states $j$, their
coefficients $c_j$ and the exterior factors are determined by the
outside presentation and the boundary data of $U$. The factor $E$
depends only on the decorated boundary and $j$, provided that
boundary extends over $U$. The admissible interfaces include the
closed-star boundaries of interior vertices and edges, after
relative refinement when necessary.
\end{defi}

\begin{prop}[Ball factorization from the controlled sum]
\label{prop:derived-ball-factorization}
Under the hypotheses of Theorem~\ref{thm:general-transverse-comparison},
the controlled sum has local ball factorization for every collared
PL ball whose interface is transverse to the complete marked
presentation. For each fixed complete interface state, the inside
factor is the sphere evaluation of its decorated boundary.
\end{prop}
\begin{proof}
Let $U$ be the ball and $T$ its interface with the exterior,
retaining any true-boundary caps. Choose a common transverse
triangulation on $T$ and extend to both sides. Sufficiently
many derived subdivisions make the inside triangulation
shellable. Make their induced subdivision on $T$ first and
then extend the exterior triangulation. For finitely many
inside presentations with the same boundary collar, choose
a common sufficiently large boundary subdivision. Relative
positioning restores inside transversality fixed on the
boundary; pulling the triangulations back keeps the physical
presentations and the common interface fixed. Fullification
and subsequent preparations are made compatibly with that
interface, before the shellable refinement is chosen.

Theorem~\ref{thm:general-transverse-comparison} permits these
convenient triangulations. Fix actual product collars along
$T$ and common local comparison rules there and in the exterior.
Put the nonboundary faces of $T$ first. In each finite prefix
branch retain identical actual comparison cylinders,
representative coupons and carriers. The controlled interface
construction separates the two sides with identical complete
states and weights. The inside inherited list is a complete
shellable tail, so its sum is $Z$ of the decorated boundary.
The other factors depend only on the common exterior and
collar. All shell backgrounds remain part of the interface
states.
\end{proof}

\begin{coro}[Descent through local null relations]
\label{cor:derived-local-null}
The controlled sum annihilates every allowed local null relation
in a space-boundary diagram.
\end{coro}
\begin{proof}
Let the finite null vector lie in one resolved disk color
and be supported in an $n$-disk $D$, with its marked
boundary fixed. Choose one actual reference cap for
that color on the inner face $D\times\{1\}$. For each
term, Lemma~\ref{lem:actual-core-comparisons} supplies
an actual labeled prism from its presentation on
$D\times\{0\}$ to this reference cap, retaining
the prescribed product side. Thus the complete inner
interface is literally the same for all terms; this
is not inferred from equality of filling classes alone.
Its interface with the exterior is
\[
 (\partial D\times I)\cup(D\times\{1\}),
\]
while $D\times\{0\}$ carries the null vector. Fix the same
collars, backgrounds and coupon supports in the interface
prefix for every term and every branch. The local boundary
data and exterior coincide, and finiteness permits one common
collar shortening. For each complete interface state,
Proposition~\ref{prop:derived-ball-factorization} identifies
the inside factor with the sphere evaluation closing the
null vector against a reflected test. This is zero by its
defining relation. The identical outside weights and factors
therefore give total value zero.
\end{proof}

\subsection{Gauge invariance}

We prove gauge invariance by the same local ball substitution as in
the group case. The additional generators are the $H$-valued edge
gauges. Local ball factorization, established in
Proposition~\ref{prop:derived-ball-factorization}, reduces both kinds
of generator to a comparison with fixed boundary labels.

\begin{lem}[Elementary supports are interior balls]\label{lem:stars}
Let $K$ triangulate a combinatorial PL $d$-manifold $B$, and let $L\subset K$ be a subcomplex whose support contains a neighborhood of $\partial B$. If a simplex $\sigma$ is not in $L$, its closed star is disjoint from $\partial B$. For an interior vertex or edge $\sigma$, this star is a PL $d$-ball, and an elementary gauge at $\sigma$ changes no labels on its boundary.
\end{lem}
\begin{proof}
If a coface $\rho$ of $\sigma$ met $\partial B$, interior points of $\rho$ sufficiently near such an intersection would lie in $|L|$. As $L$ is a subcomplex, this would imply $\rho\in L$ and hence $\sigma\in L$, a contradiction. Thus the closed star is interior. By the defining link condition for a combinatorial manifold,
\[
 \operatorname{st}_K(\sigma)=\sigma*\operatorname{lk}_K(\sigma),
 \qquad \operatorname{lk}_K(\sigma)\cong_{\mathrm{PL}}S^{d-\dim\sigma-1}.
\]
This join is a PL $d$-ball, with boundary $(\partial\sigma)*\operatorname{lk}_K(\sigma)$. None of its boundary simplices contains $\sigma$. Equations~\eqref{eq:vertexgauge}--\eqref{eq:edgegauge} change labels only on simplices containing the gauged vertex or edge. The boundary labels are therefore unchanged.
\end{proof}

\begin{thm}[Relative gauge invariance]\label{thm:gauge}
Let $d\ge3$. Suppose an evaluation $\Phi$ has local ball factorization and is invariant under the relative refinements and PL identifications used for its finite cellular presentations. Suppose a fixed boundary product collar is represented by a subcomplex $L$. Then $\Phi$ is invariant under both levels of gauge transformation that are identity on $L$, and under the gauge-of-gauge identifications. On this cellular category it is invariant under homotopies of the background relative to the boundary with the prescribed endpoint product collars.
\end{thm}
\begin{proof}
Factor a gauge into its finitely many elementary vertex and edge transformations by Proposition~\ref{prop:gaugeflat}. For each nontrivial elementary parameter its simplex is not in $L$. Lemma~\ref{lem:stars} gives an interior ball $U$ on whose boundary the labels do not change. In \eqref{eq:LBF}, before and after this change, the index set, coefficients, exterior factors, and boundary factors are identical. The two finite sums are equal term by term. Iterate this equality over all generators. Relative refinement invariance permits the same argument on any common allowed presentation. Proposition~\ref{prop:gauge2} identifies gauge-of-gauge outputs literally, so these also have equal values.

Finally apply Lemma~\ref{lem:collarhomotopy} and choose a compatible collar subcomplex. Proposition~\ref{prop:relativepresentation} represents a boundary-relative background homotopy by the relative vertex and edge gauges just considered. This proves the last assertion.
\end{proof}

\begin{coro}[Gauge invariance of the controlled evaluation]
\label{cor:derived-gauge-invariance}
In dimension $d\ge3$, the controlled evaluation satisfying
the above hypotheses is invariant under both crossed-module
gauge levels and gauge-of-gauge transformations relative to
the prescribed boundary collar.
\end{coro}
\begin{proof}
Proposition~\ref{prop:derived-ball-factorization} supplies
the local ball property in the relative gauge theorem.
The required relative refinements and PL identifications
follow from Theorem~\ref{thm:general-transverse-comparison}
and literal transport of markings. Elementary vertex and
edge gauges are supported in collared regular-neighborhood
balls disjoint from the prescribed collar. Their unchanged
complete boundary gives equal inside factors. Gauge-of-gauge
acts trivially on the final labels satisfying Definition~\ref{def:chi-labeled-manifold}. Apply the finite
elementary-gauge factorization.
\end{proof}

\begin{rmk}[The group case]
The numerical step in Theorem~\ref{thm:gauge} is a ball substitution, just as in \cite[Theorem 6.29]{FL26}. Its new geometric content is the edge gauge and its coherence. The absence of a higher obstruction for the whole ball follows from $\pi_d(B\chi)=0$ for $d\ge3$. That vanishing does not prove the local evaluation property \eqref{eq:LBF}; it explains why the property is compatible with fixed-background topology.
\end{rmk}

\subsection{Homotopy invariance}
\label{subsec:wall-homotopy-bridge}

The cellular gauge calculation can be extended without
identifying stratified labeled diagrams inside the sphere algebra.
The comparison below takes place in the bulk; its
space-boundary diagrams are fixed literally.

\begin{lem}[Relative labeled prism over a finite complex]
\label{lem:actual-relative-wall-homotopy}
Let $M$ be a compact PL $d$-manifold with two finite
recursive coherent stratified labeled presentations $P_0,P_1$.
Suppose they agree on a prescribed boundary product
collar. If their realized background maps are homotopic
relative to that collar, there is a finite actual
coherent stratified labeled presentation on $M\times I$ restricting
to the prescribed product presentations at both ends
and on the side collar. It can be chosen with compatible
whole-cell product collars for a product cellulation
over one triangulation of $M$.
\end{lem}
\begin{proof}
By Lemma~\ref{lem:collarhomotopy}, shorten the fixed
collar so that the homotopy is stationary there.
Use simultaneous marked positioning to choose a full
triangulation $K$ transverse to both endpoint
presentations, with two collar subcomplexes
$L_0\subset\Int_M L_1$ inside the stationary collar.
Both contain a neighborhood of the true boundary.
Pulling back the triangulation leaves the
two physical endpoint presentations unchanged. Retain
their compatible whole-cell collars and use the product
cells $\sigma\times I$.

Construct their stratified labeled presentations in increasing
dimension, fixed on $(K\times\partial I)\cup(L_1\times I)$.
On a vertical vertex interval choose a $G$ lift of the
path class specified by the given homotopy. On an edge
prism, choose the element $h$ realizing the relative
two-dimensional filling class of that homotopy, with
the already prescribed boundary. Its fake-flatness
equation holds because this boundary has an extension.
On a two-simplex prism, the prescribed boundary sphere
has zero $\Pi_2$-charge. For higher prisms there is no
higher obstruction. Lemma~\ref{lem:actual-core-comparisons}
therefore supplies actual labeled extensions in every case,
including the prescribed endpoint and side collars.

For completeness, the reference homotopy can be kept
through this induction. A vertical interval has the
same relative path class as its reference. The chosen
edge-prism filling has the same relative disk class.
For prisms of dimension at least three the relative
filling class is unique whenever it exists, since the
target is a two-type. The homotopy extension property
of each cell pair adjusts the reference map to the
chosen filling, leaving earlier cells fixed. Thus the
next boundary obstruction is indeed zero; it is not
inferred from its labels alone without a reference
extension.

Choose and retain short normal product collars of each
cell while extending over its cofaces. At corners use
the same orthant collars. The coned filling is inserted
only beyond these retained collars. The pieces then
glue as specified recursive stratifications with their labels: across a
cell face its strata are the face strata times the
normal collar, and the artificial seam is suppressed.
This gives simultaneous whole-cell collars. The finite
number of cells permits all shortenings to be made
with positive width. The resulting prism retains the
original endpoint stratified labeled diagrams, not merely their
relative homotopy classes.
\end{proof}

\begin{lem}[One marked front change]
\label{lem:marked-front-change}
Let $\Pi_2\searrow \Pi_2'$ be an elementary collapse in a
finite polytopal spine inside a PL $(d+1)$-manifold,
removing a free facet $\sigma^r<\tau^{r+1}$.
Suppose the actual ambient stratified labeled presentation has the
compatible whole-cell and normal product collars of
the controlled construction. Collared regular
neighborhood fronts can be chosen so that this
collapse changes the front by one $d$-ball substitution.
The two substituted balls have the identical complete
stratified labeled presentation on a neighborhood of their common
boundary. Fixed collar subcomplexes are untouched.
\end{lem}
\begin{proof}
This is the one-free-facet normal-block construction,
used here geometrically in one higher ambient
dimension. Retain the neighborhood of all remaining
faces. The short block for the removed cell pair is
\[
 B\cong D^{r+1}\times D^{d-r}.
\]
It meets the retained neighborhood along
\[
 \vartheta_-\cong
 \bigl(\overline{\partial\tau\setminus\sigma}\bigr)
       \times D^{d-r},
\]
with its rounded corner collars. The first factor is
an $r$-ball. Thus $\vartheta_-$ is a $d$-ball in $\partial B$,
and its complementary boundary piece $\vartheta_+$ is also a
$d$-ball. One can identify the pair with a cube and
one of its boundary facets: identify the two boundary
balls of $\tau$ with the two hemispheres of
$\partial D^{r+1}$ and extend over the disk, then
take the indicated product. This also covers
$r=d$, when the normal factor is a point.

The fronts before and after adding this block are
obtained by exchanging $\vartheta_-$ and $\vartheta_+$. Retain a
smaller common collar of their seam when rounding
the corners. The marked normal-block construction
pulls every filtration term and coherent label
through this collar, so both fronts have the same
specified marked data on a neighborhood there. Their restrictions are
stratified labeled $d$-disks. All other fronts and all
protected collars remain fixed. Taking the reverse
exchange gives the claimed collapse. No numerical
relation is asserted in this geometric lemma.
\end{proof}

\begin{prop}[A relative labeled homotopy is a finite ball comparison]
\label{prop:wall-homotopy-ball-chain}
Under the hypotheses of
Lemma~\ref{lem:actual-relative-wall-homotopy}, the two
bulk presentations are connected by finitely many
replacements of the labeled stratification supported in interior
collared $d$-balls, together with parameterized PL
identifications. At each substitution the entire
outside presentation and the complete boundary
collar of the ball are identical. The prescribed
space and time boundary diagrams never change.
\end{prop}
\begin{proof}
Use the actual product-cell prism just constructed.
The product cell complex collapses onto
\[
 (K\times\{0\})\cup(L_0\times I).
\]
An explicit collapse list removes
$(\sigma\times\{1\},\sigma\times I)$ for
$\sigma\notin L_0$ in decreasing dimension. At its
turn every strict coface prism and its top face
has already been removed. Thus the indicated top
face is free. All proper face prisms remain, and
the lower endpoint and $L_0\times I$ are retained.

Work between short interior levels of the endpoint
product collars. Start with a regular neighborhood
of the whole inner product spine. Its upper front
is the prescribed $P_1$ end, and its lower front
is fixed. Follow the explicit collapses by the
front changes of Lemma~\ref{lem:marked-front-change}.
At the end the upper front is a rounded collar of
$(K\times\{0\})\cup(L_0\times I)$. Choose its
rounding inside the larger collar $L_1\times I$.
It identifies with the $P_0$ end: outside $L_1$
it is a short horizontal front, and throughout
the transition region the stratified labeled presentation is
the stationary product. The rounded graph there
is identified by its retained product collar
coordinates. This identification fixes the true
boundary.

All changes avoid a positive-width subcollar of
$L_0\times I$. Indeed a cell outside $L_0$ has its
closed star away from the true boundary: if a
coface met that boundary, its relative interior
arbitrarily near that point would lie in the
boundary neighborhood contained in $L_0$, forcing
the whole coface into $L_0$. The finite normal-block
construction can consequently retain a common
smaller side collar. Its changed front balls are
interior balls in the identified copy of $M$.

Every front has the restricted stratification and labeling of the
same prism. A front change is therefore a pair of
actual $d$-ball fillings with their whole exterior
and seam fixed. Use a boundary-preserving PL ball
identification to regard the two balls as the same
support if desired. This produces the stated
finite chain. It uses the explicit product
collapse, not an assertion that an arbitrary
prism triangulation adapted to the stratification is shellable.
\end{proof}

\begin{coro}[Homotopy invariance of the labeled bulk]
\label{cor:actual-wall-homotopy-invariance}
An evaluation with local ball factorization and the
proved relative PL and triangulation invariances
assigns the same value to $P_0$ and $P_1$ in the
preceding proposition. Hence the controlled
evaluation, and its universal pairings, depend
only on the relative background homotopy class
of the bulk, with the actual boundary diagrams
and collars fixed.
\end{coro}
\begin{proof}
Apply local ball factorization at each ball in the
finite chain. The complete interface states,
coefficients, and outside factors are identical.
For each such state the inside is $Z$ of the same
decorated boundary. Thus each substitution preserves
the evaluation. The same chain can be used after
gluing any reflected exterior test, since all its
supports are disjoint from the fixed boundary
collar. Parameterized PL identifications preserve
the evaluation as well.

This is a numerical bulk conclusion derived from
ball factorization. It does not quotient the
sphere-algebra operation spaces by homotopy of
their stratifications and labels, nor remove or change a
closed codimension-one defect $e\in\mathcal M^{(n-1)}$ on the space boundary $\mathcal M$.
\end{proof}

\subsection{Continuation after a finite sequence of relations}
\label{subsec:derived-restart}

\begin{prop}[Restarting with the complete boundary state]
\label{prop:chi-restart}
After a controlled prefix in a collar-natural local-policy
computation, fix a complete prefix state $s$. The inherited
tail on each remaining component equals its evaluation from
a new full transverse triangulation. Consequently, if the
remaining components are $B_{s,1},\ldots,B_{s,r_s}$ and the
prefix coefficient is $w_s$, then
\[
 E(B)=\sum_s w_s\prod_{j=1}^{r_s}E(B_{s,j}).
\]
Every comparison cylinder, boundary coupon and paired basis
index is retained in the complete state $s$.
\end{prop}
\begin{proof}
We use the descending cellular subdivision of the inherited
truncated polytopes described in \cite[Lemma A.35 and
Proposition A.36]{FL26},
after the triangulation comparison has been established.
At the turn of an original cell $D$, its proper faces are
still unaltered and its strict cofaces have been coned.
The local stars and their common interface are
\[
 D*L,\qquad p_D*\partial D*L,\qquad\partial D*L,
\]
where $L$ is the order complex of strict cofaces. The
retained whole-cell collars and ordinary convex truncations
give the same proper cores and positive-width seam removal
as in Proposition~\ref{prop:controlled-geometric-package}.
The new interior apices, and the interior apices already
present in nonboundary cofaces of a boundary center, give
the required controlled boundary caps.

Convex polytopal boundaries have recursive shellings, and
their joins with shellable complexes are recursively
shellable. For a shellable $L$, the two inside lists thus
have explicit free-facet paired orders. The local completed
pair identity and backward induction evaluate both tails
by the same $Z$ of their complete boundary diagram. For a
general $L$, prepare its links on both sides by the lifted
centers $D*\vartheta$ and $p_D*\vartheta$. Their links are respectively
$H$ and $\partial D*H$, with $H$ shellable. The same
two-sided comparison rule assignment as in the stellar comparison
matches each interface and exterior, retaining the given
endpoint rules. Thus every cellular comparison preserves
the inherited complete scalar tail.

These are the ordinary-cell and shelling constructions
of the source derived-refinement argument. The only
choice exchange used here is the collar-natural local
one: backgrounds on the specified local neighborhoods and cylinders are carried
literally through the common caps. No relative-$\pi_1$
filling classification is used. Descending subdivision
ends in a full triangulation: an all-boundary chain of
cell centers has a boundary largest cell. Relative
positioning retains all old cells, boundary diagrams
and smaller marked collars.

Fix $s$ before these comparisons. Distinct remaining
components have disjoint supports, so their finite tail
sums multiply. The derived comparisons identify each
tail with a full transverse sum; only now apply
Theorem~\ref{thm:general-transverse-comparison} to identify
it with $E(B_{s,j})$. Multiply and sum with the original
$w_s$. This proves the formula without using global
surgery relations.
\end{proof}

\begin{coro}[A general collared interface]
\label{cor:chi-interface}
A compact separating PL hypersurface with its actual
two-sided filtered collar, and with the prescribed corner
collar at the true boundary, can be exposed by a common
face-first prefix. The resulting evaluations factor by
the restarting formula, retaining the complete interface
states and their actual background comparisons.
\end{coro}
\begin{proof}
Use the construction of \cite[Proposition A.37]{FL26}:
triangulate the hypersurface fully relative to its boundary,
extend on each side fully relative to that side's boundary,
and match the given collars. Their union is full relative
to the original true boundary. The interface's nonboundary
faces form a lower ideal. Their controlled neighborhoods
fill its two-sided collar with positive-width corner caps,
so the prefix separates the sides and shortens their
collars. Apply Proposition~\ref{prop:chi-restart} branchwise.
\end{proof}

\subsection{\texorpdfstring{Global $S^{k-1}$-relations}{Global S(k-1)-relations}}
\label{subsec:derived-global-relations}

\begin{thm}[Global relations from local completed pairs]
\label{thm:derived-global-relations}
Assume the finite typed relations and the completed-pair
disk-operator identity for their actual comparison backgrounds
in the permitted class of comparison rules. Then $E$ satisfies these $S^{k-1}$-relations
in arbitrary legal collared product neighborhoods with the stipulated local comparison rules, for
$0\le k\le n+1$. The complete relative filling sectors,
including all compensators, are those of the stipulated
typed relations; no link-only enlargement is made.
\end{thm}
\begin{proof}
Proceed downwards in $k$. Move $n+1$ is the ball evaluation,
proved by the shellable-tail calculation and triangulation
comparison. For a general move choose an intermediate
normal radius in its given product neighborhood and expose
the corresponding outer interface by
Corollary~\ref{cor:chi-interface}. The same prefix is used
before and after the proposed move: its collars are outside
the protected inner buffer, where every summand has the
original complete background. Fix a prefix state, including
its actual comparisons and coupon carriers, and finish the
common exterior. Restarting leaves a local ball before the
move and the prescribed shells after it, with the same
complete outer boundary test.

For $k=n$, both sides reduce by ball evaluation to the
perfect-pairing contraction
\[
 \langle x,y\rangle
   =\sum_j\langle x,e_j\rangle\langle e^j,y\rangle
\]
in the specified resolved sector. This is precisely the
inverse-pairing tensor, not a sum of contractions from
unrelated sectors.

Let $k<n$ and assume Move $k+1$ already holds in all legal
neighborhoods. In each actual first shell, the ordinary
support is $D^{k+1}\times S^{n-k}$. By
Lemma~\ref{lem:generic-meridian}, choose a proper meridional
$(k+1)$-core and its actual marked product chart, avoiding
the finitely many coupons. Keep the first shell fixed.
The higher move is legal and, by induction, computes that
shell's evaluation. Its meridional cut opens the sphere
factor to a disk, leaving a ball. Evaluate this ball by $Z$.
The resulting double sum is exactly the completed-pair
operator tested against the retained outer boundary
diagram. Its value equals the uncut local ball by the
assumed local identity. Every second summation sector is
the one determined by its own first shell and chosen
meridional comparison; none is identified with a sector
from another branch.

This argument includes $k=0$. Auxiliary higher cuts may
be chosen separately after fixing the outer test, since
their global invariance has already been proved. The
first move and its coefficients remain the specified
ones. Multiplying by the common exterior factors and
summing the finitely many prefix states proves the
global relation.
\end{proof}

\subsection{\texorpdfstring{$\chi$-equivariant TQFT with spacetime boundary}{chi-equivariant TQFT with spacetime boundary}}\label{sec:reconstruction}

In the universal construction of Blanchet, Habegger, Masbaum and
Vogel \cite{blanchet1995topological}, one tests a bordism by gluing
it to all bordisms with the opposite boundary. This is also how
the $3$-alterfold invariant gives rise to state spaces
\cite[Theorem~4.11]{LMWW23b}. The quotient by the radical and the
monoidal structure are separate issues, as illustrated in dimension
two by Khovanov \cite{Kho20}. The preceding restart and global-relation arguments, together with the cylinder splitting below, verify its finite-generation and monoidal-spanning hypotheses for the partition function.

Let $\operatorname{Bord}_{\chi,\mathcal V}$ be the oriented spacetime
bordism category of Section~\ref{sec:cobordism}, with morphisms
identified under the allowed PL identifications and background
homotopies relative to the entire boundary. Its composition is
gluing, and its monoidal operation is disjoint union.

\begin{defi}[Universal state space]\label{def:universal}
For an object $F$, let $\mathcal W(F)$ be the free complex vector space on morphisms $\emptyset\to F$. Let $\mathcal W^{\mathrm{test}}(F)$ be the free space on morphisms $F\to\emptyset$. Given a scalar evaluation $\Phi$ on morphisms $\emptyset\to\emptyset$, define
\[
 \langle u,v\rangle_F=\Phi(v\circ u),\qquad
 \mathcal R(F)=\{u:\langle u,v\rangle_F=0\text{ for all }v\}.
\]
The \textbf{universal state space} is $\mathcal H(F)=\mathcal W(F)/\mathcal R(F)$.
\end{defi}

\begin{thm}[Universal construction]\label{thm:reconstruct}
Here a closed decorated bordism means a morphism with empty incoming and outgoing time boundary; its space boundary may remain. Suppose $\Phi$ is well-defined on these bordisms, multiplicative under disjoint union, and $\Phi(\emptyset)=1$. Suppose, in addition, the following two geometric consequences of the surgery calculus have been established.
\begin{itemize}
\item For each $F$, the cylinder has a finite identity resolution in the universal pairing: there are finitely many vectors $u_i\in\mathcal W(F)$ and $v_i\in\mathcal W^{\mathrm{test}}(F)$, each a finite linear combination of bordisms, such that
\begin{equation}\label{eq:identityresolution}
 [x]=\sum_i[u_i]\,\Phi(v_i\circ x)\quad\text{in }\mathcal H(F)
\end{equation}
for every $x:\emptyset\to F$.
\item For each $F\sqcup F'$, its universal space is spanned by classes represented by disjoint unions $u\sqcup u'$ with targets $F,F'$ respectively.
\end{itemize}
Then the universal state spaces and bordism maps form a symmetric monoidal functor
\[
 \mathcal H:\operatorname{Bord}_{\chi,\mathcal V}\longrightarrow\mathsf{Vect}_{\C}^{\mathrm{fd}}.
\]
If $\Phi$ also satisfies the hypotheses of Theorem~\ref{thm:gauge}, the functor depends only on the indicated relative background homotopy classes.
\end{thm}
\begin{proof}
For $C:F\to F'$, send $[u]$ to $[C\circ u]$. If $u\in\mathcal R(F)$ and $v:F'\to\emptyset$ is a test, then
\[
 \Phi(v\circ C\circ u)=\langle u,v\circ C\rangle_F=0.
\]
Hence the map descends to the quotient. Associativity and the cylinder identity prove the functor laws. Equation~\eqref{eq:identityresolution} shows that the finitely many $[u_i]$ span $\mathcal H(F)$, so it is finite-dimensional.

Disjoint union defines a map
\[
 m:\mathcal H(F)\otimes\mathcal H(F')\to\mathcal H(F\sqcup F').
\]
It is well-defined: if one factor is radical, testing the union against any bordism and partially gluing the other factor gives a test for that radical factor. The second hypothesis makes $m$ surjective. To prove injectivity, the tests on each finite-dimensional universal space span its full dual, because their common annihilator is zero by definition. Tensor products of such tests therefore separate the tensor product. Multiplicativity gives
\[
 \Phi((v\sqcup v')\circ(u\sqcup u'))
 =\Phi(v\circ u)\Phi(v'\circ u').
\]
Thus an element in the kernel of $m$ pairs to zero with every product test and is zero. The empty-object state space is $\C$: every closed generator has class $\Phi(B)[\emptyset]$, by multiplicativity and $\Phi(\emptyset)=1$. The symmetry and monoidal coherence follow from the corresponding bordism identifications. Gauge invariance descends through the same quotient once Theorem~\ref{thm:gauge} applies.
\end{proof}

\begin{rmk}[The finite-generation steps]
Splitting the finitely many $S^{k-1}$-relations on an identity cylinder gives \eqref{eq:identityresolution}; at $k=n$ one splits the inverse pairing tensor. No square root of a possibly complex weight is required, since the coefficient may all be put on one side. To obtain the second hypothesis, one must prove a collar-representative spanning statement and separate the collars of distinct components. Neither finite dimension nor the radical quotient alone proves that spanning statement. In particular, the theorem states these inputs explicitly.
\end{rmk}

\subsection{Finite-dimensionality and the monoidal structure}
\label{subsec:derived-cylinder-splitting}

\begin{lem}[An admissible shell can avoid the middle]
\label{lem:chi-middle-splitting}
Consider a typed Move $k<n$ in a product cylinder, with
its normal coordinates including the time coordinate.
Assume its shell has the prescribed complete product
boundary, including the attaching side. Each admissible
summand can be represented, without changing its relative
background class, by a shell whose upper and lower halves
are spacetime bordisms with the same middle time boundary.
Its idempotent coupon occurs once in each open half.
\end{lem}
\begin{proof}
Write the shell as $C\times S^q$, with
$C=D^{k+1}$ and $q=n-k\ge1$. Its boundary background is
pulled back from $\partial C$. Choose a generic meridian
as in Lemma~\ref{lem:generic-meridian} and retain its actual
coherent core map $F=P|_{C\times\{p\}}$.
Use the specified collared labeled disk $F$ and choose
$F\times S^q$ as the comparison shell from the outset.
Its full prescribed boundary agrees with that of $P$.
Lemma~\ref{lem:radial-shell-homotopy} verifies that this
choice belongs to the same specified relative background
class, since $\pi_{n+1}(B\chi)=0$. The already proved
global relation may be applied with this admissible
choice. We do not equate two different stratified labeled
presentations by an unproved gauge extension.
The chosen $F$ retains the Move $1$ bridge class in $\Pi_2$;
it is not replaced by a preferred trivial bridge.

At $k=2$, existence of this actual $F$ enforces equality
of the complete relative disk colors at its two ends.
If raw kernel labels are compensated, their compensators
are included in those complete types and in $F$. A raw
link-compatible label without such admissible data is
not inserted by this argument.

Use $\alpha^2=\alpha$ to write the coupon as two copies
in the product chart. Move their small carriers into
opposite open hemispheres, retaining their order and
the actual product background. They avoid the equator.
The middle stratified labeled presentation is $F\times S^{q-1}$
near the new boundary and has its inherited product
collar. The upper and lower halves therefore glue to
this chosen summand in the universal pairing. No
algebraic label is placed on the middle time boundary.
\end{proof}

\begin{prop}[Finite cylinder identity]
\label{prop:derived-cylinder-identity}
Every time boundary $F$ has a finite identity resolution
in its universal pairing. Thus there are finitely many
states $u_s$ and tests $v_s$, with coefficients $c_s$, such
that
\[
 [x]=\sum_s c_s[u_s]E(v_s\circ x)
\]
for every state $x$ with time boundary $F$.
\end{prop}
\begin{proof}
Choose a full transverse triangulation of $F$ and its
actual product thickening in $F\times[-1,1]$.
Process the inherited middle cores in increasing face
order, using the controlled continuation construction.
At $k<n$, use Lemma~\ref{lem:chi-middle-splitting}; at
$k=n$, place the two factors of the inverse-pairing
tensor in the two open halves. Global surgery relations
give equality after gluing any state and any reflected
test, hence equality in the universal quotient.

At one stage write its finite branch maps as
$U_j:\mathcal H(F)\to\mathcal H(F_j)$ and
$B_j:\mathcal H(F_j)\to\mathcal H(F)$. The relation says
$\sum_j c_j B_jU_j=\id$. Here $U_j$ and $B_j$ are
unweighted bordism maps. The scalar $c_j$ is used once;
it may be absorbed into one half when the final states
are recorded, so no square root is needed. The same
decomposition is performed on every remaining middle
component. The finite face list ends when its top
cells have been removed, leaving the empty middle
boundary. There are finitely many states at each
node and finitely many nodes along every branch,
so the final list is finite. Its upper and lower
halves are the stated $u_s,v_s$, and the products
of the branch weights give $c_s$.

All maps here are defined first by gluing free
bordisms; they descend through the radical because
an exterior test can be glued to the other side.
Thus the argument does not assume finite dimension
or nondegeneracy beyond the specified local sector
pairings. At the empty object multiplicativity and
$E(\emptyset)=1$ identify the universal space with
$\C$, giving the displayed rank-one contractions.
\end{proof}

\begin{defi}[Collar representative]\label{def:collar-representative}
Let $F$ be a $\chi$-labeled time boundary. A spacetime cobordism
$\mathcal B=(B,\mathcal M,P_B):\varnothing\to F$ is a
\textbf{collar representative} if there is a collared PL identification
\[
 B\cong F\times[-\epsilon,0]
\]
under which the time-boundary inclusion is $x\mapsto(x,0)$ and
\[
 P_B|_{\partial F\times[-\epsilon,0]}
   =P_F|_{\partial F}\times[-\epsilon,0].
\]
The identification preserves the prescribed time and corner collars,
including their complete $\chi$-labels, starting chambers and paths.
The space boundary
\[
 M=(F\times\{-\epsilon\})\cup
       (\partial F\times[-\epsilon,0])
\]
retains its full $\chi$ background and $\mathcal V$-labeling, with
all coupon colors, filling data and comparisons. Its algebraic
coupons lie away from the time and corner collars. No algebraic
vector labels are placed on $F\times\{0\}$. We also call its class
in $\mathcal H(F)$ a collar representative.
\end{defi}

\begin{prop}[Collar representatives span]
\label{prop:derived-collar-spanning}
Every universal state is a finite linear combination of
bordisms whose underlying support is a collar $F\times I$
of its time boundary, with all boundary data created by
the surgery retained. Hence the universal space of
$F\sqcup F'$ is spanned by disjoint unions of states
on $F$ and on $F'$.
\end{prop}
\begin{proof}
Retain a shorter prescribed time collar and choose a
parallel copy $T$ of $F$ farther inside it. Its corner
collar and complete background are inherited products.
Expose $T$ by Corollary~\ref{cor:chi-interface}, keeping
all supports away from the time boundary. Finish the
far-side component by global relations on a full
transverse triangulation, and evaluate terminal balls
by $Z$. The remaining component adjoining $F$ is its
shortened collar, with its new background comparisons
and space-boundary coupons. Finite branching gives a
finite linear combination.

This equality holds in the universal quotient: after
gluing any reflected test at $F$, the identical global
relations are carried out away from that test. Every
transport on the new collar boundary is retained. A
collar of $F\sqcup F'$ is the disjoint union of its
component collars. Its markings and local coupons
restrict to these components, proving the last claim.
\end{proof}

\begin{thm}[$\chi$-equivariant Alterfold TQFT]
\label{thm:derived-reconstruction}
Let the $\chi$-equivariant $S^n$-algebra supply finite typed
surgery relations, perfect finite-dimensional top-sector
pairings and normalized terminal ball evaluations.
Retain the controlled collared PL geometry of
Proposition~\ref{prop:controlled-geometric-package},
with actual admissible comparisons at every branch.
Use a permitted class of comparison rules in the sense of
Definition~\ref{def:permitted-policy-class}, and assume its local
completed-pair disk-operator identity for all reflected tests
with the stipulated consistent first-move data. Then the controlled sum defines a
finite-dimensional symmetric monoidal $\chi$-equivariant
Alterfold TQFT with the prescribed spacetime boundaries.

The evaluation is independent of full transverse
triangulations and collar-natural local comparison rules in that class,
respects local null and global $S^{k-1}$-relations,
and is invariant under both gauge levels and their
gauge-of-gauge identifications relative to the boundary
collars. Ball factorization, the finite cylinder
identity and disjoint-union spanning are conclusions.
\end{thm}
\begin{proof}
Theorem~\ref{thm:general-transverse-comparison} gives
triangulation, comparison rule and isotopy independence.
Proposition~\ref{prop:derived-ball-factorization} and
Corollaries~\ref{cor:derived-local-null} and \ref{cor:derived-gauge-invariance}
give the local and gauge properties.
Theorem~\ref{thm:derived-global-relations} gives all
typed surgery relations. Propositions
\ref{prop:derived-cylinder-identity} and
\ref{prop:derived-collar-spanning} establish the cylinder and spanning hypotheses of
Theorem~\ref{thm:reconstruct}. Disjoint controlled lists
give multiplicativity of $E$, and the empty list gives
$E(\emptyset)=1$. That universal theorem
now gives the symmetric monoidal functor, retaining all
relative filling sectors and their prescribed comparison rules.
\end{proof}

\begin{proof}[Proof of Theorem~\ref{thm:four-global}]
The geometric categorical labels and their operations are
provided by Theorem~\ref{thm:geometric-output}.
Lemma~\ref{lem:actual-core-comparisons} realizes every core
comparison admitted by the relative filling criterion.
Theorem~\ref{cor:four-local} proves the completed local
disk-operator identities, for every reflected test with the
same local comparison rule. All sums and top spaces are finite by
\textup{(CF)}. Theorem~\ref{thm:derived-reconstruction}
therefore applies and proves the claimed functor and
controlled invariances. Corollary~\ref{cor:actual-wall-homotopy-invariance}
extends the relative background invariance to arbitrary actual
recursive bulk stratified labeled presentations. Thus the
properties used in reconstruction follow from the four stated
conditions and the preceding geometric constructions.

For uniqueness of the closed evaluation, choose one full
transverse triangulation and one permitted local comparison rule.
Apply its finite face-first surgery sequence to any closed
decorated bordism. The prescribed relations reduce its
value to a finite linear combination of products of sphere
evaluations on balls. Hence every evaluation with the listed
properties has exactly the same value. The functor asserted
here is its universal quotient construction; no uniqueness
claim is made for functors with additional state vectors
invisible to all bordism pairings.
\end{proof}

\subsection{Independence of representatives}
\label{subsec:representative-independence}

Assume $n\ge3$. This result is proved after reconstruction.
It does not enter the local adjacent calculation. We keep the same
relative representative convention, complete filling
sectors and packet normalizations; changing to a
different quotient such as a full homogeneous-orbit
quotient is not a change of representatives here.
The equalities of transported tubes in this subsection
are equalities in the reconstructed universal state
spaces, equivalently in all their reflected pairings.
They are not asserted in the free local diagram module
modulo disk-operation relations alone.

\begin{lem}[The norm of a marked tube]
\label{lem:marked-tube-norm}
Fix the representative families in dimensions greater
than $k$. Let $p$ be any primitive $k$-label, whether
or not it is the chosen representative at dimension
$k$. Put $q=n-k$ and let
$F_p=D^k\times S^q$ with the complete actual background
of the $p$-tube and its product reference caps.
Use the collar bordism $F_p\times I$ with time face
$F_p\times\{1\}$, the $p$-tube on its space face
$F_p\times\{0\}$, and the retained product side
$\partial F_p\times I$. Keep its coupon carriers
away from the corner collars. This bordism from the
empty object to $F_p$ defines $u_p$ in the reconstructed
universal space of $F_p$. Its reflected bordism defines
$v_p$ in the paired incoming space. Then
\[
 \langle u_p,v_p\rangle=\mu(p).
\]
Transporting the time boundary by a specified
background cylinder whose side boundary collars are retained
stationary products, and the reflected boundary
by its inverse, preserves this pairing.
\end{lem}
\begin{proof}
Glue the two tube collars along their time faces.
Their common bulk is the corresponding doubled collar
$D^k\times I\times S^q$. Its product meridian is
$D^k\times I\times\{z\}$, for a bare angular point
$z\in S^q$, with its retained normal $D^q$ chart.
Apply the already proved global Move $k+1$ along
this specified core.
For $k<n-1$, the surviving labels are exactly the
typed $p$--$p$ incidence family in the product
reference sector. The resulting ball has trace
$\Tr(\gamma)$, and the move coefficient is
$\Tr(\gamma)/\mu(\gamma)$. Hence its complete
value is
\[
 \sum_{\gamma\in\mathcal E_k(p;s_0)}
       \frac{\Tr(\gamma)^2}{\mu(\gamma)}=\mu(p).
\]
The actual unit meridian fixes $s_0$, including its
path or surface marking at the two low stages.
For $k=n-1$, the same operation is the inverse
pairing tensor on the neutral simple corner; its
contraction is $1=\mu(p)$ by the top matrix
calculation. No representative choice at level
$k$ is used in either computation.

A background cylinder with these stationary product side
collars, followed by its reflected inverse, is homotopic
relative to its full boundary
to the product cylinder. The proved labeled
homotopy invariance therefore makes its map an
isometry of the universal pairings. It does not
erase the transport of either individual cylinder.
\end{proof}

\begin{prop}[Intrinsic dimension and weighted tubes]
\label{prop:relative-representative-independence}
Suppose primitive $k$-labels $p,p'$ are equivalent
by the allowed actual relative annular comparison,
with its complete markings retained. Then
\[
 \frac{\mu(p')}{\Tr(p')^2}
   =\frac{\mu(p)}{\Tr(p)^2}.
\]
After carrying the two tube presentations to the
same marked external interface by the specified
background cylinder, their weighted surgery terms
agree in the reconstructed universal state space:
\[
 \frac{\Tr(p')}{\mu(p')}\Theta_{p'}
   =\frac{\Tr(p)}{\mu(p)}\Theta_p.
\]
Thus they have equal evaluations in every compatible
external bordism. The equality uses local-null descent
and the already proved transport and gauge identifications
of the carried annular comparison; it does not identify
distinct relative shell classes or claim an equality
in the unreconstructed free diagram module.
\end{prop}
\begin{proof}
First let $q=n-k\ge2$. The protected annular
recut gives
\[
 \Theta_{p'}=r\Theta_p+R,
 \qquad r=\Tr(p')/\Tr(p)\ne0,
\]
with $R$ a sum of allowed local null terms and
all comparison backgrounds retained. If an annular
witness is given as a finite linear combination,
insert $p'$ on its two outer product sides. Since
$p'\mathfrak{B}_Ep'=\C p'$ and the total output is $p'$, at
least one actual summand has nonzero scalar output.
Rescale that summand. Thus one may choose a witness
with a specified actual background, without mixing
background cylinders in the following pairing.

Lift this finite recut into a time collar as follows.
At each local disk relation retain the current inner
cap and its entire side collar. Join each disk term
to that same cap by an actual relative labeled prism,
as in the proof of local-null descent. The prism exists
because the relation is in one resolved disk color.
The remaining exterior and its coupons are identical.
Hence this replacement is an equality of universal
bulk states. Compose these finitely many replacements.
Define $H$ from the retained nonnull $p$-tube term of
this recut. That term has the $p$-tube on its space
boundary and the original time boundary of the $p'$-tube.
Its actual intervening background is the specified
cylinder $H$ between the two time-boundary presentations;
a short product collar separates its boundary coupon
from $H$. The other finite branches vanish by the
already proved local-null descent; their individual
prism backgrounds need not coincide with $H$.

Apply the reflected same sequence on the dual side.
Its transport is contragredient to the reverse of $H$,
so these two transports preserve the pairing. In the
resulting common universal spaces local-null descent gives
\[
 u_{p'}=r u_p,\qquad v_{p'}=r v_p.
\]
Before identifying the spaces these equalities read
$u_{p'}=r H_*u_p$ and
$v_{p'}=r(H_*^{-1})^\vee v_p$.
These are bilinear reflected spaces, so the second
coefficient is $r$, not its complex conjugate.
Lemma~\ref{lem:marked-tube-norm} and the isometry
of the carried cylinder give
\[
 \mu(p')=\langle u_{p'},v_{p'}\rangle
        =r^2\langle u_p,v_p\rangle=r^2\mu(p).
\]
This proves the dimension ratio. Substituting it
in the recut identity, using local-null descent
and the carried cylinder in the universal spaces,
proves the weighted-tube identity in its stated sense.

At $q=1$, the relative annulus has two strip components.
Project their coefficients to the $p$ and $p'$ corners.
For a finite annular witness, at least one resulting
two-strip composite is a nonzero scalar multiple of $p'$;
retain its complete opposite sector markings. Rescale
its coefficients $x:p\to p'$ and $y:p'\to p$ so that
$xy=p'$. The other composite belongs to the neutral
primitive corner, so $yx=c p$. Associativity gives
$x(yx)=(xy)x=x$, and $x\ne0$ implies $c=1$.
Thus $x,y$ are inverse morphisms with their actual
comparison strips retained. Cyclicity of the spherical
trace gives $\Tr(p')=\Tr(p)$, while both dimensions
are $1$. Inserting $xy$ on the tube and moving its
two strip coupons around the normal circle gives
the other tube using $yx=p$. This proves the top
weighted-tube assertion with its carried background.
\end{proof}

\begin{coro}[Independence within a representative convention]
\label{cor:representative-system-independence}
Changing actual representatives within the same
allowed relative annular classes, with their marked
comparisons carried consistently, leaves the typed
weighted surgery relations and the reconstructed
evaluation unchanged. The ordinary dimension
recursion is compatible with these changes.
\end{coro}
\begin{proof}
Work downwards from the top level. For a higher
representative $\gamma$, the scalar
$\Tr(\gamma)^2/\mu(\gamma)$ is invariant by
Proposition~\ref{prop:relative-representative-independence}.
Thus replacing higher representatives leaves each
term of the next fixed incidence sum unchanged.
For a changed label at that next level, the same
proposition gives exactly the square trace ratio
required by its weighted tube. Continue downwards,
retaining the actual reference caps and the induced
transport of the path and surface torsors.

The original reconstructed evaluation consequently
satisfies each new weighted surgery relation: in every
external test its summands agree after local-null
descent and the carried background-cylinder and gauge
identifications. This assertion is in the universal
pairings, not a stronger formal disk-relation quotient.
The terminal sphere functional is unchanged. Evaluate
any controlled finite algorithm using the new
representatives. At each step the original evaluation
satisfies its prescribed relation, so backward
induction from the terminal spheres gives that same
evaluation. Hence the evaluations, and therefore all
universal pairings, agree. This is the finite-algorithm
uniqueness argument applied to the transported rules.
\end{proof}

This is the marked counterpart of the tube-pairing
and intrinsic-dimension argument in
\cite[Theorems 6.30--6.32, pp.40--41]{Liu24}.

\section{Examples}\label{sec:examples}

In the graphical calculus of a spherical fusion category, a colored
graph in a disk with outgoing labels $U_1,\ldots,U_r$
gives a vector in $\Hom(\mathbf1,U_1\otimes\cdots\otimes U_r)$
\cite[Theorem~2.3]{Kir11}. Sphericality allows the point at
infinity to move across a strand \cite{BW99}. For a group
background, the string-net construction of DeLazzer Meunier,
Schweigert and Traube uses graded labels on surfaces with
$G$-bundles \cite{MST23}. In the crossed-module calculus of
S\"ozer and Virelizier \cite[Section~5]{SV23}, the vector itself
has an $H$-degree. Moving the cut past a strand changes the
coordinate for this degree by the $G$-action.

We use these disk spaces to construct a $\chi$-equivariant
$S^2$-algebra and recover the category from its rectangles.
We then prove the three-dimensional construction, allowing several
irreducible $0$-morphisms. The comparison with the state sum of
\cite{SV23} follows the disk pairings through gluing and the
cylinder projection in Section~\ref{sec:programme}.

\subsection{\texorpdfstring{$\chi$-graded spherical categories}{chi-graded spherical categories}}\label{sec:graphicalbridge}

There is a positive local realization with an explicit operation category. Let $\mathcal C$ satisfy Definition~\ref{def:hss}, with the pivotal degree conventions of Proposition~\ref{prop:trace}. Assume that the set $I_g$ of neutral-simple representatives of each degree $g\in G$ is finite and nonempty. These hypotheses hold for a spherical $\chi$-fusion category in the convention of \cite[Sections 3--4]{SV23}. Choose
\[
 \Omega_g=\bigoplus_{i\in I_g}i
\]
with neutral summand maps. An oriented string labeled $g$ will mean $\Omega_g$; its reverse means $\Omega_g^*$. We retain the oriented label as data and do not impose an unchosen identification $\Omega_g^*=\Omega_{g^{-1}}$.

\begin{defi}[Graphical colors and operations]\label{def:graphical}
A nonempty \textbf{graphical color} has the following data:
\begin{itemize}
\item a finite nonempty cyclic signed word $(g_i,\epsilon_i)$, with $\epsilon_i\in\{+1,-1\}$;
\item an extension coordinate $h_s\in H$ at each cut $s$.
\end{itemize}
These data satisfy the following properties:
\begin{itemize}
\item the cap boundary is the word product;
\item moving the cut transports the extension coordinate by the inverse of the crossed letter.
\end{itemize}
Explicitly, these equations are
\[
 \partial h_s=\prod_i g_i^{\epsilon_i},\qquad
 h_{s'}=(g_1^{\epsilon_1})^{-1}\act h_s
\]
when $s'$ is obtained by moving the first letter past the cut. An empty word instead has a specified charge $a\in \Pi_2$. These are fixed relative filling coordinates, not sums over possible caps.

A graphical operation has the following data:
\begin{itemize}
\item a parameterized oriented disk with finitely many collared input disks removed, with a stratification $\mathcal T$;
\item the elements $e\in\mathcal T^{(1)}$ are properly embedded oriented arcs and circles, each labeled by $g_e\in G$;
\item identifications of the input and output boundaries with graphical colors.
\end{itemize}
These data satisfy the following properties:
\begin{itemize}
\item there are no other interior vertices, and boundary identifications match the full signed words;
\item regarding strings as $1$-arrows in the strict $2$-group and input caps as their specified $2$-arrows, the planar pasting has the prescribed output extension coordinate.
\end{itemize}
Operations are identified by graphical isotopy and parameterized stratified PL isomorphisms preserving these data. Composition is insertion into an input disk.
\end{defi}

The orientation of an input circle is the boundary orientation of the disk to be inserted. Thus it is opposite to its boundary orientation in the punctured disk. The stated local model is exactly a finite stratified PL model whose interior defects $e\in\mathcal T^{(1)}$ are embedded one-manifolds and which has no interior zero-strata: its compact components are arcs and circles. We do not assert a presentation theorem for every stratification allowed in a broader definition. In particular, a homotopy of background maps does not delete a circle, as Example~\ref{eg:wallcircle} demonstrates.

At a cut $s$, put $U_i=\Omega_{g_i}^{\epsilon_i}$ and define
\begin{equation}\label{eq:graphspace}
 V_s=\Hom^{h_s}_{\mathcal C}
       (\mathbf1,U_1\otimes\cdots\otimes U_r).
\end{equation}
Negative powers mean duals. For the empty word set
\begin{equation}\label{eq:emptygraphspace}
 V_{\emptyset,a}=\Hom^a_{\mathcal C}(\mathbf1,\mathbf1).
\end{equation}
The latter definition retains a charge which an empty cyclic set alone would forget.

\begin{lem}[Parameterized PL isomorphisms in dimension two]
\label{lem:n2-parameterized-isomorphisms}
The graphical evaluation respects the parameterized,
orientation-preserving stratified PL isomorphisms in
Definition~\ref{def:operad}. Here the isotopy comparison
transports the parametrizations of the input disks;
it does not require those disks to remain pointwise
fixed throughout the isotopy.
\end{lem}
\begin{proof}
Use the output parametrizations to identify the two
ambient disks. Let $f$ be the given isomorphism of
the punctured disks. Fill every input hole by its
parameterized disk and extend $f$ there by the
corresponding parameterized identification. Product
collars make these extensions agree on the seams.
The result is an orientation-preserving PL
self-homeomorphism $\widehat f$ of the disk,
fixing its parameterized outer boundary.

The PL Alexander isotopy joins the identity to
$\widehat f$ relative to that outer boundary.
For example, on a star-shaped polyhedral disk
the shrinking-cone formula applies $t\widehat f(x/t)$
on the scaled disk and the identity outside it.
On the finite cones over a linear subdivision of
$\widehat f$, this formula is jointly PL.
At each time transport the input disks, their
collars and parametrizations, and every defect $e\in\mathcal T^{(1)}$,
coupon, chosen incident chamber and its local neighborhood and extension marking by this
isotopy. Its terminal data are exactly those
specified by $f$. This is a graphical isotopy
with moving, parameterized input carriers.

Its local graphical changes are cup/cap snake
moves, coupon composition and tensor naturality,
and pivotal rotations. The pivotal graphical operation
maps respect these changes. In particular a full
turn transports the marked input and its vector
using the pivotal cyclic identification, including
its prescribed extension coordinate. Thus the two
parameterized PL presentations have the same
operation map. If the isomorphism permutes numbered
inputs, include the stipulated permutation of the
tensor factors in this statement.

An isomorphism may represent a nontrivial mapping
class when every input boundary is required to
remain pointwise fixed. The above argument makes
no such assertion: the filled disks and their
parametrizations move with the ambient isotopy.
It therefore imposes no unproved fixed-hole
mapping-class relation on the graphical input.
\end{proof}

\begin{thm}[Graphical realization and recovery]\label{thm:graphicalbridge}
The spaces \eqref{eq:graphspace} have coherent cyclic identifications. Together with \eqref{eq:emptygraphspace}, they represent the graphical operation category of Definition~\ref{def:graphical}. They have perfect reflected pairings and a well-defined scalar evaluation on decorated spheres with trivial total background class. Their rectangular category, followed by additive neutral Karoubi completion, is equivalent to $\mathcal C$ as a pivotal $\chi$-graded category. Every color space is finite-dimensional, and every neutral rectangle endomorphism algebra is finite-dimensional and semisimple.
\end{thm}

\begin{proof}
\emph{Cyclic identifications.} For $f:\mathbf1\to U\otimes V$, moving $U$ to the end is the map
\[
 R(f)=(\operatorname{ev}_U\otimes\id_{V\otimes U})
       (\id_{U^*}\otimes f\otimes\id_U)
       \widetilde{\operatorname{coev}}_U,
\]
where $\widetilde{\operatorname{coev}}_U:\mathbf1\to U^*\otimes U$ is right coevaluation. Neutral associators are suppressed. If $f$ has degree $h$, the tensor rule gives degree $|U|^{-1}\act h$ for $R(f)$, as required. Bending in the opposite direction gives the inverse by the snake identities. Successive rotations agree by those identities and naturality of the pivotal structure; a complete turn acts as the identity. Its degree also returns to $h$, since
\[
 (\partial h)^{-1}\act h=h.
\]
Thus one may choose a cut or use the module of compatible families over all cuts. This is the cyclic identification in \cite[Section 5.1, equations (16)--(18), pp.~28--29]{SV23}, with its degree calculation made explicit.

\emph{Reflected pairings.} At a cut, reflection reverses and dualizes the word $W$ and replaces $h$ by $h^{-1}$. Currying identifies its space with $\Hom^{h^{-1}}(W,\mathbf1)$. The pairing is
\begin{equation}\label{eq:graphpairing}
 \Hom^h(\mathbf1,W)\times\Hom^{h^{-1}}(W,\mathbf1)
 \longrightarrow\C,\qquad (u,v)\longmapsto vu.
\end{equation}
The composite is neutral. Choose a degree-$h$ isomorphism $t:\mathbf1\to S_h$ with $S_h$ neutral simple, using Definition~\ref{def:hss}. The assignments $u\mapsto ut^{-1}$ and $v\mapsto tv$ identify the two spaces with $\Hom^1(S_h,W)$ and $\Hom^1(W,S_h)$. Neutral semisimplicity makes their composition pairing perfect: it is the pairing of the multiplicity space of $S_h$ with its dual. These spaces are finite-dimensional. Rotating a common cut bends both halves of the contraction, so the same snake and pivotal identities preserve the pairing. The empty-word case is included in this argument.

\emph{Operations and the sphere functional.} Replace strings by the objects $\Omega_g$ and input vectors by their homogeneous coupons. Cups, caps, tensor product, and composition give a multilinear map. Proposition~\ref{prop:degreecheck} shows that forgetting the vectors and retaining degrees gives exactly the strict-$2$-group pasting in Definition~\ref{def:graphical}. The output therefore lies in its prescribed extension sector. The local changes of a drawing are the snake identities, associativity, composition and tensor naturality, and pivotal coupon rotations. These equations prove graphical isotopy invariance. Substitution into an input hole is substitution of the resulting composite into its coupon, proving the operad composition law. The straight annulus acts as the identity. Product collars concatenate strings without creating bare points.

For a decorated sphere of total degree $1$, remove a point off the graph and evaluate the planar diagram. Its value lies in $\End^1(\mathbf1)=\C$. Moving the point within a complementary region changes nothing. Crossing a string replaces a right trace closure by a left trace closure of the remaining diagram. The degree calculation for this closure forces degree $1$ for the endomorphism being closed, so the two closures agree by sphericality of $\mathcal C^1$. A path between two choices of point can avoid coupons and cross strings one at a time. This proves independence of the point, including disconnected diagrams by retaining all remaining components in the endomorphism being closed. It is the neutral-trace argument of \cite[Section 5.8, pp.~39--40]{SV23}.

A closed $2$-group diagram has its degree in $\Pi_2=\pi_2(B\chi)$; degree $1$ is precisely the null-background condition. The scalar evaluation is multilinear, respects substitution, and gives \eqref{eq:graphpairing} on two reflected disks. It therefore has the claimed sphere-algebra properties on this operation category.

\emph{Rectangular recovery.} Let a word $U$ denote its object $X_U$ in $\mathcal C$. Take words as the objects of a category $\mathcal P$. A degree-$h$ morphism $U\to V$ is the color space with word $X_V\otimes X_U^*$ and cap $h$; it is zero unless $\partial h=|X_V||X_U|^{-1}$. The right-curried map
\[
 f\longmapsto(f\otimes\id_{X_U^*})\operatorname{coev}_{X_U}
\]
identifies $\Hom^h_{\mathcal C}(X_U,X_V)$ with this space, in the same degree. Its inverse closes the $X_U^*$ string against $X_U$. The snake identities show that stacking rectangles becomes composition, juxtaposition becomes tensor product, and straight strings become identities. We obtain a fully faithful pivotal $\chi$-graded monoidal functor $\mathcal P\to\mathcal C$.

Add finite direct sums and split neutral idempotents, as in Proposition~\ref{prop:karoubi}. For neutral $p,q$, the degree-$h$ corner is
\[
 q\Hom^h_{\mathcal C}(X_U,X_V)p,
\]
so full faithfulness persists in every degree. Neutral semisimplicity supplies the images of these idempotents. Every neutral simple $i$ of degree $g$ is the image of its summand projector in $\Omega_g$, and every object is a finite neutral sum of such simples. Hence the extended functor is essentially surjective. Tensor products and duals of neutral idempotents are neutral, proving the asserted pivotal graded equivalence. Finally finite neutral decompositions give finite-dimensional homogeneous Hom spaces; neutral rectangle endomorphism algebras are finite products of matrix algebras.
\end{proof}

\begin{eg}[A graphical algebra with nontrivial kernel sectors]\label{eg:graphicalA}
Let $\Pi_2$ be a nontrivial finite abelian group and take $\chi=(\Pi_2\to1)$. Use the additive linearization of its one-object strict $2$-group. Its neutral category has one simple object $\mathbf1$, and
\[
 \Omega_1=\mathbf1,\qquad
 \Hom^a(\mathbf1,\mathbf1)=\C e_a,\qquad e_ae_b=e_{ab}.
\]
Every fixed-cap graphical color has a one-dimensional space. An admissible operation multiplies the coefficients of its input basis vectors, with charges composed according to its oriented diagram. Reflected vectors $e_a,e_{a^{-1}}$ pair to $1$, and a basis-decorated null sphere evaluates to $1$. The recovered category retains the algebra $\C[\Pi_2]$ and its $H$-grading. Thus the local construction contains genuine nontrivial $\pi_2$ sectors with explicit filling grades.
\end{eg}

Theorem~\ref{thm:graphicalbridge} gives the local realization and neutral completion. Corollary~\ref{cor:n2-derived-tqft} supplies the finite-coset surgery normalizations, and Theorem~\ref{thm:sv-hqft-comparison} compares the reconstructed theory with the S\"ozer--Virelizier HQFT.

The two-strip annular quotient is compared with homogeneous orbits in
Appendix~\ref{app:orbit-comparisons}. The graphical surgery construction
below retains its separately specified neutral representative convention.

\subsection{\texorpdfstring{Reconstruction from a $\chi$-equivariant $S^2$-algebra}{Reconstruction from a chi-equivariant S2-algebra}}
\label{subsec:intrinsic-two-recovery}

The object $X_{g_e}$ assigned to a defect $e\in\mathcal T^{(1)}$ with label $g_e\in G$ need not be the sum of
all simple objects in its degree. The following recovery
keeps the original generating objects and all filling coordinates.
Its ordinary planar analogue is \cite[Theorem 2.4, p.~8]{HPT16};
the oriented, marked crossed-module construction is proved here.
No homogeneous shift property is assumed in its construction.

\begin{lem}[The declared two-dimensional operation category]
\label{lem:two-wall-graphical}
For $n=2$, the resolved operations of
Definition~\ref{def:operad} are the marked oriented
graphical operations, with all original labels $g_e\in G$,
chosen incident chambers and their local neighborhoods and relative extension classes retained.
For such a tangle $\mathcal T$, the defects $e\in\mathcal T^{(1)}$ outside input disks are embedded arcs
and circles; their degree condition is the planar
crossed-module pasting condition. No extra unlabeled
point or independently assigned regional surface
charge is introduced by this identification.
\end{lem}
\begin{proof}
The physical strata form a finite PL stratification.
An interior endpoint, crossing or branch of a
defect $e\in\mathcal T^{(1)}$ would be a zero-dimensional
physical stratum. Such a stratum is forbidden outside
the input holes by the operation convention. Hence
the closed union of its one-dimensional strata is a
properly embedded one-manifold in the punctured disk.
Its finitely many compact components are circles and
arcs ending on the input or output boundaries.
Product collars give the specified endpoint neighborhoods.
Artificial vertices in a triangulation are not
physical strata and are suppressed. Orientations
and $G$ labels are retained on every component.

A boundary circle is a cyclic signed word of these
crossings with its marked chamber cut. Its relative
extension coordinate is an $H$ element whose boundary is
the word product; changing the cut acts by the
specified inverse-prefix whisker. An empty boundary
word still retains its $\Pi_2$-charge. These are exactly
the graphical color data.

The realization of the labels $g_e\in G$ on the defects $e\in\mathcal T^{(1)}$ is the
one specified by the input convention. There are no
interior codimension-two labels outside the holes;
the two-arrows are therefore the input cap labels
and the identity two-arrows of the remaining stratified labeled
diagram. Composing this actual diagram gives the
output cap. Choosing a rectangular decomposition
computes it by vertical and horizontal crossed-module
pasting. Changing that decomposition uses associativity,
interchange and the Peiffer identities. Thus the
condition that the input caps glue to the output
class is precisely the graphical degree condition.
An additional surface charge in a complementary
region, not represented by these labels $g_e\in G$ or an
input cap, would not be a realization of the prescribed
stratified labeled presentation and is excluded by
Definition~\ref{def:operad}.

The identification retains each circle and every
defect $e\in\mathcal T^{(1)}$. Gluing concatenates their
collars on both sides, and the declared PL and
isotopy identifications agree. This proves the
identification of operation categories, not a
homotopy quotient deleting closed defects $e\in\mathcal T^{(1)}$.
\end{proof}

\begin{thm}[Intrinsic rectangular recovery]
\label{thm:intrinsic-two-recovery}
Let $\mathcal V=(V,Z)$ be a $\chi$-equivariant $S^2$-algebra on the
declared graphical operation category. Form a category $\mathcal P_V$
whose objects are finite signed words of the original
letters $g_e^{\epsilon_e}$, with $g_e\in G$. Write $X_U$ for the object of word $U$,
and define
\[
 \Hom^h_{\mathcal P_V}(X_U,X_W)
   =V_{(WU^*,h)},\qquad
 \partial h=|W||U|^{-1},
\]
with zero space when the degree equation fails.
Then $\mathcal P_V$ is a pivotal $\chi$-graded
category. Its additive neutral Karoubi completion
$\mathcal C_V$ has the same grading and duality.
For every original color there is a natural identification
\[
 V_{(U,h)}\cong
 \Hom^h_{\mathcal C_V}(\mathbf1,X_U),
 \qquad
 V_{\emptyset,a}\cong
 \Hom^a_{\mathcal C_V}(\mathbf1,\mathbf1).
\]
These identifications preserve every original disk
operation and reflected pairing. The generating
object $X_g$ is the original one-letter object; it is
not required to equal $\bigoplus_{i\in I_g}i$.

If all neutral rectangle algebras are finite-dimensional
and semisimple and all resolved spaces are finite-dimensional,
then $\mathcal C_V^1$ is semisimple, all homogeneous
Hom spaces are finite-dimensional, and its geometric
trace pairings are perfect. Every neutral simple is
represented by a neutral primitive projector on a
single original word object.
\end{thm}
\begin{proof}
Stacking rectangles defines composition, and juxtaposition
defines tensor product. The bare string rectangles are
identities. Their associativity and interchange are
equalities of the same disk operations. Word concatenation
is strictly associative, or may be equipped with the
neutral associators induced by the retained charts.
The actual degree diagrams give vertical multiplication
and the horizontal crossed-module rule. In particular
structural maps have neutral degree.

Reverse a word and dualize its letters to define its
dual. The bare cup and cap diagrams provide evaluation
and coevaluation. Their composites are straight strings
by relative PL isotopy, proving the snake equations.
The full-turn isotopy gives the pivotal coherence.
This establishes the pivotal graded category without
adding any relation to $V$.

For arbitrary words $U,W$, bending the $U$ strings
around the right side of a rectangle is the map
\[
 f\longmapsto(f\otimes\id_{X_U^*})
                         \operatorname{coev}_{X_U}.
\]
Closing those strings is its inverse by the same snake
isotopy. Both operations have neutral structural degree,
so they preserve the specified $h$ coordinate. With
$U$ empty the Hom space is the original color space
itself. Moving the boundary cut is the same pivotal
rotation and has the prescribed inverse-letter action
on the extension coordinate. This includes the charged
empty word, which is never discarded.

To compare operations, put any of the finite arc and
circle diagrams into rectangular position, with distinct
heights for its finitely many bends and input carriers.
Cut between those heights. Its pieces are straight
strings, cups, caps, juxtaposed rectangles and the
input vectors viewed as coupons by the preceding
currying. Their values in $\mathcal P_V$ are their
original operation maps by construction. Composition
of the pieces is the original disk operation, so the
graphical evaluation agrees with $V$. No choice of
the rectangular position affects this conclusion,
since both expressions evaluate that same operation.
The sphere pairing is obtained by the corresponding
cap closure and is therefore preserved as well.

Neutral completion has corner spaces
$q\Hom^h(X_U,X_W)p$, as in
Proposition~\ref{prop:karoubi}; thus it changes none
of the original Hom spaces and preserves these
identifications. Reflection makes its boundary
projectors adjoint for the sphere pairing. Hence
opposite corners have perfect pairings. Finite
semisimplicity decomposes each word identity into
finitely many neutral primitive projectors. A nonzero
neutral map between two resulting simple objects
has an opposite map with nonzero trace pairing.
Their two composites are scalars; associativity
makes the scalars equal and nonzero, so the objects
are isomorphic. Thus distinct simple classes have
zero neutral Hom and the neutral category is
semisimple.

Finally let a simple object be a summand of
$W=\bigoplus_jX_{U_j}$. Write its identity as the
sum of the composites through the word summands.
Its neutral endomorphism algebra is $\C$, so at
least one such composite is a nonzero scalar identity.
Rescaling gives a retraction through that one word.
The reverse composite is a neutral primitive
idempotent on $X_{U_j}$ with image isomorphic to the
original simple. All maps used are homogeneous
neutral maps, proving the final assertion.
\end{proof}

\begin{prop}[The connected sphere normalization]
\label{prop:connected-two-normalization}
Suppose additionally $V_{\emptyset,1}=\C\mathbf1$,
and put $\kappa=Z(S^2_{\mathrm{empty}})$. Then
$\kappa\ne0$. The neutral subcategory of
$\mathcal C_V$ is spherical, and the original sphere
functional is $\kappa$ times its scalar graphical
evaluation. In particular, if $d(X)$ denotes its
pivotal dimension, the geometric trace is
$\Tr_V(X)=\kappa d(X)$.
\end{prop}
\begin{proof}
The pairing of the neutral empty color is multiplication
followed by the functional taking $\mathbf1$ to
$\kappa$. Nondegeneracy makes $\kappa$ nonzero.
Cut a null-background sphere off a small empty disk.
The remaining graphical operation evaluates to an
element of $\End^1(\mathbf1)=\C\mathbf1$.
Gluing the empty disk applies exactly the preceding
functional. Hence $Z$ is $\kappa$ times the scalar
graphical value. The two trace closures of a neutral
endomorphism give the same oriented decorated sphere.
After dividing by $\kappa$ this is sphericality of
the neutral pivotal trace. Primitive dimensions are
nonzero because their geometric traces are nonzero.
\end{proof}

\begin{lem}[When a finite seam kernel produces a shift object]
\label{lem:finite-kernel-shift}
Let $Y$ be homogeneous in an additive $\chi$-graded
category and fix $h\in H$. Suppose finitely many
objects $Z_i$ of degree $\partial(h)|Y|$ and maps
\[
 u_i:Y\longrightarrow Z_i\quad(\deg u_i=h),
 \qquad
 v_i:Z_i\longrightarrow Y\quad(\deg v_i=h^{-1})
\]
satisfy $\sum_i v_i u_i=\id_Y$. Then neutral
Karoubi completion contains an object $Z$ and an
actual degree-$h$ isomorphism $Y\to Z$. If $Y$
is neutral simple, so is $Z$. Conversely a
degree-$h$ isomorphism supplies such a kernel.
\end{lem}
\begin{proof}
Set $W=\bigoplus_iZ_i$, $u=(u_i)_i$ and
$v=(v_i)_i$, so $vu=\id_Y$. The matrix
$p=uv\in\End^1(W)$ is an idempotent. The maps
$u:Y\to(W,p)$ and $v:(W,p)\to Y$ are inverse
homogeneous maps. Conjugation identifies their
neutral endomorphism algebras, proving simplicity
when applicable. The converse uses the isomorphism
and its inverse as a one-term kernel.
\end{proof}

In the intrinsically recovered category the entries
of this kernel are vectors in actual resolved color
spaces. Thus they are legal coupons, and their inverse
identities hold in the original sphere algebra.
For a simple object the preceding single-word argument
also realizes the new object on an original word
carrier. An abstract isomorphism between fixed-total
sector spaces, or a background prism alone, does not
provide the factorization in
Lemma~\ref{lem:finite-kernel-shift}. In particular,
neutral Karoubi completion cannot create nonzero
homogeneous spaces that were all zero. One must prove
the required kernel factorization, explicitly supply
it as structural fullness, or derive it from the
endpoint mass condition.

\subsection{The kernel coset in Move 2}
\label{subsec:raw-coset-seam}

There is a precise graphical realization of a full kernel
sum at the top interface. Its compensation changes an
internal seam object. Keeping that seam implicit can give
an incorrect fixed-degree formula.

\begin{prop}[Compensated raw-coset top tensor]
\label{prop:raw-coset-top}
Let $\mathcal C$ be a pivotal $\chi$-graded category with
the homogeneous shift property of Definition~\ref{def:hss}
and perfect finite-dimensional homogeneous trace pairings.
Suppose $\Pi_2=\ker\partial$ is finite, of order $m$.
Fix homogeneous objects $Y,X$ and an admissible degree $s$,
and put
\[
 V_s=\Hom^s(Y,X),\qquad
 V_s^\vee=\Hom^{s^{-1}}(X,Y).
\]
For each $h\in s\Pi_2$, set $r_h=h^{-1}s\in \Pi_2$ and choose
an actual degree-$r_h$ isomorphism
\[
 v_h:Y\longrightarrow Z_h.
\]
Set $V_h=\Hom^h(Z_h,X)$ and
$V_h^\vee=\Hom^{h^{-1}}(X,Z_h)$. Define
\[
 T_h(u)=uv_h,\qquad U_h(w)=v_h^{-1}w.
\]
Then $T_h:V_h\to V_s$ and
$U_h:V_h^\vee\to V_s^\vee$ are isomorphisms preserving
the reflected trace pairings. If $\Omega_h$ and $\Omega_s$
are the corresponding canonical inverse-pairing tensors,
then
\begin{equation}\label{eq:raw-coset-top}
 \Omega_s=\frac1m\sum_{h\in s\Pi_2}
                  (T_h\otimes U_h)\Omega_h.
\end{equation}
Each summand admits an actual graphical top-cut realization
in a three-dimensional product bulk with the original
external interface and total core class $s$ fixed.
\end{prop}
\begin{proof}
The shift property gives $v_h$ for a neutral simple $Y$;
for a finite neutral sum, take the direct sum of its
degree-$r_h$ shifts. Since $r_h\in \Pi_2$, $Y$ and $Z_h$
have the same $G$-degree. The two composite degrees are
\[
 \deg(uv_h)=hr_h=s,
 \qquad \deg(v_h^{-1}w)=r_h^{-1}h^{-1}=s^{-1}.
\]
Their inverse maps are composition with $v_h^{-1}$ and
$v_h$, respectively. Moreover
\[
 \operatorname{tr}_X\bigl(T_h(u)U_h(w)\bigr)
 =\operatorname{tr}_X(uv_hv_h^{-1}w)
 =\operatorname{tr}_X(uw).
\]
Thus transported dual bases are dual bases. Basis
independence of the inverse-pairing tensor gives
$(T_h\otimes U_h)\Omega_h=\Omega_s$ for every $h$.
Averaging the $m$ equal tensors proves the equation.
No coherent multiplication rule among the separately
chosen $v_h$ is required for this local tensor identity.

For the geometric statement, use a parameterized disk
core $D^2$ with its boundary object data $Y,X$ and
background class $s$, in $D^2\times[-2,2]$ with
product side collar. The top cut removes
$D^2\times(-1,1)$. On one new disk, represent a basis
vector by the two consecutive coupons
\[
 Y\xrightarrow{\ v_h\ }Z_h
   \xrightarrow{\ u\ }X.
\]
The internal seam is $Z_h$, and the complete disk has
degree $s$. On the reflected disk use
\[
 X\xrightarrow{\ w\ }Z_h
   \xrightarrow{\ v_h^{-1}\ }Y,
\]
of degree $s^{-1}$. The seam and both coupons are part
of the actual graphical operation; no bare defect
point is introduced. Each complete cap has the same
resolved class as the corresponding original core.
Lemma~\ref{lem:actual-wall-prism} supplies a coherent
comparison in each remaining slab, fixed on its
outer disk and its side collar. Thus the original
external bulk data are unchanged. The sphere-algebra
operation on each inner disk is exactly composition
with $v_h$ or $v_h^{-1}$, namely $T_h$ or $U_h$.
Consequently the displayed tensor equality is an
equality of these actual top-cut interface tensors.
\end{proof}

\begin{figure}[htbp]
\centering
\begin{tikzpicture}[>=stealth,scale=1]
\draw[rounded corners] (-.8,-.7) rectangle (7.4,2.2);
\node at (3.3,1.85) {complete degree $s$};
\node (y) at (0,1) {$Y$};
\node (z) at (3.3,1) {$Z_h$};
\node (x) at (6.6,1) {$X$};
\draw[->] (y)--node[above] {$v_h$, degree $h^{-1}s$} (z);
\draw[->] (z)--node[above] {$u$, degree $h$} (x);
\node (xx) at (0,-.15) {$X$};
\node (zz) at (3.3,-.15) {$Z_h$};
\node (yy) at (6.6,-.15) {$Y$};
\draw[->] (xx)--node[above] {$w$, degree $h^{-1}$} (zz);
\draw[->] (zz)--node[above] {$v_h^{-1}$, degree $s^{-1}h$} (yy);
\end{tikzpicture}
\caption{A compensated top tensor. The visible label $h$ varies in $s\Pi_2$,
while the internal seam object and the two inverse coupons retain the
fixed outer colors. The upper composite has degree $s$ and the lower
composite has degree $s^{-1}$. Each transported inverse-pairing tensor
is therefore the same tensor; the full symmetric packet has weight
$1/|\Pi_2|$.}
\label{fig:compensated-seam}
\end{figure}
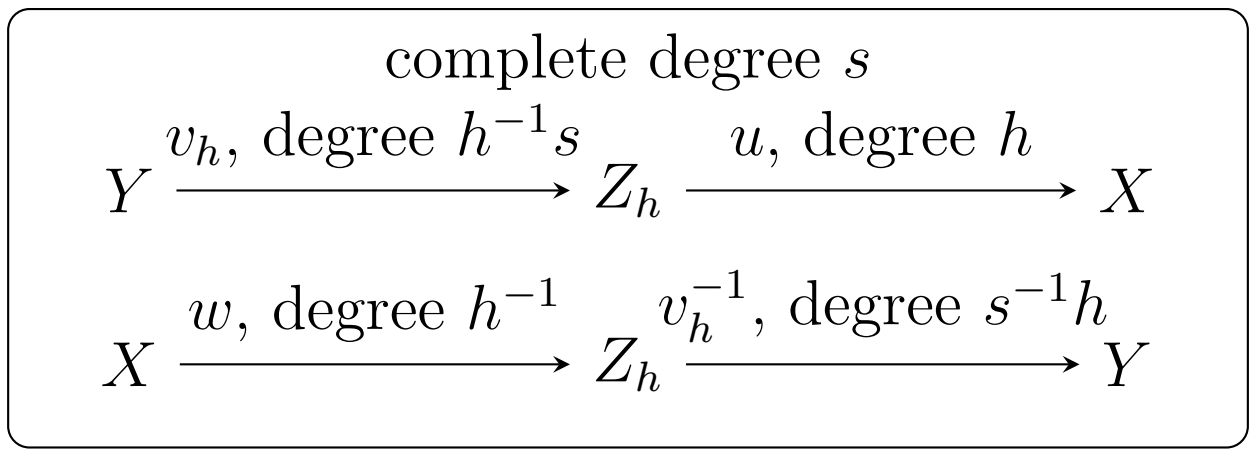

The direct sum $\bigoplus_{h\in s\Pi_2}V_h$ can be used
as an auxiliary space of tagged presentations. Its
different tags are not automatically orthogonal physical
states of the fixed interface: after applying $T_h$
they describe the same space $V_s$. Define
\[
 R((u_h)_h)=\sum_hT_h(u_h),\qquad
 S(x)=\frac1m\bigl(T_h^{-1}(x)\bigr)_h.
\]
Then $RS=\id_{V_s}$, and the dual of $S$ gives the
factor $m^{-1}$ on the reflected side. This is the
retraction interpretation of \eqref{eq:raw-coset-top}.
It is not an assertion that the unnormalized fold
of both factors preserves a coevaluation.

\begin{eg}[All homogeneous maps between graded vector spaces]
\label{eg:raw-seam-gradedvec}
Let $\chi=(\Pi_2\to1)$ with $\Pi_2$ finite, written additively,
and take finite-dimensional $\Pi_2$-graded vector spaces
with all homogeneous linear maps. Its neutral simples
are the one-dimensional objects $L_a$; a degree-$h$
map $L_b\to L_a$ exists exactly when $a-b=h$.

Fix outer object $L_a$ and total degree $s$. The required
inner object is $Y=L_{a-s}$. For every raw $h\in \Pi_2$,
take $Z_h=L_{a-h}$ and the canonical nonzero maps
\[
 v_h:L_{a-s}\to L_{a-h}\quad\text{of degree }s-h,
 \qquad
 u_h:L_{a-h}\to L_a\quad\text{of degree }h.
\]
Every $u_hv_h$ is the same canonical degree-$s$ map.
Together with its reverse, every completed term
contracts to $\id_{L_a}$. The normalized full sum is
therefore
\[
 \frac1{|\Pi_2|}\sum_{h\in \Pi_2}
       (u_hv_h)(v_h^{-1}u_h^{-1})=\id_{L_a}.
\]
All raw kernel labels occur, their complete backgrounds
remain fixed, and their different internal seam objects
are explicit.
\end{eg}

\subsection{The two lowest adjacent relations}
\label{subsec:n2-double-coset}

At $n=2$ one can also keep neutral representatives in
every raw $G$-degree. The resulting normalization differs
from the full-Hom orbit convention.

\begin{prop}[Uniform raw-degree comparison rule and the $(1,2)$ pair]
\label{prop:n2-double-coset}
Assume the graphical realization of
Theorem~\ref{thm:graphicalbridge}, homogeneous
semisimplicity, and perfect finite homogeneous trace
pairings. Suppose $\operatorname{Im}\partial$ and $\Pi_2$
are finite, and choose neutral-simple representatives
$I_g$ in each raw $G$-degree $g$. For an outer object
$X$ of degree $x$, choose, once for each $g\in x{\operatorname{Im}\partial}$,
\[
 s_g\in H,\qquad \partial(s_g)=xg^{-1}.
\]
Use this same comparison degree for every $Y\in I_g$;
the chosen physical comparison background and coupon
positions are independent of that neutral-simple label
and of every external test. Put
\[
 \mu(Y)=|{\operatorname{Im}\partial}|\qquad(Y\in I_g).
\]
Then the raw Move~$1$ sum, followed by the top tensor
in degree $s_g$, gives $\id_X$. Replacing that top
tensor by its compensated raw sum over $s_g\Pi_2$, with
weight $|\Pi_2|^{-1}$, gives the same identity. These are
actual standard collared $(1,2)$ identities with every
reflected test.
\end{prop}
\begin{proof}
For each fixed $g$, homogeneous completeness gives
\[
 \sum_{Y\in I_g}d(Y)\sum_i
       u_{Y,i}w_{Y,i}=\id_X,
\]
where $u_{Y,i}\in\Hom^{s_g}(Y,X)$ and
$w_{Y,i}\in\Hom^{s_g^{-1}}(X,Y)$ are trace-dual.
All other raw object degrees are excluded by the
degree rule. There are $|{\operatorname{Im}\partial}|$ values of $g$, so
\begin{equation}\label{eq:n2-double-coset}
 \frac1{|{\operatorname{Im}\partial}|}\sum_{g\in x{\operatorname{Im}\partial}}\sum_{Y\in I_g}
       d(Y)\sum_i u_{Y,i}w_{Y,i}=\id_X.
\end{equation}
This is exactly the Move~$1$ coefficient
$d(Y)/\mu(Y)$ followed by the fixed-degree top
inverse-pairing tensor. Proposition~\ref{prop:raw-coset-top}
replaces each such tensor by the actual compensated
average over $h\in s_g\Pi_2$, without changing it.
The combined raw coefficient is
$d(Y)/(|{\operatorname{Im}\partial}||\Pi_2|)$; when the groups are finite,
$|H|=|{\operatorname{Im}\partial}||\Pi_2|$.

The background of a neutral projector $Y$ in its
fixed graphical carrier is the same product cap for
all $Y\in I_g$. Thus the comparison of degree $s_g$
can be chosen once for this raw type and used with
every such projector. The actual slabs and their
compensating seams are those in
Proposition~\ref{prop:raw-coset-top}. The standard
opened pair composes the displayed maps, so
\eqref{eq:n2-double-coset} is an equality of its
output vector. Tensoring this identity with other
strands, composing it with coupons, and applying
currying leaves it an identity. These graphical
operations present every decorated input disk in
the model. Hence every external reflected test
gives the same value, with the original comparison rule fixed.
\end{proof}

The uniformity in $Y$ is essential. For
$\chi=(\mathbb Z/2\to1)$ and graded vector spaces,
take $s_{L_0}=0$, $s_{L_1}=1$. At $X=L_0$ both
homogeneous simple contributions are nonzero and
sum to $2\id_{L_0}$; at $X=L_1$ both are zero.
No common scalar normalization corrects both.
The proposition permits any choice of $s_g$ and
proves independence under changing it uniformly
for the whole component $I_g$. It does not permit
an unrelated comparison degree for every neutral
simple in that component.

\begin{prop}[The graphical $(0,1)$ identity]
\label{prop:n2-zero-one}
In the preceding graphical model suppose
$\End^1(\mathbf1)=\C$ and each $I_g$ is finite.
Set
\[
 D_g=\sum_{Y\in I_g}d(Y)^2.
\]
Homogeneous shifts identify these dimensions within
each ${\operatorname{Im}\partial}$-coset. Assume their common value $D_q$
is independent of the path sector $q\in \Pi_1$ and
is nonzero. Set $\mu(\mathbf1)=D_1$.
Then the standard $(0,1)$ pair preserves every
reflected test, with the same local comparison rule.
Together with Proposition~\ref{prop:n2-double-coset}
and the top snake identity, this proves all
standard completed local pairs for this graphical
two-dimensional input.
\end{prop}
\begin{proof}
The empty neutral disk algebra is
$\End^1(\mathbf1)=\C$, with its single primitive
$1$ and trace one. On this representative, the
$(0,1)$ contraction is
\[
 \frac1{D_1}\frac1{|{\operatorname{Im}\partial}|}
       \sum_{g\in x{\operatorname{Im}\partial}}\sum_{Y\in I_g}d(Y)^2
 =\frac{D_{[x]}}{D_1}=1.
\]
This is an open equality in the one-dimensional
neutral empty-boundary space, so it holds with
every reflected cap.

For an arbitrary graphical input and reflected
test in the actual local ball, the complete
boundary sphere has trivial total $\Pi_2$-class.
Keep the original two cut regions and their
comparison data fixed. In the bare endpoint
collar of the original second-cut window choose
a smaller angular disk, disjoint from the finite
graphical carriers. Its product cap has class
zero. The complementary disk $R$ has the same
resolved filling class: their difference sphere
is the actual null-total boundary sphere.
Consequently $R$ represents a scalar multiple
$c\,1$ in $\End^1(\mathbf1)$.

The relation $R-c\,1$ is supported away from the
original second-cut endpoint and, using the
retained first-support collar, away from the
first cut region. The actual labeled-prism lemma
realizes this relative disk relation without
altering either cut or its comparison. Every
term of the fixed completed pair therefore
carries the same disk-operation null relation;
its sphere evaluation under $Z$ is zero.
On the remaining representative $c\,1$
the displayed mass calculation gives $c\,1$.
No annular representative change is needed,
because the neutral algebra has only one
primitive. In particular, no second window or
three-cut comparison enters this argument.
The reduction may be made separately for each
test; the original local comparison rule is unchanged
for all tests. This proves the asserted
all-tests identity.
\end{proof}

For the linearized strict $2$-group category there
is one neutral simple in each raw $G$-degree,
all of dimension one. Thus $D_q=1$, $\mu_0=1$,
and $\mu_1=|{\operatorname{Im}\partial}|$. The compensated top average is
$|\Pi_2|^{-1}$. In particular this convention has
the constant closed value $1$ in the linearized
model, rather than the factor arising from
mistaking a full-Hom orbit coefficient for the
fixed bulk top tensor. The general graphical
local propositions do not by themselves assert
the global order or subdivision comparisons.

\begin{prop}[A fixed orbit representative cannot replace the seam]
\label{prop:fixed-orbit-interface-obstruction}
In Example~\ref{eg:raw-seam-gradedvec}, fix the inner
object to be $L_0$ and the total degree to be $s$.
If $a\ne s$, then
$\Hom^s(L_0,L_a)=0$. Every admissible compensated
diagram with exactly this fixed external disk color
therefore evaluates to zero. No scalar normalization
of their sum gives $\id_{L_a}$ after composition.
\end{prop}
\begin{proof}
The homogeneous Hom formula gives the zero space.
Every admissible resolved disk operation with this
output color takes its value in that space, regardless
of its internal seams. Hence every such value and
every finite linear combination of them are zero.
\end{proof}

For $\Pi_2=\mathbb Z/2$, $a=1$, $s=0$, this is already
a one-dimensional counterexample to combining the
single homogeneous-orbit representative $L_0$ with an
arbitrary fixed-degree top tensor. The complete
fixed-degree resolution uses neutral representatives;
the full-Hom orbit resolution uses a different
interface. Proposition~\ref{prop:raw-coset-top} is a
valid compensated realization of the former. It does
not identify it with the latter when their external
object data differ.

\begin{rmk}[Where the factor belongs]
Every transported summand in
\eqref{eq:raw-coset-top} is $\Omega_s$. Thus the
unweighted raw sum is $m\Omega_s$ whenever $V_s\ne0$.
The ordinary top Move~$2$ tensor is canonically
$\Omega_s$, so its expansion as these $m$ compensated
copies necessarily includes weights whose sum is one.
The translation-symmetric choice is $1/m$.
One may record this weight in a proposed (MI-2)
interface convention, but it is not a consequence of
an unweighted equality of sector masses. Renaming
a lower $\mu$ does not change the canonical top
inverse-pairing tensor and requires a separate check
of every other move normalization.
\end{rmk}

\begin{eg}[The constant resolved input]
Assign $V_c=\C$ to every admissible resolved color,
let every disk operation be multiplication, and let
$Z$ on a decorated null sphere be the product of
its coupon scalars. These prescriptions satisfy
substitution, gluing, and the perfect reflected pairing.
The zero extension to nonnull homogeneous spheres is
consistent because admissible substitutions preserve
the total background class.

Every neutral product algebra is $\C$, with primitive
trace one. In each actual typed admissible sector the
primitives have one relative annular class: a comparison
prism and its annular thickening act by the identity
on $\C$. Hence for $n\ge3$ all recursive masses are
one, and (SS), (CF), (MI-1), and (MI-2) hold in the
typed sector convention.

For $n=2$ and finite $\Pi_2$, the compensating annulus
of charge $s-h$ can carry the available unit vector
of that color. Its operation takes the visible
unit of degree $h$ to the complete unit of degree
$s$. The actual slab construction above applies,
and $|\Pi_2|^{-1}\sum_h1=1$ gives the fixed top tensor.
This is a nonempty model of the full compensated
kernel sum with its normalization written explicitly.
\end{eg}

\subsection{The three-dimensional construction}
\label{subsec:n2-derived-tqft}

The graphical endpoint gives a concrete class in which
both of the requested raw coset sums can be retained.
Its representative convention is the neutral one;
it is not the full-Hom orbit convention.

\begin{lem}[Closure of the uniform graphical class of comparison rules]
\label{lem:n2-policy-closure}
At every Move~$1$ node use all neutral representatives
$I_g$ in each raw degree $g\in x{\operatorname{Im}\partial}$. Choose the
comparison degree $s_g$ and its actual background
once for the whole family $Y\in I_g$, using the
same background caps and coupon carriers for these
neutral projectors. Require these choices to be
collar-natural functions of the complete local input,
independent of external tests. This class of comparison rules
is closed under the order exchanges, local star
hybrids, stellar preparations, and cylinder choices
used in Theorem~\ref{thm:derived-reconstruction}.
\end{lem}
\begin{proof}
A neutral projector changes the vector in a fixed
graphical carrier, not its background cap. Thus
each raw-$g$ family is one block of comparison rule choices.
An exchange of disjoint cuts transports that whole
block; a collar shortening transports its same
comparison and does not insert a surface charge.

In a star hybrid, replace all rules at a designated
simplex by the rules of the other comparison rule. This
replaces the entire raw-$g$ family for every local
input, rather than individual rules for selected
$Y$. The hybrid is therefore still uniform.
Policies on auxiliary stellar cells are chosen
in the same blocks. The two-sided assignments on
surviving interface cells retain their already
matched blocks. Locality and collar naturality
are preserved exactly as in the general comparison rule
comparison.

When a meridian or a radial comparison shell is
chosen for a Move~$1$ node, choose it once per
raw degree $g$ and use it for every $Y\in I_g$.
Their physical backgrounds and carriers are the
same, so a common product chart is available.
The resulting comparison degree remains $s_g$.
This applies both to the auxiliary higher cut
in the global-relation proof and to the product
shell used to split the identity cylinder.

In the latter construction, $Y^2=Y$ duplicates
only the idempotent coupon. Its coefficient
$d(Y)/|{\operatorname{Im}\partial}|$ occurs once and is assigned to one
half of the cylinder. At a top cut, the
compensated raw tensor is the canonical inverse
tensor. Its coefficient $1/|\Pi_2|$ also occurs
once, with the same raw index on the two halves;
the two halves are not independently summed.
Hence all choices remain within the stated
class of comparison rules and retain the required weights.
\end{proof}

\begin{coro}[Graphical crossed-module Alterfold TQFT]
\label{cor:n2-derived-tqft}
Let $\chi=(\partial:H\to G)$ have finite kernel
$\Pi_2$ and finite image ${\operatorname{Im}\partial}$. Let $\mathcal C$ be a
spherical $\chi$-graded category satisfying
homogeneous semisimplicity, finite-dimensional
homogeneous Hom pairings, and
$\End^1(\mathbf1)=\C$. Suppose each raw component
has a finite neutral-simple representative set
$I_g$, with nonzero simple dimensions, and
\begin{equation}\label{eq:n2-sector-dimension}
 \sum_{Y\in I_g}d(Y)^2=D\ne0
\end{equation}
for every $g\in G$. In particular every raw
component is nonempty, so all $\Pi_1$-background
sectors are covered. Use its
graphical $\chi$-equivariant $S^2$-algebra and the
normalizations
\[
 \mu_0=D,\qquad \mu_1(Y)=|{\operatorname{Im}\partial}|.
\]
Use neutral representatives in the raw Move~$1$
coset, the uniform class of comparison rules of
Lemma~\ref{lem:n2-policy-closure}, and the
canonical top Move~$2$ tensor. Equivalently,
expand the latter as the compensated raw
$s_g\Pi_2$ sum of
Proposition~\ref{prop:raw-coset-top}, with
coefficient $1/|\Pi_2|$ and its explicit seam objects.

These data define a finite-dimensional symmetric
monoidal $\chi$-equivariant Alterfold TQFT in
the graphical boundary category and the
collared PL bulk category of
Theorem~\ref{thm:derived-reconstruction}.
Its evaluation is independent of full transverse
triangulations and of comparison rules in this uniform
class, and is invariant under both relative
gauge levels. It satisfies the stipulated raw
coset surgery relations with their stated
normalizations.
\end{coro}
\begin{proof}
The graphical sphere algebra has the required
operations, neutral semisimple product algebras,
perfect reflected pairings, and normalized ball
evaluation. Every first-move sum has at most
$|{\operatorname{Im}\partial}|$ raw components, each with finitely many
neutral representatives. Every compensated top
sum has $|\Pi_2|$ sectors and finite-dimensional
Hom spaces. Its zero-label set is the single
primitive of $\End^1(\mathbf1)=\C$.
Thus all typed sums are finite.

Proposition~\ref{prop:n2-double-coset} proves
the actual $(1,2)$ operator identity, including
the compensated top expansion. Condition
\eqref{eq:n2-sector-dimension} and
Proposition~\ref{prop:n2-zero-one} prove the
$(0,1)$ identity with every reflected test.
The $(2,3)$ identity is the canonical pairing
contraction. All original local comparison rules are
fixed before the tests are attached.

Lemma~\ref{lem:n2-policy-closure} verifies
that the global comparison and cylinder
constructions use only comparison rules for which
these local identities were proved. Apply
Theorem~\ref{thm:derived-reconstruction} to
this class of comparison rules. It supplies triangulation
and comparison rule independence, restarting, global
relations, gauge invariance, finite cylinder
generation, and monoidal reconstruction.
\end{proof}

The restriction to uniform comparison rules is substantive:
the degree choices may be changed independently
between raw components, but not independently
between neutral simples inside one component.
For a spherical $\chi$-fusion input,
Theorem~\ref{thm:sv-hqft-comparison} identifies the
boundary spaces and bordism maps with those of
the S\"ozer--Virelizier HQFT.

\subsection{\texorpdfstring{Several irreducible $0$-morphisms}{Several irreducible 0-morphisms}}
\label{subsec:intrinsic-s2-multivacuum}

The two-dimensional theorem can be formulated directly for a
sphere algebra with several primitive vacuum labels. The relevant
trace is the scalar geometric trace supplied by the sphere
functional; no equality of the two unit-valued traces of an
arbitrary multifusion category is assumed.

\begin{prop}[Rectangular reconstruction and vacuum blocks]
\label{prop:s2-vacuum-reconstruction}
Let $\mathcal V=(V,Z)$ be a $\chi$-equivariant $S^2$-algebra whose homogeneous
rectangle spaces are finite-dimensional and whose neutral
word-rectangle algebras are semisimple. Words, rectangular
sector spaces, finite sums and neutral idempotent splittings
give a pivotal $\chi$-graded category $\mathcal C_V$.
Its neutral category is semisimple. Put
\[
 R=V_{\emptyset,1}=\End^1(\mathbf1).
\]
This is a finite-dimensional commutative semisimple algebra.
Write $1=\sum_{i\in J}e_i$ for its primitive idempotents,
and let $t_i=\Tr_V(e_i)$. Then $t_i\ne0$.

Every neutral simple belongs to exactly one block
$\mathcal C_{ij}$, characterized by
$X=e_i\otimes X\otimes e_j$. A homogeneous morphism
preserves these two vacuum projectors. A neutral simple
$X$ has nonzero scalar geometric trace
$t_X=\Tr_V(X)$. In matching homogeneous degrees the
reflected corner pairing is the scalar trace pairing.
The original sphere algebra is recovered graphically
using its original generating objects and this scalar trace.
\end{prop}
\begin{proof}
Theorem~\ref{thm:intrinsic-two-recovery} supplies the
category, its neutral semisimplicity, perfect geometric
pairings and recovery using the original generating objects.
In particular each neutral simple has a single actual
word-projector carrier. We prove the vacuum assertions.
The two products on the empty word agree by the planar
interchange law, so $R$ is commutative. Its finite
semisimplicity follows from the word-algebra hypothesis.
The geometric pairing restricted to a primitive corner
is nondegenerate, so $t_i$ and $t_X$ are nonzero.
Left and right multiplication by $e_i$ on an object
are commuting natural idempotents. Their finite
orthogonal decomposition gives the blocks, and
naturality applies also to homogeneous morphisms.
The scalar trace is additive and cyclic. It is unchanged
by duality, because the two closed diagrams are related
by an oriented spherical diagram identification.

The recovered scalar functional remains the original
$Z$ on the resulting closed diagram; no normalization
of $Z$ or identification $R=\C$ is made here.
\end{proof}

\begin{lem}[Homogeneous corners]
\label{lem:mf-homogeneous-corner}
For neutral simple $X,Y$, a space $\Hom^h(Y,X)$
is either zero or one-dimensional and generated by
an actual homogeneous isomorphism. In the latter
case its inverse has degree $h^{-1}$ and $t_Y=t_X$.
For fixed $X$ and $h$, at most one neutral source class $Y$ occurs.
Its vacuum boundary agrees with that of $X$.
\end{lem}
\begin{proof}
For $u\ne0$, perfectness of the reflected corner
pairing supplies $v$ with $\Tr_V(uv)\ne0$.
Write $uv=a\id_X$ and $vu=b\id_Y$ in their
neutral primitive corners. Associativity gives
$au=bu$, hence $a=b\ne0$. Rescaling $v$ gives
a two-sided inverse in degree $h^{-1}$.
Composing another degree-$h$ morphism with this
inverse proves one-dimensionality. Scalar cyclicity
gives $t_X=t_Y$. Two source objects for the same
$X,h$ are related by the neutral composite of
these inverse isomorphisms, proving uniqueness.
Naturality of the two neutral vacuum actions proves
the assertion about their boundary projectors.
\end{proof}

\begin{lem}[From annular to neutral finiteness]
\label{lem:mf-neutral-finiteness}
Let $I_g^{ij}$ denote the neutral-simple classes in
degree $g$ with vacuum boundary $(i,j)$. Suppose $\Pi_2$
is finite and, for each complete vacuum boundary and
path sector, the primitive two-strip annular classes
are finite, ranging over all word-core projectors.
Then every $I_g^{ij}$ is finite. Each such annular
class meets $I_g^{ij}$ in at most $|\Pi_2|$ classes.
\end{lem}
\begin{proof}
The two components of an actual two-strip annulus
are disks. Curry each complete strip diagram,
including its closed defects $e\in\mathcal T^{(1)}$ and coupons, to a
homogeneous rectangle. Their degrees are inverse
because the inner and outer complete caps are products.
After inserting the two endpoint projectors, an
annular action therefore has the form
$x\mapsto\sum_r u_rxv_r$ with inverse-degree pairs.
If it takes $\id_X$ to $\id_Y$, some $u_rv_r$
is nonzero. The preceding lemma gives a homogeneous
isomorphism. Conversely an isomorphism and its
inverse supply the two actual strips. Thus these
annular classes are exactly homogeneous-isomorphism
classes with the prescribed lower boundary.

Fix a degree-$g$ object $X$ in one such class.
Every other degree-$g$ object in it is reached
by an isomorphism of some degree $a\in \Pi_2$.
For each $a$ there is at most one neutral target
class, by Lemma~\ref{lem:mf-homogeneous-corner}.
This proves the bound, and the assumed finite
annular quotient proves finiteness of $I_g^{ij}$.
No homogeneous-shift fullness has been used.
\end{proof}

For $X\in I_x^{ij}$ and $h\in H$, put
$g=\partial(h)^{-1}x$ and define
\begin{equation}\label{eq:mf-top-mass}
 m_h(X)=\frac1{t_X}
       \sum_{Y\in I_g^{ij}}t_Y\dim\Hom^h(Y,X).
\end{equation}
\begin{prop}[The scalar endpoint mass supplies actual shifts]
\label{prop:mf-scalar-shifts}
One has $m_h(X)\in\{0,1\}$. For finite $\Pi_2$, the scalar
condition
\begin{equation}\label{eq:mf-mi-two}
 \frac1{|\Pi_2|}\sum_{h\in h_0\Pi_2}m_h(X)=1
\end{equation}
for every $X$ and $h_0\in H$ is equivalent to the
existence of an actual homogeneous
isomorphism in every required degree. Its inverse is
an actual rectangular coupon in the inverse sector.
The condition involves traces and dimensions of given
spaces; it does not posit an adjacent operator identity.
In particular these shifts preserve $(i,j)$ and $t_X$.
\end{prop}
\begin{proof}
Lemma~\ref{lem:mf-homogeneous-corner} leaves either
no source simple or exactly one of dimension one,
with $t_Y=t_X$. This gives the two possible values.
An average of $|\Pi_2|$ numbers in $\{0,1\}$ equals one
if and only if each number is one. In each nonzero
corner the lemma already constructs an actual
homogeneous inverse coupon. This proves the assertion
without a positivity assumption on the scalar traces.
\end{proof}

\begin{lem}[Vacuum connectivity and trace multiplication]
\label{lem:vacuum-connectivity}
Two primitive vacua $e_i,e_j$ are equivalent by actual
relative zero-label annuli if and only if
$\mathcal C_{ij}$ contains a nonzero object.
This is an equivalence relation. For composable objects
$X\in\mathcal C_{ij}$ and $Y\in\mathcal C_{jk}$,
\begin{equation}\label{eq:mf-trace-product}
 \Tr_V(X\otimes Y)=\frac{\Tr_V(X)\Tr_V(Y)}{t_j}.
\end{equation}
\end{lem}
\begin{proof}
The right pivotal trace of $Y$ is
$(\Tr_V(Y)/t_j)e_j$: its scalar closure has value
$\Tr_V(Y)$ and its unit corner is $\C e_j$.
Partial right closure inside the trace of $X\otimes Y$
therefore proves \eqref{eq:mf-trace-product}. The same calculation
works on finite sums.

Cut an actual annulus from $e_j$ to $e_i$ along a
radial arc avoiding coupon carriers. Its two new
boundaries are a word and its dual. The complete
product cap condition makes the resulting endomorphism
neutral. Cornering by $e_i,e_j$ gives an endomorphism
of a word object in $\mathcal C_{ij}$. A nonzero
annular action therefore requires a nonzero such
object. Conversely a neutral simple $X$ in that block,
closed into the actual annulus, sends $e_j$ to
$(t_X/t_i)e_i$. This scalar is nonzero; rescaling
the coupon gives an annular comparison. The dual
object gives the reverse comparison.

Finally, composable nonzero simples have tensor
product with nonzero trace by \eqref{eq:mf-trace-product}, so their
tensor product is nonzero. This proves transitivity;
the unit blocks and duality give reflexivity and
symmetry. All annuli here retain their physical
defects $e\in\mathcal T^{(1)}$ and relative extension classes.
\end{proof}

\begin{defi}[Endpoint mass data]
\label{def:mf-endpoint-data}
Assume $\Pi_2$ and ${\operatorname{Im}\partial}$ are finite.
The following are \textbf{endpoint mass data}.

The data are:
\begin{itemize}
\item Choose one primitive vacuum $e_\beta$ per actual annular
class and neutral representatives $I_g^{ij}$ with actual
word-projector carriers. Retain their full vacuum
boundary, extension sectors and lower comparison markings.
\item Write
\[
 S_g^{ij}=\sum_{X\in I_g^{ij}}t_X^2.
\]
\item Define
\begin{equation}\label{eq:mf-dimensions}
 \mu_1(X)=|{\operatorname{Im}\partial}|,\qquad
 \mu_0(e_\beta)=\frac1{|{\operatorname{Im}\partial}|}
       \sum_{g\in {\operatorname{Im}\partial}}S_g^{\beta\beta}.
\end{equation}
\end{itemize}
\Needspace{5\baselineskip}
The required properties are:
\begin{itemize}
\item The zero-label mass condition for these data is
\begin{equation}\label{eq:mf-mi-one}
 \frac1{|{\operatorname{Im}\partial}|}\sum_{g\in x{\operatorname{Im}\partial}}S_g^{\beta\beta}
      =\mu_0(e_\beta)
 \quad([x]\in \Pi_1).
\end{equation}
\item The reference value is required to be nonzero; this is the zero-level
dimension requirement in strong semisimplicity.
\end{itemize}

When \eqref{eq:mf-mi-two} holds, the resulting shifts
preserve the scalar traces and biject the neutral
classes in the corresponding components. Consequently
$S_g^{ij}$ is constant within each ${\operatorname{Im}\partial}$-coset and
$\mu_0(e_\beta)=S_1^{\beta\beta}$.
\end{defi}

\begin{lem}[Off-diagonal vacuum masses]
\label{lem:offdiagonal-vacuum-mass}
Assume \eqref{eq:mf-mi-one}, \eqref{eq:mf-mi-two}
and nonzero reference dimensions.
For every vacuum $j$ in the annular class represented
by $\beta$, every $I_g^{\beta j}$ is nonempty, and
\[
 S_g^{\beta j}=
     \frac{t_j}{t_\beta}\mu_0(e_\beta)
 \qquad(g\in G).
\]
\end{lem}
\begin{proof}
Use the complexified neutral Grothendieck group, and put
$R_g^{ij}=\sum_{X\in I_g^{ij}}t_X[X]$.
For $X\in I_r^{ij}$, with $r\in G$, rigidity and
\eqref{eq:mf-trace-product} give
\[
 [X]R_g^{jk}=\frac{t_X}{t_i}R_{rg}^{ik}.
\]
Indeed the coefficient of $[Z]$ is
$\sum_Yt_Y{\operatorname{Im}\partial}_{X,Y}^Z=\Tr_V(X^*\otimes Z)
=t_Xt_Z/t_i$.
Similarly, for $Y\in I_g^{jk}$,
\[
 R_r^{ij}[Y]=\frac{t_Y}{t_k}R_{rg}^{ik}.
\]
Multiplying the two finite regular sums in either
order of expansion consequently yields
\begin{equation}\label{eq:mf-regular-mass}
 \frac{S_r^{ij}}{t_i}R_{rg}^{ik}
   =\frac{S_g^{jk}}{t_k}R_{rg}^{ik}.
\end{equation}
This identity uses no positivity or adjacent invariance.

Vacuum connectivity supplies a neutral simple in
$\mathcal C_{\beta j}$, of some degree $u$.
The diagonal mass condition implies that
$I_{gu^{-1}}^{\beta\beta}$ is nonempty for every
$g$: its squared-trace sum is the nonzero reference
mass. Tensoring a simple in that component with the
chosen connector has nonzero trace by
\eqref{eq:mf-trace-product}.
Its neutral decomposition proves
$I_g^{\beta j}\ne\varnothing$.

Now take $(i,j,k)=(\beta,\beta,j)$ and $r=1$ in
\eqref{eq:mf-regular-mass}. The regular sum $R_g^{\beta j}$ is
nonzero since its simple coefficients $t_X$ are
nonzero. Hence
$\mu_0(e_\beta)/t_\beta=S_g^{\beta j}/t_j$,
as asserted.
\end{proof}

\begin{prop}[The multi-vacuum $(0,1)$ identity]
\label{prop:multivacuum-zero-one}
Under the preceding assumptions, the standard $(0,1)$
pair preserves every reflected test for the same local
comparison rule. No two-window or three-cut argument is needed.
\end{prop}
\begin{proof}
First take the input primitive vacuum $e_j$.
Among the chosen zero-label representatives, only
the representative $\beta$ of its annular class
can have a nonzero second incidence block.
An actual label $Y\in I_g^{\beta j}$ has open cap
value $(t_Y/t_j)e_j$: its output corner is $\C e_j$
and closing that corner has trace $t_Y$.
Thus the completed output is
\[
 \frac{t_\beta}{\mu_0(e_\beta)t_j}
   \frac1{|{\operatorname{Im}\partial}|}\sum_{g\in x{\operatorname{Im}\partial}}S_g^{\beta j}\,e_j
   =e_j
\]
by Lemma~\ref{lem:offdiagonal-vacuum-mass}.
This is an open vector identity.

For an arbitrary input and reflected test in the
actual local ball, the complete boundary sphere has
zero total $\Pi_2$-class. Keep the two original cut
regions fixed. The bare disk at the protected endpoint
of the original second cut has its product cap of
charge zero; its complementary disk consequently
has that same resolved charge. It represents an
element $r\in R$, and neutral semisimplicity writes
$r=\sum_j c_j e_j$. This single disk-operation
relation is supported away from both original cuts.
The actual relative labeled prism retains their data,
so every term of the fixed pair carries the same
local null relation. Its sphere evaluation is zero.
The open calculation applies to every remaining
$c_je_j$ and proves the assertion. The reduction
can depend on the test; the original comparison rule does not.
\end{proof}

\begin{lem}[Uniform comparison rules with distinct word carriers]
\label{lem:word-carrier-policy}
The graphical comparison rule and reconstruction arguments allow
different actual word carriers for the neutral labels
in one raw component and fixed vacuum boundary.
For each complete local input choose one comparison
degree $h_g$ for the whole family $I_g^{ij}$, and
choose an actual comparison $C_{g,Y}$ of that degree
for each of its word carriers. Make these choices
before external tests, and transport the complete
family with its marked local input.
\end{lem}
\begin{proof}
The fixed-degree completeness identity already sums
over the different source objects $Y$. Its requirement
is a common degree, not a common physical word.
Lemma~\ref{lem:actual-core-comparisons} supplies each
actual comparison with the chosen degree and its own
literal side collars.

For a radial or meridional preparation use each
$C_{g,Y}\times S^1$ with the same angular coordinate.
Its inherited product chart has meridian $C_{g,Y}$,
whose degree is the common $h_g$. No step identifies
the physical interiors of two distinct word carriers.
Any induced collar whiskering is determined by the
common local input and raw degree, and transports
the whole family uniformly.

Disjoint-order exchanges transport this entire rule.
Star hybrids and stellar preparations replace the
whole raw-component family, never selected degree
choices for individual simples. In cylinder splitting
each projector is copied on its own actual word
carrier, and its coefficient occurs on one half
only. The top kernel index and its coefficient are
likewise shared by the two halves. These observations
verify closure under the same comparison of local choicess
and identity-cylinder construction used in the
graphical reconstruction proof. The families are
finite, so their collars can be prepared together.
\end{proof}

\begin{thm}[An intrinsic multi-vacuum $S^2$ endpoint]
\label{thm:intrinsic-multivacuum-s2}
Let $\chi$ have finite $\Pi_2$ and ${\operatorname{Im}\partial}$, and let $\mathcal V=(V,Z)$ be
a $\chi$-equivariant $S^2$-algebra on the stated stratified PL
operations. Use the recovered rectangle spaces and
vacuum projectors, the representative data of
Definition~\ref{def:mf-endpoint-data}, the scalar
masses \eqref{eq:mf-top-mass}, and dimensions
\eqref{eq:mf-dimensions}. Their required properties are:
\begin{description}
\item[(SS)] The neutral word-rectangle algebras are
semisimple and the reference dimensions
$\mu_0(e_\beta)$ are nonzero.
\item[(CF)] Homogeneous rectangle spaces are
finite-dimensional, and the primitive two-strip
annular families are finite for every complete vacuum
boundary and path sector, ranging over all word cores.
\item[(MI-1)] The displayed diagonal vacuum masses
satisfy \eqref{eq:mf-mi-one} in every marked path sector.
\item[(MI-2)] The homogeneous corner masses satisfy
\eqref{eq:mf-mi-two} for every neutral simple, complete
vacuum boundary and raw kernel fiber.
\end{description}
Choose zero labels as one primitive vacuum per actual
annular class, neutral one-label representatives in
each raw component and complete vacuum boundary, and
$\mu_1=|{\operatorname{Im}\partial}|$. Use comparison degrees uniform over
each such whole raw-component family. Then $V$ defines
a finite-dimensional symmetric monoidal three-dimensional
$\chi$-equivariant Alterfold TQFT with the controlled
choice independence, global surgery relations and
relative gauge invariance of the reconstruction theorem.
The top tensor may equivalently be written as its actual
compensated raw kernel packet with coefficient $|\Pi_2|^{-1}$.
\end{thm}
\begin{proof}
Rectangular reconstruction, finite $\Pi_2$, and (CF)
give the neutral finite block category and its perfect
homogeneous pairings. The scalar top mass condition
supplies actual shifts within each vacuum block.
For a fixed simple $X$, a fixed comparison degree
therefore has precisely one contributing neutral
source simple $Y$, with $t_Y=t_X$ and trace-dual
inverse coupon $u^{-1}/t_X$. Its weighted contraction
is the identity. For an arbitrary object use its
finite neutral decomposition. Averaging the raw
path components with coefficient $|{\operatorname{Im}\partial}|^{-1}$ proves
the $(1,2)$ identity. The actual compensated top
packet is an isometry identity for the geometric
pairing, so its coefficient is $|\Pi_2|^{-1}$ as before.

Proposition~\ref{prop:multivacuum-zero-one} proves
the remaining lower identity, and the top identity
is the pairing snake. All identities hold with every
test for fixed comparison rules. Distinct word carriers are
handled by Lemma~\ref{lem:word-carrier-policy}, applied
separately to every complete vacuum boundary.
There are finitely many vacua, finite neutral lists
in each actual raw component, and finite kernel
packets. The controlled global comparison, cylinder
factorization and universal reconstruction arguments
therefore apply to these local identities and comparison rules.
No invertible transport has been inferred merely
from the existence of a bulk prism.
\end{proof}

In the connected case $R=\C$ and
$t_1=\kappa=Z(S^2_{\mathrm{bare}})$. Writing
$t_X=\kappa d(X)$ recovers
$\mu_0=\kappa^2D_1$ and $\mu_1=|{\operatorname{Im}\partial}|$.
Thus the multi-vacuum statement incorporates the
sphere-functional normalization without an additional
normalization axiom.

\begin{prop}[Necessity for the stipulated full raw rule]
\label{prop:mf-mass-necessity}
Assume the endpoint data satisfy \textup{(SS)} and
\textup{(CF)}. Use all neutral representatives in each
raw component, $\mu_1=|{\operatorname{Im}\partial}|$, and the canonical top
inverse-pairing tensor. If every standard $(1,2)$
pair is invariant for every permitted choice of the
comparison degree, uniform within each raw-component
family, then \eqref{eq:mf-mi-two} holds. If the
standard $(0,1)$ pairs are also invariant for every
marked path sector, then \eqref{eq:mf-mi-one} holds.
\end{prop}
\begin{proof}
For a neutral simple $X\in I_x^{ij}$ and choices
$h_g$ with $\partial h_g=xg^{-1}$, the actual
fixed-degree corner contraction gives
\[
 \frac1{|{\operatorname{Im}\partial}|}\sum_{g\in x{\operatorname{Im}\partial}}m_{h_g}(X)\,\id_X.
\]
This formula uses only the perfect corner pairings
and the zero-or-isomorphism lemma, before any shift
fullness or mass equality. A zero corner contributes
the zero tensor. Invariance against a reflected test
nonzero on $\id_X$ makes the coefficient one.
Each summand is zero or one, so all the selected
values $m_{h_g}(X)$ are one. Keeping the other
components fixed and varying the permitted $h_g$
through its entire raw fiber proves $m_h(X)=1$
for every $h$. This is equivalent to the saturated
condition \eqref{eq:mf-mi-two}.
Every lift in that fiber is a permitted actual
comparison by Lemma~\ref{lem:actual-core-comparisons};
this assertion does not require a nonzero coupon
space in its opened sector.

For the $(0,1)$ pair test the chosen vacuum $e_\beta$
itself. Only that first representative can contribute,
by vacuum connectivity. Its open completed coefficient
is
\[
 \frac1{\mu_0(e_\beta)}\frac1{|{\operatorname{Im}\partial}|}
        \sum_{g\in x{\operatorname{Im}\partial}}S_g^{\beta\beta}.
\]
The primitive trace $t_\beta$ is nonzero, so invariance
forces \eqref{eq:mf-mi-one} for the selected path
sector. The sector was arbitrary.
\end{proof}

This necessity statement concerns the specified full
raw rule and its normalization. It does not exclude
other interface conventions or other normalizations.
An actual compensated packet already proved equal
to the canonical top tensor has the same conclusion.

\subsection{Annular representatives in dimension two}
\label{subsec:n2-representative-independence}

The following argument takes place after the intrinsic
multi-vacuum reconstruction. Its equalities of transported
tubes are equalities in universal state spaces, or in all
their reflected pairings. They are not assertions in the
free local diagram module modulo disk relations alone.

\begin{prop}[Changing the endpoint representatives]
\label{prop:n2-representative-independence}
In Theorem~\ref{thm:intrinsic-multivacuum-s2}, changing
neutral one-label representatives within their neutral
isomorphism classes does not change the evaluation.
Changing the selected primitive zero vacuum within its
actual relative annular class also leaves the reconstructed
theory unchanged, with its marked comparisons transported
consistently. The resulting universal constructions have
the canonical identification induced by their common
evaluation.
\end{prop}
\begin{proof}
First change a neutral one-label $Y$ to $Y'$ using
an actual neutral isomorphism and its inverse.
They may live on different word-projector carriers.
Their two actual rectangular strips conjugate the
projectors, and composing the strips gives the two
identity projectors. Moving the strips around the
normal circle identifies the corresponding tube
insertions in every external test. Cyclicity gives
$t_Y=t_{Y'}$, and both dimensions are $|{\operatorname{Im}\partial}|$.
The strip degrees are neutral, so this replacement
preserves the common comparison degree of every
raw-component family. Reflected inverse tensors are
basis-independent. Thus all weights and local rules
are preserved without requiring a common physical word.

Now let $\beta'$ be another primitive vacuum in the
annular class represented by $\beta$, and put
$r=t_{\beta'}/t_\beta$. It is nonzero.
Lemma~\ref{lem:offdiagonal-vacuum-mass} gives
\[
 S_1^{\beta\beta'}
       =\frac{t_{\beta'}}{t_\beta}\mu_0(e_\beta).
\]
In \eqref{eq:mf-regular-mass} take the three vacuum
indices to be $(\beta,\beta',\beta')$ and the first
raw degree to be $1$. For every $g$, the target regular
sum $R_g^{\beta\beta'}$ is nonzero. Cancellation gives
\[
 \frac{S_g^{\beta'\beta'}}{t_{\beta'}}
  =\frac{S_1^{\beta\beta'}}{t_\beta}
  =\frac{t_{\beta'}}{t_\beta^2}\mu_0(e_\beta).
\]
Consequently the new reference dimension and every
new diagonal path mass satisfy
\begin{equation}\label{eq:n2-vacuum-dimension-change}
 \mu_0(e_{\beta'})=r^2\mu_0(e_\beta),\qquad
 \frac{\mu_0(e_{\beta'})}{t_{\beta'}^2}
   =\frac{\mu_0(e_\beta)}{t_\beta^2}.
\end{equation}
In particular (MI-1) transfers to the new representative.
This calculation uses the old mass conditions and the
regular-sum identity, not the desired representative
independence.

Choose an actual annular comparison $T$ with
$T(e_\beta)=e_{\beta'}$. If an initial witness is a
finite linear combination, sandwich each outer output
by $e_{\beta'}$. The output corner is one-dimensional,
and the total output is nonzero. Some actual summand
has nonzero scalar output; retain and rescale it.
This provides one specified background for the comparison.

We now give the endpoint version of the annular recut.
Insert $e_\beta^2=e_\beta$ into the input disk of $T$,
with the two coupons separated by a small bare product
disk. The resulting decorated sphere has null total
$\Pi_2$-class: both complete cap types of $T$ are neutral.
Recut the sphere at that bare disk. The disk has charge
zero, so its complement also has charge zero and is
a vector in $R$, even though $\pi_2(B\chi)$ need not
vanish. In the retained product coordinates the two
$e_\beta$ coupons occur at its opposite stacking ends.
The whole intervening annulus and exterior are retained
as the middle vector $a$. Therefore the recut is
$e_\beta a e_\beta=c e_\beta$ in the primitive corner.
Closing the same actual diagram by $Z$ gives
$t_{\beta'}=c t_\beta$, hence $c=r$.
The associated replacements are disk-operation null
relations in the neutral resolved color.

Lift these finitely many replacements into a collar
of the tube space boundary. Join every disk term to
its retained inner cap by an actual relative labeled prism.
Here the two caps have the same zero charge, so the
dimension-two prism criterion applies. The retained
nonnull $e_\beta$ branch defines an actual background
cylinder $H$ between the time-boundary presentations.
Other branches vanish by the already proved local-null
descent; their prism backgrounds need not coincide.
No vector-valued coupon is extended through $H$.

More explicitly the tube time object is the actual
$S^2$ background obtained by filling its coupon holes
with the chosen caps. The collar $S^2\times I$ has
its vacuum coupon only on its space face. Let $u_\beta$
denote this universal state. The lifted recut proves
\[
 u_{\beta'}=r H_*u_\beta.
\]
Using \eqref{eq:n2-vacuum-dimension-change}, it follows
that the weighted zero tubes obey
\[
 \frac{t_{\beta'}}{\mu_0(e_{\beta'})}u_{\beta'}
   =H_*\left(
       \frac{t_\beta}{\mu_0(e_\beta)}u_\beta
       \right).
\]
The cylinder $H$ may carry nontrivial $\Pi_1$-holonomy.
It is retained in this equality, rather than erased
by an appeal to relative gauge invariance.

To compare the evaluations, absorb this specified
cylinder into the corresponding first comparison
shell of Move~$0$. This is an allowed transported
comparison for that summand. The original evaluation,
its global Move~$0$ relation and its proved comparison
independence therefore satisfy the new weighted
zero-move rule. The one-move and top rules already
hold for every actual vacuum boundary by the endpoint
proof, including the newly selected vacuum. Their
new simple lists need not be matched termwise with
the old lists. The terminal sphere functional is
unchanged. Backward induction through any controlled
finite algorithm with the new representatives now
shows that its value is the original evaluation.
The universal pairings and bordism maps consequently
agree under their induced identification.
\end{proof}

The proof changes representatives within the stated
annular and neutral conventions. It does not replace
the neutral one-label system by full homogeneous
orbits or discard the compensating background data.

\begin{prop}[Direct value of the linearized model]
\label{prop:linearized-closed-one}
For the untwisted linearized strict $2$-group
category, with $\Pi_2$ and $\operatorname{Im}\partial$ finite, the evaluation
of every undecorated closed bulk is $1$.
This follows directly from the elementary sums.
\end{prop}
\begin{proof}
There is one neutral simple in each raw
$G$-degree, and each has dimension one.
Every admissible homogeneous graphical color
is one-dimensional. Choose its canonical
basis arrow. Composition, tensor product,
duality, and the neutral scalar trace have
coefficient one on these basis diagrams.
Consequently $D=1$.

Move~$0$ has its single term of weight one.
At Move~$1$ the raw coset has $|{\operatorname{Im}\partial}|$ terms,
each of weight $1/|{\operatorname{Im}\partial}|$. At a top cut the
fixed-sector tensor has its single canonical
term of weight one. If written as a raw
compensated sum, it instead has $|\Pi_2|$ terms,
each of weight $1/|\Pi_2|$. Every terminal ball
has a bounding basis-labeled sphere, whose
evaluation is one. There are no additional
structure constants in any branch.

Induct backwards on the finite state tree.
Every terminal branch has value one, and
at every preceding node the sum of the
displayed local weights is one. Its value
is therefore again one. Products over
disjoint terminal components also equal
one. This proves the claimed value directly,
independently of a calibration against a
different construction.
\end{proof}

\subsection{Finite abelian two-form backgrounds}
\label{subsec:abelian-twoform-example}

Let $\Pi_2$ be a finite abelian group, written additively,
and take $\chi=(\Pi_2\to1)$. Consider the category with
neutral simple objects $L_a$, $a\in \Pi_2$, and
\[
 L_a\otimes L_b=L_{a+b},\qquad
 \Hom^h(L_a,L_b)=
 \begin{cases}\C,&b-a=h,\\0,&b-a\ne h.\end{cases}
\]
Choose the basis map $1$ in each nonzero homogeneous
space. Composition and tensor product multiply these
scalars. The dual is $L_a^*=L_{-a}$, its evaluations
and coevaluations have scalar $1$, and $d(L_a)=1$.
Use the generating object $\Omega=\bigoplus_{a\in \Pi_2}L_a$
and sphere normalization $\kappa=1$. Here ${\operatorname{Im}\partial}=1$,
$D=|\Pi_2|$, and the graphical surgery coefficients are
$\mu_1=1$ and $\mu_0=|\Pi_2|$.

\begin{prop}[The cochain formula]
\label{prop:abelian-twoform-cochains}
Let $M$ be a closed oriented PL three-manifold with
a finite ordered triangulation $K$, and let
$b\in Z^2(K;\Pi_2)$ represent its $B\chi=K(\Pi_2,2)$
background. The controlled face-first algorithm of
this paper, with the explicit product comparison rules below,
has value
\[
 E_{\Pi_2} (M,b)=|\Pi_2|^{-|K^{(0)}|}
       \#\{x\in C^1(K;\Pi_2):\delta x=b\}.
\]
Consequently
\[
 E_{\Pi_2} (M,b)=
 \begin{cases}
 0,&[b]\ne0,\\[2pt]
 |H^1(M;\Pi_2)|/|H^0(M;\Pi_2)|,&[b]=0.
 \end{cases}
\]
This is a direct evaluation of the actual cutting
algorithm, without a comparison with another HQFT.
\end{prop}
\begin{proof}
Realize the cellular background by the barycentric
dual stratified labeled manifold $\mathcal M$ of $K$.
The defect $e_{ij}\in\mathcal M^{(2)}$ dual to an edge $[ij]$
has label $g_{e_{ij}}=1\in G$. The defect
$f_{ijk}\in\mathcal M^{(1)}$ dual to a triangle $[ijk]$
has label $h_{f_{ijk}}=b_{ijk}\in H=\Pi_2$.
At a dual vertex inside $[ijkl]$ the coherence is
\[
 b_{ijk}+b_{ikl}=b_{jkl}+b_{ijl},
\]
which is the cocycle equation. Retain all these
defects $e_{ij}\in\mathcal M^{(2)}$ with labels $g_{e_{ij}}=1\in G$.

Suppress artificial flags in the barycentric
subdivision: a defect $e_{ij}\in\mathcal M^{(2)}$ is the whole dual block, not each simplex used to triangulate it.
This presentation is transverse to the primal
triangulation. Here is a local PL chart. Near the
interior of a simplex $\sigma$ with vertex set $S$,
write $z_j$ for coordinates on the vertices outside
$S$ and $t=\sum_{j\notin S}z_j$. Project to
$\sigma$ by
\[
 y_i=x_i+\frac{t}{|S|}\qquad(i\in S).
\]
The remaining $z$ coordinates lie in the normal
link cone. This map and its inverse are PL on the
coface charts. On a sufficiently short neighborhood
the outside coordinates are smaller than every
carrier coordinate. Dual-block strata are specified
by equalities and order comparisons among the
maximal carrier coordinates, and these comparisons
are unchanged by the displayed common additive
shift. The stratified labeled presentation is therefore the
product of its restriction to the carrier with
the normal disk. These additive projections
commute for nested carrier faces, so their short
orthant collars can be chosen compatibly.
In particular, the core of $[ij]$ crosses $e_{ij}\in\mathcal M^{(2)}$
once. The core of $[ijk]$ meets the three incident defects
$e_{ij},e_{jk},e_{ik}\in\mathcal M^{(2)}$ in segments meeting
at $f_{ijk}$, whose label is $h_{f_{ijk}}=b_{ijk}\in H$.
The standard truncated primal cells are thus the
controlled product cores.

Apply the face-first cuts. At each vertex the only
zero-label is the unit, of trace $1$, so Move~$0$
contributes $|\Pi_2|^{-1}$. At an oriented edge $[ij]$
the raw $G$-degree is $1$. Move~$1$ chooses a
neutral projector onto $L_{x_{ij}}$ in the actual
object $\Omega$ assigned to $e_{ij}\in\mathcal M^{(2)}$. Each coefficient is
$d(L_{x_{ij}})/\mu_1=1$. Use the product comparison
of $H$-degree $0$ for this whole family. It is
independent of $x_{ij}$ and of every external test.
The opposite orientation carries $L_{-x_{ij}}$.
Consequently the edge choices are exactly the
cochains $x\in C^1(K;\Pi_2)$.

Retain the projector on every needed face-side
collar and tetrahedral wedge of this edge tube.
This is a legal propagation of the same label:
replace its one coupon by a finite product of
copies using $p_{x_{ij}}^r=p_{x_{ij}}$, and move
the copies through the retained angular product
collars to the finitely many prescribed positions.
Keep them off the bare face-cut meridians. The
product background and the coupon parametrizations
are carried literally. Hence each incident face
corner and each remaining tetrahedral string is
absorbed by this same projector. The edge surgery
coefficient is still inserted only once; duplicating
an idempotent introduces no further summation or weight.

The three edge product comparisons contribute no
extra surface charge. Therefore the complete
triangle core $[ijk]$ still has its specified
class $b_{ijk}$. Its boundary projectors give
the top space
\[
 \Hom^{b_{ijk}}(\mathbf1,
 L_{x_{ij}}\otimes L_{x_{jk}}\otimes L_{x_{ik}}^*)
 \cong
 \Hom^{b_{ijk}}(L_{x_{ik}},
                    L_{x_{ij}}\otimes L_{x_{jk}}).
\]
This space is one-dimensional exactly when
\[
 x_{ij}+x_{jk}-x_{ik}=b_{ijk},
\]
and is zero otherwise. In the nonzero case its
basis $1$ and reflected inverse basis $1$ have
pairing $1$. Thus Move~$2$ contributes $1$ when
the displayed equation holds and $0$ otherwise.
This is precisely the face equation $\delta x=b$.

The dual incidence in each tetrahedron gives four
face coupons joined by the six edge strings on
its remaining boundary sphere. The projectors
selected above label those strings by the
corresponding $L_a$; no additional codimension-one defect
is discarded. All coupon maps, associators, cups
and caps have scalar $1$. The cocycle equation
makes the total background null, and the terminal
sphere evaluation is therefore $1$. The finite
cutting sum is exactly the first displayed formula.

Replacing a face tensor by its compensated raw
kernel packet changes nothing in this computation.
If the face equation holds, each of its $|\Pi_2|$
raw tags is transported to the same one-dimensional
top tensor and has weight $|\Pi_2|^{-1}$. If the face
equation fails, all transported spaces are zero.
Thus the formula also evaluates the full normalized
raw-kernel presentation.

Finally, there is a solution exactly when $[b]=0$.
If $x_0$ is one, the solution set is the torsor
$x_0+Z^1(K;\Pi_2)$ for the finite abelian group $Z^1(K;\Pi_2)$. The exact sequences defining boundaries
and cohomology give
\[
 |Z^1|=|B^1|\,|H^1|,
 \qquad
 |B^1|=|C^0|/|H^0|
       =|\Pi_2|^{|K^{(0)}|}/|H^0|.
\]
Substitution proves the second formula, including
disconnected $M$.
\end{proof}

For connected $M$ with trivial background the value
is $|H^1(M;\Pi_2)|/|\Pi_2|$. In particular it is $|\Pi_2|^{-1}$
on $S^3$, $1$ on $S^2\times S^1$, and $|\Pi_2|^2$
on the three-torus. Every nonzero class in
$H^2(M;\Pi_2)$ has value zero. Replacing $b$ by
$b+\delta\lambda$ reindexes solutions by
$x\mapsto x+\lambda$, giving a direct gauge check
of the normalization in this example.

Subsection~\ref{sec:cocycle} gives the independent cohomological test HQFT
and its chain-level verification. It concerns ordinary bordisms and does
not identify that theory with the Alterfold construction.

\subsection{Comparison with the S\"ozer--Virelizier HQFT}\label{sec:programme}

A map from a closed connected oriented $3$-manifold to $B\chi$ also
admits a description up to homotopy by a $\chi$-colored Heegaard
diagram. S\"ozer and Virelizier use such diagrams and graded Hopf
algebra data to construct a scalar invariant \cite{SV26}. Here we
compare the three-dimensional construction with the categorical state sum of
\cite{SV23}. Throughout this subsection, $\mathcal C$ is a spherical
$\chi$-fusion category over $\C$, with $\chi=(\partial:H\to G,\act)$,
and both $\Pi_2$ and $\operatorname{Im}\partial$ are finite. We use
the graphical sphere algebra of Theorem~\ref{thm:graphicalbridge}.
Choose the neutral-simple representatives $I_g$ and put
\[
 D=\dim(\mathcal C^1_1),\qquad
 m=|\operatorname{Im}\partial|.
\]
Here $\mathcal C^1_1$ has objects of $G$-degree $1$ and morphisms of
$H$-degree $1$. By \cite[Section 4.10, equation (8), pp.~18--19]{SV23},
\[
 \sum_{i\in I_g}d(i)^2=D\ne0 \quad(g\in G).
\]
Thus Corollary~\ref{cor:n2-derived-tqft} applies with
$\mu_0=D$ and $\mu_1=m$. Its canonical Move~$2$ tensor may also be
written as the normalized sum of Proposition~\ref{prop:raw-coset-top}.
The source and target $H$-degrees in the formulas below use our
convention, so the groups called $E,H$ in \cite{SV23} are $H,G$ here.

\begin{lem}[Transport between raw edge degrees]\label{lem:sv-edge-transport}
Let $K$ be an ordered triangulation with crossed-module labels
$(g_{ij},h_{ijk})$. Choose $\lambda_{ij}\in H$ on its positively
oriented edges, and set
\begin{align}
 g'_{ij}&=\partial(\lambda_{ij})g_{ij},\label{eq:sv-edge-gauge}\\
 h'_{ijk}&=\lambda_{ij}(g_{ij}\act\lambda_{jk})
             h_{ijk}\lambda_{ik}^{-1}.
 \label{eq:sv-face-gauge}
\end{align}
There are dimension-preserving bijections between the neutral-simple
representatives in degrees $g_{ij}$ and $g'_{ij}$, and isomorphisms
between their face multiplicity spaces. They preserve the reflected
pairings, their inverse tensors, and the contractions of the
tetrahedral sphere evaluations. If $\lambda_{ij}=1$ on boundary
edges, these identifications fix the boundary tensor factors.
\end{lem}
\begin{proof}
For $i\in I_g$, homogeneous semisimplicity gives a neutral simple
$i'$ of degree $\partial(\lambda)g$ and a degree-$\lambda$
isomorphism $u_i:i\to i'$. If two such choices are made, their
comparison is neutral. Distinct neutral-simple classes remain
distinct: conjugating a neutral isomorphism by the $u_i$ gives a
neutral isomorphism of the original objects. Applying the same
argument with $\lambda^{-1}$ proves surjectivity. Replace $i'$ by
its chosen neutral representative. Cyclicity of the pivotal trace
of $u_i^{-1}u_i$ and $u_iu_i^{-1}$ gives $d(i)=d(i')$.

In a rectangular presentation, the multiplicity space of a face
$[ijk]$ is
\[
 \Hom^{h_{ijk}}(i_{ik},i_{ij}\otimes i_{jk}).
\]
Its transport is the invertible map
\[
 f\longmapsto (u_{ij}\otimes u_{jk})f u_{ik}^{-1}.
\]
The crossed-module tensor rule gives exactly the degree in
\eqref{eq:sv-face-gauge}. The reverse face is transported by the
inverse dual map. In their pairing, each $u_{ij}$ cancels its
inverse; a closed cancellation uses cyclicity of the neutral
trace. Hence the pairing and its canonical inverse tensor are
preserved. The same cancellation on the strings of a tetrahedral
link identifies the two sphere evaluations, with the transported
face vectors left as independent arguments. This is an equality
of multilinear forms, not only of their closed contractions.

Equations \eqref{eq:sv-edge-gauge}--\eqref{eq:sv-face-gauge} are
the edge gauge transformation of the strict $2$-group: the
$2$-arrows $\lambda_{ij}$ are pasted on the sides of each face.
The tetrahedral equation is preserved by pasting these same
$2$-arrows on both composites. Thus the transported labels
represent the same bulk background, relatively to the boundary
when its $\lambda$ labels are $1$. Choosing the identity maps on
boundary objects proves the last assertion.
\end{proof}

Let $P$ be the dual $2$-skeleton of a triangulation $K$ of a closed
three-manifold. An edge $e$ of $K$ corresponds to a disk region
$r_e$ of $P$, a triangle to an edge of $P$, and a tetrahedron to
a vertex of $P$. Use the same orientations, cyclic orders and
duality maps in the two constructions. For a labeling $(g,h)$,
write
\[
 T_{\mathcal C}(K;g,h)=
 \sum_{i_e\in I_{g_e}}\left(\prod_{e\in K^{(1)}}d(i_e)\right)
 \operatorname{contr}\left(
       \bigotimes_{t\in K^{(3)}}F_{\mathcal C}(\Gamma_t)
       \ ;\ \bigotimes_{f\in K^{(2)}}\omega_f\right),
\]
where $\omega_f$ is the canonical inverse of the face pairing.
The symbol $\operatorname{contr}$ means that all face factors are
paired with the displayed link forms. These are precisely the
cyclic multiplicity modules, contractions and spherical
$\chi$-graphs of \cite[Sections 5.1, 5.8 and 7.1]{SV23}.

\begin{prop}[Equality of the closed state sums]\label{prop:sv-closed-comparison}
For a closed oriented $\chi$-manifold $(M,b)$,
\[
 Z^{\mathrm{Alt}}_{\mathcal V_{\mathcal C}}(M,b)
       =|M,b|_{\mathcal C}^{\mathrm{SV}}.
\]
\end{prop}
\begin{proof}
Present $b$ by labels $(g,h)$ on $K$. Use the controlled primal
cores transverse to their dual stratification, as in the
construction in Proposition~\ref{prop:abelian-twoform-cochains}.
The geometric product charts in that proof depend on the dual
blocks, not on the values of their labels.

Move~$0$ contributes $D^{-1}$ at each vertex. Move~$1$ on an
edge chooses a raw degree $g'_e\in g_e\operatorname{Im}\partial$
and a neutral simple $i'_e\in I_{g'_e}$, with coefficient
$d(i'_e)/m$. Choose $\lambda_e$ realizing $g'_e$ by
\eqref{eq:sv-edge-gauge}, once for the entire component $I_{g'_e}$.
These are allowed uniform comparison rules. Their induced face
labels are \eqref{eq:sv-face-gauge}. Move~$2$ inserts the canonical
inverse face tensor, and Move~$3$ evaluates the tetrahedral sphere
by $F_{\mathcal C}$. Thus the actual surgery expansion is
\begin{equation}\label{eq:sv-coset-average}
 Z^{\mathrm{Alt}}_{\mathcal V_{\mathcal C}}(M,b)
 =D^{-|K^{(0)}|}m^{-|K^{(1)}|}
   \sum_{\substack{g'_e\in g_e\operatorname{Im}\partial\\
                         e\in K^{(1)}}}
          T_{\mathcal C}(K;g',h').
\end{equation}
Lemma~\ref{lem:sv-edge-transport} identifies each inner color sum
and its full contraction with $T_{\mathcal C}(K;g,h)$. There are
exactly $m^{|K^{(1)}|}$ choices of the raw degrees, so this factor
cancels the denominator in \eqref{eq:sv-coset-average}. The result is
\[
 D^{-|K^{(0)}|}T_{\mathcal C}(K;g,h).
\]
The complementary balls of $P$ are indexed by $K^{(0)}$, and its
regions are disks. This is the state sum in
\cite[Section 7.1, equation (27), p.~59]{SV23}.
If Move~$2$ is expanded over $h_0\Pi_2$, Proposition~\ref{prop:raw-coset-top}
identifies its normalized sum with the same $\omega_f$ before
any other contraction. Hence that presentation has the same value.
\end{proof}

For a boundary surface $\Sigma$ choose a finite cellular graph
$\sigma$ and its dual graph $\sigma^*$ in the convention of
\cite[Sections 8.2 and 9.1]{SV23}. An edge $e\in\sigma^{(1)}$
specifies the corresponding edge $e^*$ of $\sigma^*$. A coloring
$c$ assigns a neutral simple $c_e$ of the prescribed $G$-degree
to $e^*$. Let $H(\Sigma,c)$ be the tensor product of the cyclic
multiplicity spaces at the vertices of $\sigma^*$. Set
\[
 \mathcal H_\Sigma=\bigoplus_c H(\Sigma,c),\qquad
 w_\Sigma(c)=\frac{D^{v(\sigma)}}{\prod_{e\in\sigma^{(1)}}d(c_e)}.
\]
Here $v(\sigma)$ is the number of vertices of $\sigma$, or
equivalently the number of chambers of $\Sigma\setminus\sigma^*$.
All factors are nonzero. Let $W_\Sigma$ multiply $H(\Sigma,c)$
by $w_\Sigma(c)$.

\begin{lem}[Boundary tensors and their gluing weights]\label{lem:sv-boundary-comparison}
Use cellular boundary coordinates obtained by the graphical
realization, normalized by $D^{-1}$ on each boundary chamber.
Leaving the boundary multiplicity factors uncontracted, the
Alterfold surgery expansion gives the tensor
\begin{equation}\label{eq:sv-open-tensor}
 \mathcal A(M;c_-,c_+)
 =D^{-|M\setminus P|}
   \sum_{i\,|_{\partial P}=c_-\cup c_+}
       \left(\prod_{r\in\operatorname{Reg}(P)}
                         d(i_r)^{\chi(r)}\right)|i|.
\end{equation}
The complementary components counted here include the boundary
half-balls. The tensor $|i|$ is the contraction of interior link
forms and inverse edge pairings, with boundary factors left open.
Consequently \eqref{eq:sv-open-tensor} is the vector of
\cite[Section 9.5, pp.~89--90]{SV23}. Its composition law contracts
each intermediate color summand with the factor $w_\Sigma(c)$.
\end{lem}
\begin{proof}
Use product collars and a cellular decomposition extending the
chosen boundary skeleton. On interior regions, the cancellation
of the raw degrees is exactly the proof of
Proposition~\ref{prop:sv-closed-comparison}. All gauge parameters
and transports are identities at the boundary, so that argument
holds with the boundary tensor factors open. The canonical top
tensor is unchanged by its compensated expansion.

The remaining weights can be checked on the cells, including
those meeting the boundary. Each complementary interior ball
contributes $D^{-1}$ by Move~$0$. A half-ball meets a single
boundary chamber; the chosen normalization contributes the same
factor there. This is a change of the boundary coordinates by
nonzero scalars depending only on $\Sigma$. It does not change
the bulk functional. For a region with simple color $i$, a disk
contributes $d(i)$. Cutting a region into disks and reconstructing
it along arcs contracts the one-dimensional neutral endomorphism
space of $i$. Its trace pairing has value $d(i)$ on
$\id_i\otimes\id_i$, so each reconstructed arc contributes
$d(i)^{-1}$. A decomposition into disks and bands therefore has
weight $d(i)^{\chi(r)}$. This also proves independence of that
decomposition. At edges the contractions are the inverse cyclic
pairings, and at vertices the evaluations are $F_{\mathcal C}$,
by Theorem~\ref{thm:graphicalbridge}. This proves the tensor formula
with arbitrary independent boundary vectors.

When $M_0$ and $M_1$ are glued along $\Sigma$, their dual
skeletons can be matched in the product collars. The number of
complementary components decreases by $v(\sigma)$. Gluing two
regions along the edge colored $c_e$ decreases the sum of their
Euler characteristics by one. Hence the correction to the product
of the two open tensors is
\[
 D^{v(\sigma)}\prod_{e\in\sigma^{(1)}}d(c_e)^{-1}
       =w_\Sigma(c).
\]
The remaining gluing operation is the canonical contraction of
the dual multiplicity spaces. This proves the asserted law and
agrees with \cite[Lemma 9.4, pp.~91--92]{SV23}.
\end{proof}

\begin{thm}[Comparison of HQFTs]\label{thm:sv-hqft-comparison}
Let $\chi$ have finite kernel and image, and let $\mathcal C$ be a
spherical $\chi$-fusion category over $\C$. The graphical Alterfold
TQFT of Corollary~\ref{cor:n2-derived-tqft}, restricted to ordinary
$\chi$-cobordisms without space boundary, is symmetrically
monoidally naturally isomorphic to the S\"ozer--Virelizier HQFT
associated with $\mathcal C$. The comparison uses the same
background maps and their cellular boundary presentations.
\end{thm}
\begin{proof}
Theorem~\ref{thm:graphicalbridge} identifies the local multiplicity
spaces, their pairings and sphere evaluations, and recovers
$\mathcal C$ from the sphere algebra. In particular the simple
colors, dimensions and duality maps in the comparison are those
of the original category.

For a cobordism $M:\Sigma_-\to\Sigma_+$, turn the tensor
$\mathcal A(M)$ into a linear map by the canonical orientation
duality, and multiply its output color summand by
$w_{\Sigma_+}(c_+)$. Denote the resulting map by
$\mathsf T_M:\mathcal H_{\Sigma_-}\to\mathcal H_{\Sigma_+}$.
Lemma~\ref{lem:sv-boundary-comparison} identifies this map with
\cite[Section 9.6, equation (38), p.~91]{SV23}, including its
boundary normalization. The same lemma gives
\[
 \mathsf T_{M_1\circ M_0}=\mathsf T_{M_1}\mathsf T_{M_0}.
\]
Thus $p_\Sigma=\mathsf T_{\Sigma\times I}$ is an idempotent and
$\mathsf T_M=p_{\Sigma_+}\mathsf T_Mp_{\Sigma_-}$.

We identify its image with the universal Alterfold state space.
For $v\in H(\Sigma,c)$, form a product collar whose outer surface
is the time boundary and whose inner surface is a space boundary.
On the latter draw the colored dual graph, replace its edges by
the corresponding summand projectors in $\Omega_g$, and put the
components of $v$ in the vertex disks. These are legal sphere
algebra decorations, including all their relative filling labels.
Include the boundary coordinate scalars used in
Lemma~\ref{lem:sv-boundary-comparison}. This constructs an
Alterfold preparation for every vector of $\mathcal H_\Sigma$;
reflection constructs the dual preparations.

Apply the cylinder relations of
Theorem~\ref{thm:derived-reconstruction} to a boundary collar of
any bulk state. After Move~$1$, its boundary strands are neutral
simple summands; after Move~$2$, its vertex vectors lie in the
cyclic multiplicity spaces. The edge transports of
Lemma~\ref{lem:sv-edge-transport} put these strands in the fixed
cellular presentation on an inner parallel copy of $\Sigma$.
Carry each transport in the collar between that copy and the
time boundary, with gauge parameters equal to $1$ on the time
boundary itself. Thus the background on the prescribed time
boundary stays fixed. The surviving diagrams are exactly the
preparations just described. Thus these preparations span the
universal state space, and the reflected preparations span all
tests needed for its gluing radical.

Write $\langle\ ,\ \rangle$ for the perfect direct-sum pairing
between $\mathcal H_\Sigma$ and its orientation dual. The value
of two prepared collars glued together is, by the open cylinder
calculation,
\[
 (v,u)\longmapsto
       \langle W_\Sigma^{-1}p_\Sigma v,u\rangle.
\]
All boundary factors in $W_\Sigma$ are invertible. Since the
second argument ranges over the entire dual space, the radical
in the first argument is exactly $\ker p_\Sigma$. Hence the map
$[v]\mapsto p_\Sigma v$ gives an isomorphism
\[
 Z^{\mathrm{Alt}}_{\mathcal V_{\mathcal C}}(\Sigma)
      \cong\mathcal H_\Sigma/\ker p_\Sigma
      \cong\operatorname{Im}p_\Sigma.
\]
The last space is the S\"ozer--Virelizier state space
\cite[Section 9.7, pp.~92--93]{SV23}. Applying the open-tensor
calculation to an arbitrary cobordism between two preparations
identifies its induced map with $\mathsf T_M$ restricted to these
images. This proves naturality.

For disjoint unions, color sets, multiplicity modules, boundary
weights and link contractions are tensor products. The cylinder
idempotent is consequently $p_\Sigma\otimes p_{\Sigma'}$, and the
displayed isomorphisms respect the monoidal units, tensor
constraints and permutations. Changing the cellular boundary
presentation is implemented by the same background cylinder in
both theories. Its inverse cylinder and the preceding naturality
give inverse maps on the state spaces. The comparison therefore
holds on the common category of ordinary $\chi$-cobordisms and is
symmetric monoidal.
\end{proof}

The finiteness of $\operatorname{Im}\partial$ is used for the
full raw Move~$1$ sum in \eqref{eq:sv-coset-average}; finiteness of
$\Pi_2$ permits the full normalized kernel expansion of Move~$2$.
The categorical realization of Theorem~\ref{thm:graphicalbridge}
itself uses only the degreewise finiteness of a $\chi$-fusion
category. The comparison theorem concerns the full-coset
Alterfold construction defined in this article.

\subsection{Special crossed modules}

\begin{eg}[Groups]
For $H=1$, we have $\Pi_2=1$ and $\Pi_1=G$. The relative
disk and shell classes are unique whenever they exist, so the
backgrounds and surgery sectors reduce to those of
$G$-equivariant Alterfold TQFT.
\end{eg}

\begin{eg}[Injective crossed modules]
If $\partial$ is injective, then $\Pi_2=1$ and
$B\chi\simeq B\Pi_1$. The raw $G$-degrees and the
$\Pi_1$-degrees are related by the quotient map. Relating the
corresponding categorical sums also requires transporting their
representatives; Example~\ref{eg:rawlifts} describes these
representatives for $\partial=\id$.
\end{eg}

\begin{eg}[Two-form backgrounds]
If $G=1$ and $\partial$ is trivial, then $B\chi=B^2\Pi_2$.
The tetrahedral condition becomes the two-cocycle equation.
Relative disk classes and comparison shells retain their
$\Pi_2$-labels. Proposition~\ref{prop:abelian-twoform-cochains}
computes an explicit cochain-count example in this case.
\end{eg}

\subsection{Cohomological HQFTs}\label{sec:cocycle}

There are unconditional examples of fixed-background $2$-group HQFTs in every dimension, independently of the sphere-algebra construction. We record the cohomological construction as a test of the background conventions. Its origin is the example in \cite[Section 3.3, Example, p.~284]{Turaev10}; we spell out the chain and sign checks used here. This subsection concerns ordinary bordisms with closed time boundaries and no additional space boundary.

Let $X=B\chi$, let $d\ge3$, and let
\[
 \omega:C_d(X;\mathbb Z)\longrightarrow\C^{\times}
\]
be a multiplicative singular cocycle: it is a group homomorphism on chains and $\omega(\partial b)=1$ for every $(d+1)$-chain $b$. Normalized singular chains may be used. For a closed oriented $(d-1)$-manifold $F$, let $\mathcal Z(F)$ be its singular cycles representing the oriented fundamental class, including all components.

\begin{defi}[The transgression line]\label{def:line}
For $f:F\to X$, the \textbf{transgression line} $L_\omega(F,f)$ has one formal generator $e_z$ for each $z\in\mathcal Z(F)$, with relations
\begin{equation}\label{eq:linerelation}
 e_{z'}=\omega(f_*a)^{-1}e_z
 \quad\text{whenever}\quad \partial a=z'-z.
\end{equation}
The vector space is the free complex span of the generators modulo these relations. The object retains its actual background map.
\end{defi}

\begin{prop}\label{prop:line}
The relations in Definition~\ref{def:line} are consistent and the resulting vector space is one-dimensional.
\end{prop}
\begin{proof}
Every pair of fundamental cycles differs by a boundary. If $a,a'$ have the same boundary, $a-a'$ is a $d$-cycle in $F$. Since $F$ has a finite CW structure of dimension $d-1$, $H_d(F;\mathbb Z)=0$, so $a-a'$ is a boundary. The cocycle condition gives $\omega(f_*a)=\omega(f_*a')$. Adding chains verifies transitivity of the relations. Choose one cycle $z_*$; the formula in \eqref{eq:linerelation} then identifies every generator with a unique nonzero multiple of $e_{z_*}$ and imposes no nontrivial relation on $e_{z_*}$. Hence the quotient is a line.
\end{proof}

Let $(M,f):(F_0,f_0)\to(F_1,f_1)$ be a compact oriented $d$-bordism. For chosen fundamental cycles $z_0,z_1$, choose a chain $c\in C_d(M;\mathbb Z)$ representing the relative fundamental class and satisfying
\[
 \partial c=(i_1)_*z_1-(i_0)_*z_0.
\]
Such a chain exists: start from a relative fundamental chain and correct its boundary by a chain in $\partial M$. Closed components of $M$ contribute their ordinary fundamental cycles. Define
\begin{equation}\label{eq:chainmap}
 T_\omega(M,f)(e_{z_0})=\omega(f_*c)e_{z_1}.
\end{equation}

\begin{thm}[Cohomological test HQFT]\label{thm:cocycle}
The maps in \eqref{eq:chainmap}, on the spaces defined by
\eqref{eq:linerelation}, form a symmetric monoidal HQFT on oriented
$d$-bordisms with target $B\chi$. All state spaces are lines. Its closed-manifold value is
\begin{equation}\label{eq:closedcocycle}
 Z_\omega(M,f)=\omega(f_*[M]).
\end{equation}
The maps are invariant under homotopies of a bordism background relative to its boundary. No sum over background classes is involved.
\end{thm}
\begin{proof}
First hold $z_0,z_1$ fixed. If $c'$ is another relative fundamental chain with the same boundary, $c'-c$ is an absolute cycle mapping to zero in $H_d(M,\partial M;\mathbb Z)$. The exact sequence of the pair shows that its absolute homology class comes from $H_d(\partial M;\mathbb Z)=0$. Thus $c'-c$ is a boundary, and $\omega(f_*c')=\omega(f_*c)$.

If $z_1'=z_1+\partial a_1$, use $c'=c+(i_1)_*a_1$. Its coefficient is multiplied by $\omega((f_1)_*a_1)$, while \eqref{eq:linerelation} multiplies the target generator by the inverse scalar. The two changes cancel. If $z_0'=z_0+\partial a_0$, use $c'=c-(i_0)_*a_0$; the resulting inverse scalar is exactly the source relation. This proves well-definedness of \eqref{eq:chainmap}.

For glued bordisms, choose the same fundamental cycle on their common boundary. Their fundamental chains add to a relative fundamental chain of the composite, and the common boundary terms cancel. Since $\omega$ is multiplicative on sums of chains, the linear maps compose. For an identity cylinder with product background $f_0\circ\operatorname{pr}$ and the same cycle at both ends, $\operatorname{pr}_*c$ is a $d$-cycle in $F_0$. It is a boundary because $H_d(F_0)=0$, so its weight is $1$. The cylinder map is the identity.

A homotopy fixed on the boundary gives the standard prism chain identity between its endpoint pushforwards. Applied to $c$, their difference is a boundary plus the prism on $\partial c$. For a stationary boundary homotopy, the latter is the image of a $d$-cycle in $\partial M$. It bounds there because $H_d(\partial M;\mathbb Z)=0$, so its cocycle evaluation is $1$. The cocycle condition handles the other boundary term, giving equal weights. This proves relative homotopy invariance. It also shows that changing a compatible triangulation cannot change \eqref{eq:closedcocycle}, since both cycles represent the same fundamental class.

Disjoint union adds fundamental chains and sends $e_z\otimes e_{z'}$ to $e_{z\sqcup z'}$. Relation~\eqref{eq:linerelation} makes this a canonical isomorphism of lines. The empty manifold gives $\C$, and the associativity and symmetry identifications are inherited from disjoint union. This proves the symmetric monoidal assertion and \eqref{eq:closedcocycle}.
\end{proof}

\begin{eg}[A theory sensitive to the two-dimensional background]\label{eg:CP2}
Take $\chi=(\mathbb Z\to1)$, so $B\chi\simeq K(\mathbb Z,2)$. Write $u$ for its universal integral degree-two class. A map $f:M^4\to B\chi$ specifies $B=f^*u\in H^2(M;\mathbb Z)$. Applying the coefficient homomorphism $m\mapsto\exp(2\pi i t m)$ to an integral cocycle for $u^2$, with $t\in\mathbb R/\mathbb Z$, gives
\[
 Z_t(M,B)=\exp\bigl(2\pi i t\,\langle B\smile B,[M]\rangle\bigr).
\]
On $\mathbb{CP}^2$ with its complex orientation and positive generator $B$, the value is $\exp(2\pi i t)$ because the square of that generator evaluates to $1$. Thus a fixed-background theory can detect $\pi_2$ data. This is an ordinary cohomological HQFT example, not an asserted realization by the four-condition Alterfold input.
\end{eg}

\begin{rmk}[Homotopy cylinders need not be identities]
An object includes its map $f$. A nonconstant background homotopy determines a cylinder bordism and its line isomorphism; it need not act as the identity. The theorem quotients bordism maps only by homotopies relative to their specified boundary maps. It does not erase the transport carried by a homotopy cylinder.
\end{rmk}

\section*{Acknowledgement}
\addcontentsline{toc}{section}{Acknowledgements}
The main ideas and constructions of this work were developed by the authors. We used AI as auxiliary tools to help clarify and check certain technical details in PL topology and to assist with manuscript editing. The authors take full responsibility for all mathematical statements, proofs, and conclusions.

Both authors acknowledge support from the Beijing Natural Science Foundation (Key Program Grant Z220002 and Grant Z221100002722017).

\bibliographystyle{alpha}
\bibliography{ref}

\newcommand{\etalchar}[1]{$^{#1}$}
\begin{thebibliography}{BCK{\etalchar{+}}20}

\bibitem[AB13]{AB13}
Karim~A. Adiprasito and Bruno Benedetti.
\newblock Subdivisions, shellability, and collapsibility of products, 2013.
\newblock Version 3, 10 July 2013.

\bibitem[Arm66]{Armstrong1966}
Mark~Anthony Armstrong.
\newblock {\em Some theorems in combinatorial topology}.
\newblock PhD thesis, University of Warwick, 1966.

\bibitem[Ati88]{atiyah1988topological}
Michael~F Atiyah.
\newblock Topological quantum field theory.
\newblock {\em Publications Math{\'e}matiques de l'IH{\'E}S}, 68:175--186,
  1988.

\bibitem[Bal10]{Balsam11}
Benjamin Balsam.
\newblock {Turaev--Viro} invariants as an extended {TQFT III}, 2010.
\newblock arXiv:1012.0560, version 2, 30 August 2011.

\bibitem[BBCW19]{barkeshli2019symmetry}
Maissam Barkeshli, Parsa Bonderson, Meng Cheng, and Zhenghan Wang.
\newblock Symmetry fractionalization, defects, and gauging of topological
  phases.
\newblock {\em Physical Review B}, 100(11):115147, 2019.

\bibitem[BCH19]{BCH19}
Francesco Benini, Clay C{\'o}rdova, and Po-Shen Hsin.
\newblock On 2-group global symmetries and their anomalies.
\newblock {\em Journal of High Energy Physics}, 2019(3):118, 2019.

\bibitem[BCHK24]{BCHK24}
Maissam Barkeshli, Yu-An Chen, Po-Shen Hsin, and Ryohei Kobayashi.
\newblock Higher-group symmetry in finite gauge theory and stabilizer codes.
\newblock {\em SciPost Physics}, 16:089, 2024.

\bibitem[BCK{\etalchar{+}}20]{BCFMM20}
Alex Bullivant, Marcos Cal{\c{c}}ada, Zolt{\'a}n K{\'a}d{\'a}r, Jo{\~a}o~Faria
  Martins, and Paul Martin.
\newblock Higher lattices, discrete two-dimensional holonomy and topological
  phases in $(3+1)$ {D} with higher gauge symmetry.
\newblock {\em Reviews in Mathematical Physics}, 32(4):2050011, 2020.

\bibitem[BD95]{BD95}
John~C. Baez and James Dolan.
\newblock Higher-dimensional algebra and topological quantum field theory.
\newblock {\em Journal of Mathematical Physics}, 36:6073--6105, 1995.
\newblock \href{https://arxiv.org/abs/q-alg/9503002}{arXiv:q-alg/9503002}.

\bibitem[BH91]{BH91}
Ronald Brown and Philip~J. Higgins.
\newblock The classifying space of a crossed complex.
\newblock {\em Mathematical Proceedings of the Cambridge Philosophical
  Society}, 110(1):95--120, 1991.

\bibitem[BH11]{BH11}
John~C. Baez and John Huerta.
\newblock An invitation to higher gauge theory.
\newblock {\em General Relativity and Gravitation}, 43:2335--2392, 2011.

\bibitem[BHMV95]{blanchet1995topological}
Christian Blanchet, Nathan Habegger, Gregor Masbaum, and Pierre Vogel.
\newblock Topological quantum field theories derived from the {Kauffman}
  bracket.
\newblock {\em Topology}, 34(4):883--928, 1995.

\bibitem[BHR21]{BHR21}
Arkadiusz Bochniak, Leszek Hadasz, and B{\l}a{\.{z}}ej Ruba.
\newblock Dynamical generalization of {Yetter}'s model based on a crossed
  module of discrete groups.
\newblock {\em Journal of High Energy Physics}, 2021(3):282, 2021.

\bibitem[BHS11]{BHS11}
Ronald Brown, Philip~J. Higgins, and Rafael Sivera.
\newblock {\em Nonabelian Algebraic Topology: Filtered Spaces, Crossed
  Complexes, Cubical Homotopy Groupoids}, volume~15 of {\em EMS Tracts in
  Mathematics}.
\newblock European Mathematical Society, 2011.

\bibitem[BK10]{BK10}
Benjamin Balsam and Alexander Kirillov, Jr.
\newblock {Turaev--Viro} invariants as an extended {TQFT}, 2010.
\newblock arXiv:1004.1533.

\bibitem[BL04]{BL04}
John~C. Baez and Aaron~D. Lauda.
\newblock Higher-dimensional algebra {V}: 2-groups.
\newblock {\em Theory and Applications of Categories}, 12:423--491, 2004.

\bibitem[BS04]{BS04}
John~C. Baez and Urs Schreiber.
\newblock Higher gauge theory: 2-connections on 2-bundles, 2004.
\newblock arXiv:hep-th/0412325.

\bibitem[BW96]{barrett1996invariants}
John Barrett and Bruce Westbury.
\newblock Invariants of piecewise-linear 3-manifolds.
\newblock {\em Transactions of the American Mathematical Society},
  348(10):3997--4022, 1996.

\bibitem[BW99]{BW99}
John~W. Barrett and Bruce~W. Westbury.
\newblock Spherical categories.
\newblock {\em Advances in Mathematics}, 143(2):357--375, 1999.
\newblock
  \href{https://arxiv.org/abs/hep-th/9310164v2}{arXiv:hep-th/9310164v2}.

\bibitem[CDI18]{CDI18}
Clay C{\'o}rdova, Thomas~T. Dumitrescu, and Kenneth Intriligator.
\newblock Exploring 2-group global symmetries, 2018.
\newblock arXiv:1802.04790.

\bibitem[Cel26]{Cellot26}
Matthew Cellot.
\newblock Graded-fusion 2-categories and quantum homotopy invariants of
  4-manifolds, 2026.
\newblock \href{https://arxiv.org/abs/2608.20959}{arXiv:2608.20959}.

\bibitem[CGLW13]{CGW13}
Xie Chen, Zheng-Cheng Gu, Zheng-Xin Liu, and Xiao-Gang Wen.
\newblock Symmetry protected topological orders and the group cohomology of
  their symmetry group.
\newblock {\em Physical Review B}, 87:155114, 2013.

\bibitem[DR18]{DR18}
Christopher~L. Douglas and David~J. Reutter.
\newblock Fusion 2-categories and a state-sum invariant for 4-manifolds, 2018.
\newblock \href{https://arxiv.org/abs/1812.11933}{arXiv:1812.11933}.

\bibitem[DST23]{MST23}
Adrien {DeLazzer Meunier}, Christoph Schweigert, and Matthias Traube.
\newblock A {$G$}-equivariant string-net construction, 2023.
\newblock \href{https://arxiv.org/abs/2304.00106}{arXiv:2304.00106}.

\bibitem[DW90]{dijkgraaf1990topological}
Robbert Dijkgraaf and Edward Witten.
\newblock Topological gauge theories and group cohomology.
\newblock {\em Communications in Mathematical Physics}, 129(2):393--429, 1990.

\bibitem[ENO10]{etingof2010fusion}
Pavel Etingof, Dmitri Nikshych, and Victor Ostrik.
\newblock Fusion categories and homotopy theory.
\newblock {\em Quantum Topology}, 1(3):209--273, 2010.

\bibitem[FH21]{FH21}
Daniel~S. Freed and Michael~J. Hopkins.
\newblock Reflection positivity and invertible topological phases.
\newblock {\em Geometry \& Topology}, 25:1165--1330, 2021.
\newblock \href{https://arxiv.org/abs/1604.06527}{arXiv:1604.06527}.

\bibitem[FL26]{FL26}
Zixuan Feng and Zhengwei Liu.
\newblock {$G$-equivariant Alterfold TQFT in any dimension}, 2026.
\newblock \href{https://arxiv.org/abs/2610.40041v1}{arXiv:2610.40041v1}.

\bibitem[FQ93]{FQ93}
Daniel~S. Freed and Frank Quinn.
\newblock {Chern--Simons} theory with finite gauge group.
\newblock {\em Communications in Mathematical Physics}, 156:435--472, 1993.
\newblock \href{https://arxiv.org/abs/hep-th/9111004}{arXiv:hep-th/9111004}.

\bibitem[GKSW15]{GKSW15}
Davide Gaiotto, Anton Kapustin, Nathan Seiberg, and Brian Willett.
\newblock Generalized global symmetries.
\newblock {\em Journal of High Energy Physics}, 2015(2):172, 2015.

\bibitem[HBFL16]{HBFL16}
Chris Heinrich, Fiona Burnell, Lukasz Fidkowski, and Michael Levin.
\newblock Symmetry enriched string-nets: Exactly solvable models for {SET}
  phases.
\newblock {\em Physical Review B}, 94:235136, 2016.
\newblock \href{https://arxiv.org/abs/1606.07816}{arXiv:1606.07816}.

\bibitem[HPT16]{HPT16}
Andr{\'e} Henriques, David Penneys, and James Tener.
\newblock Planar algebras in braided tensor categories, 2016.
\newblock Version 2, 2 August 2016.

\bibitem[Jon99]{Jones99}
Vaughan F.~R. Jones.
\newblock Planar algebras, {I}, 1999.
\newblock arXiv:math/9909027.

\bibitem[Kap14]{Kapustin14}
Anton Kapustin.
\newblock Symmetry protected topological phases, anomalies, and cobordisms:
  beyond group cohomology, 2014.
\newblock arXiv:1403.1467.

\bibitem[Kho20]{Kho20}
Mikhail Khovanov.
\newblock Universal construction of topological theories in two dimensions,
  2020.
\newblock \href{https://arxiv.org/abs/2007.03361}{arXiv:2007.03361}.

\bibitem[Kir11]{Kir11}
Alexander Kirillov, Jr.
\newblock String-net model of {Turaev--Viro} invariants, 2011.
\newblock \href{https://arxiv.org/abs/1106.6033}{arXiv:1106.6033}.

\bibitem[KK12]{KK12}
Alexei Kitaev and Liang Kong.
\newblock Models for gapped boundaries and domain walls.
\newblock {\em Communications in Mathematical Physics}, 313:351--373, 2012.
\newblock \href{https://arxiv.org/abs/1104.5047}{arXiv:1104.5047}.

\bibitem[KT13]{KT13}
Anton Kapustin and Ryan Thorngren.
\newblock Higher symmetry and gapped phases of gauge theories, 2013.
\newblock arXiv:1309.4721, version 2, 12 February 2015.

\bibitem[Liu24]{Liu24}
Zhengwei Liu.
\newblock Functional integral construction of topological quantum field theory,
  2024.
\newblock \href{https://arxiv.org/abs/2409.17103v1}{arXiv:2409.17103v1}.

\bibitem[LMWW23a]{liu20233}
Zhengwei Liu, Shuang Ming, Yilong Wang, and Jinsong Wu.
\newblock {3-Alterfolds} and quantum invariants, 2023.
\newblock \href{https://arxiv.org/abs/2307.12284}{arXiv:2307.12284}.

\bibitem[LMWW23b]{LMWW23b}
Zhengwei Liu, Shuang Ming, Yilong Wang, and Jinsong Wu.
\newblock {Alterfold} topological quantum field theory, 2023.
\newblock \href{https://arxiv.org/abs/2312.06477}{arXiv:2312.06477}.

\bibitem[LMWW24]{LMWW24}
Zhengwei Liu, Shuang Ming, Yilong Wang, and Jinsong Wu.
\newblock {Alterfold} theory and topological modular invariance, 2024.
\newblock \href{https://arxiv.org/abs/2412.12702}{arXiv:2412.12702}.

\bibitem[Lur09]{Lurie09}
Jacob Lurie.
\newblock On the classification of topological field theories, 2009.
\newblock Preprint, \href{https://arxiv.org/abs/0905.0465}{arXiv:0905.0465}.

\bibitem[LW05]{LW05}
Michael~A. Levin and Xiao-Gang Wen.
\newblock String-net condensation: A physical mechanism for topological phases.
\newblock {\em Physical Review B}, 71:045110, 2005.
\newblock
  \href{https://arxiv.org/abs/cond-mat/0404617}{arXiv:cond-mat/0404617}.

\bibitem[Mne07]{Mnev2007}
Nikolai Mnev.
\newblock Combinatorial fiber bundles and fragmentation of a fiberwise
  {PL}-homeomorphism, 2007.
\newblock Version 3, 16 September 2007.

\bibitem[MP07]{FMP07}
Jo{\~a}o~Faria Martins and Timothy Porter.
\newblock On {Yetter}'s invariant and an extension of the {Dijkgraaf--Witten}
  invariant to categorical groups.
\newblock {\em Theory and Applications of Categories}, 18:118--150, 2007.

\bibitem[Pfe03]{Pfeiffer03}
Hendryk Pfeiffer.
\newblock Higher gauge theory and a non-{Abelian} generalization of 2-form
  electrodynamics.
\newblock {\em Annals of Physics}, 308:447--477, 2003.

\bibitem[Por98]{Porter98}
Timothy Porter.
\newblock Topological quantum field theories from homotopy $n$-types.
\newblock {\em Journal of the London Mathematical Society}, 58(3):723--732,
  1998.

\bibitem[PT08]{PT08}
Timothy Porter and Vladimir Turaev.
\newblock Formal homotopy quantum field theories, {I}: Formal maps and crossed
  {$\mathcal C$}-algebras.
\newblock {\em Journal of Homotopy and Related Structures}, 3(1):113--159,
  2008.
\newblock \href{https://emis.de/ft/51625}{Full text}.

\bibitem[Rod02]{Rod02}
Gon{\c{c}}alo Rodrigues.
\newblock Homotopy quantum field theories and the homotopy cobordism category
  in dimension {1+1}, 2002.
\newblock \href{https://arxiv.org/abs/math/0105018v4}{arXiv:math/0105018v4}.

\bibitem[RT91]{RT91}
Nicolai Reshetikhin and Vladimir~G. Turaev.
\newblock Invariants of 3-manifolds via link polynomials and quantum groups.
\newblock {\em Inventiones Mathematicae}, 103:547--597, 1991.

\bibitem[Sha15]{Sharpe15}
Eric Sharpe.
\newblock Notes on generalized global symmetries in {QFT}.
\newblock {\em Fortschritte der Physik}, 63:659--682, 2015.

\bibitem[SP11]{SP11}
Christopher Schommer-Pries.
\newblock Central extensions of smooth 2-groups and a finite-dimensional string
  2-group.
\newblock {\em Geometry \& Topology}, 15:609--676, 2011.

\bibitem[SV23]{SV23}
K\"ur{\c{s}}at S\"ozer and Alexis Virelizier.
\newblock Monoidal categories graded by crossed modules and 3-dimensional
  {HQFTs}.
\newblock {\em Advances in Mathematics}, 428:109155, 2023.

\bibitem[SV25]{SV25}
K{\"u}r{\c{s}}at S{\"o}zer and Alexis Virelizier.
\newblock {3d TQFTs} and 3-manifold invariants.
\newblock In {\em Encyclopedia of Mathematical Physics}, volume~3, pages
  529--541. Elsevier, 2nd edition, 2025.
\newblock
  \href{https://www.math.virelizier.com/sources/articles/EMP-3d-TQFTs.pdf}{Full
  text}.

\bibitem[SV26]{SV26}
K{\"u}r{\c{s}}at S{\"o}zer and Alexis Virelizier.
\newblock Quantum invariants of flat 2-bundles over 3-manifolds, 2026.
\newblock \href{https://arxiv.org/abs/2605.22405}{arXiv:2605.22405}.

\bibitem[SW13]{SW13}
Urs Schreiber and Konrad Waldorf.
\newblock Connections on non-abelian gerbes and their holonomy.
\newblock {\em Theory and Applications of Categories}, 28(17):476--540, 2013.
\newblock \href{https://arxiv.org/abs/0808.1923}{arXiv:0808.1923}.

\bibitem[Tac20]{Tachikawa20}
Yuji Tachikawa.
\newblock On gauging finite subgroups.
\newblock {\em SciPost Physics}, 8:015, 2020.

\bibitem[Tur99]{turaev1999homotopy}
Vladimir Turaev.
\newblock Homotopy field theory in dimension 2 and group-algebras.
\newblock {\em arXiv preprint math/9910010}, 1999.

\bibitem[Tur00]{Tur00}
Vladimir Turaev.
\newblock Homotopy field theory in dimension 3 and crossed group-categories,
  2000.
\newblock \href{https://arxiv.org/abs/math/0005291}{arXiv:math/0005291}.

\bibitem[Tur10]{Turaev10}
Vladimir Turaev.
\newblock Sections of fiber bundles over surfaces and {TQFTs}.
\newblock {\em Quantum Topology}, 1(3):275--319, 2010.

\bibitem[TV92]{turaev1992state}
Vladimir~G Turaev and Oleg~Ya Viro.
\newblock State sum invariants of 3-manifolds and quantum 6j-symbols.
\newblock {\em Topology}, 31(4):865--902, 1992.

\bibitem[TV10]{TV10}
Vladimir Turaev and Alexis Virelizier.
\newblock On two approaches to 3-dimensional {TQFTs}, 2010.
\newblock arXiv:1006.3501.

\bibitem[TV12]{turaev20123}
Vladimir Turaev and Alexis Virelizier.
\newblock On 3-dimensional homotopy quantum field theory, {I}.
\newblock {\em International Journal of Mathematics}, 23(09):1250094, 2012.

\bibitem[TvK15]{TvK15}
Ryan Thorngren and Curt von Keyserlingk.
\newblock Higher {SPT}'s and a generalization of anomaly in-flow, 2015.
\newblock arXiv:1511.02929.

\bibitem[Wil66]{Williamson1966}
Robert~E. Williamson, Jr.
\newblock Cobordism of combinatorial manifolds.
\newblock {\em Annals of Mathematics}, 83(1):1--33, 1966.

\bibitem[Wit88]{Witten88}
Edward Witten.
\newblock Topological quantum field theory.
\newblock {\em Communications in Mathematical Physics}, 117:353--386, 1988.

\bibitem[Wit89]{Witten89}
Edward Witten.
\newblock Quantum field theory and the {Jones} polynomial.
\newblock {\em Communications in Mathematical Physics}, 121:351--399, 1989.

\bibitem[WWW17]{WWW18}
Juven Wang, Xiao-Gang Wen, and Edward Witten.
\newblock Symmetric gapped interfaces of {SPT} and {SET} states: systematic
  constructions, 2017.
\newblock arXiv:1705.06728.

\bibitem[Yet93]{Yetter93}
David~N. Yetter.
\newblock {TQFT}'s from homotopy 2-types.
\newblock {\em Journal of Knot Theory and Its Ramifications}, 2(1):113--123,
  1993.

\end{thebibliography}

\appendix
\section{Adjacent relations}\label{app:adjacent}

This appendix proves the annular representative and three-cut
calculations used in Section~\ref{sec:moves}. The starting point is
the adjacent move of \cite[Theorem~6.9]{Liu24} and its equivariant
form \cite[Theorem~6.9]{FL26}. All comparisons retain
the full boundary labeling, collar, and filling class.

\subsection{Partial caps and traces}
\label{subsec:cap-criterion}

The following criterion isolates the algebraic consequence of the
partial-cap diagrams used in the group proof. We first specify
the required data and identities, then construct them for actual
collared product cores with the geometric $Z$-induced traces.

\begin{defi}[Marked partial-extension data]
\label{def:marked-caps}
Fix $0\le k\le n-2$. The data of a \textbf{marked partial-cap
system} are:
\begin{itemize}
\item the finite-dimensional semisimple disk algebras $\mathfrak{B}_D$ and
their nondegenerate cyclic traces $t_D$;
\item for each primitive $(k+1)$-bimodule label $\gamma$ with
endpoint primitive labels $e\in \mathfrak{B}_D$ and $f\in \mathfrak{B}_E$, a nonzero
trace $\tau_\gamma$;
\item linear maps $T_\gamma:\mathfrak{B}_D\to \mathfrak{B}_E$ and
$S_\gamma:\mathfrak{B}_E\to \mathfrak{B}_D$, represented by admissible decorated
annuli with the required side boundary, and with the entire
comparison backgrounds and markings specified.
\end{itemize}
The required properties are:
\begin{itemize}
\item \begin{align}
 fT_\gamma(e)f&=T_\gamma(e),&
 eS_\gamma(f)e&=S_\gamma(f),\label{eq:cap-corners}\\
 t_E(T_\gamma(e))&=\tau_\gamma,&
 t_D(S_\gamma(f))&=\tau_\gamma.\label{eq:cap-traces}
\end{align}
\end{itemize}
The annular backgrounds include the actual surface comparison
when $k=1$; no quotient by all elements of $\Pi_2$ is performed.
The intended value of $\tau_\gamma$ is $\Tr(\gamma)$. Its
nonvanishing follows from Lemma~\ref{lem:primitive-span-trace}
when $\gamma$ is primitive in its own semisimple disk algebra
with the indicated nondegenerate trace.
\end{defi}

\begin{prop}[Partial caps from a collared product core]
\label{prop:constructed-caps}
Let $q=n-k\ge2$. Let $C$, with support $D^k\times I$, be an
actual $\chi$-labeled collared core from $D$ to $E$, with
the prescribed side product $\partial D^k\times I$.
Put $\mathfrak{B}_C=\mathfrak{B}(C\times D^{q-1})$, and let
$P:\mathfrak{B}_D\to \mathfrak{B}_C$ and $J:\mathfrak{B}_E\to \mathfrak{B}_C$ be insertion in its two
endpoint product collars. Use on each product disk algebra
the geometric trace obtained by closing with its reflected bare cap.
If idempotents $e,f,\gamma$ satisfy
\[
 P(e)\gamma J(f)=\gamma,
\]
then the resolved disk operations construct marked annular maps
$T_\gamma:\mathfrak{B}_D\to \mathfrak{B}_E$ and $S_\gamma:\mathfrak{B}_E\to \mathfrak{B}_D$ satisfying
\[
 fT_\gamma(e)f=T_\gamma(e),\qquad
 eS_\gamma(f)e=S_\gamma(f),
\]
and
\[
 t_E(T_\gamma(e))=t_C(\gamma)
                   =t_D(S_\gamma(f)).
\]
The complete comparison backgrounds are retained in these maps.
If the three algebras are finite-dimensional semisimple with nondegenerate geometric
traces and the idempotents are primitive, then $t_C(\gamma)\ne0$.
\end{prop}
\begin{proof}
We first record the endpoint-collar motion used below.
The maps $P,J$ are unital algebra maps, and their images are central.
Choose one normal stacking coordinate $z$ of $C\times D^{q-1}$
and an inward endpoint collar coordinate $t$. An endpoint coupon
can be shrunk and moved past any interior coupon through the unused
endpoint strip in the $(t,z)$-rectangle. A polygonal path in that
strip, thickened by a small rectangular neighborhood, gives a PL
isotopy fixed at the external boundary and near the interior coupon.
Take its product with the remaining coordinates; near
$\partial D^k$, taper it in the specified side collar after
shrinking the coupon away from that boundary.
Every stratum in the region of motion is pulled back from the
endpoint core, so all labels are transported literally.
This proves centrality, including $q=2$, when $\mathfrak{B}_C$ need not be
commutative. Moving and then merging two endpoint coupons proves
multiplicativity. Idempotence and the assumed bimodule equation
now give
\[
 P(e)\gamma=\gamma P(e)=\gamma,
 \qquad J(f)\gamma=\gamma J(f)=\gamma.
\]

Choose a collared angular disk $B\subset S^{q-1}$ and form
$W=C\times S^{q-1}$, with the actual labeling pulled back from $C$.
This is the annulus from $D\times S^{q-1}$ to $E\times S^{q-1}$.
Insert $\gamma$ in the carrier $C\times B$, retaining its entire
boundary collar. Capping its inner boundary by $x\in \mathfrak{B}_D$ defines
$T_\gamma(x)$. The resulting product-relative extension class is the class for
$E$: after replacing coupons by their relative extension classes, its closure
is the boundary background of $C\times D^q$ and extends over that
product ball. Since $q-1\ge1$, every core stratum outside the
coupon acquires a positive-dimensional angular factor; no bare
zero-dimensional interior stratum is introduced.

Orient all pieces using this product ball, with its angular
carrier oriented as the supplied $\gamma$ color. Use the incoming
and outgoing collar identifications and reflected closing caps
induced by that orientation. To obtain the reverse annulus, reverse
the core interval and one angular coordinate simultaneously.
Their two signs cancel. Transport both the labeling and the
coupon by this orientation-preserving map, and cap the E-end.
This defines $S_\gamma$ using the reversed actual comparison,
without choosing another background.

Write $T_b$ for the same construction with any $b\in \mathfrak{B}_C$ in
the angular carrier. The endpoint-collar motion proves
\[
 aT_b(x)=T_{J(a)b}(x),\qquad
 T_b(x)a=T_{bJ(a)}(x).
\]
Both are equalities of disk diagrams modulo the declared local
relations. With $a=f$ and $b=\gamma$, absorption gives the first
corner identity. Transporting the argument to the reverse
annulus gives the second.

For the traces we prove the more general identity
\begin{equation}\label{eq:constructed-cap-trace}
 t_E(T_\gamma(x))=t_C(P(x)\gamma).
\end{equation}
Close by the reflected bare E-cap and insert the specified side
collars. This presents the closed diagram on
$\partial(C\times D^q)$, with $\gamma$ in $C\times B$, $x$ on
the D-end cap, and the bare background elsewhere. Move the
shrunken $x$ coupon around the lower product corner into the
endpoint strip of the angular carrier. In the normal
two-dimensional slice this is a boundary motion around a PL
rounded rectangle. Its product with the other coordinates is
supported where the background is the D-product. The coupon
therefore becomes $P(x)$ next to $\gamma$, and the local
operation gives $P(x)\gamma$.

Choose the cubical model $D^q=D^{q-1}\times I$, with
$B=D^{q-1}\times\{1\}$. Now
$C\times D^q=(C\times D^{q-1})\times I$, whose boundary is the
two product disks joined by their product side collar.
Thus the same oriented closed diagram is precisely the
geometric trace on the right side of
\eqref{eq:constructed-cap-trace}. This proves that equation by
the isotopy and gluing axioms for $Z$.
Setting $x=e$ and absorbing $P(e)$ proves
$t_E(T_\gamma(e))=t_C(\gamma)$.
Cutting the same closed diagram at the opposite endpoint gives
$t_D(S_\gamma(y))=t_C(\gamma J(y))$, and $y=f$ gives the
remaining equality. No orientation-reversing invariance of
$Z$ is used. Finally, the primitive-trace lemma proves the
nonvanishing assertion.
\end{proof}

\begin{prop}[Nonzero caps give annular equivalence]
\label{prop:cap-equivalence}
Under Definition~\ref{def:marked-caps}, there are linear
combinations of the specified annular operations sending $e$ to
$f$ and $f$ to $e$. In particular, a representative system taking
one primitive per such annular-equivalence class cannot contain
both endpoint labels of a nonzero primitive bimodule as distinct
representatives.
\end{prop}
\begin{proof}
The corner identities and $f\mathfrak{B}_Ef=\C f$, $e\mathfrak{B}_De=\C e$ give
\[
 T_\gamma(e)=c f,\qquad S_\gamma(f)=d e.
\]
Taking traces gives
$c=\tau_\gamma/t_E(f)$ and $d=\tau_\gamma/t_D(e)$.
All these scalars are nonzero. Multiplying the two annular maps
by $c^{-1}$ and $d^{-1}$ respectively gives the claimed maps.
Only their values on the primitive labels are asserted; the
maps are not claimed to be inverse on the whole disk algebras.
\end{proof}

\begin{rmk}[The scope of the cap construction]
Proposition~\ref{prop:constructed-caps} supplies the required
maps and identities for actual collared core bimodules with
the standard $Z$-induced traces. It does not require a separate
trace-identity axiom in that geometric setting. It does require
the core, endpoint collars, and their labeled realizations;
an abstract higher label without such data is not yet covered.
Replacing the geometric traces by unrelated cyclic functionals
would also require a new compatibility argument.
\end{rmk}

\subsection{The annular representative calculation}
\label{subsec:completed-pairs}

An adjacent identity is stronger than equality for one closed
test diagram when it holds with every decoration of the untouched
external disk. This distinction gives a useful way to compare
shell choices without first assuming invariance under local
relations of an unevaluated surgery sum.

Fix an empty-disk color $c$. Write
$B_c(x,y)=Z(x\cup y)$ for its reflected pairing. Let
$\mathcal P_c$ be a set of admissible marked presentations of
an $n$-disk with color $c$, and let
\[
 q_c:\C\langle\mathcal P_c\rangle\longrightarrow V_c
\]
be their evaluation by the disk operations. The markings include
the actual cutting collars. We do not identify presentations
merely because their background maps are homotopic.

A \emph{completed local comparison rule} consists of a finite adjacent
two-cut expansion for each $P\in\mathcal P_c$, with all core
comparisons and their stratified labeled presentations specified. Its outgoing
local boundary is an $n$-disk with the same marked outer collar;
any additional isolated ball components are evaluated by the
defining sphere functional. Thus the comparison rule gives a map on the
free presentation space
\[
 \widetilde C:\C\langle\mathcal P_c\rangle\longrightarrow V_c.
\]
Only the original disk operations and evaluations of isolated
balls are used in defining this map. In particular its descent
through $q_c$ is not part of the definition. A comparison rule may depend
on a fixed earlier state and on labels already selected within
the pair. It is chosen independently of the reflected test
vector and of any state not yet selected.

\begin{lem}[Descent by all reflected tests]
\label{lem:completed-pair-descent}
Suppose a completed local comparison rule satisfies
\begin{equation}\label{eq:completed-tests}
 B_c\bigl(\widetilde C(P),y\bigr)
       =B_c\bigl(q_c(P),y\bigr)
 \qquad(P\in\mathcal P_c, y\in V_{\overline c}),
\end{equation}
with the same comparison rule for every $y$. Then
$\widetilde C=q_c$. In particular the comparison rule kills
$\ker q_c$ and descends to the identity on $\operatorname{im}q_c$.
If $q_c$ is surjective, it defines the identity of $V_c$.
Any two comparison rules satisfying these hypotheses have identical
completed outputs, even when their intermediate colors and
state sets are different.
\end{lem}
\begin{proof}
For a fixed presentation $P$, the vector
$\widetilde C(P)-q_c(P)$ pairs to zero with every reflected
vector. Nondegeneracy gives
$\widetilde C(P)=q_c(P)$. Extend linearly over the free
presentation space. This proves the equality of maps and its
descent. Apply it separately to the two comparison rules for the last
assertion. Neither local-relation invariance of the unevaluated
sum nor a pre-existing TQFT is used.
\end{proof}

Surjectivity can be arranged in an explicitly supplied uniform
input-slot model: every $x\in V_c$ is placed in a coupon, with
the cutting collars disjoint from that coupon. If only a
specified collection of geometric presentations admits the
chosen cuts, the conclusion is instead the stated identity on
their image; surjectivity must not be silently inferred from
the existence of cuts for one diagram.

\begin{lem}[A common actual ball cap fixes the filling color]
\label{lem:common-actual-cap}
Let $D_-$ and $D_+$ be parameterized $n$-disks with the same
entire marked boundary and collar. Suppose there is a specified
complementary $n$-disk $C$, with its background fixed, such
that $D_-\cup C$ and $D_+\cup C$ are the boundaries of actual
background-labeled $(n+1)$-balls. Assume these are the collared
two-disk decompositions supplied by the local model. Then
$D_-$ and $D_+$ have the same relative filling class, in
particular when $n=2$.
\end{lem}
\begin{proof}
Glue the two balls along their specified copies of $C$,
reversing the orientation of the second ball. Their collared
two-disk decompositions identify this union with an
$(n+1)$-ball; its boundary is the difference sphere
$D_-\cup\overline{D_+}$. The actual maps agree on $C$ and
therefore glue. Thus the difference sphere extends over a
ball, which says precisely that the two disk fillings agree
relative to their marked boundary. No vanishing of $\pi_n$
is used, and no assertion about the complement of an
arbitrarily embedded disk is required.
\end{proof}

\begin{prop}[Open-cap form of the representative calculation]
\label{prop:open-pair-cap}
Use the actual collared core construction of
Proposition~\ref{prop:constructed-caps}, with $0\le k\le n-2$.
Assume the endpoint disk algebras are finite-dimensional
semisimple, their geometric traces are nondegenerate, and
the representatives $\beta$ and the surviving corner labels
$\gamma$ are primitive as in that construction. Suppose an adjacent
pair is opened at the bare outgoing product disk of a
representative $\beta$-tube, retaining the first coupon at
the incoming endpoint. On a surviving endpoint-bimodule
label $\gamma$, the opened outgoing disk is the partial
cap $T_\gamma(\beta)$. Consequently
\begin{equation}\label{eq:open-pair-cap}
 T_\gamma(\beta)
       =\frac{\Tr(\gamma)}{\Tr(\beta)}\,\beta.
\end{equation}
If the actual finite second-state set obeys its sector mass
identity, its completed representative output is $\beta$,
as an equality of vectors before any reflected test is
attached.
\end{prop}
\begin{proof}
The geometric identification is made by gluing, not by
comparing only one scalar closure. The second replacement
core is the actual collared $(k+1)$-disk $C_\gamma$.
Its new angular boundary is
$C_\gamma\times S^{n-k-1}$, carrying $\gamma$ in its
specified angular carrier. The unremoved part of the first
new tube caps the incoming endpoint by the $\beta$-disk.
Cutting at the specified bare outgoing product disk leaves
exactly these pieces with their side collars. These are
the definition of $T_\gamma(\beta)$ in the constructed-cap
model. All their complete backgrounds, including the
retained comparison data, are those of the actual pair.
No second cap or replacement bridge is introduced.
The original outgoing $\beta$ collar projectors are retained;
endpoint absorption gives
$\beta T_\gamma(\beta)\beta=T_\gamma(\beta)$, so they do
not create an extra factor.

The endpoint absorption gives
$T_\gamma(\beta)\in\beta \mathfrak{B}_D\beta=\C\beta$.
The constructed trace identity and nonzero primitive trace
give
\[
 \Tr\bigl(T_\gamma(\beta)\bigr)=\Tr(\gamma),
 \qquad \Tr(\beta)\ne0,
\]
which proves \eqref{eq:open-pair-cap}. Before this step,
a nonzero endpoint corner with first label $\widehat\beta$
forces annular equivalence of $\widehat\beta$ and $\beta$;
the fixed annular representative system therefore leaves
only $\widehat\beta=\beta$, as in the adjacent calculation.
The weighted open output is now
\[
 \frac{\Tr(\beta)}{\mu(\beta)}
 \sum_{\gamma\in\mathcal E(\beta;s)}
       \frac{\Tr(\gamma)}{\mu(\gamma)}T_\gamma(\beta)
 =\frac{1}{\mu(\beta)}
 \sum_{\gamma\in\mathcal E(\beta;s)}
       \frac{\Tr(\gamma)^2}{\mu(\gamma)}\,\beta
 =\beta.
\]
This equality is in the original disk space. Pairing it
with any reflected vector, or applying any fixed linear
disk operation, preserves it.
\end{proof}

The opening in this proposition is part of the specified
standard collared pair. For a different geometric realization
one must check that its opened output is this partial-cap
operation. Equality after closing with one bare cap alone
does not establish that assertion. Together with protected
representative reductions and marked interchange leaving the
test disk untouched, the proposition supplies the all-tests
version of the adjacent proof.

\begin{prop}[Comparison of completed shell choices]
\label{prop:completed-shell-comparison}
Let $n\ge2$. Fix the external collared interface of an actual
free-facet cancelling block and its background. Assume that
each completed comparison rule under consideration is a legal finite
realization of the adjacent calculation, and that the adjacent
identity holds for that same comparison rule after attaching every
reflected test outside the block. Then all these comparison rules
induce the same completed local output. On every interface
space presented by these diagrams, that output is the original
vector.

In particular this compares different Move~$1$ shell classes
after completion by Move~$2$. For the following scalar mass
criterion assume $n\ge3$. For a fixed past history $\eta$,
a first label $\beta$, and its chosen bridge $b_{\eta,\beta}$,
write
\[
 s(\eta,\beta,b_{\eta,\beta})
\]
for the actual second-cut sector. This sector may vary with
all three arguments. For the representative-tube calculation
it is sufficient that the finite sum satisfies
\begin{equation}\label{eq:completed-sector-mass}
 \sum_{\gamma\in
 \mathcal E_1(\beta;s(\eta,\beta,b_{\eta,\beta}))}
 \frac{\Tr(\gamma)^2}{\mu(\gamma)}=\mu(\beta)
\end{equation}
for every sector encountered, together with the representative,
incidence, closure, and all-tests hypotheses of the adjacent
calculation. No bijection between the second-label sets of two
different bridges is needed.
\end{prop}
\begin{proof}
The incoming and outgoing local boundaries in the cancelling
block are $n$-disks with the same entire marked boundary and
collar. They have actual filling maps. The standard
free-facet block before and after the completed modification
has the same fixed complementary cap: the modification is
a collar bulge of its other boundary disk. Thus
Lemma~\ref{lem:common-actual-cap} identifies their resolved
colors, even in dimension two. Alternatively, for $n\ge3$
equality already follows from $\pi_n(B\chi)=0$.
Either argument only checks their type; it does not erase
or identify their stratified labeled diagrams. Evaluate each outgoing disk using the
given disk-operation representation and multiply by the
defining evaluations of any isolated balls. This defines the
free-presentation map of Lemma~\ref{lem:completed-pair-descent}.

Gluing a reflected test outside the block leaves every core,
bridge, state set, and coefficient of the comparison rule unchanged.
The assumed adjacent identity is exactly
\eqref{eq:completed-tests}. The lemma therefore applies.

For the scalar criterion with $n\ge3$, the actual first bridge in the $1$--$2$ pair determines the
complete boundary data of the second core, hence its particular
relative disk sector. After the protected representative and
incidence reductions, its coefficient is
\[
 \frac{\Tr(\beta)}{\mu(\beta)}
 \sum_{\gamma\in
 \mathcal E_1(\beta;s(\eta,\beta,b_{\eta,\beta}))}
 \frac{\Tr(\gamma)^2}{\mu(\gamma)}.
\]
Equation~\eqref{eq:completed-sector-mass} reduces it to
$\Tr(\beta)$ in each case separately. The retained external
test is unaffected by these local reductions. Thus the
all-tests adjacent proof uses the actual sector in each
branch, rather than identifying the intermediate states of
different branches. Applying the descent lemma separately
to each completed comparison rule proves the comparison.
\end{proof}

If the common boundary and its reference data are fixed, a
change of the first bridge translates the second filling
torsor by the transported $\Pi_2$-class, with the orientation of
the gluing included. Different first labels may have different
boundary torsors, so a single formula $s=s_0+a$ is not needed
and need not have a common domain. The proof only requires
\eqref{eq:completed-sector-mass} at the sector actually used.
Visible kernel labels with compensating annuli are included
when they belong to these complete core data.

\begin{rmk}[Exact scope of the comparison]
The proposition uses a proved adjacent identity with every
reflected test, not just its value on one bare cap. The
conditional adjacent theorem supplies this identity whenever
its protected reductions, incidence data, and marked
interchange apply with the test disk left untouched. Numerical
mass equalities alone do not supply those geometric hypotheses.

The conclusion compares completed two-cut outputs. It does
not identify distinct first-shell backgrounds relative to
their new inner interfaces, assert invariance of an isolated
Move~$1$, or compare arbitrary state trees with different
future dependence. In dimension two the same descent argument
works, and the actual collared ball cap supplies the color
match in the free-facet model. The appropriate matrix
completeness identity is still required instead of
\eqref{eq:completed-sector-mass}. For a more general comparison rule
without such a common actual cap, the output color must be
checked separately.
\end{rmk}

\subsection{The bimodule summation}
\label{subsec:typed-incidence}

A representative convention can remove an ambiguity that
would otherwise obscure the scalar conditions. For each
complete marked link, fix its boundary projector list,
collars, and admissible background sector. Take annular
equivalence relative to all these boundary data, and
choose one primitive representative in each such relative
class. In particular, an annular operation used at this
level fixes the boundary projectors; it does not merely
send them to unspecified equivalent projectors. Types
with different prescribed boundary lists are treated
separately. A comparison bridge is chosen once for each
representative by the local comparison rule and is not a second
summation index.

\begin{lem}[Central endpoint blocks]
\label{lem:central-endpoint-blocks}
In the actual collared core model, let
$P:\mathfrak{B}_D\to \mathfrak{B}_C$ and $J:\mathfrak{B}_E\to \mathfrak{B}_C$ be the endpoint maps
of Proposition~\ref{prop:constructed-caps}. Let
$(e_i)_i$ and $(f_j)_j$ be fixed finite orthogonal
idempotent decompositions of the two endpoint units.
Then
\[
 z_{ij}=P(e_i)J(f_j)
\]
are central orthogonal idempotents with sum $1$.
Every primitive idempotent $\gamma\in \mathfrak{B}_C$ is absorbed
by exactly one nonzero $z_{ij}$. The primitive idempotents
of the block $z_{ij}\mathfrak{B}_C$ are exactly the primitive
idempotents of $\mathfrak{B}_C$ absorbed by $P(e_i)$ and $J(f_j)$.
\end{lem}
\begin{proof}
The endpoint maps are unital algebra maps with central
images. Orthogonality and the sum formula follow by
multiplying the two endpoint decompositions. For any
primitive $\gamma$,
\[
 \gamma=\sum_{i,j}z_{ij}\gamma
\]
is an orthogonal decomposition into idempotents. At
least one term is nonzero, and primitivity makes exactly
one term nonzero; that term equals $\gamma$. The last
assertion follows because a central block is a direct
algebra factor: a decomposition inside the block is a
decomposition in $\mathfrak{B}_C$, and any decomposition of an
idempotent in that block remains in the same block.
\end{proof}

\begin{prop}[Exact typed incidence in the adjacent sum]
\label{prop:exact-typed-incidence}
Use the relative typed representative convention above
in the actual standard adjacent construction, with
$n\ge3$ and $0\le k\le n-2$. Let the
old representative tube carry $\beta$. Assume every
candidate second label is included once precisely when
its complete core admits the specified actual comparison
in the sector selected by the first bridge. Then the
surviving second-label set is exactly
\[
 \mathcal E_k(\beta;s)
 =\left\{\begin{array}{l}
 \text{relative primitive representatives with the prescribed}\\
 \text{$\beta$--$\beta$ boundary and sector $s$}
 \end{array}\right\}.
\]
There is no additional multiplicity from a bridge choice.
This conclusion does not require canonical transport of
primitive labels between different typed boundaries.
\end{prop}
\begin{proof}
For a first inserted label $\alpha$, the actual second
link has endpoints $\alpha$ and $\beta$, with the given
lower boundary projector list. The central block lemma
shows that a primitive second label either absorbs this
endpoint block or has zero product with it. Taking the
representatives directly in this typed block is
equivalent to discarding the zero contributions from a
fixed complete endpoint decomposition.

A nonzero primitive in the $\alpha$--$\beta$ block gives
the two nonzero partial caps. The cap-equivalence
proposition therefore makes $\alpha$ and $\beta$
annular equivalent, relative to their common lower
boundary data. The annuli here retain the complete
admissible sector supplied by the actual core: its
underlying $(k+1)$-disk is a comparison between the
endpoint $k$-disks, with their common side fixed.
For $k=1$ this preserves the path class in $\Pi_1$;
for $k=2$ it preserves the relative disk class;
for $k\ge3$ the relative filling class is already
unique. Thus the two first labels belong to the
same sector used by the representative convention.
Since
the first-level representative system has one
representative in this class, $\alpha=\beta$.

The remaining complete link is thus literally the
$\beta$--$\beta$ link, with its prescribed projector
list, collars, and sector $s$. By the stated inclusion
rule the next move sums once over every relative
primitive representative of this typed data, and over
no others. This is exactly the displayed set. A chosen
comparison is attached to each representative after
this set is specified; choosing another comparison
does not create another copy of that representative
in the index set.
\end{proof}

The admissibility inclusion rule in the proposition is
the definition of the typed move, together with the
existence of its actual core comparisons. It is not the
adjacent-invariance conclusion. At the map level the
cylinder criterion checks the required complete filling
class. In a stratified PL model an actual comparison
presentation must also be available, as for every
declared surgery term.

If representatives are instead chosen under an annular
relation that may change boundary projectors, the
proposition need not apply to that set. One must either
transport the complete typed data and prove its effect
on primitive blocks, traces, and multiplicities, or use
the relative convention above. Separate choices for
each actual typed boundary avoid any assumption of
canonical such transport.

\begin{rmk}[Raw kernel indexing requires an interface comparison]
A fixed complete second-core sector may be presented by
raw labels $h\in h_0\Pi_2$ with compensating side annuli.
To rewrite its typed mass as that raw sum, one must
construct either a weight-preserving bijection
\[
 \{(\gamma_h,\text{specified compensator})\}_{h\in h_0\Pi_2}
          /\text{the specified relative equivalence}
 \longrightarrow \mathcal E_1(\beta;s),
\]
or the corresponding equality of complete contraction
tensors after the explicitly supplied interface maps.
Existence of a background compensator alone proves
neither statement. Its operation need not preserve
primitive idempotents or their trace normalization, and
several raw labels can represent the same typed class.
Any finite stabilizer or other fiber multiplicity must
be accounted for by the actual contraction. In the
finite retraction model, the equality is the explicit
identity $(R_s\otimes S_s^*)C_W=C_{V_s}$.
\end{rmk}

\subsection{The highest adjacent relations}
\label{subsec:top-adjacent-base}

At the top nonvector level we use the recursive dimension
convention
\[
 \mu(S)=1\qquad\text{for every primitive $(n-1)$-label }S.
\]
This is the starting definition of the dimensions, not an
additional invariance condition.

\begin{lem}[Top adjacent identities from semisimplicity]
\label{lem:top-adjacent-base}
Let $n\ge3$. Use the geometric operations of
Theorem~\ref{thm:geometric-output} and the complete relative
typed representative convention of
Subsection~\ref{subsec:typed-incidence}. Under (SS) and (CF),
the standard adjacent pairs $(n,n+1)$ and $(n-1,n)$ induce
the identity on the original local disk space. Their
comparison rules are fixed independently of every reflected test.
No additional adjacent-move axiom is required.
\end{lem}
\begin{proof}
Fix the entire lower boundary projector list and its
collars. The geometric top compositions form a linear
category: its objects are the typed $(n-1)$-disk projectors,
and its morphisms are the corresponding top corner spaces.
An incompatible complete boundary has zero morphism space.
All backgrounds and filling sectors are retained. Since
$n\ge3$, an extendible marked $(n-1)$-sphere has a unique
relative $n$-disk filling class. Consequently the
endomorphism algebra of $(D,p)$ is precisely $p\mathfrak{B}_Dp$,
rather than an unrestricted sum of distinct endomorphism
sectors. Composition, identities, cyclic traces, and the
reflected nondegenerate corner pairings are those proved
in Theorem~\ref{thm:geometric-output}.

By (SS), these endomorphism algebras are finite-dimensional
semisimple. Splitting a finite primitive decomposition of
$p$ gives its direct-sum decomposition in the geometric
idempotent completion. Each primitive object $S$ has
$\End(S)=\C\id_S$ and
$d_S=\Tr(\id_S)\ne0$, by
Lemma~\ref{lem:primitive-span-trace}. If a morphism between
two primitive objects is nonzero, the nondegenerate
reflected pairing supplies a reverse morphism whose
composition has nonzero trace. The first composition is
a nonzero scalar identity. Rescaling the reverse morphism
and using that the other endomorphism algebra is also
one-dimensional shows that the two maps are inverses.
Thus nonisomorphic primitive objects have zero morphism
space, and isomorphic ones have one-dimensional morphism
space.

At this level the actual annular support is
\[
 D^{n-1}\times\bigl(I\setminus\tfrac12\Int I\bigr),
\]
the disjoint union of two strips. Each strip evaluates to
a top morphism with its actual typed boundary. An annular
operation between projectors therefore acts as a finite
sum of two-sided compositions. A nonzero image between
primitive projectors implies a nonzero morphism between
the corresponding objects, and hence an isomorphism.
Conversely an isomorphism and its inverse give the two
strips of annular operations in both directions. Thus the
relative annular representatives used by the move are
exactly the simple isomorphism representatives of this
typed category. This argument preserves all lower
projectors and uses no transport between different typed
boundaries.

For any object $X$, choose a primitive decomposition and
identify its summands with these representatives. Write
the resulting inclusions and projections as
\[
 f_{S,i}:S\longrightarrow X,\qquad
 g_{S,i}:X\longrightarrow S,
\]
so that
\[
 g_{S,i}f_{T,j}=\delta_{S,T}\delta_{i,j}\id_S,
 \qquad \sum_{S,i}f_{S,i}g_{S,i}=\id_X.
\]
The nonzero spaces are finite-dimensional by (CF).
Cyclicity shows that the trace-dual of $f_{S,i}$ is
$g_{S,i}/d_S$. Hence
\begin{equation}\label{eq:top-typed-completeness}
 \sum_S\Tr(S)\sum_i
 f_{S,i}\frac{g_{S,i}}{d_S}=\id_X.
\end{equation}
The first move in the $(n-1,n)$ pair has coefficient
$\Tr(S)/\mu(S)=\Tr(S)$; the next move inserts precisely
the inverse tensor of the displayed corner pairing.
The standard collared gluing composes its two strips.
Thus \eqref{eq:top-typed-completeness} is the opened
adjacent identity. The state set, its actual comparisons,
and the inverse tensor are selected from this local input
before attaching an external test. Basis independence of
the inverse tensor makes the identity independent of its
chosen dual bases.

For $(n,n+1)$, the top move inserts the inverse tensor
of the finite-dimensional perfect reflected pairing,
and the last move evaluates its ball cap. Its opened
contraction is the identity by
Proposition~\ref{prop:dual}. Both conclusions are vector
identities before a test is attached; pairing with every
reflected vector gives the required all-tests statements.
\end{proof}

\begin{rmk}[Why the top annulus has no hidden kernel sum]
\label{rmk:top-strip-sector}
The top typed category for $n\ge3$ uses all admissible
top morphisms, not a neutral summand chosen from a larger
top endomorphism space. An endomorphism of $(D,p)$ has
the complete product boundary of $D\times I$.
Its relative $n$-disk filling class is unique because
$\pi_n(B\chi)=0$. Hence its full endomorphism algebra
is $p\mathfrak{B}_Dp$.

In the borderline case $n=3$, the objects $D,E$ are
two-dimensional cores and may carry different relative
$\Pi_2$-classes. They are not automatically connected by
a top morphism. Each component of an actual $q=1$
relative annulus is a three-dimensional strip with
ends $D,E$ and the fixed product side
$\partial D\times I$. The existence of that strip
forces $D$ and $E$ to have the same relative filling
class by Lemma~\ref{lem:cylinder}. Its other strip
cannot cancel this obstruction: each is already a
separate actual filling. Coupon caps do not evade it,
because every resolved three-dimensional coupon cap
itself fills its prescribed boundary. The collar
push-in only adds the already prescribed side product
and inserts no compensating surface charge.

For $n\ge4$ the corresponding relative core ambiguity
lies in $\pi_{n-1}(B\chi)=0$. Thus in every case the
two-strip equivalence used in
Lemma~\ref{lem:top-adjacent-base} is precisely
isomorphism in the complete typed top category.
Its primitive objects have one-dimensional full
endomorphism algebras. This differs from the graphical
$n=2$ endpoint, where $\pi_2(B\chi)=\Pi_2$ leaves
additional top sectors and full homogeneous orbits
must be distinguished from neutral-simple objects.
\end{rmk}

\subsection{Three-cut comparison}
\label{subsec:marked-interchange}

Write $F^k_+$ and $F^k_-$ for the two adjacent-cut expansions
obtained by performing Move~$k$ and then Move~$k+1$ on the two
opposite angular sides. In this notation the first shell, its
background, the parametrizations and the bridges to every
replacement core are part of the expansion. They are not omitted
choices to be made anew after each equality.

\begin{defi}[Marked three-cut interchange]
\label{def:marked-interchange}
The data are:
\begin{itemize}
\item The data are legal, finite adjacent expansions with specified
shell backgrounds and comparison bridges.
\end{itemize}
The
\textbf{marked three-cut interchange property} requires the
following, for each $0\le k\le n-2$ and every common external
diagram to which the displayed expansions apply.
\begin{itemize}
\item The two iterated expansions
\begin{equation}\label{eq:marked-interchange}
 F^{k+1}_-F^k_+\quad\hbox{and}\quad F^{k+1}_+F^k_-
\end{equation}
admit realizations in the same collared local comparison region,
fixed on its entire external interface.
\item After identifying the common marked interface spaces,
the two finite expansions determine the same element of the
corresponding resolved local diagram space. The identification
preserves sectors and the complete inverse-pairing tensors.
A state bijection preserving coefficients and final decorated
diagrams is sufficient. A sector-preserving linear change of
basis is also allowed; independently chosen top bases need not
match term by term.
\item The comparison transports each specified shell and its
background. If a reference disk or bridge changes, its induced
map of relative filling torsors is recorded and used on both
sides. In particular an $\Pi_2$-sector is never replaced by an
unrestricted sum over its torsor, and different raw lifts are
not counted a second time.
\end{itemize}
These conditions concern formal diagrams and their indexing,
before applying $Z$. They do not assume adjacent invariance.
\end{defi}

The following criterion organizes the descending adjacent-move proof. Its geometric hypotheses will be verified in the actual protected meridional model below.

\begin{thm}[Two-cut reduction criterion for $n\ge3$]
\label{thm:conditional-adjacent}
Let a $\chi$-equivariant $S^n$-algebra be equipped with finite typed
surgery expansions and a fixed annular representative system.
Assume the following local statements.
\begin{itemize}
\item The two highest adjacent expansions are the inverse
pairing identity and the finite semisimple matrix completeness
identity. All local traces used below are nondegenerate cyclic
traces.
\item Each diagram to be cut admits a product region as in
Proposition~\ref{prop:protected-span}. Moreover, replacement
of a primitive by its chosen annular representative gives a
linear combination of representative tubes plus finitely many
local null terms, each disjoint from the first surgery region and from at least one of the two
alternative second cutting regions. The actual marked annular bridges are retained
in this replacement.
\item Marked partial-extension data exist; Proposition~\ref{prop:constructed-caps}
supplies them for the stated geometric core model. On a representative
$\beta$-tube, the two surgery expansions enumerate precisely
the primitive endpoint-bimodule labels, with their actual
fixed-background sectors and with no multiplicity from a choice
of a bridge. Closing a surviving label $\gamma$ evaluates to
$\Tr(\gamma)$ by the endpoint absorption and trace operations.
\item Marked three-cut interchange holds.
\end{itemize}
For $0\le k\le n-2$, let
$\mathcal E_k(\beta;s)$ be the resulting set of irreducible
$\beta$--$\beta$ bimodule representatives in the actual sector
$s$. Suppose the nonzero numbers $\mu(\beta)$ satisfy
\begin{equation}\label{eq:conditional-sector-mass}
 \sum_{\gamma\in\mathcal E_k(\beta;s)}
 \frac{\Tr(\gamma)^2}{\mu(\gamma)}=\mu(\beta)
\end{equation}
for every sector occurring in these expansions. Then every
adjacent expansion preserves $Z$.

For $k=0$, condition~\eqref{eq:conditional-sector-mass} is the
condition (MI-1) over the specified $\Pi_1$-sector. For $k=1$, it
is condition (MI-2) over the specified relative $\Pi_2$-sector.
For $k\ge2$, it is the ordinary recursion when the shell and
the fixed link determine the full admissible sum.
\end{thm}
\begin{proof}
The two highest adjacent identities are the first hypothesis.
Proceed downwards in $k$. Suppose the $(k+1,k+2)$ adjacent
identity has been established. Apply $Z$ to the formal
interchange~\eqref{eq:marked-interchange}. The induction
hypothesis removes the leftmost adjacent expansion on each
side, and gives
\[
 ZF^k_+=ZF^k_-.
\]
All sums are finite, so this is an equality on every linear
combination in the specified domain.

Use the protected representative reduction in the second
hypothesis. A local null term avoiding the positive cut has
zero image under $ZF^k_+$, because its unchanged local
disk-operation relation survives the cutting operation and
$Z$ respects that relation. The corresponding statement holds
for a term avoiding the negative cut. Equality of the two
evaluations therefore kills both kinds of terms. It remains
to evaluate a representative tube.

For such a tube, initially sum over the first inserted
representative $\widehat\beta$ and the endpoint-bimodule
labels $\gamma$. A nonzero such label yields annular
equivalence of $\widehat\beta$ and $\beta$ by
Proposition~\ref{prop:cap-equivalence}. Since both are in the
fixed representative system, only the representative $\beta$
contributes. The incidence and closure hypotheses now give
\[
 ZF^k_\pm(\text{$\beta$-tube})
 =\frac{\Tr(\beta)}{\mu(\beta)}
   \sum_{\gamma\in\mathcal E_k(\beta;s)}
   \frac{\Tr(\gamma)}{\mu(\gamma)}\Tr(\gamma).
\]
Equation~\eqref{eq:conditional-sector-mass} reduces this to
$\Tr(\beta)$, the evaluation of the original tube. Linearity
and the null-term argument finish the induction.
\end{proof}

\begin{rmk}[What this theorem does and does not remove]
The theorem permits different $\Pi_2$-classes of the first shell
in the $1$--$2$ calculation: each actual class has its own
admissible second-cut sector, and the same numerical
normalization applies. It establishes equality after the
paired adjacent calculation. It does not identify those shell
backgrounds as relative homotopy classes, or prove invariance
of an individual Move~$1$ with an arbitrary exterior.

Section~\ref{sec:moves} supplies the controlled PL comparisons for these complete marked expansions. It proves continuation, shellable-tail evaluation, local-policy and triangulation independence, followed by ball factorization. The restart and global-relation proofs then establish the hypotheses of the reconstruction theorem in their dependency order.
\end{rmk}

Appendix~\ref{app:local-coordinate-models} records an explicit common
cubical comparison and the radial background-class lemma. The local
argument now uses an actual meridional chart in the retained stratified labeled
presentation.

\subsection{Meridional cuts}
\label{subsec:generic-meridian}

The final cut in a three-cut comparison is auxiliary data.
One can find its actual product chart directly in the common
bulk after the two middle cuts. No radial replacement of the
background, or equality of the two middle core types, is needed.

\begin{lem}[A generic meridian is an actual product core]
\label{lem:generic-meridian}
Let $J$ be a parameterized PL $m$-disk, let $s\ge1$, and
give $W=J\times S^s$ a finite recursive PL stratified labeled presentation,
with its full coherent $\chi$ labels and marked boundary faces.
Assume its finitely many coupon carriers can be taken small
around their marked points. Then there are a point $p\in S^s$,
a small angular $s$-disk $C$, and a product chart
\[
 h:(J\times\{p\})\times C\longrightarrow\pi^{-1}(C),
 \qquad \pi h=\operatorname{pr}_C,\qquad h_p=\id,
\]
for the full marked stratified labeled presentation. Here $\pi:W\to S^s$
is the ordinary projection. The core $J\times\{p\}$
is a proper stratified $m$-disk; its core boundary is on
$\partial W$, and the chart misses the coupon carriers.
The chart uses its induced boundary parameterizations and
collars. It is not asserted to fix a previously prescribed
boundary coordinate system.
\end{lem}
\begin{proof}
Triangulate the projection using \cite[Lemma 1.1.2, p.~3]{Williamson1966}, together with every closed
filtration term, boundary face, and marked coupon point.
Choose $p$ in the interior of a top-dimensional target
simplex, away from the images of those finitely many
points, and take a sufficiently small closed disk $C$
there. Shrink the coupon carriers, in their given collars,
so that $\pi^{-1}(C)$ misses them.

The simultaneous simplicial product trivialization of \cite[Theorem 1.3.1, pp.~4--5]{Williamson1966}, over
that target simplex preserves every source subcomplex
\cite[Lemma 1.1.2 and Theorem 1.3.1]{Williamson1966}.
Normalize its central fiber to the identity. This gives
the displayed $h$, preserving all boundary faces and
all filtration terms. The product-slice property of a
recursive PL stratification gives the core its required
stratification: an original $r$-stratum has dimension
$r-s$ on the fiber, with its original normal link.
In particular the fiber is a stratified manifold with
the stated boundary, rather than merely a filtered
polyhedron.

Each complete labeled local diagram is transported by
$h$. Its ordered crossing words, two-dimensional pastings,
flags, and coherence equations are therefore unchanged.
Since $C$ is connected, the labels on product strata are
the labels of the central fiber. Thus $h$ is the required
actual product chart. This proof constructs a chart for
the existing presentation; it neither replaces its map
by a homotopic map nor changes any component of the specified stratification.
\end{proof}

\begin{prop}[Formal interchange for actual meridional pairs]
\label{prop:generic-meridian-interchange}
Let $n\ge3$, $0\le k\le n-2$, $q=n-k\ge2$, and
$H=D^k\times I$. After a common first Move~$k$, suppose
the local shell has support $H\times S^q$. Choose two
disjoint standard angular balls $B_+,B_-\subset S^q$,
with buffered normal neighborhoods. Assume the corresponding
middle cores $H\times\{p_+\}$ and $H\times\{p_-\}$
are actual legal Move~$k+1$ cores. Their background types
may differ. Fix finite middle state sets and actual shells
as functions of the earlier history and the respective
local middle label, independently of the other middle
label and the order of these two cuts.

Then the two four-move expansions admit the same legal
final Move~$k+2$ as an adjacent cut, and their formal
outputs agree. All arbitrary actual first and middle
shell presentations are retained. The first and middle
comparison rules can be fixed independently of an external
reflected test; the auxiliary final chart may be chosen
separately in each resulting common diagram.
\end{prop}
\begin{proof}
For each first label and each pair of middle labels, the
two middle modifications have disjoint supports. Their
complete physical outputs are therefore literally the
same in either order. The underlying support is
\[
 H\times\bigl(S^q\setminus
       (\operatorname{Int}B_+\cup\operatorname{Int}B_-)\bigr)
 \cong (H\times I)\times S^{q-1}.
\]
Use a standard angular cylinder identification, with its
end collars those of $B_+$ and $B_-$. Put $J=H\times I$.
It is a $(k+2)$-disk. Apply
Lemma~\ref{lem:generic-meridian} to this actual common
output, with $s=q-1$. The resulting core $J\times\{p\}$
and its product normal $(q-1)$-disk give a legal final
Move~$k+2$. All changes of core type between the two ends,
including annular comparison data and $\Pi_2$-charges, are
part of this central fiber.

Here the final core is exactly a meridian of the ordinary
angular cylinder. After only one middle cut, the remaining
angular region is a $q$-ball; the other middle core is
its interior meridional point. Its removal leaves the
displayed cylinder, and the selected meridian is the
standard next adjacent core. Equivalently, take the
two-dimensional meridional rectangle and its collared
proper crosscut, then multiply by the remaining normal
coordinates and by $D^k$. This is the same exact
adjacent-core model as in the cubical comparison.
The chart $h_p=\id$ leaves this underlying core fixed.
Its induced collars, labels, and orientations are used
on both sides. No identification of independently
prescribed boundary normal coordinates is presumed.

Choose the final state set, its actual comparisons, and
its inverse-pairing tensor once for this common final
input. Both orders then give
\[
 \sum_{\beta,\gamma_+,\gamma_-,\lambda}
 w_\beta w_{\gamma_+}w_{\gamma_-}w_\lambda
 D(\beta,\gamma_+,\gamma_-,\lambda).
\]
The final state range may depend on both middle labels.
Finite distributivity interchanges the two independent
middle sums. At the top index the inverse-pairing tensor
is basis independent. This is a formal equality before
any numerical adjacent identity is applied.
\end{proof}

\begin{rmk}[Why no common auxiliary chart for all tests is needed]
To prove $ZF^k_+=ZF^k_-$, apply the preceding formal
comparison to one fixed external test, and then use the
already established higher adjacent identity to remove
its two final adjacent expansions. The auxiliary final
chart may depend on that test because the higher identity
holds for every legal chart of the stated class. The
original $F^k_+$ and $F^k_-$ comparison rules remain fixed.
Consequently the resulting equality holds for every
test with those same original comparison rules, as required
by Lemma~\ref{lem:completed-pair-descent}.

If a common final chart is desired for a finite family,
triangulate all its projections and closed marks
simultaneously and choose $p$ in a common top-dimensional
target cell away from its finite coupon images. The
argument does not require such a simultaneous choice
over the infinite set of all vectors in a test space.
\end{rmk}

\begin{lem}[An actual relative labeled prism]
\label{lem:actual-wall-prism}
Let $n\ge2$. Two finite $\chi$-labeled $n$-disk
presentations of the same empty-disk color admit
an actual coherent background presentation on
$D^n\times I$, with their prescribed endpoint collars
and with the given product side collar. Algebraic
coupon vectors are left on the boundary; only their
specified background caps enter the bulk construction.
\end{lem}
\begin{proof}
Join the two endpoint background disks by their fixed
side collar, reversing the second orientation. This
is an actual $\chi$-labeled $n$-sphere. Preserve
its entire physical product collar and cone the
inner boundary, stratum by stratum, with its labels.
Every coned stratum has dimension one larger than
its boundary stratum. Thus its codimension is unchanged,
and every codimension-one, -two, or -three equation
away from the apex is the original boundary equation.

For $n\ge3$ the apex has codimension at least four
and creates no additional crossed-module equation.
Its recursive filtered link is the original stratified
$n$-sphere, so it is an allowed bulk stratum. For
$n=2$ the apex has codimension three; its one new
spherical coherence condition is that the marked
$\Pi_2$-charge of the difference sphere is the identity.
The equality of the resolved filling classes gives
exactly this condition.

The collared cone is a PL $(n+1)$-ball. The specified
boundary identification with the two ends and side
of $D^n\times I$ extends over the ball, while the
already preserved product collar is retained. This
gives the claimed actual prism. Bulk zero-strata are
allowed here; the prohibition of bare interior
zero-strata in a disk operation is not a prohibition
on bulk apex strata. The construction does not extend
a vector into the bulk or identify different stratified labeled
diagrams by homotopy.
\end{proof}

\begin{prop}[Application to a protected representative reduction]
\label{prop:protected-generic-adjacent}
Use the standard protected spanning and annular recut
model with its fixed first-surgery collar and two
disjoint prescribed angular windows. Choose the small
coupon carriers so that every term has a bare product
disk in each of these windows, with the appropriate
core type; these two types need not agree. Suppose the
initial actual bulk and first-cut data are given.

Then all terms admit actual bulk presentations and
legal meridional second cuts in these windows. For
each supported null relation, the first cut and the
second cut in its avoided window can be retained
literally, with the same local comparison rule.

Proposition~\ref{prop:generic-meridian-interchange}
supplies the marked interchange needed by the adjacent
proof on these terms. With the open-cap calculation and
the sector mass identities, its downward induction
proves the adjacent identity for every reflected test
in this controlled class. A separate marked-interchange
axiom is unnecessary for this class.
\end{prop}
\begin{proof}
The recut construction can use fixed small north and
south windows. Its initial substitution is supported
away from the south window; its final compression is
supported away from the north window. The intermediate
bare gap has the input core type, whereas the opposite
window may have the output core type of the actual
annulus. This change of type causes no problem in
Proposition~\ref{prop:generic-meridian-interchange}.
It is retained in the final generic meridian.

Here is the actual bulk realization of these terms.
In any one supported disk-operation relation, its
presentations have the same resolved color on the
supporting $n$-disk $R$. Use
Lemma~\ref{lem:actual-wall-prism} to replace its
boundary presentation in a small collar of $R$.
The prism is fixed on the side and at its endpoint
collars. Its support can be chosen disjoint from
the first surgery and from the avoided second
window, because $R$ is disjoint from those specified
closed supports. It consequently retains their
actual backgrounds, charts, state sets, and bridges.
This constructs a bulk for each new boundary term;
it is not an assertion of numerical invariance
under the prism.

Inside the other angular window, the new boundary
term has its stated bare product disk, and the
first replacement tube is a product away from its
small coupon. Project the actual intervening shell
$H\times C_{\mathrm{window}}$ to its angular factor.
The same simultaneous simplicial trivialization as
in Lemma~\ref{lem:generic-meridian}, over a small
top-dimensional target disk inside this window,
gives a legal meridional high core and product chart.
Its central fiber has exactly these prescribed
endpoint types. No isotopy of the retained first
shell is required: use this product chart directly.
The two selected neighborhoods are disjoint and
the safe one has not changed. Finitely many such
relations and first states are involved; choose
their local data once before attaching any external
test. Whenever the same unchanged local input occurs,
use the same comparison rule. This proves the realization and
locality assertions of the proposition.

For each term separately, formal interchange and the
already proved next adjacent identity give
$ZF^k_+=ZF^k_-$. The auxiliary final chart can be chosen
after that term and its test are fixed. A null relation
avoiding the positive second window is evaluated using
$F^k_+$; its first and second local comparison rules are the same
on every term of the relation, by the locality rule just
constructed.
The untouched disk-operation relation therefore remains
a null relation after those cuts and is killed by $Z$.
Use $F^k_-$ for a null relation avoiding the negative
window. Equality of the two evaluations permits both
types of null terms to be discarded.

The remaining representative terms have the open output
of Proposition~\ref{prop:open-pair-cap}. Their sector
mass identity gives the original representative vector,
before the test is attached. Lemma~\ref{lem:top-adjacent-base} supplies the two highest adjacent
identities from semisimplicity and the perfect reflected pairing. Descending induction
therefore proves the claim. It never invokes an
unevaluated-tail or a numerical gauge invariance.
\end{proof}

The fixed north and south windows in this proposition
are the freely chosen windows of the standard protected
recut, not arbitrary independently prescribed knotted
cores. The original coupon can be moved off the small
north gap within its product carrier; after substituting
$T(p^2)$ the same gap is the bare input-type disk.
The south window lies outside that carrier. In the
complement compression the north gap is fixed, and
the final small primitive coupon can again avoid both
windows. These are precisely the small-carrier choices
in the standard annular proof. The first-surgery collar
is retained throughout. Thus the argument supplies the
actual local realizations needed in that model, while
making no general arbitrary-order or global subdivision
assertion.

\subsection{Necessity of (MI-1) and (MI-2)}

\begin{prop}[Pointwise necessity of the two mass identities]
\label{prop:pointwise-mi-necessity}
Let $n\ge3$, and use the $\chi$-equivariant $S^n$-algebra, relative
typed representative convention and global dimensions
of Definition~\ref{def:four-conditions}. Assume (SS) and (CF).
If every actual standard $(0,1)$ and $(1,2)$ adjacent
pair preserves the sphere functional with every reflected
test, for every permitted first-shell comparison, then
(MI-1) and (MI-2) hold on the actual chosen primitive
representative families in every geometrically admissible
complete marked sector.

More precisely, for $k=0,1$, a prescribed primitive
$k$-representative $\beta$ and sector $s$ can be tested
by a standard $\beta$-tube whose completed output is
\[
 \frac{M_k(\beta;s)}{\mu(\beta)}\,\beta.
\]
Thus invariance of these representative tests already
forces the stated mass identity.
\end{prop}
\begin{proof}
First we realize the sector without changing the
representative $\beta$. Use its standard product tube,
with all side collars, projectors and angular coupon
carriers retained. For $k=0$ the first comparison is
an interval between the two marked points. Choose its
path class $q$ and an actual $G$ lift, using
Lemma~\ref{lem:actual-core-comparisons}. Its product
with $S^n$ is a permitted first shell. The bare second
meridian is that interval, with the fixed endpoint
markings. Hence every admissible marked path sector
is realized.

For $k=1$ the two endpoint cores are the same actual
path type underlying $\beta$. Their comparison is
a disk $C$ with its full side product collar fixed.
The classes of such disks form the relative $\Pi_2$-torsor.
Choose the prescribed class and realize it by
Lemma~\ref{lem:actual-core-comparisons}; equivalently,
choose the required $H$ lift of its boundary word.
Use $C\times S^{n-1}$ as the actual first shell.
It has the required fixed product endpoints and
attaching side. Choose a bare angular meridian outside
the finite coupon carriers. The second core is exactly
$C$ in these product coordinates, including its
background and markings. If the previously fixed
orientation convention reverses the comparison or
includes a whisker, apply that fixed invertible
transport when choosing $C$. Thus the induced sector
runs through the entire prescribed relative torsor.
In particular, changing this first shell does not
require a change of $\beta$ or of its side data.

Choose arbitrary permitted comparisons for the other
first-level representatives. They exist by the same
relative filling criterion. The actual choices are
fixed before attaching a reflected test. In the
representative calculation a nonzero second label
between a first label $\alpha$ and $\beta$ gives
their relative annular equivalence. The fixed
representative convention therefore leaves only
$\alpha=\beta$, by
Proposition~\ref{prop:exact-typed-incidence}. Its
second-state set is precisely $\mathcal E_k(\beta;s)$.

The open-cap formula
\eqref{eq:open-pair-cap}, which is proved before any
mass identity is used, gives the completed vector
\[
 \sum_{\gamma\in\mathcal E_k(\beta;s)}
   \frac{\Tr(\beta)}{\mu(\beta)}
   \frac{\Tr(\gamma)}{\mu(\gamma)}
   \frac{\Tr(\gamma)}{\Tr(\beta)}\,\beta
 =\frac{M_k(\beta;s)}{\mu(\beta)}\,\beta.
\]
The sums are finite, the dimensions are nonzero, and
the primitive traces used here are nonzero by the
semisimple geometric trace calculation. Since
$\beta\ne0$ in its resolved disk space, its perfect
reflected pairing has a test nonzero on $\beta$.
Invariance against that test forces
$M_k(\beta;s)=\mu(\beta)$. For $k=0$ this is (MI-1),
and for $k=1$ it is (MI-2). No already completed
adjacent-invariance theorem is used in this argument.
\end{proof}

The quantifier on the first-shell choice is essential.
A statement only about a prescribed weighted mixture
of shell classes can test a corresponding mixture of
sector masses. It need not test each of the above
product shells separately. The proposition explains
why an aggregate raw-fiber mass cannot replace the
pointwise condition for the stronger all-bridge
invariance statement without an additional argument.
The direct assertion concerns representatives used by
the fixed first-level move. If invariance is assumed
for every allowed choice of these representative
families, choose any prescribed primitive as its
class representative to obtain the corresponding
assertion for that primitive as well. A fixed-system
argument alone does not silently change its chosen
representative to an unchosen equivalent idempotent.

The local model and the actual relative representative
convention specify the domain of the statement; the
four listed conditions are its only scalar finiteness,
semisimplicity, and mass requirements. The corollary
does not assert that arbitrary independently
prescribed knotted cores are in this standard class,
or supply arbitrary-order, subdivision, restart,
or global common-interface comparisons. A raw
$h_0\Pi_2$ indexing is an alternative presentation
only after its compensating interface and its
weights have been identified with the typed
contraction, as in
Proposition~\ref{prop:raw-coset-top} at the
two-dimensional graphical endpoint.

\label{app:local-coordinate-models}

\subsection{A cubical coordinate model}
\label{subsec:cubical-interchange}

The formal interchange can be proved in a particular common
local model. The following result keeps the shell comparisons
as data. A complete state may include an algebraic coupon and
a compensating annular layer; its core background means their
combined background.

\begin{prop}[Three-cut interchange in a common cubical shell]
\label{prop:cubical-interchange}
Let $n\ge3$, $0\le k\le n-2$, and put $q=n-k\ge2$.
Use coordinates $(x,t,u,z)$ with
$x\in D^k$ and $z\in\mathbb R^{q-1}$, and set
\[
 U=[-4,4]^{q+1},\quad K=[-1,1]^{q+1},\quad
 B_0=D^k\times U,\quad B_1=D^k\times(U\setminus\mathring K).
\]
Give $B_0$ the original product background
$P_0=f_0\circ\operatorname{pr}_{D^k}$ for a prescribed core map $f_0$.
Suppose the first Move~$k$ produces $B_1$. For each of its
states $\beta$, prescribe a comparison background
\[
 C_\beta:D^k\times[1,4]\longrightarrow B\chi
\]
from the replacement core to the original core, fixed on the
side boundary and equal to the original core background for
radii at least $5/2$. On $B_1$ prescribe its radial pullback
\begin{equation}\label{eq:radial-first}
 P_{1,\beta}(x,t,u,z)
 =C_\beta(x,\max\{|t|,|u|,\|z\|_\infty\}).
\end{equation}
Assume compatible finite stratified labeled presentations and product collars
for these maps have been supplied. Middle replacement
backgrounds are prescribed by radial pullbacks of actual
core-comparison maps, as in the proof. Choose finite state sets
and the final inverse-pairing tensors on the common resulting
data, independently of the order of the two middle moves.

Then the marked three-cut comparison holds in this model. With
the oriented coordinate conventions in the proof, it is
\[
 F^{k+1}_-F^k_+=F^{k+1}_+F^k_-
\]
as an equality of formal local expansions, before applying $Z$.
It also holds for sector-preserving basis changes of the
inverse-pairing tensors; termwise matching is only needed when
the same bases have been chosen.
\end{prop}
\begin{proof}
The first surgery can be supported in
$D^k\times[-3,3]^{q+1}$. The outer-stationarity assumption
on $C_\beta$ makes \eqref{eq:radial-first} agree with the
unchanged old background near and outside that support.

Set $\delta=1/2$, $a=1/4$, and $b=1/8$. The two middle cores
and their neighborhoods are
\[
 H_+=D^k\times[1,4],\qquad
 H_-=D^k\times[-4,-1],\qquad
 U_\pm=H_\pm\times[-\delta,\delta]^q.
\]
Their normal coordinates are $(u,z)$. Their core boundaries
are on the current boundary: $t=\pm1$ is on the inner cube,
$t=\pm4$ is on the outer cube, and the $x$-side is on
$\partial D^k\times(U\setminus\mathring K)$.
They are disjoint legitimate Move~$k+1$ neighborhoods.
Remove $H_\pm\times(-a,a)^q$ in the two middle moves.

For a middle state $\gamma_\pm$, retain a comparison
\[
 K_{\beta,\gamma_\pm}:H_\pm\times[a,\delta]\to B\chi
\]
from its complete replacement core to the old core, constant
in a collar of the outer end and fixed on the side boundary.
Use its pullback by $\max\{|u|,\|z\|_\infty\}$ in the
normal annulus, and keep the old background elsewhere.
On $U_+$ the old radial coordinate is $t$, and on $U_-$ it is
$-t$. These prescriptions therefore glue. They are independent
because $U_+\cap U_-=\emptyset$. The resulting background
after both moves is literally the same in the two orders.

The common final core is $D^k\times R_+$, where
\[
 R_+=([-4,4]\times[1,4])
 \cup([-4,-1]\times[a,1])
 \cup([1,4]\times[a,1]).
\]
This is a polygonal PL disk in the $(t,u)$-plane.
Its neighborhood is
$(D^k\times R_+)\times[-b,b]^{q-1}$.
Every part of its core boundary lies on the current boundary.
Moreover $u\ge a>b$ there. Thus both radial prescriptions
are independent of $z$ on this neighborhood: the first uses
$\max\{|t|,u\}$ and a middle replacement uses $u$.
This proves the required background product condition for the
final Move~$k+2$.

We check that this is the prescribed adjacent core, not merely
another legal core. After only the positive middle strip is
removed, the planar section is a square annulus cut along that
strip. It is a PL disk $T_+$. The remaining negative radial
arc $[-4,-1]\times\{0\}$ is a collared proper crosscut of
$T_+$, and removing its narrow rectangular neighborhood gives
exactly the two polygonal disks $R_+$ and its reflection.
The pair consisting of $T_+$ and this crosscut is PL
isomorphic to $([-1,1]^2,[-1,1]\times\{0\})$, with the
isomorphism linear on the prescribed rectangular collar.
Indeed, cut along that collar; each remaining side is a
polygonal disk. Triangulate its boundary compatibly with the
fixed collar edge and extend its boundary identification with
the corresponding rectangle by a PL disk identification.
Gluing the two extensions to the fixed collar gives the
claimed pair identification. Taking the product with $D^k$
identifies the second pair of cores with the standard adjacent
pair. The same argument applies after only the negative strip
has been removed.

Orient the positive radial core by increasing $t$, and the
negative radial core by the outward coordinate $r=-t$.
Their oriented transverse coordinates in the displayed plane
are respectively $u$ and $-u$. Consequently $R_+$ is the
positive second side for $H_+$ and the negative second side
for $H_-$. These are precisely the signs in the displayed
interchange. The coordinate identifications carry the full
backgrounds and their bridges; they do not trivialize them.

Coupons can avoid all later cuts. Place the first coupon on
the inner face $u=-1$. Place the two middle coupons on normal
faces $z_1=a$, outside the final neighborhood $|z_1|\le b$.
The coordinate $z_1$ exists because $q\ge2$. Small product
carriers and collars give the required separation.

For fixed $\beta$, the two finite middle state sets depend on
their disjoint local neighborhoods. Choose their bridges once
for each local state. For a pair $(\gamma_+,\gamma_-)$, the
final state set and tensor are those of the common final
background. Both orders therefore give
\[
 \sum_{\beta,\gamma_+,\gamma_-,\lambda}
 w_\beta w_{\gamma_+}w_{\gamma_-}w_\lambda\,
 D(\beta,\gamma_+,\gamma_-,\lambda).
\]
The final range for $\lambda$ may depend on both middle states;
it is identical in the two orders. Finite distributivity
interchanges the two middle sums. If the final move is the
top move, use the same inverse-pairing tensor on the common
sector; its basis independence proves the last assertion.
No numerical invariance is used.
\end{proof}

\begin{figure}[htbp]
\centering
\begin{tikzpicture}[scale=.65]
\fill[blue!10] (-4,.25)--(-1,.25)--(-1,1)--(1,1)--(1,.25)--(4,.25)--(4,4)--(-4,4)--cycle;
\fill[gray!20] (-1,-1) rectangle (1,1);
\fill[red!15] (-4,-.25) rectangle (-1,.25);
\fill[red!15] (1,-.25) rectangle (4,.25);
\draw (-4,-4) rectangle (4,4);
\draw (-1,-1) rectangle (1,1);
\draw[thick] (-4,.25)--(-1,.25)--(-1,1)--(1,1)--(1,.25)--(4,.25)--(4,4)--(-4,4)--cycle;
\draw (-4,-.25)--(-1,-.25);
\draw (1,-.25)--(4,-.25);
\draw[dashed,->] (-1.2,0)--(-3.8,0);
\draw[dashed,->] (1.2,0)--(3.8,0);
\node at (0,2.5) {$R_+$};
\node at (0,-2.5) {$R_-$};
\node at (0,0) {$K$};
\node at (-2.5,.7) {$H_-/D^k$};
\node at (2.5,.7) {$H_+/D^k$};
\node at (4.45,0) {$t$};
\node at (0,4.4) {$u$};
\end{tikzpicture}
\caption{The normal $(t,u)$-section of the common cubical model. The central square and the two narrow radial strips are removed. The upper polygon $R_+$ supplies the same final core in both orders, after taking the product with $D^k$. The remaining normal coordinates are suppressed.}
\label{fig:cubical}
\end{figure}
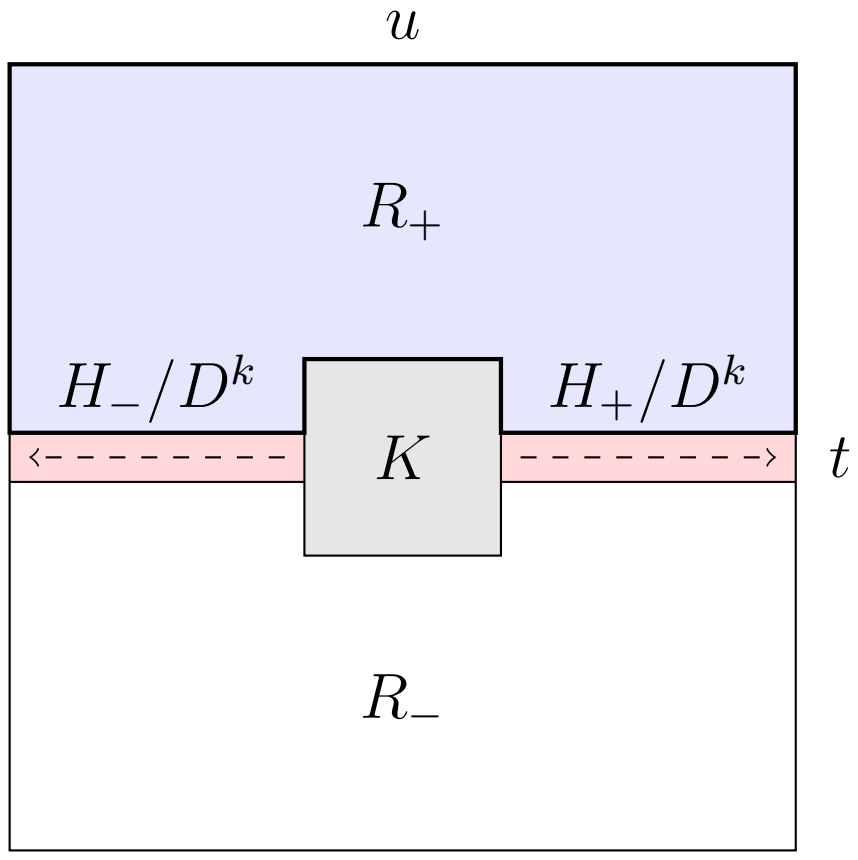

\begin{rmk}[Compatible choices and compensators]
The proposition allows a state whose visible disk coupon has
class $a$ and whose retained annular layer compensates it to
the required total class. The maps $K_{\beta,\gamma_\pm}$
compare these complete cores. It also allows normalized
coefficients, including a finite kernel average when a
specified calculus supplies it. What it requires is that the
same local choices be used on the common data. It does not
prove that arbitrary order-dependent choices of shell
backgrounds give equal expansions.
\end{rmk}

\subsection{Radial comparison cylinders}

\begin{lem}[Radial normalization at the level of background maps]
\label{lem:radial-shell-homotopy}
Let $C=D^d$, $d\ge1$, let $q\ge1$, and let
$P:C\times S^q\to X$ have boundary restriction
$P|_{\partial C\times S^q}=b\circ\operatorname{pr}_{\partial C}$.
Fix $p\in S^q$ and put $F=P|_{C\times\{p\}}$.
If $\pi_{d+q}(X)=0$, then $P$ is homotopic to
$F\circ\operatorname{pr}_C$, relative to
$(\partial C\times S^q)\cup(C\times\{p\})$.
Here $X$ is a CW target and mapping spaces use the compact-open
topology.
\end{lem}
\begin{proof}
Let $\mathcal M_b$ be the space of extensions of $b$, based
at $F$. The adjoint of $P$ is a based map
$S^q\to\mathcal M_b$. Restriction of maps from the disk to
its boundary is a fibration, by the homotopy extension
property of the CW pair $(C,\partial C)$. Contracting $C$
through the specified extension $F$ gives a path from $b$ to
a constant boundary map. Fiber transport along this path
identifies $\mathcal M_b$ up to homotopy with $\Omega^dX$.
The component selected by $F$ has the same positive homotopy
groups as the constant component, by translation in the
iterated loop space. Hence
$\pi_q(\mathcal M_b,F)\cong\pi_{d+q}(X)=0$.
The based nullhomotopy, followed by adjunction, is the desired
relative homotopy.
\end{proof}

For the first shell, $d=k+1$ and $q=n-k$, so $d+q=n+1$.
The lemma therefore applies to $X=B\chi$. It retains the
chosen bridge $F$, including its $\Pi_2$-component when $k=1$.
It is used in Subsection~\ref{sec:reconstruction} to check the relative class
of a chosen radial product shell. Actual meridian charts are constructed directly in
the retained stratified labeled presentation. The finite-cylinder proof then
chooses an admissible product shell from the outset.

\section{Relative PL constructions and evaluation on balls}\label{app:global-geometry}

We separate the transport of a labeling from the choice of a
triangulation. First we follow the labels under the relative PL
constructions of \cite[Appendix~A]{FL26}. We then use shellable
balls to pass from local moves to evaluations with prescribed
boundary data.

\begin{lem}[Literal transport of coherent markings]
\label{lem:literal-label-transport}
A parameterized PL isomorphism of a finite stratified labeled presentation transports its $\chi$-labeling of Definition~\ref{def:chi-labeled-manifold}. If it is fixed on a marked collar, the labeling there is unchanged. The same statement holds along an ambient PL isotopy.
\end{lem}
\begin{proof}
Transport every chosen incident chamber and its local neighborhood, flag, coorientation, and boundary identification. The ordered crossing word at a triangle and the ordered two-dimensional pasting at a tetrahedron are then the same words as before transport. Equations~\eqref{eq:fakeflat} and~\eqref{eq:tetra} remain identical equalities. All compositions are actual compositions of the transported presentations. No homotopy between different stratified labeled diagrams is substituted for this PL identification.
\end{proof}

We use the finite collared PL construction in the appendix of \cite{FL26}. Its geometric conclusions, in the form needed here, are as follows.
\begin{proof}[Proof of Proposition~\ref{prop:controlled-geometric-package}]
The relative positioning and subdivision preparations are the constructions of \cite[Lemma A.6 and Lemma A.12]{FL26}. They use simultaneous boundary collars and marked product extensions. The ordinary truncated-core and marked-neighborhood arguments are \cite[Lemmas A.23--A.24]{FL26}. In their continuation argument, retain the actual comparison disk at each cut, its unchanged outer and end collars, and its buffered angular coupon carrier. Later cofaces meet its central region in products with angular faces. These are the geometric steps of \cite[Lemma A.25]{FL26}; they use no group-specific relation once the actual comparison is supplied. Finiteness permits the same ordinary cuts for the finitely many current marked filtrations.

The incomparable-face geometry is the shared-cap construction in \cite[Proposition A.27]{FL26}; only this geometric part is used here. The common-interface construction is \cite[Lemma A.31]{FL26}: use fine collars, amalgamate them over coarse cells, and remove the complete seam with positive width. The inside-ball assertion is its explicit radial polyhedral model. Shellable-link factorization is \cite[Lemma A.33]{FL26}. Its construction first prepares the nonempty links by induction and then applies eventual derived shellability, \cite[Corollary I.3.10, p.~11]{AB13}, to the resulting PL ball or sphere. These are separate steps; shellable vertex links alone are not used to infer shellability of the whole complex.

These constructions depend on the complete finite filtration and its collars, rather than on whether its labels form a group or a crossed module. Lemma~\ref{lem:literal-label-transport} therefore carries all their marked equations unchanged. In particular this transfer uses no relative-$\pi_1$ classification of comparison shells. The filling comparison of \cite[Lemma A.26]{FL26} is not imported; the local comparison argument in Section~\ref{sec:moves} replaces that numerical step.
\end{proof}

\subsection{Shellable balls}
\label{subsec:prescribed-paired-tail}

We next keep the order fixed from the outset. Consequently no
comparison of arbitrary face orders, and no arbitrary shell
filling comparison, enters the argument.

\begin{lem}[Paired relative face list]
\label{lem:paired-relative-list}
Let $U$ be a finite shellable simplicial $d$-ball. Choose its
first shelling simplex $\Omega$. Then
$U\setminus\operatorname{Int}\Omega$ collapses to $\partial U$.
Reversing this collapse gives a face-first order of the faces
interior to $U$, consisting of consecutive pairs
$(\sigma_r,\tau_r)$ with $\sigma_r$ a facet of $\tau_r$,
followed by $\Omega$.
\end{lem}
\begin{proof}
After removing the open first top simplex, process the other
top simplices in shelling order. For a simplex $F$, let its
attaching ball be a nonempty proper union of its facets.
Partition the vertices into nonempty sets $R,T$ so that this
union is $\partial R*T$ and the complementary boundary ball
is $R*\partial T$. Fix a vertex $v\in R$. For all faces
$\eta\subseteq R\setminus\{v\}$, including the empty face,
in decreasing dimension, remove the pairs
\[
 (T*\eta,\ T*v*\eta).
\]
All other cofaces of the low face in $F$ have already been
removed. Its relative interior lies in the interior of the
attaching ball; after $F$ was attached it was interior to the
partial shelling ball. Hence no later top simplex contains
it. Previously treated simplices have already been reduced
to the current boundary. Thus the low face is free at the
stated step. These pairs remove $F$ and the interior of its
attaching ball, leaving its complementary boundary ball.
Induction leaves exactly $\partial U$.

In the reverse list, the boundary faces are already present.
At each reversed pair, every proper face of the low face and
every face of the high face other than the low face is already
present. Placing the low face before its high face therefore
extends the face order. The only remaining top simplex is
$\Omega$.
\end{proof}

\begin{lem}[A single collared free-facet block]
\label{lem:single-paired-block}
Let $d=n+1$, and consider consecutive faces
$(\sigma,\tau)$ in the preceding list, with
$\dim\sigma=k$. Suppose the current truncated cells have
the inherited compatible product collars, and that each
selected replacement core is equipped with an actual
admissible comparison presentation. Then the cuts for
$\sigma$ and $\tau$ can be made as one standard adjacent
pair, fixed on the exterior of their collared support.
This assertion concerns this one free-facet block and does
not require straightening its whole coface fan.
\end{lem}
\begin{proof}
Every face of $\tau$ except $\sigma$ and $\tau$ has already
been processed or belongs to the fixed boundary. Regard the
high cell as a ball whose boundary is the low facet and its
complementary boundary ball. The shared collars identify
their common boundary and extend over a collar of each ball.
Multiplying by the inherited normal disk gives a cancelling
block whose incoming boundary is
\[
 \bigl((S^{k-1}\times I)\cup_{S^{k-1}}D^k\bigr)
           \times D^{n-k}.
\]
The factor in parentheses is a $k$-disk with an extended
boundary collar, so the displayed space is an $n$-disk.
The outgoing boundary is another $n$-disk with the same
outer collar. For $k=0$ the cylinder on $S^{-1}$ is absent.

After the low cut, the boundary of the high core is the
inserted $k$-disk joined to the complementary old $k$-disk.
Its normal disk is $D^{n-k}$. These are precisely the two
cores in the definition of an adjacent expansion. At the
attaching ends, use the same product collars, where the
chosen comparisons are fixed. Transport the complete marked
stratified labeled presentations through these identifications; centrally
retain the actual comparison presentations. This changes no
crossed-module equation and replaces no bridge by a newly
chosen one.

The ordinary completed modification is a boundary collar
bulge. Thus the remaining component is again a ball. When
$k=n$, the first cut can additionally isolate a ball; the
second move evaluates this ball by its defining $Z$ factor.
The same conclusion holds after that evaluation. This is
the local free-face cancellation, and makes no assertion
about exchanging this block with any other one.
\end{proof}

\begin{thm}[Shellable tail in a prescribed paired order]
\label{thm:prescribed-shellable-tail}
Let $n\ge2$, and suppose a fixed prefix has separated a
component $U_0$ whose complete boundary is a decorated
$n$-sphere and whose bulk is a ball. Let its remaining face
list be the relative interior list of a shellable ball,
chosen from the outset in the paired order of
Lemma~\ref{lem:paired-relative-list}. Assume the following.
\begin{itemize}
\item The inherited truncated cells have compatible marked
product collars. At every branch, all comparisons selected
for the paired cuts are actual admissible presentations as
in Lemma~\ref{lem:single-paired-block}.
\item Every state sum used is finite. For every possible
complete past history, the resulting local pair satisfies
the adjacent identity on the current boundary diagram;
in particular the all-tests hypotheses of
Proposition~\ref{prop:completed-shell-comparison} suffice.
\item Choices at a stage may depend on that past history
and on labels already selected within the stage. They do
not depend on future labels. The final remaining ball and
any isolated top balls are evaluated by the defining $Z$.
\end{itemize}
Then the complete remaining sum is
\[
 E_{\mathrm{pair}}(U_0)=Z(\partial\mathcal U_0).
\]
It is independent of all these allowed, possibly
history-dependent, bridge and representative choices within
the prescribed paired order. No general order-independence
or arbitrary filling-comparison theorem is used.
\end{thm}
\begin{proof}
By Lemma~\ref{lem:single-paired-block}, every completed pair
leaves a ball, after evaluating any isolated top balls.
There are finitely many pairs, and finite branching gives a
finite state tree. A node $\eta$ records its entire past,
its actual current boundary diagram $S_\eta$, and the
remaining prescribed face list. Different nodes may carry
different bridges and different relative disk sectors.

Induct backwards on the number of pairs remaining, with
the assertion quantified over every complete node and every
allowed continuation comparison rule from that node. At the terminal
node the remaining ball is evaluated by definition, so its
value is $Z(S_\eta)$. Suppose the assertion holds after the
next pair. Let $\mathcal J_\eta$ be its finite set of complete
two-cut states. For $j\in\mathcal J_\eta$, write
$w_{\eta,j}$ for its two move coefficients and
$z_{\eta,j}$ for the product of the defining evaluations
of balls isolated by this pair. Let $\eta j$ be the
remaining-ball node. Substituting the induction hypothesis
in each branch gives
\[
 E_\eta
 =\sum_{j\in\mathcal J_\eta}
       w_{\eta,j}z_{\eta,j}E_{\eta j}
 =\sum_{j\in\mathcal J_\eta}
       w_{\eta,j}z_{\eta,j}Z(S_{\eta j})
 =Z(S_\eta).
\]
The last equality is the actual adjacent identity for this
node. In a $1$--$2$ pair it uses the sector
$s(\eta,\beta,b_{\eta,\beta})$ of that branch and its
normalization, not a sector imported from another branch.
The hypothesis is pointwise in $\eta$, so arbitrary
dependence on the full past causes no problem.

This proves the induction. It uses no equality of separate
unevaluated tails: each entire subsequent tail has already
been evaluated by the induction hypothesis before the
adjacent identity is applied. Isolated sphere factors
commute with the remaining sums because they are scalars
and all sums are finite.
\end{proof}

\begin{rmk}[What remains after the fixed-order result]
The theorem applies to a specified legal paired computation,
including one obtained by restricting a controlled algorithm
to a separated shellable ball. It does not first reorder an
arbitrary computation into that form. Such a reordering may
turn a bridge depending on a previously chosen label into
one depending on a future label. Comparing the two algorithms
then needs an additional argument or a fixed local choice
rule compatible with the exchange.

Likewise, using this result for subdivision or a global null
relation still requires a common fixed external interface
whose two interior computations admit these paired lists.
The present result supplies their evaluation once that
interface and their actual collared realizations are given;
it neither assumes nor proves that global comparison.
\end{rmk}

The preceding paired-tail theorem applies for $n\ge2$ once its
actual completed-pair identities are supplied. For $n\ge3$ these
are proved in Theorem~\ref{cor:four-local}; for the graphical
$n=2$ model they are Propositions~\ref{prop:n2-double-coset}
and~\ref{prop:n2-zero-one}, together with the top pairing identity.
For the intrinsic $n=2$ endpoint, the corresponding identities follow
from Propositions~\ref{prop:mf-scalar-shifts}
and~\ref{prop:multivacuum-zero-one}.

\subsection{Relative positioning and transverse triangulations}
\label{app:pl-connectors}

These are the PL positioning results used in
Theorem~\ref{thm:general-transverse-comparison}. Their proofs use no
scalar evaluation or conclusion of that theorem.

\begin{lem}[Finite marked positioning with preservation]
\label{lem:marked-shifts}
Let $L$ be a finite Brouwer triangulation of a compact PL
manifold, initially assumed closed. A finite list of finite families of closed PL subspaces
can be simultaneously placed in product position compatible with
the fixed star projections of $L$ by finitely many small
ball-supported PL shifts. Every family initially in that position
remains so after each partial composition. The supports may be
chosen in prescribed open stars containing their small support
balls. If all families agree and have these coordinates on a
boundary neighborhood, the construction is fixed on a smaller
boundary neighborhood. This relative assertion is for compact
manifolds with boundary; work in their double away from the
protected collar.
\end{lem}
\begin{proof}
We use the map version of Armstrong's transimplicial positioning
argument: \cite[Part III, Theorem 3, printed p.20; local shifts and
Lemmas 9--11, pp.24--35; descending induction, pp.35--36]{Armstrong1966}.
Its preservation estimate is the ambient estimate proved in
\cite[Part II, Lemma 14, pp.57--65]{Armstrong1966}.
Here are the finite-family and relative details.

Choose one triangulation $J$ adapted to all marks, put
$R=|J^{m-1}|$, and retract a compact regular neighborhood $W$
onto $R$. Double $W$ along its boundary and use the same
retraction on both copies. They agree on the seam, giving a
PL map $f:D(W)\to R$ with closed manifold source. This avoids
any source-boundary convention in the map theorem. A
transimplicial diagram for the shifted map
gives a product image. Near each point of the shifted
$R$, its image contains a relative neighborhood in $R$: the retraction fixes $R$, and a
source neighborhood of a point of $R\subset\Int W$ in the
first copy contains an ambient neighborhood of that point.
We use Theorem 3 and this direct local-image argument, not
Armstrong's subsequent codimension-restricted polyhedral lemma.
For $1\le j<m$, the nonmanifold locus of $|J^j|$ is exactly
$|J^{j-1}|$, since at least three $j$-simplices meet each
$(j-1)$-simplex and the nonmanifold locus is closed. These loci
commute with the Euclidean product factor. They recover all lower
skeleta; the components between consecutive skeleta recover open
simplices, including the components of the complement of $R$.
Connected normal fibers stay in their respective components.
Their closures, and hence every marked union of simplices, are
products in the same ambient coordinates.

For preservation, work in the single Brouwer linear chart used
by a local shift $\mu$. At a point on its support boundary, write
the old product chart as $\phi(z,u)$, where $p\phi(z,u)=z$ for
parallel normal projection $p$, and each mark is given by
$u\in Y_i$. The conversion from the fixed star projection to
this parallel projection is Armstrong's Lemma 11. On the fixed
finite subdivision of the shift support, sufficiently small
vertex displacement makes $\operatorname{Lip}(\mu-\id)$
arbitrarily small. Put
\[
 \delta=\operatorname{pr}_u\phi^{-1}\mu^{-1},\qquad \Phi=(p,\delta).
\]
For fixed $u$, the Lipschitz constant of
$z\mapsto p\mu\phi(z,u)-z$ is at most
\[
 \|p\|\operatorname{Lip}(\mu-\id)\operatorname{Lip}(\phi)<1.
\]
Equality under $\Phi$ first gives equal $u$ and then equal $z$.
Thus $\Phi$ is injective; shrinking and invariance of domain give
an ambient PL product chart. Membership in $\mu(X_i)$ is
precisely $\delta\in Y_i$, simultaneously for every mark.
Use finitely many charts on the compact support boundary and
impose their bounds together. In the support interior the map
positioning lemma already treats the entire adapted skeleton;
outside the support nothing moves. Repeat with the resulting
charts after each shift. This is preservation by the specified
shifts, not openness under arbitrary small PL perturbations.

For the relative assertion choose two nested collars in the
already prepared neighborhood. Put $r=m-1$ and choose compact
sets $C_0\subset\Int C_1\subset\cdots\subset\Int C_{r+1}$,
where $C_0$ is the complement of the larger collar and all
sets avoid the smaller collar. Before stage $j$, the bad image
over $C_{j+1}$ lies in the current target $j$-skeleton.
This holds initially for $j=r$ because the image is the full
adapted $(m-1)$-skeleton. Choose
$C_j\subset\Int D_j\subset D_j\subset\Int C_{j+1}$.
Subdivide finely and shift every image $j$-simplex meeting
$D_j$, with supports in $C_{j+1}$ and displacement small
enough that $h_j^{-1}(C_j)\subset D_j$. The open $j$-cells
become good by the local positioning lemma; old good points
stay good by preservation. These shifts fix the target
$(j-1)$-skeleton. Hence the bad image over $C_j$ lies in
that lower skeleton. Retriangulate by subdivision, retaining
it, and continue. At $j=0$ no bad points remain over $C_0$.
On the intervening band,
the already good marked families remain good by the preceding
estimate. The smaller collar is fixed. This argument makes no
transversality assumption on the artificial skeleton $R$ in the
protected collar.
\end{proof}

\begin{lem}[Exact transverse star connector]
\label{lem:exact-transverse-connector}
Let $P$ and $F_{1*}P$ be transverse to a finite combinatorial
triangulation $K$, where $F_t$ is an ambient PL isotopy.
There is a finite replacement by ambient isotopies supported in
open $K$-vertex stars, with transverse intermediate endpoints
and with total endpoint homeomorphism exactly $F_1$.
Complete markings are transported by those homeomorphisms.
\end{lem}
\begin{proof}
First assume the manifold closed and the endpoints prepared for
a sufficiently fine Brouwer subdivision $L$. Fragment $F_t$
into ball-supported paths $g_j$ and let $P_j=g_j\cdots g_1P$.
Apply Lemma~\ref{lem:marked-shifts} to this finite list, preserving
the two prepared endpoints, and write $q=q_s\cdots q_1$ for
the resulting small composition. Use
\[
 P\longrightarrow qP\longrightarrow qP_1\longrightarrow
 \cdots\longrightarrow qP_r\longrightarrow P_r.
\]
Insert and withdraw the individual shifts at the ends; in the
middle use $qg_jq^{-1}$. Choose $q$ small enough that each
conjugated compact support stays in its designated original
open star. All endpoints are transverse, and the total map is
$q^{-1}(qF_1q^{-1})q=F_1$. The parameter square $\Psi_sF_t$
also retains the endpoint-relative path homotopy class.
Ball fragmentation with this path control follows from the
graph-height construction; see also \cite[p.12]{Mnev2007}.

General endpoints are prepared by $K$-cell-preserving isotopies
$a_t,b_t$ at the initial and final ends. Apply the prepared
construction to $H_t=b_tF_ta_t^{-1}$, insert $a_t$ first,
and withdraw $b_t$ last. The exact total endpoint is
$b_1^{-1}H_1a_1=F_1$.
Fragment these with the cells retained; every intermediate
endpoint remains transverse to $K$. Insert their factors and
inverse factors in the preceding chain. Choose $L$ fine enough
that its closed vertex stars lie in original open $K$-stars.

For a true boundary, first apply the closed argument on the
boundary. We require a collar, not just pointwise fixation,
at the interface of each ambient vertex star. Write its
boundary as $D\cup E$, where $D$ is the true-boundary star
and $E=\operatorname{lk}_K(v)$. A boundary step $h_t$ has
compact support in $\Int D$. In a short $D$-collar extend it
by $(x,r)\mapsto(h_{\min(t,\kappa(r))}(x),r)$, where
$\kappa=1$ near the outer end and $\kappa=0$ near the inner
end. This jointly PL extension has support away from $E$.
Retain a positive-width simultaneous marked cell collar of
$E$ on which the extension is the identity. Cutting off a
shorter such collar leaves a ball $U_0$ whose new front $E'$
is inside the original open vertex star. Its inherited
truncated boundary cells are still transverse. Choose a
transverse subdivision of this boundary by pulling back a
cell-preserving preparation, and extend that subdivision
over the truncated cells in $U_0$. Relative positioning on
$U_0$, fixed on its whole boundary, restores transversality
there. Extend it by the identity over the removed collar.
Amalgamation gives transversality to $K$, and the entire
correction is stationary on a neighborhood of $E$. Thus
every support closure remains in the original open star.
Preparation factors are likewise fragmented into compact
balls subordinate to the open-star cover, retaining their
cells; their supports also have this collar separation.
The
resulting boundary path has the prescribed endpoint-relative
homotopy class. Subtract that homotopy on an ordinary boundary
collar; the residual path fixes the boundary pointwise.
Prepare its two endpoints with the same boundary collars,
straighten their collars, and squeeze the residual path to
be stationary on a thinner collar. Apply the relative case of
Lemma~\ref{lem:marked-shifts} and the preceding construction.
These are the explicit collar operations of the source
star-localization proof; they preserve its exact endpoint.
All labels are pulled back along actual PL maps throughout.
\end{proof}

\subsection{Gauge invariance from Move 0}

There is also a shorter numerical argument once the global relations have been established. It uses less than a full factorization theorem, but requires the stated common-choice form of Move~$0$.

\begin{prop}[Common capping implies interior gauge invariance]
\label{prop:common-capping}
Suppose $\Phi$ satisfies the global Move~$0$ relation for every admissible interior ball. Suppose its relation permits a common replacement shell whenever two input backgrounds agree outside a smaller ball and on its outer collar: the finite zero-label set, coefficients, and complete replacement diagrams can then be chosen identically for both inputs. Then $\Phi$ has the same value on those two inputs. In particular, under the presentation and collar hypotheses of Theorem~\ref{thm:gauge}, it is invariant under relative vertex and edge gauges.
\end{prop}
\begin{proof}
Choose the common replacement shell and the same representatives $\alpha$ of zero-labels. Both Move~$0$ equations have the same right side,
\[
 \Phi(B,P_i)=\sum_\alpha
 \frac{\Tr(\alpha)}{\mu(\alpha)}
 \Phi(B_\alpha,P_{\alpha,*}),\qquad i=0,1.
\]
The sums are finite. This proves equality directly. Each elementary relative gauge is supported in an interior closed-star ball by Lemma~\ref{lem:stars}. An allowed small collared enlargement makes the support interior to the comparison ball, with the exterior presentation fixed. Apply the first assertion and then factor a general gauge into its elementary generators.
\end{proof}

At the background-map level, the common capping is compatible with the two-type. An extendible marked $S^n$-background admits a nullhomotopy to a constant inner sphere, based at its specified radial point. This gives a shell whose outer boundary and radial marking depend on that boundary, rather than on the chosen interior filling. The coherent cellular realization is supplied by Proposition~\ref{prop:relativepresentation}. The numerical proposition nevertheless requires the corresponding actual shell to be allowed by the proved global Move~$0$ relation. The existence of a nullhomotopy alone is not the numerical relation. Thus both this proposition and Theorem~\ref{thm:gauge} isolate the final gauge step without using gauge invariance to prove the preceding surgery construction.

\section{Coset sums and annular comparisons}\label{app:coset-comparisons}

Fix a circle with boundary word $w$. The equation $\partial h=w$
determines the possible labels of a disk. A surgery sum also
specifies how the disk is attached to its complement. We compare
these two descriptions and keep track of the multiplicity with
which an annular class occurs in a sum over labels.

\subsection{Transport of the surgery relations}

\begin{prop}[Transport of categorical incidence data]
\label{prop:seam-incidence-transport}
Equivariant seam transport preserves primitive projectors
and their annular classes. It also preserves source and
target corners, cap traces, and the finite incidence sets
in the dimension recursion. Consequently it preserves
the recursively defined dimensions.
\end{prop}
\begin{proof}
An algebra isomorphism carries idempotents to idempotents
and preserves primitivity: a nontrivial decomposition
would pull back to one. Compatibility with the boundary
operators transports the corresponding corners.
Transporting the actual annular vectors and their
compositions gives the same equivalence on the other
side. Use the images of the actual representative
vectors, rather than reselecting arbitrary annularly
equivalent representatives and assuming equal traces.
Naturality of higher compositions preserves each
source--target incidence and transports its entire
comparison background. The sphere-functional condition
preserves traces. Starting with the perfect top-sector
pairings, descend through the finite dimension recursion:
every summand, its trace and the previously determined
denominator have the same transported value. Carry
the actual product identities, reference caps and
reference sector $s_0$ at every stage; do not reset
an affine filling torsor to a new chosen zero. Thus the
next dimension agrees. No sector mass equality has
been assumed in this argument.
\end{proof}

\begin{prop}[A normalized packet of raw kernel labels]
\label{prop:seam-normalized-packet}
Fix a complete total sector $s$ and a finite set of
framed raw labels $\mathcal P\subset s\Pi_2$. For each
$h\in\mathcal P$, retain its actual compensating seam
data, sector space $V_h$, reflected space $V_h^\vee$,
and an isometric seam arrow to the fixed total-sector
interface. Write its transports as
\[
 T_h:V_h\xrightarrow{\sim}V_s,\qquad
 T_h^\vee:V_h^\vee\xrightarrow{\sim}V_s^\vee.
\]
Let $\Omega_h$ be the inverse-pairing tensor and choose
coefficients $\rho_h$ with $\sum_h\rho_h=1$. Then
\[
 \sum_{h\in\mathcal P}\rho_h
       (T_h\otimes T_h^\vee)\Omega_h=\Omega_s.
\]
This identity is independent of the chosen isometric
arrow to each framed representative. If $\Pi_2$ is finite
and all its raw labels are used symmetrically, one may
take $\rho_h=|\Pi_2|^{-1}$.
\end{prop}
\begin{proof}
An isometry carries a basis and its paired dual basis
to a paired dual basis. Consequently
$(T_h\otimes T_h^\vee)\Omega_h=\Omega_s$ for every
$h$, and summing gives the formula. Two choices of
arrow differ by an automorphism of a marked interface.
Its diagonal action preserves the inverse-pairing
tensor by the same argument, even when its linear
holonomy is nontrivial. For primitive incidence sums,
retain the transported actual representative family
and all its annular vectors. Its terms keep their
traces and dimensions; no reselection is implicit.
\end{proof}

In a based two-cell patch, write $h=s a$ and retain
the compensator $a^{-1}=h^{-1}s$, so the ordered
total label is $h(h^{-1}s)=s$. A relative edge gauge
with parameter in $\Pi_2$ changes these two contributions
oppositely. In a higher-dimensional carrier, retain
all incident-face compensators dictated by that gauge,
rather than dropping the other faces. The full
crossed-module action transports these labels to
their prescribed basepoints. The raw labels form
an $\Pi_2$-torsor, but the complete seam groupoid can
still have automorphisms and nontrivial holonomy.
No groupoid-cardinality formula is asserted here.

\begin{prop}[Transport of the full primitive surgery element]
\label{prop:seam-primitive-packet}
Let $k<n$ and let $\mathcal D_k(s)$ be the complete
local diagram module for a fixed marked surgery
interface. Fix its primitive representative family
$\mathcal I_k(s)$ and its ordinary global dimensions.
For a specified seam arrow $\lambda_h:h\to s$, use
the transported representative families
$\mathcal I_k(h)=T_{\lambda_h}^{-1}\mathcal I_k(s)$, including
their higher incidence families, at $h$. Put
\[
 K_k(h)=\sum_{\gamma\in\mathcal I_k(h)}
       \frac{\Tr(\gamma)}{\mu(\gamma)}\Theta_\gamma
       \ \in\mathcal D_k(h),
\]
where $\Theta_\gamma$ retains its actual comparison
shell and all compensating seam data. Then
\[
 T_{\lambda_h}K_k(h)=K_k(s),\qquad
 \sum_h\rho_h T_{\lambda_h}K_k(h)=K_k(s)
 \quad\text{if }\sum_h\rho_h=1.
\]
At $k=n$ the same statement uses the inverse-pairing
tensor in place of $K_k$.
\end{prop}
\begin{proof}
Gluing naturality transports each complete tube diagram
and its primitive label. Proposition
\ref{prop:seam-incidence-transport} preserves its trace
and dimension. In that dimension induction, the
reference product sector is also transported: unit
and product naturality carry its actual unit caps,
boundary projectors and neutral incidence family to
the target reference sector. Thus the displayed
summands agree term by term after transport, proving
the first identity; the second is its weighted sum.
The top case is Proposition~\ref{prop:seam-normalized-packet}.

The representative families here are transported along
the chosen arrows, rather than assumed fixed by every
seam automorphism. Changing an arrow and transporting
its family with it still gives the same displayed
element at the reference interface. No arbitrary
change of annular representatives is hidden in this
assertion.
\end{proof}

For raw path labels choose $g\in g_0{\operatorname{Im}\partial}$ and an actual
$H$-comparison $u_g$ with $g=\partial(u_g)g_0$.
Retain its inverse compensator and the induced path-seam
transport. The same proposition applies. When ${\operatorname{Im}\partial}$ is
finite, the uniform redundant packet has weight
$|{\operatorname{Im}\partial}|^{-1}$ per raw $g$. Different lifts can differ by
an $\Pi_2$-automorphism of the seam; its actual action is
retained rather than set equal to the identity.

\begin{coro}[Raw cosets as normalized presentation packets]
\label{cor:raw-coset-equivariant-input}
Let $n\geq3$. Suppose a seam-equivariant $\chi$-equivariant $S^n$-algebra
satisfies strong semisimplicity, complete finiteness
and the two resolved mass identities used in the
completed-pair calculation. Then the resulting
resolved surgery theory also admits the following
raw-label presentations whenever the packets are
finite:
\[
 K_1(g_0)=\sum_{g\in g_0{\operatorname{Im}\partial}}|{\operatorname{Im}\partial}|^{-1}T_gK_1(g),
 \qquad
 K_2(h_0)=\sum_{h\in h_0\Pi_2}|\Pi_2|^{-1}T_hK_2(h),
\]
where every term includes
its actual compensating seam and transported types.
These presentations satisfy the same completed-pair
and global relations because they are equal as
complete local diagram elements to the resolved ones.
\end{coro}
\begin{proof}
Apply Proposition~\ref{prop:seam-primitive-packet}
with the uniform normalized packet. The local
completed-pair argument still uses exactly the four
stated numerical conditions. The seam action supplies
structural transport, and the packet identities
rewrite the already specified resolved tensors.
They neither add independent categorical channels
nor sum over different global background classes.
\end{proof}

The packet identity itself also applies to the graphical
$n=2$ theory once that theory has been established with
its own normalization. There the raw path-component sum
already uses $\mu_1=|{\operatorname{Im}\partial}|$, and the compensated top packet
has coefficient $|\Pi_2|^{-1}$. Rewriting its top tensor by
Proposition~\ref{prop:seam-normalized-packet} inserts no
further factor $|{\operatorname{Im}\partial}|^{-1}$. The preceding corollary does
not assert a generic four-scalar theorem for arbitrary
two-dimensional sphere input.

When all transported primitive masses are $M_s$, a
redundant raw packet has unnormalized mass
$|\mathcal P|M_s$ and normalized mass
$\sum_h\rho_h M_s=M_s$. Thus the ordinary recursive
dimensions can be retained, with normalization in
the seam packet. Absorbing this factor into a new
symbol $\mu$ would require a separate check of its
recursion. The averaging factor is used only for
redundant representatives of one resolved interface;
it is not inserted into unrelated sums of genuinely
different categorical channels.

\begin{rmk}[What this structural input does and does not prove]
The transport data allow a raw kernel-indexed packet
to implement the same local tensor as a resolved
sector, without summing over global background
classes. Strong semisimplicity, complete finiteness
and the two mass identities remain the numerical
conditions used in the adjacent calculation. The
definition of transport contains none of those mass
equalities and does not declare a completed pair
to be the identity. Conversely, a bare representation
of the labeled disk operations need not possess this
equivariant structure: a bulk comparison prism alone
does not force an invertible annular linear map.
\end{rmk}

\subsection{Coset sums and Morita invariance}
\label{subsec:raw-mass-scope}

A fiber $\partial^{-1}(w)=h_0\Pi_2$ specifies the
link-compatible raw surface labels. It does not by itself
specify a complete marked surface filling in a fixed
bulk. Different total relative fillings with the same
boundary are different points of this one fiber, rather
than different $\Pi_2$-cosets. Consequently constancy of a
mass summed over each entire fiber, as $w$ varies, must
be distinguished from constancy in each complete
relative surface sector.

\begin{prop}[Pushforward of a raw mass]
\label{prop:raw-mass-pushforward}
Fix a complete marked sector $s$ and its finite primitive
incidence family $\mathcal E_s=\mathcal E_1(\beta;s)$.
Let $\mathcal R_s$ be a finite family of complete raw
presentations, including their compensators, and suppose
actual marked identifications give a map
$\pi_s:\mathcal R_s\to\mathcal E_s$. Assume their
intrinsic masses are preserved:
\[
 m(r)=\frac{\Tr(\pi_s(r))^2}{\mu(\pi_s(r))}.
\]
For coefficients $c_r$, put
$b_s(\gamma)=\sum_{\pi_s(r)=\gamma}c_r$.
Then the raw mass is
\[
 \sum_{r\in\mathcal R_s}c_r m(r)
 =\sum_{\gamma\in\mathcal E_s}
       b_s(\gamma)\frac{\Tr(\gamma)^2}{\mu(\gamma)}.
\]
In particular, if $b_s(\gamma)=1$ for every $\gamma$,
the raw mass equals $M_1(\beta;s)$. A raw mass identity
with this normalization, imposed for every complete
admissible $s$, is equivalent to the resolved (MI-2).
\end{prop}
\begin{proof}
Regroup the finite sum according to $\pi_s$.
The final assertion follows from the definition of
$M_1(\beta;s)$ and the same retained product reference
mass $\mu(\beta)$.
\end{proof}

\begin{coro}[Compensated seam packets]
\label{cor:raw-mass-seam-packet}
Suppose the seam-equivariant structure gives, for each
$h$ in a finite framed packet $\mathcal P\subset h_0\Pi_2$,
an actual transport of complete presentations to the
fixed sector $s$. Use exactly the transported families
$\mathcal E_h=T_h^{-1}\mathcal E_s$, including their
actual representative vectors, higher incidence families
and product reference caps. Then
\[
 \sum_{h\in\mathcal P}\rho_h
    \sum_{\gamma_h\in\mathcal E_h}
      \frac{\Tr(\gamma_h)^2}{\mu(\gamma_h)}
       =M_1(\beta;s)
       \quad\text{if }\sum_h\rho_h=1.
\]
For the full finite raw fiber the uniform choice is
$\rho_h=|\Pi_2|^{-1}$. Its unweighted mass is instead
$|\Pi_2|M_1(\beta;s)$.
Consequently, with the same higher-dimensional
denominators retained, constancy of this unweighted
\emph{compensated packet mass for every complete $s$}
is equivalent to constancy of $M_1(\beta;s)$:
\[
 \widehat M_1(\beta;s)=\widehat M_1(\beta;s_0)
 \quad\Longleftrightarrow\quad
 M_1(\beta;s)=M_1(\beta;s_0).
\]
\end{coro}
\begin{proof}
Seam incidence transport preserves the actual traces
and global dimensions. Its inverse-image convention
gives one copy of each $\gamma\in\mathcal E_s$ for
each tag $h$. Thus every pushforward coefficient in
Proposition~\ref{prop:raw-mass-pushforward} is
$\sum_h\rho_h$. For the unweighted comparison the
common nonzero factor $|\Pi_2|$ cancels.
\end{proof}

All raw core types in this corollary, with their actual
compensating annuli and seam types, are already admissible
complete objects in sector $s$. Their raw tags are not
additional independent channels after relative annular
equivalence. This statement does not assert that an
arbitrary neutral-simple raw family is a uniform packet:
its actual quotient and fiber multiplicities must first
be determined. In particular, the factor $|\Pi_2|^{-1}$ is
not a groupoid-cardinality rule; seam automorphisms and
their holonomy are retained.
One can name the unweighted reference mass
$\widehat\mu(\beta)=|\Pi_2|\mu(\beta)$ at this one stage,
but replacing the normalization throughout every move
and every recursive denominator is a further change
of convention whose recursion must be checked.

If instead raw $h$ records the \emph{complete},
uncompensated relative filling, a sum over $h_0\Pi_2$
aggregates different sectors. With compatible
representative conventions, whenever the following sum is finite, its mass is
\[
 R(w)=\sum_{s\in\partial^{-1}(w)}M_1(\beta;s).
\]
Constancy of $R(w)$ alone is an aggregate condition.
It does not isolate any one summand. The marked seam
groupoid defined above fixes the total relative class;
its transports therefore do not prove equality between
these different total sectors. Such a deduction would
require an additional actual transport between them,
preserving the incidence data and reference masses,
or a separate sector-resolving argument.

The same pushforward criterion applies to raw path
labels $g\in g_0{\operatorname{Im}\partial}$. At that stage the complete path
sector is already the coset $[g_0]\in \Pi_1$, so (MI-1)
compares different ${\operatorname{Im}\partial}$-cosets. At the surface stage
the distinction between a whole raw fiber and one
complete relative filling is essential. In dimension
$n=2$ the surface move is the top inverse-pairing
tensor, and the graphical tensor statements, with
their own normalization, replace this primitive
surface-mass formulation.

\begin{eg}[A labeled sphere input with a missing surface sector]
\label{eg:support-ideal-aggregate}
There is a resolved labeled sphere algebra satisfying
\textup{(SS)}, \textup{(CF)} and \textup{(MI-1)} for which
constancy of an uncompensated mass over whole raw fibers
does not imply \textup{(MI-2)}. This tests the weaker
aggregate interpretation, not every possible interpretation
of a raw kernel sum.

Take $n=3$ and $\chi=(\Pi_2\to1)$ with
$\Pi_2=\{1,a\}\cong\mathbb Z/2$. Use the actual labeled
operations of Definition~\ref{def:operad}. We allow zero
color spaces and the zero semisimple algebra, whose unit
map is $\C\to0$; a primitive idempotent is always nonzero.
Call a specified stratification and labeling \emph{supported} if it
contains a codimension-two stratum labeled $a$.
Here physical strata belong to the displayed operation
or sphere. Auxiliary cap representatives used only to
specify a filling class are not inspected by this rule.

For a resolved color $c$, set
\[
 V_c=\begin{cases}
 \C,&\text{if its actual boundary has no such stratum},\\
 0,&\text{otherwise}.
 \end{cases}
\]
If an operation and all its boundary colors are unsupported,
let its operation map be multiplication of its input scalars,
with nullary value $1$. Every other operation has the zero
map between its prescribed spaces. Define $Z$ of a decorated
null-background sphere to be the product of its coupon
scalars when its specified stratification and labeling and coupon
boundary colors are unsupported, and zero otherwise.
Multilinearity determines the functional on linear combinations.

These rules satisfy the sphere-algebra axioms. Positive-width
boundary collars make a nonidentity boundary label continue
into the corresponding physical operation. Under operadic
gluing, such strata join or close; they are not deleted.
In particular, a nonidentity stratum in an outer operation
cannot disappear when its inputs are filled. If an inserted
operation is supported, its interior support also remains;
if its output boundary is supported, that input color of
the outer operation is already a zero space. Consequently
composition has value zero in exactly the cases prescribed
by composition of the assigned maps. In the unsupported
case both orders multiply the same scalars. Identity
operations act as identities, including the identity of
the zero space. Relative PL identifications and isotopies
preserve this condition. Reversing a coorientation changes
a label to its inverse and does not change whether it is
the identity. The allowed auxiliary homotopies retain the
fixed labeled presentation and hence do not remove support.

The same persistence proves that $Z$ respects every local
disk-operation relation. If the exterior is supported, both
sides evaluate to zero. Otherwise the interior rule is exactly
the operation rule just defined. A supported input color
contributes only its zero vector. On an unsupported color,
the reflected pairing is $(x,y)\mapsto xy$, so it is perfect;
on a zero color it is nondegenerate vacuously. The background
cap condition remains the one in Definition~\ref{def:operad}:
the construction assigns maps only to its already admissible
operations and does not identify different relative extension classes.

Every neutral product algebra is $\C$ or zero. Every nonzero
primitive is therefore $1$, and its geometric trace is $1$.
For a two-dimensional core, a nontrivial total $\Pi_2$-charge
requires a point labeled $a$. In its product thickening
this gives a supported boundary color, so that core has no
primitive label. Conversely every unsupported core has
trivial charge. Within fixed complete boundary data, any
two unsupported core presentations are relatively annular
equivalent by operations using only identity labels. To
construct these comparisons, retain their common product
side, extend the finite boundary stratified labeled presentations cellwise
with identity labels, and place any bare three-dimensional
cone vertices inside coupon balls. Their boundary colors
are unsupported, and the scalar $1$ coupons give annular
action $1$ in both directions. This uses the ordinary actual
collared extension and push-in constructions, and introduces
no $a$-stratum. Thus each admissible primitive family has
zero or one representative; every top color has dimension
zero or one. In particular \textup{(CF)} holds.

The reference-sector recursions give $\mu=1$ for every
nonzero primitive: the top value is $1$, and each lower
product-reference incidence family has its single
unsupported representative of trace $1$. Hence
\textup{(SS)} holds. Since $\Pi_1=1$, the only path-sector
mass is its reference mass and \textup{(MI-1)} holds.
For the unique primitive one-label $\beta$, the two
geometrically admissible surface sectors instead give
\[
 M_1(\beta;1)=1,\qquad M_1(\beta;a)=0,
 \qquad \mu(\beta)=1.
\]
The second sector is geometrically admissible even though
its algebraic incidence family is empty.

There is only one boundary word $w\in G=1$ and only one
raw fiber $\partial^{-1}(w)=\Pi_2$. Its aggregate mass is $1$;
constancy as $w$ varies is therefore vacuous. Nevertheless
the charged product first shell has completed $(1,2)$
output zero on the nonzero $\beta$-tube, by the same
incidence and open-cap calculation used in
Proposition~\ref{prop:pointwise-mi-necessity}.
Thus whole-fiber aggregate constancy alone is insufficient
for invariance under every actual first-shell choice.

This example does not supply the additional invertible
compensated seam structure of
Definition~\ref{def:seam-equivariance}. An actual operation
carrying the nonidentity seam has zero action here and
cannot be inverse to the identity on a nonzero sector.
Accordingly the example makes no insufficiency claim
after such extra invertible seam data are imposed.
\end{eg}

\subsection{Homogeneous orbits}
\label{app:orbit-comparisons}

These comparisons concern the stated homogeneous and graphical models.
Their orbit normalizations are separate from the complete relative
representative convention in the main construction.

\subsubsection{Completeness with orbit representatives}
\label{subsec:orbit-completeness}

Homogeneous completeness uses neutral-simple representatives
and one fixed morphism degree. There is a second algebraic
resolution using one representative per homogeneous orbit
and the full Hom space. Its normalization involves a
stabilizer, rather than the size of the whole grading group.

\begin{lem}[Homogeneous orbits and stabilizers]
\label{lem:homogeneous-orbits}
Under Definition~\ref{def:hss}, the group $H$ acts on the
neutral-simple classes $I$: the class $h\cdot i$ is the
unique class admitting a degree-$h$ isomorphism $i\to h\cdot i$.
Moreover
\[
 \dim_\C\Hom^h(i,j)=
 \begin{cases}1,&j=h\cdot i,\\0,&j\ne h\cdot i.\end{cases}
\]
For $Y\in I$, its stabilizer
$K_Y=\{h\in H:Y\cong_hY\}$ is a subgroup of $\ker\partial$.
If $i=h_i\cdot Y$, then
$K_i=h_iK_Yh_i^{-1}=K_Y$.
\end{lem}
\begin{proof}
The shift hypothesis for $h^{-1}$, followed by taking an
inverse, gives the required degree-$h$ isomorphism.
Two such targets are neutrally isomorphic by composition.
Composition also gives $(fh)\cdot i=f\cdot(h\cdot i)$.
Comparing a degree-$h$ map with this isomorphism reduces its
Hom space to a neutral Hom space between neutral simples,
proving the dimension formula.

Composition and inverse make $K_Y$ a subgroup. Degree
compatibility for a degree-$h$ automorphism gives
$\partial(h)|Y|=|Y|$, so $h\in\ker\partial$.
Conjugating an automorphism by a degree-$h_i$ isomorphism
gives $K_i=h_iK_Yh_i^{-1}$. The crossed-module kernel is
central in $H$, which proves the last equality.
\end{proof}

For an arbitrary full endomorphism $f=\sum_h f_h$, define
the scalar functional
\begin{equation}\label{eq:orbit-trace}
 \tau_X(f)=\operatorname{tr}_X(f_1).
\end{equation}
This explicitly takes the neutral part before taking its
scalar pivotal trace. It is not an unstated extension of a
partially defined sphere functional. For composable full
maps $u:Y\to X$ and $v:X\to Y$, finite homogeneous expansion
and pivotal cyclicity give
\begin{equation}\label{eq:orbit-cyclic}
 \tau_X(uv)=\sum_h\operatorname{tr}_X(u_hv_{h^{-1}})
 =\sum_h\operatorname{tr}_Y(v_{h^{-1}}u_h)=\tau_Y(vu).
\end{equation}

\begin{thm}[Orbit completeness]
\label{thm:orbit-completeness}
Assume Definition~\ref{def:hss}. Choose a set $J\subset I$
of representatives of the $H$-orbits, and suppose every
$K_Y$, $Y\in J$, is finite. For a homogeneous object $X$,
the full Hom spaces $\Hom(Y,X)$ and $\Hom(X,Y)$ are
finite-dimensional, their pairing
\[
 (u,v)\longmapsto\tau_X(uv)
\]
is perfect, and only finitely many $Y\in J$ contribute.
For any trace-dual full Hom bases $\{u_{Y,j}\}$ and
$\{v_{Y,j}\}$ one has
\begin{equation}\label{eq:orbit-completeness}
 \sum_{Y\in J}\frac{d(Y)}{|K_Y|}
       \sum_j u_{Y,j}v_{Y,j}=\id_X.
\end{equation}
No finiteness of $H$ or of all of $\ker\partial$ is assumed.
\end{thm}
\begin{proof}
Choose a finite neutral decomposition of $X$, with distinct
neutral-simple representatives $i$ and multiplicity maps
$q_{i,r}:i\to X$, $p_{i,r}:X\to i$ satisfying
\[
 p_{i,r}q_{j,s}=\delta_{ij}\delta_{rs}\id_i,
 \qquad \sum_{i,r}q_{i,r}p_{i,r}=\id_X.
\]
Fix $Y\in J$. A summand $i$ contributes only if it is in the
orbit of $Y$. For each such $i$, choose a degree-$h_i$
isomorphism $t_i:Y\to i$. The degrees of isomorphisms
$Y\to i$ are exactly $h_iK_Y$. Each homogeneous space is
one-dimensional by Lemma~\ref{lem:homogeneous-orbits}.
Thus both full Hom spaces are finite-dimensional, and their
dimension is $|K_Y|$ times the sum of these multiplicities.
Only the finitely many orbits meeting the decomposition of
$X$ can contribute.

For $k\in K_Y$, choose a homogeneous automorphism $a_k$ of
degree $k$ and its genuine inverse. The maps
\[
 u_{i,r,k}=q_{i,r}t_i a_k
\]
form a basis of $\Hom(Y,X)$. We claim that their trace-dual
basis is
\[
 v_{i,r,k}=\frac{1}{d(i)}a_k^{-1}t_i^{-1}p_{i,r}.
\]
By \eqref{eq:orbit-cyclic}, a mixed pairing has the factor
$p_{j,s}q_{i,r}$ and vanishes unless $i=j$, $r=s$.
In the remaining case it reduces to the neutral trace of
$a_\ell^{-1}a_k/d(i)$ on $Y$. This is zero if $k\ne\ell$,
because its degree is not one. If $k=\ell$, it is
$d(Y)/d(i)=1$. The last equality follows from pivotal
cyclicity applied to $t_i$ and $t_i^{-1}$.
This proves perfectness and the asserted dual bases.

For each fixed $i,r$, their composition sum is
\[
 \sum_{k\in K_Y}u_{i,r,k}v_{i,r,k}
 =\frac{|K_Y|}{d(i)}q_{i,r}p_{i,r}.
\]
Multiplication by $d(Y)/|K_Y|$ therefore gives the neutral
multiplicity projector $q_{i,r}p_{i,r}$. Summing proves
\eqref{eq:orbit-completeness}. The inverse-pairing tensor
is basis independent, so the formula holds for any trace-dual
bases. No multiplicatively coherent choice of the $a_k$ is
needed; each is paired with its own inverse.
\end{proof}

\begin{eg}[Two different stabilizer normalizations]
For the linearized one-object $2$-group of $(\Pi_2\to1)$ with
$\Pi_2$ finite, $J=\{X\}$, $K_X=\Pi_2$, $d(X)=1$, and the full
trace-dual bases are $e_a,e_{-a}$. Formula
\eqref{eq:orbit-completeness} is
\[
 \frac1{|\Pi_2|}\sum_{a\in \Pi_2}e_ae_{-a}=\id_X.
\]
For $\Pi_2$-graded vector spaces with all homogeneous linear
maps, the neutral simples $L_a$ form one regular $\Pi_2$-orbit.
Its stabilizer is trivial. Taking representative $L_0$,
the full Hom space to $L_b$ is one-dimensional in degree
$b$, and the formula has coefficient one, with no $|\Pi_2|$
factor. Finite-support objects give the same example for
infinite $\Pi_2$, because the relevant Hom spaces remain finite.
\end{eg}

\begin{rmk}[Representative systems remain separate]
The theorem gives the normalization for homogeneous orbits
and full Hom pairings. It does
not identify these orbits with geometric annular equivalence,
or prove that the pairing used by an Alterfold surgery is
$\tau$. Those comparisons must be supplied before applying
\eqref{eq:orbit-completeness} to a geometric move. In
particular, neither a full TQFT construction nor an
all-dimensional four-axiom theorem is inferred here.
\end{rmk}

\subsubsection{Annular equivalence and homogeneous orbits}
\label{subsec:graphical-annular-orbits}

In the graphical model of Theorem~\ref{thm:graphicalbridge},
one annular representative relation can be identified explicitly.
The relevant case is $k=1$, $n=2$: the relative annulus
$I\times(I\setminus\mathring I_0)$ has two rectangular
components. We keep the product side collars and require the
inner and outer rectangles to have their specified product
relative extension classes. All coupons remain filling typed.

\begin{prop}[Annular classes in the two-strip graphical model]
\label{prop:graphical-annular-orbits}
Assume the graphical input of Theorem~\ref{thm:graphicalbridge}.
Let $p,q$ be neutral primitive projectors on word objects,
with images the neutral simples $X,Y$.
For the two-strip annuli just specified, the following hold.
\begin{enumerate}
\item After taking the $p$- and $q$-corners, every annular
action is a finite sum of maps
\begin{equation}\label{eq:two-strip-action}
 \mathcal A_{u,v}(x)=uxv,\qquad
 u\in\Hom^h(X,Y),\quad
 v\in\Hom^{h^{-1}}(Y,X),\quad
 x\in\End^1(X).
\end{equation}
Conversely, each such pair gives an admissible two-strip
annular action.
\item The projectors $p,q$ are annular equivalent in this
model if and only if $X,Y$ lie in the same homogeneous
$H$-orbit.
\end{enumerate}
\end{prop}
\begin{proof}
Use the normal coordinate of the rectangle as the vertical
composition direction. The upper strip carries a map
$u:X\to Y$; the lower strip carries a map $v:Y\to X$.
Each strip is an actual disk, so its complete decorated
diagram reduces by its disk operation to its rectangular
Hom vector. This reduction keeps its boundary collar and
its relative extension class. Any closed strings or further
coupons in the strip are included in that vector.

If the upper and lower degrees are $h$ and $\ell$, the
stacked rectangle has degree $h\ell$, because the middle
product cap is neutral. No horizontal whisker occurs in
this fixed vertical stacking convention, and the side
collars are the prescribed products. The output product
cap therefore requires $h\ell=1$, or $\ell=h^{-1}$.
Conversely, that equality gives exactly the product output
class when the two cap-typed strip vectors are pasted to
the product input. They can be inserted as actual coupons
with retained rectangular collars, without a bare
zero-dimensional defect.

For word objects before taking corners, let the reduced
strip vectors be $\widetilde u,\widetilde v$. Inserting the
neutral endpoint projectors gives
$u=q\widetilde u p$ and $v=p\widetilde v q$, with their
degrees unchanged. This proves \eqref{eq:two-strip-action}.
Finite linear combinations of annular diagrams give finite
sums of these expressions.

Suppose an annular action takes $p$ to $q$. Cornering its
output does not change that equality. Hence
\[
 \id_Y=\sum_j u_jv_j
\]
for finitely many inverse-degree homogeneous pairs.
At least one term is nonzero, so at least one homogeneous
map $u_j:X\to Y$ is nonzero. By
Lemma~\ref{lem:homogeneous-orbits}, such a map between
neutral simples is a scalar multiple of a homogeneous
isomorphism. Thus $X,Y$ are in the same $H$-orbit.

Conversely, choose a homogeneous isomorphism $u:X\to Y$
and its genuine inverse $v$. The annulus $u(-)v$ takes
$\id_X$ to $\id_Y$, and the annulus $v(-)u$ takes
$\id_Y$ to $\id_X$. Their cap degrees are inverse and
their complete output caps are products. This proves the
equivalence.
\end{proof}

The full-Hom pairing in this model is also explicit. For
$u:Y\to X$ and $v:X\to Y$, closing the stacked rectangle
in matching inverse degrees gives its neutral pivotal
trace. In other degree pairs the total cap is nonneutral,
so the zero extension of
Proposition~\ref{prop:packpairing} gives zero. The resulting
pairing is precisely
\[
 B(u,v)=\tau_X(uv)
\]
with $\tau$ defined in \eqref{eq:orbit-trace}.

\begin{coro}[Full annular contraction]
\label{cor:graphical-annular-completeness}
Choose one neutral-simple representative $Y$ per
two-strip annular class, and suppose each stabilizer $K_Y$
is finite. For any homogeneous object $X$, choose homogeneous
bases of the full Hom spaces $u_{Y,j}:Y\to X$ and their $\tau$-dual bases
$v_{Y,j}:X\to Y$. The corresponding annular contractions
satisfy
\[
 \sum_Y\frac{d(Y)}{|K_Y|}
       \sum_j\mathcal A_{u_{Y,j},v_{Y,j}}(\id_Y)
 =\id_X.
\]
These bases give individual admissible two-strip annuli.
The contraction depends only on the inverse-pairing tensor.
An expression in nonhomogeneous bases is interpreted after
collecting its matching-sector tensor components; its
individual mixed pure tensors need not be admissible annuli.
\end{coro}
\begin{proof}
Proposition~\ref{prop:graphical-annular-orbits} identifies
the representative classes, and the preceding calculation
identifies the pairing. The claim is therefore
Theorem~\ref{thm:orbit-completeness}, with composition
realized by the two strips. That theorem also supplies
the required finiteness.
\end{proof}

For this particular representative and pairing convention,
the stabilizer is the required denominator. Indeed, if
$X$ is neutral simple, only its orbit representative $Y$
contributes, and the unweighted contraction is
$|K_Y|\id_X/d(Y)$. A coefficient $d(Y)/\mu(Y)$ gives
the identity exactly when $\mu(Y)=|K_Y|$. In particular,
retaining $\mu(Y)=1$ need not work for this full-Hom
contraction. This statement fixes the representative,
pairing and coefficient convention; it does not exclude
other interface normalizations.

There is a useful finiteness consequence. If one exact
$G$-degree contains finitely many neutral-simple classes
and contains $Y$ with finite-dimensional full $\End(Y)$,
then $\Pi_2=\ker\partial$ is finite. The $\Pi_2$-orbit of $Y$
lies in that finite set, its stabilizer is $K_Y$, and
\[
 \dim_\C\End(Y)=|K_Y|,\qquad
 |\Pi_2|=[\Pi_2:K_Y]|K_Y|<\infty.
\]
This does not contradict the infinite-$\Pi_2$ regular-orbit
example, where the set of neutral simples in the single
exact $G$-degree is infinite.

\begin{rmk}[Annular identity versus a bulk surgery]
The proposition and corollary concern the actual
two-dimensional graphical annulus with product input,
output and side data. They identify its representative
classes and its full-Hom contraction. They do not prove
that this entire annular contraction is realized by a
legal three-dimensional bulk surgery with arbitrary
fixed external data. Such an application must supply the
complete shell or compensated block and verify its
interface identifications. No claim about arbitrary
annular operations outside this graphical model, or
about the all-dimensional construction, follows from
this local comparison.
\end{rmk}

\end{document}